\documentclass[11pt]{article}
\usepackage{fullpage}
\usepackage{mathrsfs}
\usepackage{float}
\usepackage{amsmath, amsfonts, amssymb, amsthm, amsbsy, amscd, bm,
	bbm, mathtools, multirow,multicol
} 
\usepackage{array}
\usepackage{booktabs}
\usepackage{mathabx}
\usepackage{graphicx}
\usepackage[small,bf]{caption}
\usepackage{subcaption}
\usepackage{color,xcolor}
\usepackage{ifthen}
\usepackage{xspace}
\usepackage{algorithm, algorithmic}
\usepackage[colorlinks,citecolor={blue},urlcolor={blue},linkcolor={blue}]{hyperref}
\usepackage{url}
\usepackage{tocbibind}
\usepackage{authblk}

\usepackage{thmtools}
\usepackage{bm,bbm}
\usepackage{tikz}
\usepackage{multirow,multicol}
\usepackage{enumitem}
\usepackage{geometry}
\usepackage{titletoc}

\usepackage[round, sort]{natbib}

\makeatletter
\renewcommand{\@fnsymbol}[1]{%
	\ifcase#1\or
	\ensuremath{*}\or
	\ensuremath{\S}\or
	\ensuremath{\ddagger}\or
	\ensuremath{\dagger}\or       
	\ensuremath{\P}\else
	\@ctrerr
	\fi
}
\makeatother

\DeclareGraphicsExtensions{.eps,.pdf}
\graphicspath{{figs/}}
\newcommand\E{\mathbb{E}}
\renewcommand\P{\mathbb{P}}

\newcommand\wt{\widetilde}
\newcommand\wh{\widehat}
\newcommand{\iid}{\overset{\scriptsize{\mbox{i.i.d.}}}{\sim}}

\DeclareMathOperator*{\argmin}{argmin}

\DeclareMathOperator*{\Var}{Var}

\newcommand{\R}{\mathbb{R}}
\newcommand\T{\mathcal{T}}

\newcommand\A{{\mathcal{A}}}

\newcommand\F{\mathcal{F}}

\newcommand\loss{\mathcal{L}}

\newcommand\D{{\mathfrak{D}}}

\newcommand\Y{{\mathcal{Y}}}
\newcommand\X{{\mathcal{X}}}

\newcommand\1{{(1)}}

\newcommand\0{{(0)}}

\newcommand\bias{{\mbox{\scriptsize{\normalfont{bias}}}}}

\newcommand\forest{{\{ \T_l \}_{l=1}^L}}

\newcommand\newforest{{\mathcal{E}}} 

\newtheorem{theorem}{Theorem}[section]
\newtheorem{corollary}[theorem]{Corollary}

\newtheorem{proposition}[theorem]{Proposition}
\newtheorem{definition}[theorem]{Definition}
\newtheorem{lemma}[theorem]{Lemma}
\newtheorem{remark}{Remark}[section]
\newtheorem{example}{Example}[section]

\newtheorem{condition}{Condition}
\newtheorem{conditionalt}{Condition}[condition]
\newenvironment{conditionp}[1]{
	\renewcommand\theconditionalt{#1}
	\conditionalt
}{\endconditionalt}

\newtheorem{step}{Step}
\newtheorem{stepalt}{Step}[step]
\newenvironment{stepp}[1]{
	\renewcommand\thestepalt{#1}
	\stepalt
}{\endstepalt}

\newcommand{\tech}[1]{\textcolor{black}{#1}}

\newcommand{\writing}[1]{{\textcolor{black}{#1}}}

\makeatletter
\def\namedlabel#1#2{\begingroup
	#2%
	\def\@currentlabel{#2}%
	\phantomsection\label{#1}\endgroup
}
\makeatother

\title{Oracle Inequalities for Honest Trees and Honest Forests and
	the Implications for Pruning}
\author[1]{Linxi Liu \thanks{The two authors contributed equally and
		their names are listed alphabetically.} \thanks{Correspondence to linxi\_liu@pitt.edu.}}
\author[1]{Shi Qu \protect \footnotemark[1]}
\affil[1]{Department of Statistics, University of Pittsburgh}
\date{\today}

\begin{document}
\maketitle

\begin{abstract}
We study honest trees and honest forests in the context of
nonparametric regression. When the dimension may grow
with sample size, we provide empirical risk bounds and establish
oracle inequalities for both methods. Among the many implications of
these inequalities, we investigate how they guide the pruning of
tree-based methods. Informed by the risk bounds, we
propose a cost-complexity pruning strategy. We demonstrate that the
pruned tree or forest estimator can adapt to the underlying features
of the true regression function. This includes adaptation to unknown 
smoothness and sparsity. We also show that, with an
appropriate design of tree-based methods and a tailored pruning procedure, the statistical adaptation is
near-optimal.  
\end{abstract}

\section{Introduction}
\label{sec:intro}

Tree-based methods, especially tree ensembles, have been widely applied
across disciplines and have achieved great success during the past
decade. For example, in causal inference, random forests (RF,
\cite{amit1997,ho1998,breiman2001random}) and Bayesian additive
regression trees (BART, \cite{chipman2010}) represent the
state-of-the-art methods for estimating heterogeneous causal 
effects
\citep{wager2018,hill2011,hahn2020,wager2019observational,athey2019,ting2025}. However,
despite their widespread popularity, the theoretical foundations of
tree-based methods remain an active area of research 
\citep{biau2008,biau2012analysis,scornet2015,scornet2016,denil2014,chi2022,syrgkanis2020,mentch2016,
  arlot2014analysis,mourtada2020,cattaneo2023inference,rockova2019,castillo2021uncertainty}.
Several open problems are still under investigation.  As a motivating example, in the aforementioned causal inference problem, 
it remains unclear how tree-based methods, especially tree ensembles, can effectively trade off bias and variance to achieve optimal statistical adaptation. 

This work aims to investigate the bias-variance trade-off for tree-based methods, including both single-tree methods and tree ensembles, by establishing empirical risk bounds and oracle inequalities in the context of nonparametric regression.

In the literature on high-dimensional statistics, empirical risk bounds and oracle inequalities for
sequence models and linear regression models have been extensively studied. By
providing a clear bias-variance decomposition, sharp oracle
inequalities play a central role in revealing how these models 
achieve optimal statistical adaptation. In particular, they guide the design of
model regularization, the investigation of consistency rates, and the
study of model selection properties (see references 
\cite{foster1994,donoho1994,birge2001,bunea2006aggregation,bickel2009simultaneous}, for
example, among many others). In the Bayesian
framework, these inequalities are also informative for choosing an
appropriate 
prior distribution and deriving posterior contraction rates
\citep{castillo2014bayeslasso}. In addition to sequence models and linear regression models, \cite{schmidt2020nonparametric} has recently established oracle-type inequalities for deep ReLU networks.  

In contrast, for tree-based methods, such types of inequalities have not been sufficiently studied. In the literature, \cite{gey2005} first derived oracle inequalities for penalized classification and regression trees (CART, \cite{breiman1984classification}), with a  primary focus on the regression setting. 
More recently, \cite{klusowski2024} studied a specific type of CART
and RF estimators constructed using the greedy algorithm, establishing the corresponding excess risk bounds and oracle inequalities. 

In this work, we mainly consider trees and
forest-type tree ensembles as an average of trees with
{\em predetermined} weights (forests). The complexity of trees and forests is naturally
indexed by their depth. For both trees and forests, we define empirical risk with {\em honesty} to avoid overfitting and
 better adapt to data heterogeneity
\citep{biau2012analysis,denil2014,athey2019}. Our first set of theoretical results provides lower and upper bounds for the empirical risk associated with honest trees and forests, which clearly reveals a bias-variance decomposition. Next, at any given depth, for the honest tree or honest forest estimator obtained by minimizing the empirical risk {\em globally}, we establish oracle inequalities to rigorously quantify the variance inflation due to searching over the tree or forest space.

These technical devices can be useful in different scenarios. In particular, they guide the design of the pruning algorithm. When training tree-based methods, pruning \citep{breiman1984classification,friedman2008predictive,brianliu2026} is widely applied to avoid overfitting in deep levels and to adapt to data heterogeneity. Despite its ubiquitous usage, however, the theoretical understanding of how pruning works is limited. Oracle inequalities, in particular the
variance component in the prediction error bound, shed
light on the design of pruning procedures. In this work, we show that, in pruning, with an oracle-inequality-informed regularization term, honest trees and honest forests can effectively trade off bias and variance, achieving near-optimal statistical adaptation over \tech{H\"older space} with an unknown smoothness parameter or
an unknown sparsity level.

The remainder of the paper is organized as follows. In Section
\ref{sec:notations}, we introduce a decision-theoretic framework for learning honest trees and forests. In Sections~\ref{sec:tree} and~\ref{sec:forest}, we establish oracle inequalities for honest trees and forests, respectively. In Section~\ref{sec:pruning}, we demonstrate how these inequalities guide the pruning of tree-based methods and study when tree-based methods can achieve optimal statistical adaptation. 

\section{A decision-theoretic framework for fitting tree-based methods with honesty}
\label{sec:notations}

We mainly focus on the nonparametric regression problem. $X \in \mathbb{R}^d$ denotes a set of potential explanatory
variables and $Y$ is the outcome of interest. We assume that the
support of $X$ is $\Omega = [0, 1]^d$ and $\mu$ is the Lebesgue
measure on $\Omega$. The underlying true
conditional expectation of $Y$ given $X$, or $\E(Y |X)$, is denoted as
$\eta_0(X)$. We use the following notation to characterize the growth rate of a sequence: $a_n = O(b_n)$, iff there exists a constant $C>0$ such that when $n$ is sufficiently large $|a_n| \leq C |b_n|$; $a_n = \Omega(b_n)$ iff $b_n = O(a_n)$; $a_n = \Theta (b_n) $ iff $a_n = O(b_n)$ and $b_n = O(a_n)$.

In the regression problem, the data model is 
\begin{eqnarray}
  \label{eq:regmodel}
  Y_i = \eta_0(X_i) + \epsilon_i, \quad X_i \iid G_X, \quad \epsilon_i \iid F_\epsilon,
  \quad i = 1, \ldots, n. 
\end{eqnarray}
$F_\epsilon$ denotes the distribution of error terms and satisfies the following condition. 
\begin{conditionp}{Sub-Gaussianity}
  \label{cond:tail}
  $F_\epsilon$ is symmetric around zero and is
    sub-Gaussian with parameter $\sigma$ in the sense that
    $\E_{\epsilon \sim F_\epsilon} \left[ \exp (\epsilon t) \right]
    \leq \exp( \sigma^2 t^2 /s)$ holds for any $t \in \R$.
\end{conditionp}
Under this assumption, $\text{Var}(\epsilon_i) \leq
\sigma^2$. Regarding the regression function $\eta_0$, we assume it is
bounded. 
\begin{conditionp}{Boundedness}
  \label{cond:boundedness}
  There exists $M_\eta >0$, such that $\| \eta_0 \|_\infty
  \leq M_\eta$.
\end{conditionp}
In terms of the marginal distribution of $X$, we impose the following
assumption to ensure that the observations are adequately distributed
across the entire domain $\Omega$. 
\begin{conditionp}{Marginal}
  \label{cond:marginal}
  The marginal distribution on $X$ has a density with respect to the
  Lebesgue measure $\mu$, denoted as $g_X$. The density function $g_X$ is bounded from above and below.
\end{conditionp}
Conditions~\ref{cond:tail}, ~\ref{cond:boundedness}, and~\ref{cond:marginal} are commonly imposed in the theoretical analysis of tree-based methods \citep{klusowski2024,rockova2019,chi2022}. We acknowledge that these conditions may somewhat restrict the scope of our theoretical results.  For example, Condition~\ref{cond:tail} excludes scenarios involving heavy-tailed error distributions, while Condition~\ref{cond:boundedness}
limits our ability to accommodate regression functions with sharp local
variations, such as those characterized by the Besov space. Nevertheless, we adopt these assumptions because the resulting theoretical guarantees remain applicable to a broad range of settings frequently encountered in practice.

Under these model assumptions, we first provide a unified decision-theoretic framework for learning trees and forests with honesty. 

First, following the idea of fitting tree-based methods
with``honesty'' \citep{biau2012analysis,denil2014,athey2019}, we split the full dataset into
two subsets: 
	$D_n^\0= \{ (X_1, Y_1),\ldots,\\ (X_{n_0}, Y_{n_0}) \}$ of size $n_0$ and 
	$D_n^\1 = \{ (X_{n_0+1}, Y_{n_0+1}), \ldots, (X_{n_0+n_1}, Y_{n_0+
		n_1})
	\}$ of size $n_1$. We denote $(X_i, Y_i)$ as $Z_i$.
	We also define $\X_n^\0 = \{ X_1, \ldots,
	X_{n_0} \}$, $\Y_n^\0 = \{Y_1, \ldots, Y_{n_0} \}$, $\X_n^\1 = \{ X_{n_0+1}, \ldots,
	X_{n_0+ n_1} \}$, $\Y_n^\1 = \{Y_{n_0+1}, \ldots, Y_{n_0+n_1} \}$. $n_0$ and $n_1$ satisfy $n_1 = \Theta(n_0)$. 
We use
$D_n^\0$ for learning the conditional mean given a tree
partition and $D_n^\1$ for evaluating the goodness of a tree or
forest topology.

We assume that $n=n_0+n_1$. We may allow the full dimension
$d$ to grow with $n$. Throughout this work, we consider the {\em moderately
	high-dimensional} setting where $\log d = O(\log
n)$. 

The second element is a collection of candidate tree ($\T$) or forest
($\newforest = \forest$) topologies with complexity indexed by the depth $\D$. The complexity of a tree can be alternatively indexed by the number of leaf nodes $t$.

A tree topology is a partition of the sample space. We
denote it as $\T = \{ \Omega_j \}_{j=1}^t$, where each
rectangular subregion $\Omega_j$ is called a leaf node. We
adopt the standard recursive procedure to grow the tree. The
construction starts from the
root $\Omega= [0,1]^d$, which is a depth-0 tree. After one split, the
root becomes a
depth-1 tree. The set of candidate splits is restricted to be 
dyadic splits. As the tree grows, we define the {\em depth of a node} as the number of splits used to generate this node, and {\em the depth of a tree $\T= \{ \Omega_j \}_{j=1}^t$} as the maximum depth of leaf nodes $\Omega_j$. To describe the
recursive step more precisely, suppose that we have 
already constructed a depth-$\D$ tree with $t$ leaf nodes, denoted as $\T= \{ \Omega_j
\}_{j=1}^t$. To perform an additional split, we first randomly
select a node $\Omega_j$ in $\T$. Then, we further split this node into two child nodes at the midpoint of a randomly chosen coordinate, resulting in a
dyadic split.

With this recursive tree-growth procedure, we formally define dyadic
trees as the following. 
\begin{definition}[Dyadic Trees]
	In the recursive tree-growth procedure described above, if we
	restrict the set of candidate splits to be dyadic, the corresponding tree
	partitions are called dyadic trees or dyadic tree topologies. 
\end{definition}

For dyadic trees, we have exact control over the volume of the leaf nodes. Specifically, for a depth-$\D$ node, the volume under the Lebesgue measure is exactly $2^{-\D}$. In addition, the dyadic tree topologies are {\em not} data dependent. These two properties are quite useful in theoretical analysis. Therefore, although slightly restrictive, dyadic trees are frequently considered in theoretical work on tree-based methods \citep{castillo2021uncertainty,liu2023,liu2024}

We further define $\newforest = \forest$ as a forest
topology, which is a collection of dyadic trees. The depth of a forest
is the maximum depth of trees. 

For dyadic trees, we can index the complexity of the tree space using depth. We denote the collection of dyadic tree topologies of depth $\D$ as $\mathbb{T}_\D$ and of depth no more than $\D$ as $\mathbb{T}_\D^\prime$. Similarly,  we denote the collection of forest topologies of depth $\D$ consisting of dyadic trees by $\mathbb{F}_\D$, and that of depth no more than $\D$ by $\mathbb{F}_\D^\prime$.

To estimate the unknown $\eta_0$, on any tree partition $\T = \{\Omega_j \}_{j=1}^t$, we consider the following class of tree-supported regression functions 
\begin{eqnarray}
	\label{eq:spaceF}
	\F_\T \coloneqq \Big \{ \sum_{j=1}^t \beta_j \mathbbm{1}_{\Omega_j}:
	|\beta_j| \leq \tech{M_{n_0}}
	\Big\},
\end{eqnarray}
where $M_{n_0}$ may grow with $n_0$ and also $n$. Here we introduce
the (slowly) growing bound $M_{n_0}$ to avoid the technical
difficulties associated with unbounded functions in the theoretical
analysis. Since the true regression function $\eta_0$ is assumed to be
bounded by $M_\eta$, this assumption does not substantially compromise the accuracy of the estimation. 

Next, we need an appropriate loss function
	$\loss( \cdot,\cdot)$. For the regression problem, we focus on the
	squared error loss.
The commonly used ``overall loss'' and risk function for the
regression problem are $\| \eta- \eta_0 \|_{x_1^n, L_2}^2 = \frac{1}{n}
\sum_{i=1}^n[ \eta(x_i) - \eta_0(x_i) ]^2$ and $\E_{X \sim g_X} [ \eta(X) -
\eta_0(X) ]_2^2$. We present our main
	results with respect to the risk (or the integrated squared error
	loss), while may also use the other norm in the proof.

Lastly, to form an ensemble, we need an appropriate aggregation
scheme. 
Given a collection of tree topologies 
$\newforest = \forest$, $\eta_{\T_l}$ denotes a tree-supported
piece-wise constant 
regression function on $\T_l$. For forest-type ensembles, we consider
an aggregation
scheme of the form
\begin{eqnarray}
	\label{eq:forestdef}
	\eta_\newforest=\eta_{\forest} = \sum_{l=1}^L \frac{1}{L} \eta_{\T_l}.
\end{eqnarray}
More generally, we may define a forest as $ \eta_\newforest=\eta_{\forest} =\sum_{l=1}^L w_l \eta_{\T_l}$, where $w_l$ is a sequence of \emph{fixed} weights that satisfy $w_l > 0$ and $\sum_{l=1}^L w_l =1$. For the rest of the paper, we primarily focus on forests of the form~\eqref{eq:forestdef}, as it is closer to the RF algorithms \writing{whiling acknowledging that
	it is feasible to consider a more general form of forests.}

The decision-theoretic framework for fitting
trees and forests is
risk-based. We calculate the empirical risk associated
with a tree or a forest in two steps. Let $\A$ denote either a given tree partition $\T$ or a given forest topology $\newforest$. 
\begin{stepp}{S1}
	\label{step:1}
	Estimate the conditional means on leaf nodes
	using the first subset of data {$D_n^\0$} through minimizing the
	empirical risk under the loss $\mathcal{L}$. For a forest, this is done separately for all trees within the
	ensemble. The $\A$-supported estimated regression function is denoted as $\hat{\eta}_\A$.
\end{stepp}

For any tree topology $\T$, the estimated
conditional mean on a leaf node {$\Omega_l$} is simply { $\sum_{i=1}^{n_0}
	\mathbbm{1}_{\{x_i \in \Omega_j \}} y_i \\ / (n_j^\0 \vee 1)$}, where
$n_j^\0$ is the size of the set $\X^\0 \cap \Omega_j$. 
It is worthy to emphasize that, for a tree ensemble, estimation of
conditional means for a tree {$\T_l$} is completed \emph{without} looking
at other trees. With the estimated regression function $\hat{\eta}_\A$ given $\A$,
\begin{stepp}{S2}
	\label{step:2}
	Define the empirical risk associated with a
	tree or tree ensemble topology as { $R_n (\A) =
		\frac{1}{n_1}\sum_{i=n_0+1}^{n_0+n_1} \loss( 
		\hat{\eta}_\A(x_i), Y_i)$}, where $\loss(\cdot, \cdot)$ is the
	chosen loss function.
\end{stepp}
The ``best''
depth-$\D$ 
tree or forest structure learned from data is defined as the {\em global} minimizer of the empirical
risk, 
\begin{eqnarray}
	\label{eq:treetopologylearning}
	\widehat{\A}_\D = \argmin_{\A \text{ is a tree or forest
			topology of depth } \leq \D} \hspace{2mm}
	R_n (\A). 
\end{eqnarray} 
The final depth-$\D$ estimate for the regression function is denoted as
$\hat{\eta}_{\widehat{\A}_\D}$, with \emph{both} conditional means on leaf nodes and
tree or forest topology learned from data.

The motivation for fitting trees or forests with honesty can also be
understood from the perspective of selective inference \citep{wager2016adaptiveconcentrationregressiontrees}. We may
view a tree or forest topology $\mathcal{A}$ as a candidate ``model''
for the data, with the function values at the leaf nodes serving as
``model parameters''. From the perspective of selective inference,
one way to avoid using the same data for model selection and parameter
estimation is to estimate the model parameters using one subset of
the data and select an appropriate model using another independent
subset. The aforementioned two-step procedure is precisely an
implementation of this strategy in the context of tree-based methods.

\section{Empirical Risk Bounds and Oracle Inequalities for
		Honest Trees}
\label{sec:tree}
We study honest trees
\tech{in the moderately high-dimensional setting}. In the following, we use $\T$ to denote a dyadic tree topology. Under
the squared error loss, the empirical risk with honesty associated
with $\T$ is 
	$ {R}_n(\T)=\frac{1}{ n_1} \sum_{i=n_0+1}^{n_0+ n_1}
	|Y_i-\hat{\eta}_\T(X_i)|^2$, 
	where $\hat{\eta}_\T$ is the estimator supported by $\T$
	obtained using $D_n^\0$ in Step~\ref{step:1}. We also introduce the centered
	empirical risk as
	\begin{align}
		\label{eq:treeriskcentered}
		\wt{R}_n(\T)=\frac{1}{n_1} \sum_{i=n_0+1}^{n_0+n_1}\Big[
		|Y_i-\hat{\eta}_\T(X_i)|^2 - |Y_i-\eta_0(X_i)|^2\Big].
	\end{align}
	The centered risk is usually inaccessible in practice, as
	$\eta_0$ is unknown. However, the centered empirical risk permits
	a clear bias-variance decomposition and the corresponding bounds for
	$\wt{R}_n(\T)$ are sufficient for theoretical analysis in most scenarios, such as
	establishing oracle inequalities.
	
	\subsection{Complexity of the Tree Space}
	\label{subsec:treecomplexity}
	To better motivate the
	assumptions made in the theoretical analysis, we first provide
	a quantitative characterization of the complexity of the tree space. Rather than
	calculating the metric entropy or the Vapnik-Chervonenkis (VC)
	dimension of the space, we depict the complexity by providing an
	upper bound for the {\em number} of possible forest topologies. This
	is feasible as we consider trees with dyadic splits. For the remainder, we index the tree space by the number of leaf nodes $t$ or the tree depth  $\D$, obtaining a complexity bound as a function of $t$ or $\D$, respectively.
	
	\begin{lemma}[Complexity of the Dyadic Tree Space with at Most $t$
		Leaf Nodes]
		\label{main:lemma:dyadictreecomplexity}
		Let $\mathbb{T}_t^\prime$ denote the collection of all dyadic
		trees with at most $t$ leaf nodes. Then, $\text{Card}(\mathbb{T}_t^\prime) \leq (t-1)!\cdot
		(d+1)^{t-1}$. 
	\end{lemma}
	\begin{proof}
		To grow a dyadic tree with $t$ leaf nodes, we need to apply recursive
		dyadic splits $t-1$ times. When we make the $j$th split, as we already
		obtained an intermediate tree structure with no more than $j$ leaf nodes, we can choose to split any of
		these $j$ nodes along any dimension or stop making a further
		split. There are no more than $j(d+1)$ such choices to
		make the $j$th split. Therefore, the number of possible ways to grow a
		dyadic tree by making $t-1$ recursive dyadic splits is bounded by $(t-1)!\cdot
		(d+1)^{t-1}$. This is also an upper bound for the number of
		different tree structures with $t$ leaf nodes. 
	\end{proof}
	
	\noindent Based on the observation that any depth-$\D$ tree has at most $2^\D$ leaf nodes, we have the following result on the complexity of the tree space of depth $\D$.
	\begin{corollary}[Complexity of the Dyadic Tree Space of Depth $\mathfrak{D}$]
		\label{main:cor:dyadictreecomplexity}
		Let $\mathbb{T}_\D$ denote the collection of all depth-$\D$ dyadic
		trees, defined on the space of covariates $\Omega \subset
		\mathbb{R}^d$. Then $\text{Card}(\mathbb{T}_\D) \leq (2^\D-1)!(d+1)^{2^\D-1}$. 
	\end{corollary}
	
	Examining these bounds closely, we observe that the bound depends on the complexity index, such as the number of leaf nodes $t$ or the depth $\D$, and the dimension $d$. Later we will see, these complexity bounds are closely related to the variance bounds for empirical risk.
	
	\subsection{Empirical Risk Bounds for Honest Trees}
	\label{subsec:treerisk}
	To reveal the bias-variance decomposition, we first introduce
	\begin{align}
		\label{eq:treeapprox}
		\eta_{\T}=\sum_{j=1}^{t}\mathbbm{1}_{\Omega_{j}}\cdot \frac{
			\int_{\Omega_{j}}\eta_{0}(x)g(x)d\mu(x) }{
			\int_{\Omega_{j}}g(x)d\mu(x) }.
	\end{align}
	\tech{This tree-supported function is
		well-defined under Condition~\ref{cond:marginal}}. In
	Proposition~\ref{prop:approx_eta_t} from the
	Supplementary Materials, we show that
	$\eta_{\T}$ is in fact the best $\T$-supported approximation to $\eta_{0}$
	under the integrated squared error loss. With this definition of $\eta_\T$, we decompose the centered empirical risk
	as
	{\normalsize
		\begin{align*}
			\wt{R}_n(\T)&=\frac{1}{ n_1} \sum_{i=n_0+1}^{n_0+ n_1}  
			\Big[|Y_i-\hat{\eta}_\T(X_i)|^2 -
			|Y_i-\eta_\T(X_i)|^2 \Big] \\
			& \hspace{1cm} +\frac{1}{ n_1} \sum_{i=n_0+1}^{n_0+ n_1}
			\Big [|Y_i-\eta_\T(X_i)|^2 - |Y_i-\eta_0(X_i)|^2 \Big].
		\end{align*}
	}
	Intuitively, the summation of the terms $|Y_i-\hat{\eta}_\T(X_i)|^2
	-|Y_i-\eta_\T(X_i)|^2$ corresponds to the variance, whereas the
	summation of the terms $|Y_i-\eta_\T(X_i)|^2-|Y_i-\eta_0(X_i)|^2$ is a
	reflection of the approximation error. Next, we 
	provide a more precise and rigorous characterization of this
	intuition.
	
	We start with the variance bound. To avoid overly deep trees and the
	associated technical difficulties for bounding the variance,
	we define
	\begin{eqnarray}
		\label{eq:maxdepth}
		\D_{\max}= \lfloor \log_2(n/\log n) \rfloor \quad \mbox {and } \quad
		t_{\max}=2^{\D_{\max}},
	\end{eqnarray}
	and only consider trees of depth no more than $\D_{\max}$ or with the
	number of leaf nodes no larger than $t_{\max}$.
	
	With a sample of size $n$, for a tree topology with $t$ leaf nodes, we introduce the following
	quantity, which approximately captures the level of the variance for the 
	appropriately scaled empirical risk,
	\begin{eqnarray}
		\label{eq:Vdef}
		V^2(n,t)=\frac{(t \vee t_{\min})\log (t \vee t_{\min})}{n/ \log n},
	\end{eqnarray}
	where $t_{\min}=2^{\D_{\min}}$ and $\D_{\min}= \lfloor \log_2(n/\log
	n)^{1/10} \rfloor$. We introduce the cutoff $\D_{\min}$, and correspondingly $t_{\min}$, to avoid the difficulty of establishing sharp risk bounds for shallow trees. That is, our strategy for dealing with trees with less than $t_{\min}$ leaf nodes is to only provide a bound as tight as that for a tree with $t_{\min}$ leaf nodes. The exponent $\frac{1}{10}$ in the definition of $\D_{\min}$ can be replaced by any other
	positive value such that at the corresponding depth the bias obviously dominates the variance.
	
	To deal with the unboundedness of $Y_i$, we leverage the~\ref{cond:tail} condition. 
	With the standard concentration bounds for sub-Gaussian random variables, we introduce
	\begin{eqnarray}
		\label{eq:errortruncation}
		A_{n_0}= \bigcap_{i=1}^{n_0}  \left \{
		|\epsilon_i| \leq t_{n_0} = \sqrt{4 \sigma^2 \log n_0}
		\right \}
		\quad
		\mbox{and}
		\quad
		A_{n_1}= \bigcap_{i=n_0+1}^{n_0+n_1}  \left \{
		|\epsilon_i| \leq t_{n_1} = \sqrt{4 \sigma^2 \log n_1}
		\right \}. 
	\end{eqnarray}
	and perform most of the
	theoretical analysis conditional on $A_{n_0}$ and/or $A_{n_1}$.
	
	A technical tool for establishing the variance bound is the
	analysis of the convergence rate of the tree
	estimator 
	obtained in Step~\ref{step:1} given the tree structure.
	\begin{proposition}\label{main:col:mle-approximation}
		In the regression problem~\eqref{eq:regmodel}, assume that Conditions~\ref{cond:boundedness}, ~\ref{cond:tail}, and~\ref{cond:marginal} hold. We also assume that $M_\eta \geq \max(\sigma, 1)$. $\T$ is a dyadic tree. $\eta_\T$, $V(n,t)$, and the event $A_{n_0}$ are defined in~\eqref{eq:treeapprox}, ~\eqref{eq:Vdef}, and~\eqref{eq:errortruncation}, respectively. $M_{n_0}$ in~\eqref{eq:spaceF} satisfies $M_{n_0} \geq M_\eta + 2 t_{n_0}$ and $M_{n_0}\geq \max(\sigma,1)$. Then, when $n_0$ is sufficiently large, for some constant $\delta \in (0, \frac{1}{2}]$, any $b\geq 1$, $\alpha=b V^2(n_0,t)/2 $, $\beta=\frac{1}{n_0}$, and a slowly growing sequence \tech{$M_{n_0} = \Theta( \sqrt{\log n_0})$}, we have 
		\begin{align}
			\label{eq:mletoapprox}
			\nonumber
			&\P \Big\{ E_X [ \hat{\eta}_\T(X) - \eta_\T(X) ]^2 \geq b\cdot V^2(n_0,t)  \Big| A_{n_0} \Big\}\\
			&\hspace{1cm} \leq 14 \cdot \Big(  1+\frac{10M_{n_0}(M_{n_0}+M_\eta+t_n)}{\delta\beta}  \Big)^t \cdot \exp \Big\{  - \frac{\delta^2(1-\delta) \alpha n_0}{15(1+\delta)(M_{n_0}+3M_\eta+2t_n)^4}  \Big\}.
		\end{align}
	\end{proposition}
The proof of the proposition is provided in Section~\ref{subsec:cartMLEconvergence} of the Supplementary Materials. Although a number of existing results establish convergence rates for tree estimators \citep{wager2016adaptiveconcentrationregressiontrees, chi2022,NEURIPS2023_b418964b,klusowski2024,rockova2019, castillo2021uncertainty}, Proposition~\ref{main:col:mle-approximation} provides a characterization from a slightly different perspective. Rather than directly studying convergence to the true regression function $\eta_0$, it establishes that, given a tree structure $\T$, the empirical risk minimizer converges to the best approximation $\eta_\T$ with high probability. In terms of characterization of the convergence, the work of 
\cite{wager2016adaptiveconcentrationregressiontrees} and \cite{castillo2021uncertainty} studied convergence properties in a similar flavor. In fact, their results are under the {\em stronger} supnorm. To establish the convergence rates, the former work assumes that each split allocates at least an $\alpha \in (0,\frac{1}{2}]$ fraction of the data points in the parent node to each child node, a condition commonly referred to as $\alpha$-regularity in the literature, and that each leaf node contains a sufficient number of data points. In the latter work, the authors employ Haar wavelets to facilitate a multiresolution analysis of tree-supported functions. Using this representation, they first establish posterior contraction rates toward the best approximation under the supnorm and subsequently develop uncertainty quantification results for Bayesian CART. Most of the remaining works directly characterize convergence to the true regression function. These include prediction error bounds under the sufficient impurity decrease (SID) condition \citep{chi2022,NEURIPS2023_b418964b}, convergence rates for CART estimators constructed via a greedy splitting algorithm \citep{klusowski2024}, and posterior contraction rates for Bayesian CART over H\"older classes \citep{rockova2019}.

	After carefully checking the statement in~\eqref{eq:mletoapprox},  we notice that with a target rate $b V^2(n,t)$, the probability of seeing an ill-behaved estimator is exponentially small. In fact, with the complexity bounds for the tree spaces provided in Section~\ref{subsec:treecomplexity},  we can further claim that, in the moderately high-dimensional setting, for {\em all} potential tree topologies under consideration, the estimator obtained in Step~\ref{step:1} is close to the best approximation simultaneously. A rigorous characterization is as follows. 
	
	With dyadic trees, let 
	\[\mathcal{C}_\D=\bigcup_{ \T \in \mathbb{T}_\D} \Big\{ D_n^{(0)}:
	\|\hat{\eta}_\T-\eta_\T \|_X^2\geq b\cdot V^2(n_0,2^\D)  \Big\}.
	\]
	The set $\mathcal{C}_\D$ is a subset of the sample space in which, for
	{\em any} potential depth-$\D$ tree topologies, the tree estimator obtained in Step~\ref{step:1} is ill-behaved. We further define
	\[\mathcal{B}_n=\Big( \bigcup_{\D=0}^{\D_{\max}} \mathcal{C}_\D
	\Big)^\complement.\]
	Then, the set $\mathcal{B}_n$ is the subset of the sample space where, for
	{\em all} tree topologies considered in the estimation procedure, the
	estimator in Step~\ref{step:1} based on the first subset of
	data is close to the best approximation. The following lemma
        shows that the event $\mathcal{B}_n$ occurs with high probability, and its
        proof is provided in
        Section~\ref{sec:uniform-tree} of the
        Supplementary Materials.
        
	\begin{lemma}\label{main:lem:tree-mle-concentration2}
		In the same setting as in Proposition~\ref{main:col:mle-approximation}, assume that $b=\Theta(\log^2 n_0)$, where $b$ appears in the definition of $\mathcal{B}_n$. Then, $\lim_{n_0\rightarrow +\infty} \P\Big( \mathcal{B}_n \Big)=1.$
	\end{lemma}
	
	With this lemma, we are ready to bound the variance component $\frac{1}{ n_1} \sum_{i=n_0+1}^{n_0+ n_1}[ |Y_i-\hat{\eta}_\T(X_i)|^2 - |Y_i-\eta_\T(X_i)|^2]$. For honest trees, a key step to establishing such a bound is to condition on the event $\mathcal{B}_n$. Intuitively, conditional on $\mathcal{B}_n$, the estimates on the leaf nodes from Step~\ref{step:1} are always ``close" to the tree approximation. Consequently, when evaluating the risk using the second subset, the difference between the terms $|Y_i-\hat{\eta}_\T(X_i)|^2 - |Y_i-\eta_\T(X_i)|^2$ is expected to be small on average. In particular, in the moderately high-dimensional setting, when $n_0$ and $n_1$ are large enough, for some constant $\delta \in (0, \frac{1}{2}]$, we expect the following bounds to hold simultaneously for all trees with $\D \leq \D_{\max}$ with high probability: 
	\begin{align*}
	- \delta bV^2(n_1,2^\D) - \frac{\delta}{n_1} - (1-\delta) b V^2(n_0,2^\D) 
	&\leq
	\frac{1}{n_1} \sum_{i=n_0+1}^{n_0+ n_1} \Big[ |Y_i-\hat{\eta}_\T(X_i)|^2 -
	|Y_i-\eta_\T(X_i)|^2\Big] \\
	&\hspace{0.3in}
	\leq
	\delta bV^2(n_1,2^\D)+\frac{\delta}{n_1} + (1+\delta) b V^2(n_0,2^\D).  
\end{align*}

	We then proceed to provide a bound for the bias part, mostly captured by  the terms $|Y_i-\eta_\T(X_i)|^2 - |Y_i-\eta_0(X_i)|^2$. Here, we present a lower bound for the bias terms for a fixed tree topology $\T$ with depth $\D$, deferring the proof and a similar upper bound to Sections~\ref{subsubsec:treerisklowerbound} and ~\ref{sec:upper-risk-tree-section} of the Supplementary Materials, respectively. Since the tail probability decays exponentially fast, it is not hard to show that the bias bound holds uniformly for {\em all} trees of depth no more than $\D_{\max}$ with high probability.
	
	\begin{lemma}\label{main:lem:bias-upper-modified}
		The assumptions are the same as those in Proposition~\ref{main:col:mle-approximation}. $\T$ is a depth-$\D$ tree. For some constant $c_0\in (0,1)$, any $q>0$, we have the following probabilistic statement on the lower bound 
		\begin{align}
			&\P \bigg( \frac{1}{n_1} \sum_{i=n_0+1}^{n_0+ n_1}
			\Big[ |Y_i-\eta_\T(X_i)|^2  - |Y_i-\eta_0(X_i)|^2 \Big] \label{main:eq:bias-upper-modified-1} \\
			& \hspace{0.5in}
			\leq  (1-c_0) \| \eta_0 - \eta_\T \|_X^2 - 2 \sigma^2 c_0  q V^2(n_1,2^\D) \Big| A_{n_1} \bigg)
			\leq \exp \Big\{-c_{2} n_1 q V^2(n_1,2^\D) \Big\}, \notag
		\end{align}
		where $c_2=\frac{c_0^2}{8 M_\eta^2 c_0+ 32 M_\eta^2}\sigma^2>0$. 
	\end{lemma}
	
	Combining the results for bias and variance, we obtain the following empirical risk bounds, which hold uniformly for all trees
	that satisfy $\D \leq \D_{\max}$ conditional on the event $\mathcal{B}_n$.
	
	\begin{theorem}[Empirical Risk Bounds for Honest Trees with Dyadic Splits]
		\label{thm:treeriskbound}
	In the regression problem~\eqref{eq:regmodel} of moderately high dimensions, assume that Conditions~\ref{cond:boundedness}, ~\ref{cond:tail}, and~\ref{cond:marginal} hold, and $M_\eta \geq \max(\sigma, 1)$. We consider dyadic trees. $M_{n_0}$ in~\eqref{eq:spaceF} satisfies $M_{n_0} \geq \max(\sigma,1)$ and $M_\eta + 2 t_{n_0} \leq M_{n_0} = \Theta{(\sqrt{\log n})} $. Then, when $n_0$ and $n_1$ are sufficiently large, for some constants $\delta \in (0, \frac{1}{2}]$ and $c_0 \in (0, 1)$, $b = \Theta(\log^2 n_0)$, and any $q >1$, the empirical risk has a lower bound in the sense 
		\begin{align*}
			&\lim_{n\rightarrow
				+\infty}\mathbbm{1}(D_n^{(0)}\in \mathcal{B}_n \cap A_{n_0}) \cdot \P\Big( \bigcup_{\D=0}^{\D_{\max}} \Big\{ \exists \T \in \mathbb{T}_\D: \wt{R}_n(\T) <  (1-c_0) \| \eta_0 - \eta_\T \|_X^2 \\
			&\hspace{1.6in} - [2 \sigma^2 c_0 q+\delta b]
			V^2(n_1,2^\D)- \frac{\delta}{n_1} - (1-\delta) b V^2(n_0,2^\D)  \Big\} \Big| D_n^{(0)}  \Big) =0.
		\end{align*}
		Meanwhile, we establish a risk upper bound in the following form,
		\begin{align*}
			&\lim_{n\rightarrow +\infty} \mathbbm{1} (D_n^{(0)}\in
			\mathcal{B}_n \cap A_{n_0}) \cdot \P \Big( \bigcup_{\D=0}^{\D_{\max}}
			\Big\{ \exists \T \in \mathbb{T}_\D: \wt{R}_n(\T) >
			(1+c_0) \| \eta_0 - \eta_\T \|_X^2
			\\
			&\hspace{1.6in}+ [2\sigma^2 c_0 q+ \delta b]
			V^2(n_1,2^\D) +\frac{\delta}{ n_1}
			+ (1+\delta) b V^2(n_0,2^\D)\Big\} \Big| D_n^{(0)}  \Big) =0.
		\end{align*}
	\end{theorem}

	The proof of Theorem~\ref{thm:treeriskbound} is provided in Sections~\ref{subsubsec:treerisklowerbound} and ~\ref{sec:upper-risk-tree-section} of the Supplementary Materials. These results present a clear bias-variance decomposition for empirical risk. In particular, they suggest that the variance in the empirical risk $\wt{R}_n$ for honest trees comes mainly from two sources: the terms containing $b V^2(n_0, 2^\D)$ capture the variance due to the estimation of the regression function in leaf nodes using the first subset $D_n^\0$ in Step~\ref{step:1}, and the term $(2 \sigma^2 c_0 q + \delta b) V^2(n_1, 2^\D) + \frac{1}{n_1}$ corresponds to the variance attributed to risk evaluation using the second subset $D_n^\1$ in Step~\ref{step:2}. 
	
Several results on empirical risk bounds for regression tree estimators have been established in the literature, although most rely on a different set of assumptions. In particular, \cite{wager2016adaptiveconcentrationregressiontrees} impose the $\alpha$-regularity assumption on tree partitions and derive a bound for the variance component of the generalization risk of the form
$O((\log n + \log d)/k)$, where $k$ denotes the minimum number of data points in a leaf node.  Under the $\alpha$-regularity assumption, for a tree with $t$ leaf nodes, $k$ is of the order of $n/t$ when the tree partition is sufficiently balanced. Consequently, their bound is comparable to ours for balanced tree partitions. More recently, \cite{klusowski2024} establish empirical risk bounds for CART estimators constructed via a greedy algorithm. For a depth-$\D$ tree estimator, the resulting bound for the variance
component is approximately of the order of $1/\D$.

\subsection{Oracle Inequalities For Honest Trees}
\label{subsec:treeoracle}
In this subsection, we establish oracle inequalities for dyadic trees under honesty. At any depth $\D$, the optimal tree topology that can provide the best approximation to
	$\eta_0$ under the integrated
	squared error loss is :  
	\[\T^\star_\D = \argmin_{\T \in \mathbb{T}^\prime_\D} \| \eta_0 -
	\eta_\T \|_X^2.
	\]
The optimal depth-$\D$ tree structure is the oracle information in the regression tree problem: it is inaccessible in practice but plays a key role in constructing a well-performing tree estimator for $\eta_0$. If this information were available, we could define a depth-$\D$ tree estimator based on the dataset $D_n^{(0)} \cup D_n^{(1)}$ of size $n$ as 
\begin{eqnarray*}
	\hat{\eta}_\D^{\text{oracle}} = \argmin_{\eta \in \mathcal{F}_{\T_\D^\star}} \frac{1}{n} \sum_{i=1}^n |Y_i -
	\eta(X_i) |^2,
\end{eqnarray*}
where $\mathcal{F}_{\T_\D^\star}$ is the collection of regression functions supported by $\T_\D^\star$. Let $\eta_{\D}^\star = \eta_{\T_\D^\star}$ be the best $\T_\D^\star$-supported approximation to $\eta_0$ under the integrated squared error loss. Based on the definition of $\T_\D^\star$, $\eta_{\D}^\star$ is also the best depth-$\D$ approximation. The prediction error for the oracle estimator at depth $\D$ admits the following decomposition:
\begin{eqnarray*}
  \|  \hat{\eta}_\D^{\text{oracle}} - \eta_0 \|_X^2 = \|
  \eta_{\D}^\star - \eta_0 \|_X^2
  + \| \hat{\eta}_\D^{\text{oracle}}  - \eta_{\D}^\star\|_X^2.
\end{eqnarray*}
For the oracle estimator with dyadic tree partitions, when the error terms $\epsilon_i$ are bounded and satisfy $\mathrm{Var}(\epsilon_i) \geq \sigma^2$, we can establish a risk lower bound by applying Corollary 6 of~\cite{Saumard2012}. Specifically, under several mild assumptions, the result in \cite{Saumard2012} implies that there exists a constant $b^\prime$ such that uniformly over all depths $\D \in [\D_{\min}, u\D_{\max}]$, where $1/10 < u <1$,
\[
  \P \Big( \bigcup_{\D=\D_{\min}}^{u\D_{\max}}
  \Big \{
  \|  \hat{\eta}_\D^{\text{oracle}}  - \eta_{\D}^\star\|_X^2 \geq b^\prime \sigma^2  \cdot \frac{t}{n}
  \Big \}
  \Big)
  \rightarrow 1. 
  \]
 We review this result in detail in Section~\ref{subsec:CARTlowerbound} of the Supplementary Materials.
  Therefore, as $n \rightarrow +\infty$,  with probability tending to 1, uniformly over all depths between $\D_{\min}$ and $u \D_{\max}$, the prediction error for the oracle estimator learned {\em without} sample-splitting has the following lower bound, 
  \begin{align}
\label{main:eq:oraclerate} 
    \|  \hat{\eta}_\D^{\text{oracle}} - \eta_0 \|_X^2 \geq \|
	\eta_{\D}^\star - \eta_0 \|_X^2 + b^\prime \sigma^2  \cdot \frac{t}{n}. 
  \end{align}
	
	In the absence of oracle information, we learn the
	tree topology from data by searching for the {\em global} empirical risk minimizer over
	the tree space
	\begin{eqnarray*}
		\wh{\T}_\D = \argmin_{\T \in \mathbb{T}^\prime_\D} R_n (\T)
		= \argmin_{\T \in \mathbb{T}^\prime_\D} \wt{R}_n (\T) =
		\argmin_{\T \in \mathbb{T}^\prime_\D}
		\frac{1}{n_1}\sum_{i=n_0+1}^{n_0+n_1} \Big[
		|Y_i-\hat{\eta}_\T(X_i)|^2 - |Y_i-\eta_0(X_i)|^2\Big]. 
	\end{eqnarray*}
	\writing{Global optimization has become increasingly feasible with the recent development in mixed integer programming for tree-based methods \citep{bertsimas2007,brianliu2026}}. With the data-dependent tree topology $\wh{\T}_\D$, we then construct the depth-$\D$ tree estimator for the regression function as $\hat{\eta}_\D \coloneqq \hat{\eta}_{\wh{\T}_\D}$, which is a $\wh{\T}_\D$-supported estimator with conditional means on the leaf nodes estimated based on $D_n^\0$ via empirical risk minimization. The estimator $\hat{\eta}_\D$ does not rely on any oracle information and therefore is accessible in practice.
	
	Next, we establish the oracle inequality as prediction error bounds for the estimators $\hat{\eta}_\D \coloneqq \hat{\eta}_{\wh{\T}_\D}$. The result holds at any depth $\D \leq \D_{\max}$. We first introduce several notations. For constants
	$c_0$, $\delta$, and $q$ being the same as those in
	Theorem~\ref{thm:treeriskbound}, let
	\begin{align}
		\label{eq:treevariance}
		\begin{split}
			&V_1 \coloneqq (2\sigma^2 c_0 q + \delta b)V^2(n_1,2^\D) + (1-\delta) b
			V^2(n_0,2^\D)+ \frac{\delta}{n_1} ,\\
			&V_2\coloneqq (2\sigma^2 c_0 q + \delta b) V^2(n_1,2^\D) +
			(1+\delta) b V^2(n_0,2^\D) + \frac{\delta}{n_1}.    
		\end{split}		
	\end{align}
	
	\begin{theorem}\label{main:thm:oracle-tree}
		Under the same setting as Theorem~\ref{thm:treeriskbound}, 
		at any depth $\D \leq \D_{\max}$,  $\eta_{\T^\star_\D}$ and $\hat{\eta}_\D$ are as defined above. 
		For $c_0$, $\delta$, $b$, and $q$ the same as those in Theorem~\ref{thm:treeriskbound}, we introduce 
		\[ r_n(\D) \coloneqq \frac{V_1+V_2}{1-c_0} + b V^2(n_0, 2^\D),
		\]
		where $V_1$ and $V_2$ are as defined in~\eqref{eq:treevariance}. Then, the estimator $\hat{\eta}_{\D}$ has the following prediction error bounds
		\[ \lim_{n \rightarrow +\infty} \P\Big(
		\bigcap_{\D=0}^{\D_{\max}} \Big \{ \| \hat{\eta}_{\D} -
		\eta_0 \|^2_X  \leq \frac{1+c_0}{1-c_0} \cdot \|
		\eta_{\T^\star_\D} - \eta_0 \|^2_X +  r_n(\D) \Big \}\Big) =1. \]         	
	\end{theorem}
	
Although oracle inequalities for tree models have been studied less
extensively than those for linear models, several relevant results have appeared in different strands of the literature. As an illustrative example, \cite{gey2005} consider a sample-splitting strategy and provide oracle inequalities for {\em penalized} regression tree estimators.
Their approach is to view tree partitions as a sequence of candidate
models, followed by adapting the general model selection framework
proposed by~\cite{BirgeMassart2001} to regression trees. More
recently, assuming that the true regression function $\eta_0$ is
additive, \cite{klusowski2024} provides oracle inequalities for greedy
tree estimators without honesty.
	
	In our result, the prediction error bound in
        Theorem~\ref{main:thm:oracle-tree} clearly has two components: 
        the term $\frac{1+c_0}{1-c_0} \cdot \| \eta_{\T_\D^\star} -
        \eta_0 \|^2_X$ characterizes the bias, exactly reflecting how
        well trees of depth no more than $\D$ can approximate the true
        regression function. The term $r_n(\D)$ is a bound for the
        estimation error (variance). Alternatively, we may view this
        term mainly as consisting of the cost of searching over the
        tree space $\mathbb{T}_\D^\prime$. The proof of
        Theorem~\ref{main:thm:oracle-tree} relies on the empirical
        risk bounds shown in Theorem~\ref{thm:treeriskbound} and can
        be found in Section~\ref{sec:oracle-honest-tree} of the
        Supplementary Material. 

        For dyadic trees, comparing the result of
        Theorem~\ref{main:thm:oracle-tree} with the generalization
        error lower bound for the oracle estimator in~\eqref{main:eq:oraclerate}, \tech{we can conclude that, when $c_0$ is sufficiently small, {\em without} oracle information, although we split data to avoid incurring selection bias, the prediction error of the honest tree estimator $\hat{\eta}_{\D}$ only inflates by a logarithmic factor---the cost for searching over the tree space is quite affordable.} Rather surprisingly, the conclusion that the risk at most inflates by a logarithmic factor happens to coincide with the existing oracle-inequality-type results for sequence models and high-dimensional linear models \citep{foster1994,birge2001,bunea2006aggregation,bickel2009simultaneous}.

	\section{{\large Empirical Risk Bounds and Oracle Inequalities for
			Honest Forests}}
	\label{sec:forest}
	We proceed to study honest forests in the moderately
		high-dimensional setting. For any forest topology
	$\newforest = \forest$, to evaluate the empirical risk, we first
	estimate the regression function on the leaf nodes of all $\T_l$'s using the first
	subset of data $D_n^{(0)}$, as described in Step~\ref{step:1}. 
	The corresponding estimators, denoted as $\hat{\eta}_l \coloneqq \hat{\eta}_{\T_l}$, can be
	alternatively viewed as CART estimators that minimizes the usual CART
	empirical risk under the $L^2$-loss on the subset
	$D_n^{(0)}$. Plugging in the tree estimators $\hat{\eta}_l$'s, the
	forest estimator is $\hat{\eta}_{\newforest} = \frac{1}{L}
	\sum_{l=1}^L \hat{\eta}_l$. Then, following Step~\ref{step:2}, the empirical risk associated with
	$\newforest$ under honesty is $R_n (\newforest) =
	\frac{1}{n_1}\sum_{i=n_0+1}^{n_0+n_1} | Y_i -
	\hat{\eta}_{\newforest}(X_i)|^2$. In addition, similar to the analysis
	of honest trees, we introduce the
	centered empirical risk
	\begin{align}
		\label{eq:forestriskcentered-new}
		\wt{R}_n(\newforest)=\frac{1}{n_1} \sum_{i=n_0+1}^{n_0+n_1}\Big[
		|Y_i-\hat{\eta}_{\newforest}(X_i)|^2 - |Y_i-\eta_0(X_i)|^2\Big].
	\end{align}
	
	For the analysis of empirical risk for honest forests, oracle inequalities, and forest pruning, we consider forests constructed from dyadic trees.
	Next, we define the following complexity level to ensure that the forest space is not too complex, so that it is feasible to obtain uniform results over the corresponding space of forests.  
	
	\begin{conditionp}{Complexity}
		\label{cond:complexity}
\writing{ We consider a case where the complexity of the forest space
  remains approximately the same as that of the tree space. More specifically, we assume that the number of possible depth-$\D$ forest topologies is upper bounded by $\exp \{ c_f \cdot \D \cdot 2^{\D} \}$ for some constant $c_f>0$ and the number of trees within a depth-$\D$ forest is at most at the order of $o(\exp\{ 2^\D\})$. }
\end{conditionp}
 In this case, we introduce the following quantity to characterize the variance associated with the honest forest empirical risk 
\[V^2(n,t)=\frac{(t \vee t_{\min})\log (t \vee t_{\min})}{n/ \log
				n}.\]
This quantity remains the same that for honest trees.
	
	\subsection{Empirical Risk Bounds for Honest Forests}
	To reveal the bias-variance decomposition, for each forest
	topology $\newforest = \forest$, we first introduce
	\begin{align}
		\label{eq:forestapprox}
		\eta_{\newforest} \coloneqq \frac{1}{L} \sum_{l=1}^{L} \eta_{\T_l},
		\quad 
		\mbox{where given $\T_l$, $\eta_{\T_l}$ is as defined
			in~\eqref{eq:treeapprox}.}
	\end{align}
	$\eta_\newforest$ is an approximation to the true regression function
	$\eta_0$, {\em not} data-dependent. \tech{Although $\eta_{\newforest}$
		is not guaranteed to be the best approximation to $\eta_0$ supported
		by $\newforest$, we later show that this construction already allows
		for a satisfying approximation to a rich class of functions.} With
	respect to $\eta_\newforest$, we decompose the centered empirical risk
	as
	{\normalsize
		\begin{align*}
			\wt{R}_n(\newforest)&=\frac{1}{ n_1} \sum_{i=n_0+1}^{n_0+ n_1}  
			\Big[|Y_i-\hat{\eta}_{\newforest}(X_i)|^2 -
			|Y_i-\eta_{\newforest}(X_i)|^2 \Big] \\
			& \hspace{1cm} +\frac{1}{ n_1} \sum_{i=n_0+1}^{n_0+ n_1}
			\Big [|Y_i-\eta_{\newforest}(X_i)|^2 - |Y_i-\eta_0(X_i)|^2 \Big].
		\end{align*}
	}
	Similar to the analysis of honest trees, the term in the first line
	mainly captures the variance, while the other term in the second line
	is a bias term. 
	
	To bound the variance, we still introduce $\D_{\max}$, $t_{\max}$,
	$\D_{\min}$ and $t_{\min}$ as in
	Section~\ref{subsec:treerisk} to avoid the difficulty of analyzing overly deep or shallow trees.

	To deal with the unboundedness of $Y_i$'s, we still introduce
	the truncation, as defined
	in~\eqref{eq:errortruncation}.
	
	In the following, we focus on forests with dyadic tree base learners
	and establish empirical risk bounds.  
	Our first step is still to study the convergence properties of
	the estimation of the regression function on leaf nodes in
	Step~\ref{step:1}. For forests consisting of dyadic trees,
	define
	\begin{align*}
		\bar{\mathcal{C}}_\D = \bigcup_{\{\T_l\}_{l=1}^L \in
			\mathbb{F}_\D} \Big\{ D_n^{(0)}: \exists 1\leq l \leq
		L,\text{ such that }  \| \hat{\eta}_{\T_l}-\eta_{\T_l}
		\|_X^2\geq b\cdot V^2(n_0,2^\D) \mbox{ for some } b
		\geq 1  \Big\}.
	\end{align*}
	On the event $\bar{\mathcal{C}}_\D$, for
	{\em all} trees within {\em any} depth-$\D$ forest structure, the estimated 
	regression function on leaf nodes converges to the best
	approximation at the rate $ b\cdot V^2(n_0,2^\D)$. We also define
	\[\bar{\mathcal{B}}_n=\Big( \bigcup_{\D=0}^{\D_{\max}} \bar{\mathcal{C}}_\D
	\Big)^\complement.\]
	The event $\bar{\mathcal{B}}_n$ implies that, for
	{\em all} trees within {\em all} forest structures
	under consideration, the CART-type 
	estimators from Step~\ref{step:1} on $D_n^{(0)} $ behaves
	reasonably well. Similar to the result of
	Lemma~\ref{main:lem:tree-mle-concentration2} for honest trees,
	we can show that the event $\bar{\mathcal{B}}_n$ occurs with probability
	tending to 1. A rigorous characterization of this property and
	the corresponding proof will be provided in
	Section~\ref{subsec:uniform-property-mle-forests} of the Supplementary
	Materials. The event $\bar{\mathcal{B}}_n$ plays a critical
	role in bounding the variance component of the honest forest
	empirical risk. Our strategy is similar to that for honest
	trees: conditional on the event $\bar{\mathcal{B}}_n$, we
	expect modest variance due to risk evaluation on the subset
	$D_n^{(1)}$, as the forest estimators are close to
	$\frac{1}{L}\sum_{l=1}^L \eta_{\T_l}$. 
	
	To establish empirical risk bounds, we first provide upper and lower bounds for $\frac{1}{ n_1} \sum_{i=n_0+1}^{n_0+ n_1}
	[ |Y_i-\hat{\eta}_{\newforest} (X_i)|^2 -
	|Y_i-\eta_{\newforest}(X_i)|^2]$. We take the lower bound as
	an example, and the derivation of the upper bound is very
	similar due to the symmetry of the error distribution. For each
	$|Y_i-\hat{\eta}_\newforest(X_i)|^2 - |Y_i-\eta_\newforest(X_i)|^2$
	appeared in the summation and some $\gamma>0$, 
	\begin{align*}
		&\nonumber |Y_i-\hat{\eta}_\newforest(X_i)|^2 - |Y_i-\eta_\newforest(X_i)|^2 \\
		&\hspace{0.5cm} \geq- \frac{1}{L}\sum_{l=1}^L 2\epsilon_i
		\cdot (\hat{\eta}_{\T_l}(X_i) -\eta_{\T_l}(X_i))
		-\frac{1}{\gamma
			L}\sum_{l=1}^L
		(\hat{\eta}_{\T_l}(X_i)-\eta_{\T_l}(X_i))^2- \gamma(\eta_0(X_i)- \eta_\newforest(X_i))^2,
	\end{align*}
	where a step-by-step derivation of this inequality is presented in
	Section~\ref{subsubsec:forest-risk-lower} of the Supplementary
	Materials. After taking summation over all observations in $D_n^{(1)}$,
	we can show that the summations of the first two terms are under control
	conditional on the event $\bar{\mathcal{B}}_n$, and the summation of
	the last term concentrates around $ \gamma n_1 \| \eta_0 -
	\eta_\newforest \|_X^2$.
	
	We can bound the other term $\frac{1}{n_1} \sum_{i=n_0+1}^{n_0+n_1}|Y_i-\eta_\newforest(X_i)|^2 -
	|Y_i-\eta_0(X_i)|^2$ by applying an extension of
	Lemma~\ref{main:lem:bias-upper-modified} presented in
	Sections~\ref{sec:forest-lower-bias} and~\ref{sec:upper-risk} of the
	Supplementary Materials.

	With the bounds for the two terms, we can show the following empirical
	risk bounds, which hold uniformly for {\em all} forests
	with depth no more than $\D_{\max}$ conditional on the event
	$\bar{\mathcal{B}}_n$.
	
	\begin{theorem}[Empirical Risk Bounds for Honest Forests with
		Dyadic Tree Base Learners]
		\label{thm:forestriskbound}
		Under the model \eqref{eq:regmodel}, assume that the
		conditions~\ref{cond:boundedness}, \ref{cond:tail}, \ref{cond:marginal}, and \ref{cond:complexity} hold. We also assume that the bound in
		Condition~\ref{cond:boundedness} satisfy $M_\eta \geq
		\max(\sigma,1)$, $M_{n_0}\geq \max(\sigma,1)$, and $ \Theta(\sqrt{\log n}) = M_{n_0} \geq M_{\eta} + 2 t_{n_0} $. We consider the moderately high dimension case when $\log d = O(\log
		n)$. The event $A_{n_0}$
		and $A_{n_1}$ are defined
		in~\eqref{eq:errortruncation}. Let
		$t=2^\D$. Then, when $n_1$ is large enough, for
		$0<c_0=1-c_1<1$, $c_5>1$, $0<\delta\leq \frac{1}{2}$, $b=(\log
		n_0)^2\geq 1$, any $q\geq 1$, $q_2\geq 1$, and any $\gamma>0$
		satisfying $1-c_0-\gamma c_5>0$, we have the lower bound for
		the empirical risk in the sense 
		\begin{align*}
			&\lim_{n\rightarrow +\infty} \mathbbm{1}(D_n^{(0)}\in
			\bar{\mathcal{B}}_n \cap A_{n_0} ) \cdot  \P\Bigg( \bigcup_{\D=0}^{\D_{\max}} \Big\{ \exists \newforest \in \mathbb{F}_\D:  \wt{R}_n(\newforest)<(1-c_0-\gamma \cdot c_5)  \|\eta_0-\eta_\newforest\|_X^2 \\
			& - (\delta+\frac{1+\delta}{\gamma}) b
			V^2(n_0,2^\D) - [b\frac{\delta}{ \gamma}
			+ 2\sigma^2 c_0 q + 2\sigma^2 \gamma(c_5-1)q_2]
			V^2(n_1,2^\D) - \delta
			(\frac{1}{n_0}+\frac{1}{\gamma n_1}) \Big\}
			\Big|D_n^{(0)} \Bigg)=0,
		\end{align*}
		An upper bound for the empirical risk is 
		\begin{align*}
			&\lim_{n\rightarrow +\infty}\mathbbm{1}(D_n^{(0)}\in
			\bar{\mathcal{B}}_n \cap A_{n_0} ) \cdot  \P\Bigg( \bigcup_{\D=0}^{\D_{\max}} \Big\{ \exists \newforest \in \mathbb{F}_\D:  \wt{R}_n(\newforest)>(1+c_0+\gamma c_5) \| \eta_0-\eta_\newforest \|_X^2 + \delta (\frac{1}{n_0}+\frac{\gamma+1}{\gamma n_1}) \\
			& + (\delta+\frac{(1+\delta)(\gamma+1)}{\gamma}) b V^2(n_0,2^\D) + [b\frac{(\gamma+1)\delta}{\gamma} + 2\sigma^2 c_0 q + 2\sigma^2 \gamma(c_5-1)q_2] V^2(n_1,2^\D) \Big\} \Big|D_n^{(0)} \Bigg)=0,
		\end{align*}
		where the constants $c_2$ and $c_6$ are specified in the proof. 
	\end{theorem}
	
	The proof of this result is provided in Section \ref{sec:risk} in the Supplementary Materials.

	\subsection{Oracle Inequalities For Honest Forests}
	\label{subsec:forestoracle}
	In this subsection, we investigate oracle inequalities for
	honest forests with dyadic tree base learners. At any depth $\D$, 
	we {\em define} the forest topology that can ``best'' approximate 
	$\eta_0$ under the integrated
	squared error loss to be   
	\[\newforest^\star_\D = \{\T_{\D, l}^\star \}_{1\leq l \leq L}= \argmin_{\newforest \in \mathbb{F}^\prime_\D} \| \eta_0 -
	\eta_\newforest \|_X^2, \quad
	\eta_\newforest \mbox{ is as defined in~\eqref{eq:forestapprox}.}
	\]
	Note that due to the specific construction of $\eta_\newforest$ given the forest topology $\newforest$, $\eta_{\newforest^\star_\D}$ is not guaranteed to be the best approximation to $\eta_0$ in the {\em entire} space of regression functions supported by forests in $\mathbb{F}_\D^\prime$. Nevertheless, since $\eta_{\newforest^\star_\D}$ can already approximate a wide range of functions very well, we still view the underlying forest structure $\newforest^\star_\D$ as the oracle. With oracle knowledge, we could define a depth-$\D$ forest estimator using the dataset $D_n^{(0)} \cup D_n^{(1)}$ of size $n$ as  
	\begin{eqnarray*}
		\hat{\eta}_\D^{\text{oracle}} = \frac{1}{L}
		\sum_{l=1}^L \hat{\eta}_{\T_{\D, l}^\star}^{\text{\scriptsize{oracle}}},
		\quad \mbox{where }
		\hat{\eta}_{\T_{\D, l}^\star}^{\text{\scriptsize{oracle}}} = \argmin_{\eta \in
			\mathcal{F}_{\T_{\D, l}^\star}} \frac{1}{n} \sum_{i=1}^n |Y_i -
		\eta(X_i) |^2,
	\end{eqnarray*}
	where $\mathcal{F}_{\T_{\D,l}^\star}$ is the collection of regression
	functions supported by $\T_{\D,l}^\star$. 
	\tech{A bias-variance
		decomposition in combination with
		Proposition~\ref{main:col:mle-approximation} implies that, for the
		estimator with the oracle
		information, as $n \rightarrow \infty$, for any $k>0$, 
		\begin{eqnarray}
			\label{main:eq:oraclerate}
			\|  \hat{\eta}_\D^{\text{oracle}} - \eta_0 \|_X^2 \leq (1+k)\|
			\eta_{\newforest_\D^\star} - \eta_0 \|_X^2 + (1 + \frac{1}{k})b V^2(n, 2^\D)
			\mbox{  with
				probability tending to 1}. 
	\end{eqnarray}}
	
	Without oracle information, at depth
	$\D$, we learn the forest structure through empirical risk minimization. 
	\[ \wh{\newforest}_\D = \argmin_{\newforest \in \mathbb{F}_\D^\prime} \wt{R}_n
	(\newforest) = \argmin_{\newforest \in \mathbb{F}_\D^\prime} \frac{1}{n_1} \sum_{i=n_0+1}^{n_0+n_1} \Big[ |Y_i-\hat{\eta}_\newforest(X_i)|^2 - |Y_i-\eta_0(X_i)|^2\Big], \]
	where $\hat{\eta}_\newforest = \frac{1}{L} \sum_{l=1}^L \hat{\eta}_l$
	and $\hat{\eta}_l$ is the $\T_l$-supported
	tree estimator with conditional means on leaf nodes
	estimated based on $D_n^\0$ through risk minimization in Step~\ref{step:1}. With the
	forest topology $\wh{\newforest}_\D$ learned from data, our depth-$\D$
	forest-level estimator for the regression function is $\hat{\eta}_\D
	\coloneqq \hat{\eta}_{\wh{\newforest}_\D}$, where the regression
	function supported by $\wh{\newforest}_\D$ is further estimated by
	averaging the tree estimators obtained based
	on $D_n^\0$.

	Next, we establish an oracle inequality to quantify the
	variance inflation due to searching over the forest space when
	minimizing the 
	emprical risk. 
	To simplify the notation, for some constants $c_0$, $c_5$, $\delta$,
	and $\gamma$, and $b$ the same as those in the definition of the event
	$\bar{\mathcal{B}}_n$, we define the following two variance-related
	terms. 
	\begin{align*}
		\bar{V}_1&\coloneqq (\delta+\frac{1+\delta}{\gamma}) b V^2(n_0,2^\D) + \big[ b\frac{\delta}{\gamma} + 2\sigma^2 c_0 q + 2\sigma^2 \gamma(c_5-1)q_2 \big] V^2(n_1,2^\D) + \delta (\frac{1}{n_0}+\frac{1}{\gamma n_1}),\\
		\bar{V}_2 &\coloneqq
		(\delta+\frac{(1+\delta)(\gamma+1)}{\gamma}) b
		V^2(n_0,2^\D) + \big[
		b\frac{(\gamma+1)\delta}{\gamma} + 2\sigma^2 c_0 q +
		2\sigma^2 \gamma(c_5-1)q_2 \big] V^2(n_1,2^\D) \\
		& \hspace{1in} + \delta (\frac{1}{n_0}+\frac{\gamma+1}{\gamma n_1}).
	\end{align*}
	Note that, both $\bar{V}_1$ and $\bar{V}_2$ are
	functions of the sample sizes $n_0$, $n_1$, and the forest depth
	$\D$. Now, we present the oracle inequality to study the prediction error of the honest forest estimator $\hat{\eta}_\D =
	\hat{\eta}_{\wh{\newforest}_\D}$. The proof is provided in
	Section~\ref{sec:oracle-forest} of the Supplementary Materials.

	\begin{theorem}\label{main:thm:oracle-forest}
		Under the same assumptions as those for
		Theorem~\ref{thm:forestriskbound}, $\wh{\newforest}_\D$ and
		$\newforest^\star_\D$ are as defined above.
		Then, for $0<c_0<1$, $c_5>1$, $0< \delta \leq \frac{1}{2}$,
		$b=(\log n_0)^2\geq 1$, any $q\geq 1$, any $q_2 \geq 1$, any
		$\gamma>0$ satisfying $1-c_0-\gamma c_5>0$, and any $k>0$, we have
		\[ \lim_{n \rightarrow +\infty} \P\Big( \bigcap_{\D=0}^{\D_{\max}} \Big \{  \| \hat{\eta}_\D - \eta_0 \|_X^2 \leq (1+k) \cdot \frac{1+c_0+\gamma c_5}{1-c_0-\gamma c_5} \cdot \| \eta_{\newforest^\star_\D} - \eta_0 \|_X^2 + \bar{r}_n(\D) \Big\} \Big) =1, \]
		where 
		\begin{align*}
			\bar{r}_n(\D) &\coloneqq (1+k)\cdot \frac{\bar{V}_1+\bar{V}_2}{1-c_0-\gamma c_5} + (1+\frac{1}{k})b V^2(n_0, 2^\D).
		\end{align*}
	\end{theorem}
	
	\writing{Empirical risk bounds and oracle inequalities for forest-type tree ensembles have
		not been extensively studied. Among the available results, \cite{klusowski2024} assume that the
		true regression function admits an additive structure and mainly investigate random forests estimators constructed through the greedy algorithm. More recently, \cite{brianliu2026} establish oracle inequalities for pruned tree ensembles. Their framework imposes a shared complexity budget on the selected terminal nodes across all trees. The budget $K$ is assumed to be finite in the theoretical analysis. This is to say, in the special case of unit node costs, at most $K$ terminal nodes across the ensemble can have nonzero fitted coefficients.}

	\section{Implications for Pruning}
	\label{sec:pruning}
	Pruning is a very commonly applied training technique when implementing
	tree-based methods. Since the early introduction by
	\citep{breiman1984classification}, various forms of the
	pruning technique have become available, accommodating different types
	of tree-based methods. Taking the regression tree model as an
	example, the classical pruning technique is usually applied to a
	sequence of trained tree models, $\widecheck{\T}_1, \widecheck{\T}_2,
	\ldots$, of increasing complexity. For simplicity, we assume that each
	$\widecheck{\T}_t$ is a tree with $t$ leaf nodes. When it is
	infeasible to globally optimize over the entirely tree space
	$\mathbb{T}_t$ to find the solution minimizing the empirical risk, one possible way to construct the sequence $\{ \widecheck{\T}_t
	\}_{t \geq 1}$ is to apply the greedy algorithm, obtaining 
	an approximate solution to the empirical risk minimization
	problem. With such a sequence, to trade off the bias and the variance, the cost-complexity pruning usually takes the following
	form:
	\begin{eqnarray*}
		\widecheck{\T}^{\ast} = \argmin_{t} 
		\Big\{ n R_n(\widecheck{\T}_t) + \alpha \cdot \text{complexity}\Big\}, 
	\end{eqnarray*}
where $\alpha$ is an important tuning parameter. Several open problems remain in cost-complexity pruning. First, it is unclear how to appropriately quantify model complexity, particularly for tree ensembles. 
Second, it is unclear how to choose the tuning parameter $\alpha$ to  achieve an optimal bias-variance tradeoff. 
\writing{Last but not least, there are limited results on the prediction risk bound for the pruned estimator, especially in the setting when the complexity of tree-based methods is allowed to grow with sample size.}   
	
	In this section, we aim to address these issues. 
	Assuming that global optimization is feasible, we formulate pruning as a regularization technique for the empirical risk minimization problem. More specifically, our aim is to demonstrate that, for honest trees and honest forests, one can achieve an optimal bias-variance tradeoff by solving the following complexity-regularized optimization problem
	\begin{eqnarray*}
		\widehat{\A}^{\ast} = \argmin_{\A \text{ is of depth no larger than
			}\D_{\max}}
		\Big\{ n R_n(\A) + \alpha \cdot \text{complexity} \Big\},
	\end{eqnarray*}
where the choice of $\alpha$ and the complexity measure should be tailored to the training algorithm. The output of this optimization problem is a tree partition or forest topology $\widehat{\A}^{\ast}$ that is expected to fit the data well while being protected from overfitting given the complexity-based penalty. 
	
	As pruning is a reflection of the bias-variance tradeoff, the analysis of the pruning procedure relies on the approximation bias for the true regression function. To flexibly characterize the approximation error, we introduce the following condition.
	
	\begin{conditionp}{Approximation}
		\label{cond:forest-approx}
		For any depth $\D$ large enough, one can always find a depth-$\D$ tree or forest $\A$, such that $\| \eta_0 - \eta_\A \|_X \leq c_{\text{appr}} \cdot 2^{-r \D}$, where $r >0$ and $c_{\text{appr}}>0$. $r$ and $c_\text{appr}$  may grow slowly with $n$. In particular, we assume $\log c_{\text{appr}} = O(\log \log n)$ and $r\leq \log\log n$.
	\end{conditionp}
	
	 Later, in specific examples, when the true regression function satisfies different conditions, we calculate the values of $c_{\text{appr}}$ and $r$ explicitly. In this condition, we allow $c_{\text{appr}}>0$ and $r$ to grow with $n$ mainly to accommodate moderately high-dimensional regression problems. 
	For dyadic trees, approximation theory is well developed, partially due to the connection between tree-based methods and Haar wavelets \citep{donoho1997cart}. In contrast, approximation theory for trees or forests with data-dependent splits typically builds upon relatively strong restrictions that exclude partitions with large-volume leaf nodes in advance \citep{rockova2019}. Since our goal is to study the pruning strategy, we focus on trees and forests with dyadic splits, which require less restrictions on the underlying partitions for deriving the approximation results. We leave the approximation theory for trees and forests with data-dependent splits and an investigation of effective pruning for future work.   
	
	In the following, we present the results on how to prune honest
	forests, while deferring the results for dyadic trees to
	Section~\ref{sec:tree-pruning} of the Supplementary Materials.
	
	For honest forests, \tech{informed by the empirical risk
          bounds and oracle inequalities for honest forests, we
          introduce the following pruning strategy}, 
	\begin{align*}
		\wh{\newforest}^{\ast} = \argmin_{ \substack{ \newforest \ \text{is of depth} \ \D, 0\leq \D \leq \D_{\max} } } 
		\Big\{ n R_n( {\newforest}) + \alpha \cdot \D \cdot 2^\D \Big\}. 
	\end{align*}
        The pruning strategy ensures the complexity-based penalty precisely matches the variance bound $ n \bar{r}_n$ in Theorem~\ref{main:thm:oracle-forest} up to a logarithmic term. 

	For the remaining part of the
	this section, we denote the depth of $\wh{\newforest}^\ast$ as
	$\wh{\D}^\ast$. Our main technical tools for investigating pruning are
	the empirical risk bounds established in the previous section. 
	Let $\eta_{ \wh{\newforest}^\ast}$ be the approximation to $\eta_0$
	supported by $ \wh{\newforest}^\ast$, as defined in~\eqref{eq:forestapprox}. Our first result is to provide an upper bound for the integrated
	squared error loss associated with $\eta_{ \wh{\newforest}^\ast}$ to
	reveal the effectiveness of pruning. The proof relies on the empirical risk bounds shown in Section~\ref{sec:forest} and is provided in Section~\ref{sec:forestpruning} of the Supplementary Materials.  
	
	\begin{theorem}\label{main:thm:forest-pruning-thm1}
		In the regression problem~\eqref{eq:regmodel} of \tech{moderately high dimension}, assume that
		Conditions~\ref{cond:boundedness}, ~\ref{cond:tail},
		~\ref{cond:marginal}, \ref{cond:complexity}, and~\ref{cond:forest-approx} hold. In addition, we assume that
		$M_\eta \geq \max(\sigma,1)$,  $M_{n_0} \geq \max(\sigma,1)$, and $\Theta(\sqrt{\log n})=M_{n_0} \geq M_{\eta} + 2 t_{n_0} $, where $t_{n_0}$ is defined as in \eqref{eq:errortruncation}. In the optimization problem
		associated with forest pruning, we set the tuning parameter
		$\alpha$ at the order of $(\log n)^3$. Let
		\[\mathcal{C}_f = \Big\{ \text{forest } \newforest: \text{ } \| \eta_0 - \eta_\newforest \|_X \geq L_n \cdot c_{\text{appr}}^{   \frac{1}{2r+1}  } \cdot (n/ \log n)^{- \frac{r}{2r+1} }  \Big\},\]
		where $L_n$ is at most as polynomials of $\log n$. Then, 
		\[ \lim_{n \rightarrow + \infty }  \P\big\{ \wh{\newforest}^\ast \in \mathcal{C}_f  \big\} = 0. \]
	\end{theorem}
	
	It is also feasible to establish an error bound for the estimator for
	the regression $\hat{\eta}_{ \wh{\newforest}^\ast}$. Since we
	primarily focus on forest topology learning here, we do not provide
	that type of result here.

	Next, we provide several examples to explain the implications of 
	Theorem~\ref{main:thm:forest-pruning-thm1}. Throughout the section, we
	mainly focus on true regression functions lying in the isotropic H\"older space,
	although with dyadic tree base learners, it is also feasible to
	discuss the prediction error for 
	regression functions from other nonparametric classes, such as the
	anisotropic H\"older space and the
	Besov space.
	
	\begin{definition}[Isotropic H\"older Space]
		The isotropic H\"older space $\mathcal{C}^\beta(\Omega; L)$ with
		smoothness parameter $\beta \in (0, 1]$ and norm $L$ is the
		collection of functions $f$ with $\mbox{supp}(f) \subset \Omega$ that satisfy the
		following two conditions: (i) $|f| \leq L$; (ii) for any $x_1, x_2 \in
		\text{interior}(\Omega)$, $|f(x_1) - f(x_2) | \leq L \cdot \| x_1 - x_2 \|_2^\beta$. 
	\end{definition}
	
	In the following, we calculate the approximate rate $r$ and $c_{\text{appr}}$ in
	Condition~\ref{cond:forest-approx} for two examples. For each example, 
	with the plug-in values of $r$ and $c_{\text{appr}}$, we can apply Theorem~\ref{main:thm:forest-pruning-thm1}
	to access the effectiveness of the pruning procedure.
	
	\begin{example}[Isotropic H\"older Space]
		\label{eg:Hspace}
		If the true regression function $\eta_0$ lies in the isotropic
		H\"older space  $\mathcal{C}^\beta(\Omega; L)$ with $\beta \in (0, 1]$, then the
		approximation rate $r = \beta /d$. Under the assumptions of
		Theorem~\ref{main:thm:forest-pruning-thm1}, for the forest topology
		$\wh{\newforest}^\ast$ learned from the pruning procedure, $\| \eta_0
		- \eta_{\wh{\newforest}^\ast}\|_X \leq L_n \cdot \tech{(dL)}^{
			\frac{d}{2\beta+d}  } \cdot (n/
		\log n)^{- \frac{\beta}{2\beta+d} }$ with
		probability tending to 1 for some sequence $\{L_n\}_{n \geq 1}$
		introduced in the proof of Theorem~\ref{main:thm:forest-pruning-thm1}.
	\end{example}
	
	 To show the conclusion in this example, the key is to quantify the
	approximation error. We provide a proof in
	Theorem~\ref{thm:forest-pruning-thm2} from the Supplementary
	Materials. In this example, if we assume $d$ is fixed, the rate for the pruned estimator is $ (dL)^{
		\frac{d}{2\beta+d}  } \cdot (n/
	\log n)^{- \frac{\beta}{2\beta+d} }$ up to a logarithmic term. This
	rate is near-minimax over the H\"older space, and is also
	adaptive to the unknown smoothness level $\beta$. In addition, by
	showing that the pruning procedure leads to a rate-optimal estimator
	over the H\"older space, we provide evidence that this forest
	pruning strategy could be optimal, although a 
	rigorously argument with explicit rate lower bounds is lacking. 
	
	Our second example focus on how well 
	honest trees can adapt to the effective dimensions, which is a
	property that can significantly reduce the
	prediction error in the regression problem.
	
	\begin{example}[Adaptation to the Effective Dimensions]
		\label{eg:variablesreen}
		If the true regression function $\eta_0$ only relies on $d_0$
		explanatory variables, and is $\beta$-H\"older continuous with respect to
		those $d_0$ variables with $\beta \in (0, 1]$. In this case, the
		approximation rate $r = \beta /d_0$. Under the assumptions of
		Theorem~\ref{main:thm:forest-pruning-thm1}, for the forest topology
		$\wh{\newforest}^\ast$ learned from the pruning procedure, $\| \eta_0
		- \eta_{\wh{\newforest}^\ast}\|_X \leq L_n \cdot \tech{(d_0L)}^{
			\frac{d_0}{2\beta+d_0}  } \cdot (n/
		\log n)^{- \frac{\beta}{2\beta+d_0} }$ with
		probability tending to 1 for some sequence $\{L_n\}_{n \geq 1}$
		introduced in  Theorem~\ref{main:thm:forest-pruning-thm1}.
	\end{example}
	
For this example, the proof of the approximation error is very similar to
Example~\ref{eg:Hspace}. Our analysis suggests that the prediction error associated with $\hat{\eta}_{\wh{\newforest}^\ast}$ is determined by the effective dimension of the problem. When the ambient dimension $d$ grows with $n$ while $d_0$ is fixed and relatively small, the pruning procedure allows us to ``learn'' which subset of variables
is associated with the outcome, thereby achieving a much faster
convergence rate than that dictated by the full dimension $d$. Note
that the ambient dimension may grow fast, as we only require $\log d =
O( \log (n) )$. This suggests that, for honest forests, adaptation to
sparsity may still hold in the high-dimensional setting. 

	\section{Discussion}
	\label{sec:discussion}
In this work, we established empirical risk bounds and oracle inequalities for honest trees and honest forests. Rather than quantifying the complexity of the tree or forest space using metric entropy, we directly counted the number of possible tree or forest structures, using an upper bound for this count to characterize the complexity. Following this characterization, we obtained empirical risk bounds and oracle inequalities. Among the many applications of these inequalities, we studied how to use them to guide tree and forest pruning. After formulating the pruning procedure as a complexity-regularized optimization problem, we demonstrated that, with an empirical-risk-bound-informed penalty on complexity, the pruning procedure can effectively trade off bias and variance.

To understand the effectiveness of pruning, we mainly examined the case where the regression function is in the isotropic H\"older class with the smoothness parameter $\beta \in (0, 1]$. Over this class, honest trees and honest forests perform similarly after pruning; both can achieve the minimax rate adaptively. In fact, honest forests have the potential to outperform honest trees given their better approximation ability. With equal weights in the tree aggregation scheme, after introducing small perturbations, forests can approximate either isotropic or anisotropic H\"older functions well when the smoothness parameter is no greater than two \citep{liu2026}. With specially designed unequal weights and under certain boundary conditions, forests can approximate arbitrarily smooth functions well \citep{randrianarisoa2021smoothing}. These improved approximation results may allow us to study the effectiveness of pruning for honest forests in a broader setting, possibly establishing a faster rate with a tailored pruning procedure.

In this work, we presented an explanation of the bias-variance tradeoff phenomenon for honest trees and forests. Our approach is to provide {\em upper} bounds for variance inflation in prediction error as a characterization of the cost for searching over the tree or forest space. It is unclear whether these upper bounds can be further improved. To better understand the unavoidable estimation error due to searching over the parameter space, we need to establish a lower bound for the bias-variance tradeoff. Furthermore, we justify the effectiveness of the pruning procedure indirectly by showing that after pruning, tree-based methods can achieve the near-minimax rate adaptively over the isotropic H\"older space. However, to directly justify the optimality of the pruning procedure, we also need a lower bound for the variance. We cannot immediately obtain such lower bound results with the technical tools developed in this work and will leave investigation of the lower bounds for future work.

	
	
	


	
	\clearpage
	
	\appendix
	
	\section{Empirical Risk Bounds for CART Regression Trees}
	In order to show our main results on honest trees and
	forests, including empirical risk bounds and oracle inequalities, a
	set of useful technical devices are the empirical risk bounds for CART
	regression trees. Such type of results are useful in the following two
	perspectives. First, it allows us to make a comparison between the
	honest tree model and the classical CART model. Second, the results are useful for analyzing the estimation error associated with the leaf node estimation for honest trees and honest forests in Step~\ref{step:1}.
	
	In this section, we still focus on the nonparametric regression
	problem~\eqref{eq:regmodel}, and assume that
	Conditions~\ref{cond:boundedness}, \ref{cond:tail} and
	\ref{cond:marginal} hold. For the CART algorithm, the tree
	construction still relies the
	elements introduced in Section~\ref{sec:notations} of the main text. However, one major difference between the classical CART and the honest
	tree algorithm is that the CART algorithm does not require
	sample-splitting when evaluating the
	risk function. This is, we merge
	the two subsets of data together and define $n = n_0+ n_1$. Then, the bound in the definition of $\F_\T$~\eqref{eq:spaceF} can be denoted by $M_{n}$ when we consider the CART and $M_{n_0}$ when we consider trees and forests with honesty as defined in~\eqref{eq:spaceF}.
	
	In the
	classical CART algorithm, we usually evaluate the
	goodness-of-fit of a tree topology based on the minimum empirical risk
	that can be achieved by this tree structure. More explicitly, if we
	use $\F_\T$ to denote the collection of piece-wise constant regression functions
	supported by $\T$, then, without sample split, we can evaluate the
	goodness-of-fit of $\T$ using the
	following {\em centered} risk
	\begin{eqnarray}
		\label{eq:cartcenteredrisk}
		\wt{R}_n^{\text{\tiny CART}} (\T) = \inf \limits_{\eta\in \F_\T}
		\frac{1}{n} \sum_{i=1}^{n}
		\Big [ |Y_i-\eta(X_i)|^2  -|Y_i-\eta_0(X_i)|^2\Big ].
	\end{eqnarray}
	The empirical risk $\wt{R}_n^{\text{\tiny CART}}$ in the CART algorithm plays a
	similar role as the risk defined in~\eqref{eq:treeriskcentered} for
	honest trees. Note that when the error terms $\epsilon_i$'s are
	i.i.d. normal random variables in~\eqref{eq:regmodel}, $- \wt{R}_n^{\text{\tiny CART}}$ is exactly
	the largest log-likelihood that can be achieved by the regression functions
	in $\F_\T$ up to some constant.
	
	Our first result is on the explicit form of the best approximation in $\F_\T$ to the
	true regression function under the integrated squared error loss.
	
	\begin{proposition} \label{prop:approx_eta_t}
		Consider a fixed tree $\T = \{\Omega_j\}_{j=1}^t$, where $\T$ is a dyadic tree. For
		model~\eqref{eq:regmodel},  assume that
		Condition~\ref{cond:marginal} holds. Let
		\begin{eqnarray}
			\label{eq:bestapprox}
			\eta_{\T}=\sum_{j=1}^{t}\mathbbm{1}_{\Omega_{j}}\cdot \frac{
				\int_{\Omega_{j}}\eta_{0}(x)g_X(x)d\mu(x) }{
				\int_{\Omega_{j}}g_X(x)d\mu(x) }
			= \sum_{j=1}^{t}\mathbbm{1}_{\Omega_{j}}
			\cdot
			\frac{\langle \eta_0, \mathbbm{1}_{\Omega_j} \rangle} 
			{\langle 1, \mathbbm{1}_{\Omega_j} \rangle},
		\end{eqnarray}
		where $\langle \cdot, \cdot \rangle$ is the inner product
		with respect to the measure $g_X d\mu$. 
		Then, $\eta_{\T}$ is the best $\T$-supported approximation to $\eta_{0}$ under the integrated squared error loss.
	\end{proposition}
	
	\begin{proof}
		For any $f_{\T}:=\sum_{j=1}^{t} \mathbbm{1}_{\Omega_{j}}\cdot c_{j}$,
		the integrated squared error loss is
		\begin{align*}
			\E_{X}[( f_{\T}(X)-\eta_{0}(X) )^{2}]
			&=\E_{X} \big[\sum_{j=1}^{t} \mathbbm{1}(X\in \Omega_{j})\cdot(c_{j}-\eta_{0}(X))^{2} \big]=\sum_{j=1}^{t} \E_{X} \big[ \mathbbm{1}(X\in \Omega_{j})\cdot(c_{j}-\eta_{0}(X))^{2} \big].
		\end{align*}
		To minimize the integrated squared error loss, it suffices to minimize
		$\E_{X} \big[\mathbbm{1}(X\in \Omega_{j})\cdot(c_{j}-\eta_{0}(X))^{2}
		\big]=\int_{\Omega_{j}}\left(c_{j}-\eta_{0}\left(x\right)\right)^{2}g_X(x)d\mu(x)$
		for each $j$. By calculating the derivative with respect to $c_j$ and
		setting it to be zero, 
		\[\frac{\partial\left(\int_{\Omega_{j}}\left(c_{j}-\eta_{0}\left(x\right)\right)^{2}g_X(x)d\mu(x)\right)}{\partial c_{j}}=\int_{\Omega_{j}}2(c_{j}-\eta_{0}(x))g_X(x)d\mu(x)=0,\]
		we have
		\[c_{j}=\frac{ \int_{\Omega_{j}}\eta_{0}(x)g_X(x)d\mu(x) }{ \int_{\Omega_{j}}g_X(x)d\mu(x) }.\]
		Therefore, $\eta_{\T}$ is the best $\T$-supported approximation to $\eta_{0}$ under the integrated squared error loss.
	\end{proof}
	
	Next, we show that under Condition~\ref{cond:tail}, the probability of
	observing $\max_{i=1}^n |\epsilon_i|$ grows faster than the rate
	$\sqrt{\log n}$ decays to zero. This lemma helps avoid the technical difficulty
	of dealing with the 
	unboundedness of $Y_i$'s, as we can perform
	the analysis conditional on the event that $Y_i$'s are uniformly bounded. We define the truncation event as 
	\begin{align}
		A_n\coloneq \cap_{i=1}^n \{ |\epsilon_i| \leq t_{n} \}, \quad \text{where }t_n = \sqrt{4\sigma^2 \log n}. \label{eq:truncation_an}
	\end{align} 
	
	\begin{lemma}
		\label{lemma:truncation}
		In the regression problem~\eqref{eq:regmodel}, define  $A_{n}$ and $t_n$ as those in \eqref{eq:truncation_an}. If Condition~\ref{cond:tail} holds, then $\lim_{n \rightarrow \infty} \P(A_n) =1.$
	\end{lemma}
	\begin{proof}
		Under Condition~\ref{cond:tail}, 
		\begin{align*}
			\P \left(A_n^\complement \right)&= \P\Big\{ \bigcup_{i=1}^n (|\epsilon_i|>t_n) \Big\} \leq \sum_{i=1}^n \P\Big\{ |\epsilon_i|>t_n \Big\} \leq 2n\cdot \exp\Big\{ -\frac{t_n^2}{2\sigma^2}  \Big\}.
		\end{align*}
		When $t_n=\sqrt{4\sigma^2 \log n}=\sqrt{2\sigma^2 \log (n^2)}$,
		the upper bound for $\P\left( A_n^\complement \right)$ is
		$2n\cdot \exp\Big\{ -\frac{t_n^2}{2\sigma^2}  \Big\} = \frac{2}{n}$, which decays to zero.
	\end{proof}

	\subsection{A Lower Bound for the Empirical Risk of the CART
		Regression Tree }\label{sec:upperbound-likelihood}

	The goal of this subsection is to derive a lower bound for the risk
	function $\wt{R}_n^{\text{\tiny CART}}$ that reveals a bias-variance
	decomposition. Technically, our proof strategy is to split the
	terms $|Y_i-\eta(X_i)|^2  -|Y_i-\eta_0(X_i)|^2$ into a bias component
	and a variance component. In specific, when the tree topology $\T$ is
	given, for any regression function $\eta \in \F_\T$, we have
	\begin{eqnarray}
		\label{eq:decomposition-general}
		&& \nonumber \frac{1}{n} \sum_{i=1}^{n}
		\Big [ |Y_i-\eta(X_i)|^2  -|Y_i-\eta_0(X_i)|^2\Big ]\\
		&& \hspace{0.5cm} =
		\frac{1}{n} \sum_{i=1}^{n}\Big [ |Y_i-\eta(X_i)|^2  -|Y_i-\eta_\T(X_i)|^2\Big ]
		+ \frac{1}{n} \sum_{i=1}^{n} \Big [ |Y_i-\eta_\T(X_i)|^2  -|Y_i-\eta_0(X_i)|^2\Big ],
	\end{eqnarray}
	where $\eta_\T$ is the best approximation introduced
	in~\eqref{eq:bestapprox}. Then, in~\eqref{eq:decomposition-general},
	the term $\frac{1}{n} \sum_{i=1}^{n} \Big [ |Y_i-\eta_\T(X_i)|^2
	-|Y_i-\eta_0(X_i)|^2\Big ]$ mainly captures the bias, and the term
	$\frac{1}{n} \sum_{i=1}^{n}\Big [ |Y_i-\eta(X_i)|^2
	-|Y_i-\eta_\T(X_i)|^2\Big ]$ is a reflection of the variance level.

	\subsubsection{Bias}
	\label{subsubsec:CARTbias}
	
	The next two lemmas provide bounds for the bias term $\frac{1}{n} \sum_{i=1}^{n} \Big [ |Y_i-\eta_\T(X_i)|^2
	-|Y_i-\eta_0(X_i)|^2\Big ]$ in \eqref{eq:decomposition-general}. In
	the proof, we apply the Bernstein's inequality with moment
	conditions. Suppose that we have independent random variables
	$X_{i}$'s, satisfying that $\E |X_{i}|^{k}\leq k!R^{k-2}q^{2}_{i}/2$, $
	\forall k\geq 2$, and $\forall 1\leq i \leq n$. $X_{i}$'s may not have mean zero. Then we have
	\[ \mathbb{P} \left(  \sum_{i=1}^{n} \left(X_{i}- \E[X_{i}]\right) \geq t \right)
	\leq e^{-\frac{ t^{2} }{ 2Rt+2\sum_{i=1}^{n}q^{2}_{i} }}, \  \forall t>0.\]
	
	\begin{lemma} \label{lem:bias_term}
		Under model \eqref{eq:regmodel}, assume that the conditions
		\ref{cond:boundedness}, \ref{cond:tail} and \ref{cond:marginal}
		hold. Let $f$ be an function on $\Omega$, satisfying that $\int_\Omega f^2
		g d \mu < \infty$ and $|f| \leq M_\eta$.  Assume that $M_\eta \geq \sigma$. Then,
		for constant $c_0  \in (0,1)$, we have
		\[\P\Big( \sum_{i=1}^n \Big[(Y_i-\eta_0(X_i))^2 - (Y_i-f(X_i))^2 \Big] \geq - (1 - c_0) n \| \eta_0 - f \|_X^2 \Big) \leq \exp \left\{ -c_{2}^\prime n \| \eta_0 - f \|_X^2 \right\},\]
		where the constants $c_{2}$ and $c_2^\prime = c_2/(2\sigma^2)$ are specified in the proof.   
	\end{lemma}
	
	\begin{proof}
		Define $W_{f} (X_i, Y_i) \coloneqq \frac{1}{2\sigma^2} \Big[ (Y_i - \eta_0(X_i))^2 - (Y_i - f(X_i))^2 \Big]$. Then
		\begin{align*}
			\E W_{f}(X,Y) &= \frac{1}{2\sigma^2} \E [
			2Y(f(X)-\eta_0(X))+\eta^2_0(X)-f^2(X)
			] =-\frac{1}{2\sigma^2}
			\E_X[(\eta_0(X)-f(X))^2], \\
			W_{f}(X,Y) & 
			= \frac{1}{2\sigma^2}\left[ -(f(X)-\eta_0(X))^2+2\epsilon (f(X)-\eta_0(X)) \right].
		\end{align*} 
		
		To apply the Bernstein's inequality, we apply $(x+y)^p\leq
		2^{p-1}(x^p+y^p)$ to bound $\E |W_{f}(X,Y)|^k$ for $k\geq 2$,
		where the expectation is taken over the true joint distribution:
		\begin{align*}
			\E |W_{f}(X,Y)|^k &= \frac{1}{2^k\sigma^{2k}} \E \left| -(f(X)-\eta_0(X))^2+2\epsilon (f(X)-\eta_0(X)) \right|^k\\
			&\leq \frac{1}{2^k\sigma^{2k}}\cdot 2^{k-1}\cdot \E \left[ |f(X)-\eta_0(X)|^{2k}+|2\epsilon (f(X)-\eta_0(X))|^k \right]\\
			&=\frac{1}{2\sigma^{2k}} \left[ \E |f(X)-\eta_0(X)|^{2k}+2^k\cdot \E|\epsilon|^k\cdot  \E|f(X)-\eta_0(X)|^k \right].
		\end{align*}
		For the normally distributed error term $\epsilon$,
		\begin{align*}
			\E |\epsilon|^k&=\sigma^k\cdot (k-1)!!\cdot  \begin{cases}
				\sqrt{2/\pi}, & \text{when $k$ is odd},  \\
				1,  & \text{when $k$ is even}. 
			\end{cases} 
		\end{align*}
		In both cases, we have $\E |\epsilon|^k \leq \sigma^k \cdot
		k!$. In the more general setting where $\epsilon$ is $\sigma$
		sub-gaussian, we also have $\E |\epsilon|^k \leq \sigma^k
		\cdot k!$, as sub-Gaussianity implies that the tail decays at
		least as fast as the normal distribution. Then by the
		boundedness of $\eta_0$, we have $|f| \leq M_\eta$, and
		{\small
			\begin{equation}
				\begin{aligned}
					\E |W_{f}(X,Y)|^k&\leq \frac{1}{2\sigma^{2k}} \left[ (2M_\eta)^{2k-2}\cdot \E |f(X)-\eta_0(X)|^2+2^k\sigma^k k!\cdot (2M_\eta)^{k-2} \cdot  \E|f(X)-\eta_0(X)|^2 \right]\\
					&\leq \frac{1}{2\sigma^{2k}} \cdot \E
					|f(X)-\eta_0(X)|^2 \cdot 4^{k-1}M_\eta^{k-2}(M_\eta^k+k!\sigma^k)\\
					&\leq \frac{1}{2\sigma^{2k}} \cdot \| f
					- \eta_0 \|_X^2 \cdot 4^{k-1}M_\eta^{k-2}\cdot
					2M_\eta^k k! = k!
					\left(\frac{4M_\eta^2}{\sigma^2}\right)^{k-2}
					\cdot \frac{4M_\eta^2}{\sigma^4} \| f - \eta_0 \|_X^2.
				\end{aligned}
				\label{eq:moment-condition}
			\end{equation}
		}

		Now we apply the Bernstein's inequality with
		$R=\frac{4M_\eta^2}{\sigma^2}$ and $q^{2}_{i}=\frac{8M_\eta^2}{\sigma^4}
		\| f-\eta_0 \|_X^2$, and obtain
		\begin{align*}
			\mathbb{P} \left( \sum_{i=1}^{n} W_{f}(X_i,Y_i) \geq t- \frac{n}{2\sigma^2} \| \eta_0 - f \|_X^2 \right)\leq e^{-\frac{ t^{2} }{ 2Rt+2\sum_{i=1}^{n}q^{2}_{i} }}.
		\end{align*}
		Finally, take $t=c_0 \cdot  \frac{n}{2\sigma^2} \| \eta_0 - f \|_X^2>0$ with $0<c_0<1$, we have
		\begin{align*}
			&\mathbb{P} \left( \sum_{i=1}^{n} W_{f}(X_i,Y_i) \geq -(1-c_0) \frac{n}{2\sigma^2} \| \eta_0 - f \|_X^2 \right)\\
			&\leq \exp\left(- \frac{c_0^2 n^2(\| f-\eta_0 \|_X^2)^2/(4\sigma^4)}{n c_0 4M_\eta^2 \| f-\eta_0 \|_X^2 / \sigma^4+16 n M_\eta^2 \| f-\eta_0 \|_X^2/\sigma^4} \right)\\
			& = \exp\left( -\frac{c_0^2}{16 M_\eta^2 c_0
				+64 M_\eta^2}\cdot 2 \sigma^2 \cdot \frac{n}{2\sigma^2} \| \eta_0 - f \|_X^2 \right).
		\end{align*}
		Therefore, we can take $c_2=\frac{c_0^2}{16 M_\eta^2 c_0+64 M_\eta^2}\cdot 2
		\sigma^2$.
	\end{proof}

	The following corollary is an extension of Lemma~\ref{lem:bias_term}, where we
	provide a bound for the bias component after conditioning on the event
	$A_n \coloneqq \bigcap_{i=1}^n \big\{  |\epsilon_i|\leq t_n\big\}$.

	\begin{corollary}\label{col:bias-upper}
		Under the same assumptions as for Lemma~\ref{lem:bias_term} and with $A_{n}$ and $t_n$ introduced in~\eqref{eq:truncation_an}, for some constant $c_0 \in (0, 1)$, we have
		\[\P\Big( \sum_{i=1}^n \Big[(Y_i-\eta_0(X_i))^2 - (Y_i-f(X_i))^2 \Big] \geq -(1 - c_0) n \| \eta_0 - f \|_X^2 \Big| A_n \Big) \leq \exp \{ -c_{2}^\prime n \| \eta_0 - f \|_X^2 \},\]
		where $c_2^\prime = c_2/(2\sigma^2)$, and $c_2$ is specified in the proof.
	\end{corollary}

	\begin{proof}
		As in the proof of Lemma~\ref{lem:bias_term}, we use $W_i$ to denote $W_{f}(X_i,Y_i)=W'_{f}(X_i,\epsilon_i)$. That is, 
		\[ W_i=\frac{1}{2\sigma^2}  \Big[(Y_i-\eta_0(X_i))^2 -
		(Y_i-f(X_i))^2 \Big] = \frac{1}{2\sigma^2}\left[
		-(f(X_i)-\eta_0(X_i))^2+2\epsilon_i (f(X_i)-\eta_0(X_i))
		\right]. \]
		The following observation is useful in the proof. Let
		$\sigma(A_n)$ be the sigma algebra generated by $A_n$, then 
		\begin{align*}
			\E[W_i|\sigma(A_n)]&=\frac{1}{2\sigma^2} \E[-(f(X_i)-\eta_0(X_i))^2|\sigma(A_n)] + \frac{1}{\sigma^2} \E[\epsilon_i(f(X_i)-\eta_0(X_i))|\sigma(A_n)]\\
			&=\frac{1}{2\sigma^2} \E [-(f(X_i)-\eta_0(X_i))^2] +
			\frac{1}{\sigma^2} \E[\epsilon_i|\sigma(A_n)] \cdot
			\E[f(X_i)-\eta_0(X_i)] \text{ a.s..}
		\end{align*}
		where the last step is based on the fact that $\epsilon_i$ and
		$X_i$ are independent conditional on $\sigma(A_n)$. Together
		with $\E[\epsilon_i|\sigma(A_n)]=0$, we have $
		\E[W_i|\sigma(A_n)] = \E[W_i]$ a.s..
		Our proof strategy is to apply the conditional version of the
		concentration inequality to bound $\P\Big(  \sum_{i=1}^n
		(W_i-\E W_i) \geq t \Big| A_n  \Big)$.
		
		The first step is to apply the Markov inequality to show that,
		for any $\lambda > 0$, 
		\begin{equation}
			\P\Big(  \sum_{i=1}^n (W_i-\E W_i) \geq t \Big| A_n
			\Big) \leq e^{-\lambda t}
			\cdot \exp \Big\{ -\lambda \sum_{i=1}^n \E[W_i|A_n]
			\Big\}
			\cdot \E \Big[ \exp \Big(\lambda \sum_{i=1}^n W_i \Big) \Big|A_n \Big].
			\label{eq:bias-upper-1}
		\end{equation}
		To do so, with the Laplace transformation of $ \sum_{i=1}^n
		(W_i-\E W_i) $, we have
		\begin{equation}
			\begin{aligned}  	
				&\P\Big(  \sum_{i=1}^n (W_i-\E W_i) \geq t \Big| \sigma(A_n)  \Big)\\
				&=\P\Big(  \exp \Big\{ \lambda \sum_{i=1}^n
				\big(W_i-\E[W_i|\sigma(A_n)] \big) \Big\} \geq \exp(
				\lambda t )\Big| \sigma(A_n)  \Big)\\
				&\leq e^{-\lambda t} \cdot \E\Big[ \exp \Big\{ \lambda
				\sum_{i=1}^n \big (W_i-\E[W_i|\sigma(A_n)] \big) \Big\}
				\Big| \sigma(A_n) \Big] \ \text{ a.s.}\\
				&= e^{-\lambda t} \cdot \exp \Big\{ -\lambda \sum_{i=1}^n \E[W_i|\sigma(A_n)] \Big\} \cdot \E\Big[ \exp \Big\{ \lambda \sum_{i=1}^n W_i \Big\} \Big| \sigma(A_n) \Big] \ \text{ a.s.}\\
				&= e^{-\lambda t} \cdot \exp \Big\{ -\lambda
				\sum_{i=1}^n \E[W_i|A_n] \Big\} \cdot \E\Big[ \exp \Big\{
				\lambda \sum_{i=1}^n W_i \Big\} \Big|A_n \Big] \ \text{
					a.s. on } A_n.
			\end{aligned}
			\label{eq:bias-upper-2}
		\end{equation}
		In addition, we also have
		\begin{align}
			\label{eq:bias-upper-3}
			\P(A_n)>0
			\quad
			\text{and}
			\quad
			\P\Big(  \sum_{i=1}^n (W_i-\E W_i) \geq t \Big|
			\sigma(A_n)  \Big)= \P\Big(  \sum_{i=1}^n (W_i-\E W_i)
			\geq t \Big| A_n  \Big)
			\text{ a.s. on } A_n. 
		\end{align}
		Then, \eqref{eq:bias-upper-2} and~\eqref{eq:bias-upper-3}
		imply that, there exists $A_n' \subseteq A_n$, such that
		$\P(A_n' | A_n)=1$, and for any $\omega \in A_n'$, all the
		equalities and inequalities that hold
		a.s. in~\eqref{eq:bias-upper-2} and~\eqref{eq:bias-upper-3}
		hold exactly for $\omega$. 
		Then, for any $\omega \in A_n'$, 
		\begin{align*}
			&\P\Big(  \sum_{i=1}^n (W_i-\E W_i) \geq t \Big| A_n  \Big)\\
			&=\P\Big(  \exp \Big\{ \lambda \sum_{i=1}^n
			\big(W_i-\E[W_i|\sigma(A_n)] (\omega) \big) \Big\} \geq \exp(
			\lambda t )\Big| \sigma(A_n)  \Big) (\omega)\\
			&\leq e^{-\lambda t} \cdot \exp \Big\{ -\lambda
			\sum_{i=1}^n \E[W_i|\sigma(A_n)] (\omega) \Big\} \cdot \E\Big[ \exp \Big\{ \lambda \sum_{i=1}^n W_i \Big\} \Big| \sigma(A_n) \Big] (\omega)\\
			&= e^{-\lambda t} \cdot \exp \Big\{ -\lambda
			\sum_{i=1}^n \E[W_i|A_n] \Big\} \cdot \E\Big[ \exp \Big\{
			\lambda \sum_{i=1}^n W_i \Big\} \Big|A_n \Big].
		\end{align*}
		Therefore, the bound in~\eqref{eq:bias-upper-1} holds.
		
		The second step is to bound $\E \Big[ \exp \Big\{ \lambda
		\sum_{i=1}^n W_i \Big\} \Big|A_n \Big] = \prod_{i=1}^n \E
		\Big[ e^{\lambda W_i}\Big| A_n \Big]$. 
		Applying the Taylor expansion,
		\begin{align*}
			&\E \Big[ e^{\lambda W_i} \Big| A_n \Big] = \E \bigg[ \sum_{k=0}^{+\infty} \frac{(\lambda W_i)^k}{k!} \Big| A_n \bigg] \leq 1+\lambda \E[W_i | A_n] +\sum_{k=2}^{+\infty} \frac{\lambda^k}{k!} \E \Big[|W_i|^k \Big| A_n \Big],
		\end{align*}
		where the last inequality holds whenever $\sum_{k=2}^{+\infty}
		\frac{\lambda^k}{k!} \E \Big[|W_i|^k \Big| A_n \Big] <
		\infty$. 
		Next, we provide a bound for $\E \Big[ |W_i|^k \Big| A_n
		\Big]$. Using a similar argument as that for~\eqref{eq:moment-condition}, we have
		\begin{align*}
			\E \Big[ |W_i|^k \Big| A_n \Big] &= \frac{1}{2^k \sigma^{2k}} \E \Big[ |-(f(X_i)-\eta_0(X_i))^2 + 2 \epsilon_i (f(X_i)-\eta_0(X_i))|^k \Big| A_n \Big]\\
			&\leq \frac{1}{2\sigma^{2k}} \E \Big[ |f(X_i)-\eta_0(X_i)|^{2k} + 2^k |\epsilon_i|^k  |f(X_i)-\eta_0(X_i)|^k \Big| A_n \Big]\\
			&=\frac{1}{2\sigma^{2k}} \cdot \Big\{
			\E|f(X_i)-\eta_0(X_i)|^{2k} + 2^k \cdot
			\E|f(X_i)-\eta_0(X_i)|^{k} \cdot \E \big[ |\epsilon_i|^k
			\big| A_n \big] \Big\}. 
		\end{align*}
		It suffices to bound $\E [ |\epsilon_i|^k | A_n ]$. We claim
		that when $\epsilon_i$'s are sub-Gaussian, $\E [
		|\epsilon_i|^k | A_n ] \leq \E [ |\epsilon_i|^k ]$. This is
		because according to the definition of $A_n$, 
		\begin{align*}
			\E \Big[|\epsilon_i|^k \Big| A_n \Big] &= \E[|\epsilon_i|^k
			\mathbbm{1}(A_n)]/\P(A_n) \leq
			\E[t_n^k \cdot
			\mathbbm{1}(A_n)]/\P(A_n) =
			t_n^k,\\
			\E \Big[|\epsilon_i|^k \Big| A_n^\complement \Big] &= \E[|\epsilon_i|^k \mathbbm{1}(A_n^\complement)]/\P(A_n^\complement) \geq \E[t_n^k \cdot \mathbbm{1}(A_n^\complement)]/\P(A_n^\complement) = t_n^k.
		\end{align*}
		Then, 
		\begin{align*}
			&\E |\epsilon_i|^k = \P(A_n) \E \Big[|\epsilon_i|^k
			\Big| A_n \Big] + \P(A_n^\complement) \E \Big[|\epsilon_i|^k \Big|
			A_n^\complement \Big] \\
			& \hspace{1cm} \geq  \P(A_n) \E \Big[|\epsilon_i|^k \Big| A_n \Big] + \P(A_n^\complement) \E \Big[|\epsilon_i|^k \Big| A_n \Big] = \E \Big[|\epsilon_i|^k \Big| A_n \Big].
		\end{align*}
		In the proof of Lemma~\ref{lem:bias_term}, we have shown that
		$\E [ |\epsilon_i|^k ] \leq k! \cdot \sigma^k$. Therefore, if
		we define $R=\frac{4M_\eta^2}{\sigma^2}$, and
		$q_i^2=\frac{8M_\eta^2}{\sigma^4} \cdot \| f-\eta_0 \|_X^{2}$, then
		$\E \Big[ |W_i|^k \Big| A_n \Big]
		\leq k! R^{k-2} q_i^2$, and 
		\begin{align*}
			\E \Big[ e^{\lambda W_i} \Big| A_n \Big] &\leq  1+\lambda \E[W_i|A_n] +\sum_{k=2}^{+\infty} \frac{\lambda^k }{k!} \cdot k! R^{k-2} q_i^2 / 2 = 1+\lambda \E[W_i|A_n] + \frac{\lambda^2 q_i^2}{2} \sum_{k=2}^{+\infty} (\lambda R)^{k-2}\\
			&= 1+\lambda \E[W_i|A_n] + \frac{\lambda^2 q_i^2}{2} \cdot \frac{1}{1-\lambda R} \leq \exp \Big\{ \lambda \E[W_i|A_n] + \frac{\lambda^2 q_i^2}{2} \cdot \frac{1}{1-\lambda R} \Big\},
		\end{align*}
		when $\lambda$ satisfies $\lambda
		R<1$.

		In the final step, we combine these results to establish the
		conditional version Bernstein's inequality: 
		\begin{align*}
			\P\Big(  \sum_{i=1}^n (W_i-\E W_i) \geq t \Big| A_n  \Big) & \leq e^{-\lambda t}  \exp \Big\{ -\lambda \sum_{i=1}^n \E[W_i|A_n] \Big\} \exp \Big\{ \lambda \sum_{i=1}^n \E[W_i|A_n] + \sum_{i=1}^n \frac{\lambda^2 q_i^2}{2(1-\lambda R)} \Big\}\\
			&=\exp \Big\{  -\lambda t+\frac{\lambda^2}{2(1-\lambda R)} \sum_{i=1}^n q_i^2  \Big\}.
		\end{align*}
		We can pick $\lambda = \frac{t}{Rt+\sum_{i=1}^n q_i^2}>0$,
		which satisfies $\lambda R<1$. In this case, 
		\[  -\lambda t+\frac{\lambda^2}{2(1-\lambda R)} \cdot \sum_{i=1}^n q_i^2= \frac{t^2}{2Rt+2\sum_{i=1}^n q_i^2}. \]
		Then, we set $t=\frac{1}{2\sigma^2} c_0 n \| \eta_0-f
		\|_X^2>0$, where $0<c_0<1$. By plugging in these selected values, we have:
		\begin{align*}
			\P\Big(  \sum_{i=1}^n (W_i-\E W_i) \geq t \Big| A_n  \Big) & \leq \exp \Bigg\{  -\frac{c_0^2 n^2 (\frac{1}{2\sigma^2} \| \eta_0-f \|_X^2)^2}{8M_\eta^2c_0 \frac{n}{2\sigma^2} \| \eta_0-f \|_X^2/\sigma^2 + 16 M_\eta^2 \| \eta_0-f \|_X^2 \cdot n /\sigma^4 }  \Bigg\}\\
			&= \exp \Bigg\{  -\frac{c_0^2}{16 M_\eta^2 c_0+64 M_\eta^2} \cdot 2\sigma^2  \cdot \frac{n}{2\sigma^2} \| \eta_0-f \|_X^2  \Bigg\}.
		\end{align*}
		Thus, we can take $c_2=\frac{c_0^2}{16M_\eta^2c_0+64M_\eta^2} \cdot 2\sigma^2>0$. Then the statement is proved.
	\end{proof}

	\subsubsection{Variance}
	\label{subsubsec:CARTvariance}
	Next, we focus on the variance term in the decomposition
	\eqref{eq:decomposition-general}. We derive an upper bound for
	$\sup\limits_{\eta\in \F_\T} \sum_{i=1}^{n}
	(-|\eta(X_i)-Y_i|^2+|\eta_\T(X_i)-Y_i|^2)$  by modifying the proof of
	Theorem 11.4 from the book by \cite{GyorfiKohlerKrzyzakWalk2002}. In
	the following lemma, we provide such a bound conditional on the event $A_n:= \bigcap_{i=1}^n \big\{  |\epsilon_i|\leq t_n \big\}$.
	
	\begin{lemma} \label{lem:variance_term}
		In the model~\eqref{eq:regmodel}, assume that conditions \ref{cond:boundedness}, \ref{cond:tail} and \ref{cond:marginal} hold and \tech{$M_\eta \geq 1$}. Consider a dyadic tree topology $\T$ with $t$ leaf nodes. $\F_\T$, as defined in~\eqref{eq:spaceF}, denotes the collection of piecewise constant functions supported by $\T$, where \tech{ $M_n = \Theta(\sqrt{\log n})\geq 1$}. $\eta_\T$ is the best approximation defined as in Proposition \ref{prop:approx_eta_t}, and $A_n$ and $t_n$ are as introduced in~\eqref{eq:truncation_an}. 
		Then for some constant $0<\delta \leq \frac{1}{2}$, any $\alpha>0$, and any $\beta>0$, we have 
		\begin{align*}
			&\P \Big(  \sup\limits_{\eta\in \F_\T}\Big[ \frac{1}{n}\sum_{i=1}^{n} (-|\eta(X_i)-Y_i|^2+|\eta_\T(X_i)-Y_i|^2)\\ 
			&\hspace{2.5cm}+(1-\delta)\left(\E|\eta(X)-Y|^2 - \E|\eta_\T(X)-Y|^2\right)\Big] > \delta (\alpha+\beta)  \Big| A_n  \Big)\\
			&\leq 14 \cdot \Big(  1+\frac{10M_n(M_n+M_\eta+t_n)}{\delta\beta}  \Big)^t \cdot \exp \Big\{  - \frac{\delta^2(1-\delta) \alpha n}{15(1+\delta)(M_n+3M_\eta+2t_n)^4}  \Big\}.
		\end{align*}
	\end{lemma}
	
	\begin{proof}
		Let $Z=(X,Y)$, $Z_i=(X_i,Y_i)$, and
		$g_\eta(X,Y)=|\eta(X)-Y|^2-|\eta_\T(X)-Y|^2$. Then, for
		$\epsilon_i \in A_n$, $|Y_i|\leq |\eta_0(X_i)|+|\epsilon_i|\leq M_\eta + t_n$. $Z^{\prime n}_1$
		is an i.i.d. copy of the original data $Z_1^n$ and $A_n^\prime := \bigcap_{i=1}^n \big\{  |\epsilon_i^\prime|\leq t_n \big\}$.
		With these notations, we can rewrite our goal as providing an upper bound
		for the following probability: 
		\begin{equation}\label{eq:var_cond_step1}
			\P\Big( \exists \eta \in \F_\T: \E g_{\eta}(Z)-\frac{1}{n}\sum_{i=1}^n g_{\eta}(Z_i)\geq \delta(\alpha+\beta+ \E g_{\eta}(Z)) \Big| A_n \Big).
		\end{equation}
		Conditional on $A_n$, if such a function exists, we may
		consider a function $\eta_n\in \F_\T$, depending on $Z_1^n$,
		such that  
		\[ \E \Big[g_{\eta_n}(Z) \Big| Z_1^n
		\Big]-\frac{1}{n}\sum_{i=1}^n g_{\eta_n}(Z_i)\geq \delta
		(\alpha+\beta)+\delta \E \Big[g_{\eta_n}(Z) \Big| Z_1^n
		\Big]. \] 
		Otherwise, we set $\eta_n$ to be an arbitrary function in $\F_\T$. The proof proceeds in the following six steps.
		
		\textbf{Step 1.}
		We begin by establishing an initial bound of the probability in
		\eqref{eq:var_cond_step1} after introducing an i.i.d copy
		$Z^{\prime n}_1$ of $Z_1^n$. We follow an argument similar to
		that used in the proof of
		Theorem 11.4 of \cite{GyorfiKohlerKrzyzakWalk2002}. For
		$Z^{\prime n}_1$, we also introduce the event $A_n^\prime
		\coloneqq \bigcap_{i=1}^n \{ | \epsilon_i' | \leq t_n \}$, to ensure that
		$Y_i^\prime$ is bounded conditional on $A_n^\prime$. For some constant $c>0$, we hope to
		obtain a bound in the following form: 
		\begin{align*}
			\eqref{eq:var_cond_step1} &\leq \P\Big( \E[g_{\eta_n}(Z)|Z_1^n]-\frac{1}{n}\sum_{i=1}^n g_{\eta_n}(Z_i)\geq \delta(\alpha+\beta + \E[g_{\eta_n}(Z)|Z_1^n]) \Big| A_n \Big)\\
			&\leq c\cdot \P\Big(\exists \eta \in \F_\T: \frac{1}{n}\sum_{i=1}^n g_\eta(Z_i^\prime)-\frac{1}{n}\sum_{i=1}^n g_\eta(Z_i)\geq \frac{\delta}{2}(\alpha+\beta + \E g_\eta(Z))\Big| A_n,A_n^\prime\Big).
		\end{align*}
		To do so, starting from the right hand side, we have  
		\begin{align*}
			&\P\Big(\exists \eta \in \F_\T: \frac{1}{n}\sum_{i=1}^n g_\eta(Z_i^\prime)-\frac{1}{n}\sum_{i=1}^n g_\eta(Z_i)\geq \frac{\delta}{2}(\alpha+\beta+ \E g_\eta(Z))\Big|A_n,A_n^\prime\Big)\\
			&\geq \P\Big( \frac{1}{n}\sum_{i=1}^n g_{\eta_n}(Z_i^\prime)-\frac{1}{n}\sum_{i=1}^n g_{\eta_n}(Z_i)\geq \frac{\delta}{2}(\alpha+\beta+ \E [g_{\eta_n}(Z)|Z_1^n])\Big|A_n,A_n^\prime\Big)\\
			&\geq \frac{1}{\P(A_n)} \cdot \E\Bigg\{ \mathbbm{1}
			\Big( \E[g_{\eta_n}(Z)|Z_1^n]-\frac{1}{n}\sum_{i=1}^n
			g_{\eta_n}(Z_i)\geq \delta(\alpha+\beta+
			\E[g_{\eta_n}(Z)|Z_1^n]) \Big)\cdot \mathbbm{1}(A_n) \\
			&\hspace{1in}   \cdot \P\Big( \E[g_{\eta_n}(Z)|Z_1^n]-\frac{1}{n}\sum_{i=1}^n g_{\eta_n}(Z_i^\prime)\leq \frac{\delta}{2}(\alpha+\beta + \E[g_{\eta_n}(Z)|Z_1^n]),A_n^\prime \Big| Z_1^n \Big)/\P(A_n^\prime) \Bigg\},
		\end{align*}
		where we have applied the tower property in the last step. 
		We also observe that 
		\begin{align}
			&1-\P\Big( \E[g_{\eta_n}(Z)|Z_1^n]-\frac{1}{n}\sum_{i=1}^n g_{\eta_n}(Z_i^\prime)\leq \frac{\delta}{2}(\alpha+\beta + \E[g_{\eta_n}(Z)|Z_1^n]),A_n^\prime \Big| Z_1^n \Big)/ \P(A_n^\prime) \notag \\
			&=\P\Big( \E[g_{\eta_n}(Z)|Z_1^n]-\frac{1}{n}\sum_{i=1}^n g_{\eta_n}(Z_i^\prime)> \frac{\delta}{2}(\alpha+\beta + \E[g_{\eta_n}(Z)|Z_1^n]),A_n^\prime \Big| Z_1^n \Big)/ \P(A_n^\prime) \ \   \text{a.s.} \notag\\
			&=\P\Big( \E[g_{\eta_n}(Z_1^\prime)|Z_1^n]-\frac{1}{n}\sum_{i=1}^n g_{\eta_n}(Z_i^\prime)> \frac{\delta}{2}(\alpha+\beta+ \E[g_{\eta_n}(Z_1^\prime)|Z_1^n]),A_n^\prime \Big| Z_1^n \Big) / \P(A_n^\prime),
			\label{eq:variance_term-step1.2}
		\end{align}
		where in the last equality, we replace
		$\E[g_{\eta_n}(Z)|Z_1^n]$ by
		$\E[g_{\eta_n}(Z_1^\prime)|Z_1^n]$. If we can derive an upper
		bound for \eqref{eq:variance_term-step1.2}, then an upper
		for~\eqref{eq:var_cond_step1} follows.
		
		To bound \eqref{eq:variance_term-step1.2}, we fix
		$Z_1^n=z_1^n$, rendering $\eta_n$ a fixed function in
		$\F_\T$ and the randomness only from $Z^{\prime n}_1$. Based on the freezing lemma \ref{lem:freezing}, it
		suffices to bound 
		\begin{equation}
			\begin{aligned}
				\P\Big( \E g_{\eta_n}(Z_1^\prime)-\frac{1}{n}\sum_{i=1}^n g_{\eta_n}(Z_i^\prime)> \frac{\delta}{2}(\alpha+\beta+ \E g_{\eta_n}(Z_1^\prime)) \Big| A_n^\prime \Big)
			\end{aligned}
			\label{eq:var_cond_step1-long-chebyshev}
		\end{equation}
		for every fixed $z_1^n$. 
		
		We bound the probability
		in~\eqref{eq:var_cond_step1-long-chebyshev} by applying the Chebyshev inequality. 
		First, we show the following property of the conditional
		expectation given $A_n'$: 
		\begin{equation}\label{eq:var_cond_step1_expectation}
			\E \Big[  g_{\eta_n}(Z_1^\prime) \Big| A_n^\prime
			\Big] = \E\Big[  g_{\eta_n}(Z_1^\prime)   \Big]. 
		\end{equation}
		We rewrite the conditional expectation as 
		\begin{align*}
			\E \Big[  g_{\eta_n}(Z_1^\prime) \Big| A_n^\prime  \Big] &= \E \Big[ |\eta_n(X_1^\prime)-\eta_0(X_1^\prime)-\epsilon_1^\prime|^2-|\eta_\T(X_1^\prime)-\eta_0(X_1^\prime)-\epsilon_1^\prime|^2  \Big| A_n^\prime  \Big]\\
			&=\| \eta_n-\eta_0 \|_X^2 - \|\eta_\T-\eta_0\|_X^2 + \E \Big[ 2\epsilon_1^\prime(\eta_\T-\eta_n)  \Big| A_n^\prime  \Big].
		\end{align*}
		Note that, conditional on $A_n^\prime$, the distribution of
		$\epsilon_1^\prime$ is still symmetric around zero, and
		\begin{align*}
			&\E \Big[\epsilon_1^\prime(\eta_\T-\eta_n)  \Big| A_n^\prime  \Big] = \E\Big[\epsilon_1^\prime(\eta_\T-\eta_n) \cdot \mathbbm{1}( A_n^\prime)  \Big]/\P(A_n^\prime) = \E\Big[(\eta_\T-\eta_n) \Big]\cdot \E \Big[\epsilon_1^\prime \cdot \mathbbm{1}( A_n^\prime)  \Big]/\P(A_n^\prime)=0.
		\end{align*}
		This implies that 
		\begin{align*}\label{eq:var_cond_1}
			\E \Big[  g_{\eta_n}(Z_1^\prime) \Big| A_n^\prime  \Big] 
			&=\E \Big[ |\eta_n(X_1^\prime)-\eta_0(X_1^\prime)|^2-|\eta_\T(X_1^\prime)-\eta_0(X_1^\prime)|^2+2\epsilon_1^\prime(\eta_\T(X_1^\prime)-\eta_n(X_1^\prime)) \Big]\\
			& = \E \Big[  g_{\eta_n}(Z_1^\prime)   \Big].
		\end{align*}
		Then, we can replace $\E \Big[  g_{\eta_n}(Z_1^\prime)\Big]$ in~\eqref{eq:var_cond_step1-long-chebyshev}
		by $\E \Big[  g_{\eta_n}(Z_1^\prime) \Big| A_n^\prime  \Big]$,
		rewriting the target probability as
		\begin{align*}
			&\eqref{eq:var_cond_step1-long-chebyshev} =\P\Bigg( \E \Big[  g_{\eta_n}(Z_1^\prime) \Big| A_n^\prime  \Big]-\frac{1}{n}\sum_{i=1}^n g_{\eta_n}(Z_i^\prime)> \frac{\delta}{2}\Big(\alpha+\beta + \E\Big[  g_{\eta_n}(Z_1^\prime) \Big| A_n^\prime  \Big]\Big) \Bigg| A_n^\prime \Bigg).
		\end{align*}
		Second, we provide an upper bound for $\Var
		\Big(g_{\eta_n}(Z_1^\prime)\Big|A_n^\prime \Big)$. Note that
		\begin{align*}
			\Var \Big(g_{\eta_n}(Z_1^\prime)\Big|A_n^\prime \Big) &\leq \E \Big(g^2_{\eta_n}(Z_1^\prime)\Big|A_n^\prime \Big) = \E \Big(  |\eta_n(X_1^\prime)+\eta_\T(X_1^\prime)-2Y_1^\prime|^2\cdot |\eta_n(X_1^\prime)-\eta_\T(X_1^\prime)|^2 \Big| A_n^\prime   \Big) \\
			&\leq (M_n + 3 M_\eta +2 t_n)^2\cdot \E \Big(  |\eta_n(X_1^\prime)-\eta_\T(X_1^\prime)|^2 \cdot \Big| A_n^\prime   \Big).
		\end{align*}
		Thus, from the proof of \eqref{eq:var_cond_step1_expectation}
		and the fact that $\| \eta - \eta_0 \|_X^2 - \|\eta_\T -
		\eta_0 \|_X^2 = \| \eta - \eta_\T \|_X^2$ for any $\eta \in \F_\T$, we have
		\begin{align*}
			\E \Big[  g_{\eta_n}(Z_1^\prime) \Big| A_n^\prime
			\Big] &= \E \Big[
			|\eta_n(X_1^\prime)-\eta_0(X_1^\prime)|^2-|\eta_\T(X_1^\prime)-\eta_0(X_1^\prime)|^2
			\Big] \\
			&=\E \Big[ |\eta_n(X_1^\prime)-\eta_\T(X_1^\prime)|^2\Big] = \E\Big[ |\eta_n(X_1^\prime)-\eta_\T(X_1^\prime)|^2 \Big| A_n^\prime \Big] \geq 0,
		\end{align*}
		Plugging this result into the calculation of the second moment,
		\begin{equation}\label{eq:var_cond_varbound}
			\E \Big(g^2_{\eta_n}(Z_1^\prime)\Big|A_n^\prime \Big) \leq (M_n + 3 M_\eta +2 t_n)^2 \cdot \E \Big[ g_{\eta_n}(Z_1^\prime) \Big| A_n^\prime \Big].
		\end{equation}
		Now, we apply the Chebyshev inequality to
		bound~\eqref{eq:var_cond_step1-long-chebyshev} as 
		\begin{align*}
			\eqref{eq:var_cond_step1-long-chebyshev} &= \E \Bigg\{
			\mathbbm{1}
			\Bigg[ \E \Big[  g_{\eta_n}(Z_1^\prime) \Big| A_n^\prime  \Big]-\frac{1}{n}\sum_{i=1}^n g_{\eta_n}(Z_i^\prime)> \frac{\delta}{2}\Big(\alpha+\beta + \E \Big[  g_{\eta_n}(Z_1^\prime) \Big| A_n^\prime  \Big]\Big) \Bigg]\cdot \mathbbm{1}(A_n^\prime) \Bigg\}/ \P(A_n^\prime)\\
			&\leq \frac{ \E \Bigg\{ \Big| \frac{1}{n}\sum_{i=1}^n
				g_{\eta_n}(Z_i^\prime)- \E \big[  g_{\eta_n}(Z_1^\prime)
				\big| A_n^\prime  \big]\Big|^2 \Bigg| A_n^\prime  \Bigg\}
			}{ \Big| \frac{\delta}{2}\Big(\alpha+\beta + \E \big[
				g_{\eta_n}(Z_1^\prime) \big| A_n^\prime  \big]\Big) \Big|^2
			} = \frac{\Var \Big(g_{\eta_n}(Z_1^\prime)\Big|A_n^\prime \Big)}{n\delta^2 \cdot \Big| \Big(\alpha+\beta + \E \big[  g_{\eta_n}(Z_1^\prime) \big| A_n^\prime  \big]\Big) \Big|^2/4}.
		\end{align*}
		Taking into account the variance bound~\eqref{eq:var_cond_varbound}, we have
		\begin{align*}
			& \eqref{eq:var_cond_step1-long-chebyshev} \leq \frac{(M_n + 3 M_\eta +2 t_n)^2 \cdot \E \Big[ g_{\eta_n}(Z_1^\prime) \Big| A_n^\prime \Big]}{n\delta^2 \cdot \Big| \Big(\alpha+\beta + \E \big[  g_{\eta_n}(Z_1^\prime) \big| A_n^\prime  \big]\Big) \Big|^2/4}.
		\end{align*}
		Based on the fact that $f(x)=\frac{x}{(a+x)^2}\leq
		f(a)=\frac{1}{4a}$ for all $x\geq 0$ and $a>0$, we can further
		upper bound~\eqref{eq:var_cond_step1-long-chebyshev} by
		$\frac{(M_n + 3 M_\eta +2
			t_n)^2}{n\delta^2(\alpha+\beta)}$. In particular, when
		$n>\frac{8 (M_n + 3 M_\eta +2
			t_n)^2}{\delta^2(\alpha+\beta)}$, we have $\frac{(M_n + 3
			M_\eta +2 t_n)^2}{n\delta^2(\alpha+\beta)} \leq
		\frac{1}{8}.$ 
		Note that here both $M_n = \Theta(\sqrt{\log n})$ and $t_n = \Theta(
		\sqrt{\log n}) $ grow much slower than $n$. Therefore, the condition
		$n>\frac{8 (M_n + 3 M_\eta +2
			t_n)^2}{n\delta^2(\alpha+\beta)}$ holds when $n$ is large enough. 
		
		To conclude the proof in this step, for $n>\frac{8 (M_n + 3 M_\eta +2 t_n)^2}{n\delta^2(\alpha+\beta)}$, we have:
		\begin{align*}
			&\P\Big(\exists \eta \in \F_\T: \frac{1}{n}\sum_{i=1}^n g_\eta(Z_i^\prime)-\frac{1}{n}\sum_{i=1}^n g_\eta(Z_i)\geq \frac{\delta}{2}(\alpha+\beta + \E g_\eta(Z))\Big|A_n,A_n^\prime\Big)\\
			&\geq \frac{7}{8}\cdot \P\Big( \E[g_{\eta_n}(Z)|Z_1^n]-\frac{1}{n}\sum_{i=1}^n g_{\eta_n}(Z_i)\geq \delta(\alpha+\beta + \E[g_{\eta_n}(Z)|Z_1^n]) \Big| A_n \Big)\\
			&=\frac{7}{8}\cdot\P\Big( \exists \eta \in \F_\T: \E g_{\eta}(Z)-\frac{1}{n}\sum_{i=1}^n g_{\eta}(Z_i)\geq \delta(\alpha+\beta + \E g_{\eta}(Z)) \Big| A_n \Big).
		\end{align*}
		
		\textbf{Step 2.} 
		In step 2, we aim to provide an upper bound for 
		\begin{equation}\label{eq:var_cond_step2}
			\P\Big(\exists \eta \in \F_\T: \frac{1}{n}\sum_{i=1}^n g_\eta(Z_i^\prime)-\frac{1}{n}\sum_{i=1}^n g_\eta(Z_i)\geq \frac{\delta}{2}(\alpha+\beta + \E g_\eta(Z)) \Big|A_n ,A_n^\prime\Big).
		\end{equation}
		We can decompose the probability (\ref{eq:var_cond_step2})
		into the following two parts based on the fact that $Z_1^n$
		and $Z_1^{\prime, n}$ follow the same distribution: 
		\begin{align*}
			\eqref{eq:var_cond_step2} &\leq \P \Big(\exists \eta \in \F_\T: \frac{1}{n}\sum_{i=1}^n g_\eta(Z_i^\prime)-\frac{1}{n}\sum_{i=1}^n g_\eta(Z_i)\geq \frac{\delta}{2} \big(\alpha+\beta + \E g_\eta(Z) \big),\\
			&\hspace{1.2cm}(1+\delta) \E[g^2_\eta(Z_1)|A_n]\geq (1-\delta)\frac{1}{n}\sum_{i=1}^n g^2_\eta(Z_i)-\delta(\alpha+\beta),\\
			&\hspace{1.2cm}(1+\delta) \E[g^2_\eta(Z_1^\prime)|A_n^\prime]\geq (1-\delta)\frac{1}{n}\sum_{i=1}^n g^2_\eta(Z_i^\prime)-\delta(\alpha+\beta) \Big|A_n,A_n^\prime\Big)\\
			&\hspace{0.2in} + 2\P \Big(  \exists \eta \in \F_\T: (1+\delta) \E[g^2_\eta(Z_1)|A_n]< (1-\delta)\frac{1}{n}\sum_{i=1}^n g^2_\eta(Z_i)-\delta(\alpha+\beta) \Big| A_n \Big).
		\end{align*}
		
		For the first part, based
		on~\eqref{eq:var_cond_step1_expectation} and~\eqref{eq:var_cond_varbound}, we have
		\begin{align*}
			&\frac{\delta}{2} \E[g_\eta(Z)] \geq \frac{\delta}{4}\cdot \frac{1}{(M_n + 3 M_\eta +2 t_n)^2} \E[g^2_\eta(Z_1)|A_n]+\frac{\delta}{4}\cdot \frac{1}{(M_n + 3 M_\eta +2 t_n)^2} \E[g^2_\eta(Z_1^\prime)|A_n^\prime].
		\end{align*}
		Then, the first part is upper bounded by
		\begin{equation}\label{eq:step2.part1}
			\begin{aligned}
				&\P\Big(\exists \eta \in \F_\T: \frac{1}{n}\sum_{i=1}^n g_\eta(Z_i^\prime)-\frac{1}{n}\sum_{i=1}^n g_\eta(Z_i)\geq \frac{\delta}{2}(\alpha+\beta)-\frac{\delta^2(\alpha+\beta)}{2(1+\delta)(M_n + 3 M_\eta +2 t_n)^2}\\
				&\hspace{0.5in}+\frac{\delta(1-\delta)}{4(1+\delta)(M_n + 3 M_\eta +2 t_n)^2}\cdot \frac{1}{n}\sum_{i=1}^n [g^2_\eta(Z_i)+g^2_\eta(Z_i^\prime)] \Big| A_n, A_n^\prime \Big).
			\end{aligned}
		\end{equation}
		
		We obtain an upper bound for the second part by applying
		Theorem \ref{lem:condtional11.6}, which is an extension of
		Theorem 11.6 in \cite{GyorfiKohlerKrzyzakWalk2002} conditional
		on the event $A_n$. Specifically, the bound for the
		second part is 
		\begin{align*}
			8 \E \Big[ N\Big( \frac{\delta(\alpha+\beta)}{5},\  \big\{ g_\eta:\eta \in \F_\T \big\},\  \| \cdot \|_{Z_1^n,L_1} \Big) \Big| A_n \Big] \cdot \exp\Big\{- \frac{3(\alpha+\beta)\delta^2 n}{40 B} \Big\},
		\end{align*}
		where $B = \max\big\{(2M_\eta + t_n)^4, (M_n + M_\eta + t_n)^4 \big\} \leq (M_n + 3M_\eta + 2t_n)^4$, and $\| \cdot \|_{Z_1^n,L_1}$ is the empirical $L_1$ norm based on data $Z_1^n$.
		
		\textbf{Step 3.} 
		In this step, we bound the probability in
		\eqref{eq:step2.part1}. Let $U_1,\ldots,U_n$ be
		i.i.d. Rademacher random variables uniformly distributed on
		$\{-1,1 \}$, independent of $Z_1^n$ and $Z_1^{\prime
			n}$. Based on the facts that the joint distribution of
		$Z_1^n$, $Z_1^{\prime n}$ remains the same if we swap $Z_i$
		with $Z_i'$ whenever $U_i =-1$ and that the value of
		$\frac{1}{n}\sum_{i=1}^n [g^2_\eta(Z_i)+g^2_\eta(Z_i^\prime)]$
		is not changed after such swaps, we have 
		\begin{align}
			\eqref{eq:step2.part1} &= \P\Big(\exists \eta \in \F_\T: \frac{1}{n}\sum_{i=1}^n U_i( g_\eta(Z_i^\prime) - g_\eta(Z_i) )\geq \frac{\delta}{2}(\alpha+\beta)-\frac{\delta^2(\alpha+\beta)}{2(1+\delta)(M_n + 3M_\eta + 2t_n)^2} \notag\\
			&\hspace{0.5in}+\frac{\delta(1-\delta)}{4(1+\delta)(M_n + 3 M_\eta+2t_n)^2}\cdot \frac{1}{n}\sum_{i=1}^n [g^2_\eta(Z_i)+g^2_\eta(Z_i^\prime)] \Big| A_n, A_n^\prime \Big)\notag\\
			&\leq  2\P\Big(\exists \eta \in \F_\T:
			\Big|\frac{1}{n}\sum_{i=1}^n U_i g_\eta(Z_i) \Big |\geq \frac{\delta}{4}(\alpha+\beta)-\frac{\delta^2(\alpha+\beta)}{4(1+\delta)(M_n + 3M_\eta +2t_n)^2}\notag\\
			&\hspace{0.5in} +\frac{\delta(1-\delta)}{4(1+\delta)(M_n +3M_\eta + 2t_n)^2}\cdot \frac{1}{n}\sum_{i=1}^n g^2_\eta(Z_i) \Big| A_n \Big).
			\label{eq:var_cond_step3_last}
		\end{align}
		
		\textbf{Step 4.}
		In this step, we bound the probability
		\eqref{eq:var_cond_step3_last} from Step 3 using the covering number.
		First, let $\mathcal{G}_r(Z_1^n)$ be an $L_1$ $r$-cover of $\{
		g_\eta:\eta \in \F_\T \}$ on $Z_1^n$. Note that this
		cover is random when we do not fix the dataset
		$Z_1^n=z_1^n$. Next, with $r=\frac{\delta\beta}{5}$,
		we show that
		\begin{equation}\label{eq:cond11.4step4}
			\begin{aligned}
				&\mathbbm{1} \Big(  \exists \eta \in \F_\T: |\frac{1}{n}\sum_{i=1}^n U_i g_\eta(Z_i)|\geq \frac{\delta}{4}(\alpha+\beta)-\frac{\delta^2(\alpha+\beta)}{4(1+\delta)(M_n+3M_\eta+2t_n)^2}\\
				&\hspace{0.5in}+\frac{\delta(1-\delta)}{4(1+\delta)(M_n+3M_\eta+2t_n)^2}\cdot \frac{1}{n}\sum_{i=1}^n g^2_\eta(Z_i) \Big)\cdot \mathbbm{1}(A_n)\\
				&\leq \mathbbm{1} \Big(  \exists g \in \mathcal{G}_r: |\frac{1}{n}\sum_{i=1}^n U_i g(Z_i)|\geq \frac{\delta\alpha}{4}-\frac{\delta^2\alpha}{4(1+\delta)(M_n+3M_\eta+2t_n)^2}\\
				&\hspace{0.5in}+\frac{\delta(1-\delta)}{4(1+\delta)(M_n+3M_\eta+2t_n)^2}\cdot \frac{1}{n}\sum_{i=1}^n g^2(Z_i) \Big)\cdot \mathbbm{1}(A_n).
			\end{aligned}
		\end{equation}
		To show this result, first note that, if the LHS of \eqref{eq:cond11.4step4} equals to 1,
		then we can find a dataset $Z_1^n = z_1^n$, lying
		in the set $A_n$, together with a realization of the Rademacher sequence
		$U_1^n = u_1^n$, satisfying the condition that $\exists \eta \in \F_\T$ such that $|\frac{1}{n}\sum_{i=1}^n u_i
		g_\eta(z_i)|\geq
		\frac{\delta}{4}(\alpha+\beta)-\frac{\delta^2(\alpha+\beta)}{4(1+\delta)(M_n+3M_\eta+2t_n)^2}+\frac{\delta(1-\delta)}{4(1+\delta)(M_n+3M_\eta+2t_n)^2}\cdot
		\frac{1}{n}\sum_{i=1}^n g^2_\eta(z_i)$.  In the following, we
		may view $z_1^n$ and $u_1^n$
		as given. For such a fixed
		$z_1^n$, $\mathcal{G}_r=\mathcal{G}_r(z_1^n)$ is a fixed
		cover. Then, $\exists g \in \mathcal{G}_r$,
		such that $\frac{1}{n}\sum_{i=1}^n
		|g(z_i)-g_\eta(z_i)|<r$. This implies that
		\begin{align*}
			&|\frac{1}{n}\sum_{i=1}^n u_i g_\eta(z_i)| = |\frac{1}{n}\sum_{i=1}^n u_i g(z_i) + \frac{1}{n}\sum_{i=1}^n u_i (g_\eta(z_i)-g(z_i))| \leq |\frac{1}{n}\sum_{i=1}^n u_i g(z_i)|+r.
		\end{align*}
		Since $z_1^n  \in A_n$, we also
		have $-(2M_\eta+t_n)^2\leq g(z_i) \leq (M_n + M_\eta
		+t_n)^2$. Let $B_0 := \max \big\{ (2M_\eta+t_n)^2,
		(M_n + M_\eta +t_n)^2 \big\}$. It is easy to see that $B_0
		\leq (M_n + 3M_\eta +2t_n)^2$. Thus, 
		\begin{align*}
			&\frac{1}{n}\sum_{i=1}^n g^2_\eta(z_i) =\frac{1}{n}\sum_{i=1}^n g^2(z_i) + \frac{1}{n}\sum_{i=1}^n (g_\eta(z_i)+g(z_i))(g_\eta(z_i)-g(z_i)) \geq \frac{1}{n}\sum_{i=1}^n g^2(z_i)-2 B_0 \cdot r.
		\end{align*}
		Since $M_n \geq 1$, $M_\eta \geq 1$, $0<\delta\leq
		\frac{1}{2}$, and we have set $r=\frac{\delta\beta}{5}$, the
		following inequality holds. 
		\begin{align*}
			&\frac{\delta\beta}{4}-\frac{\delta^2\beta}{4(M_n+3M_\eta+2t_n)^2(1+\delta)}-r-r\cdot 2 B_0 \cdot \frac{\delta(1-\delta)}{4(1+\delta)(M_n+3M_\eta+2t_n)^2}\\
			&\geq \frac{\delta \beta}{20} - \frac{\delta^2 \beta}{64} -\frac{2\delta \beta}{5} \cdot (M_n+3M_\eta+2t_n)^2 \cdot \frac{\delta(1-\delta)}{4(1+\delta)(M_n+3M_\eta+2t_n)^2} \geq 0.
		\end{align*}
		This implies that for the same dataset $z_1^n$ and the same realization
		of Rademacher sequence $u_1^n$, $\exists g \in
		\mathcal{G}_r(z_1^n)$, such that $|\frac{1}{n}\sum_{i=1}^n u_i g(z_i)|\geq \frac{\delta\alpha}{4}-\frac{\delta^2\alpha}{4(1+\delta)(M_n+3M_\eta+2t_n)^2}+\frac{\delta(1-\delta)}{4(1+\delta)(M_n+3M_\eta+2t_n)^2}\cdot \frac{1}{n}\sum_{i=1}^n g^2(z_i)$.
		Therefore, the observation (\ref{eq:cond11.4step4}) holds. 
		
		Next, we upper bound the probability
		\eqref{eq:var_cond_step3_last} using the observation
		(\ref{eq:cond11.4step4}) and the covering number. 
		{\small
			\begin{align*}
				\eqref{eq:var_cond_step3_last} &= 2 \E \Bigg\{  \E
				\Big[  \mathbbm{1} \Big(  \exists \eta \in \F_\T: \Big|\frac{1}{n}\sum_{i=1}^n U_i g_\eta(Z_i)\Big|\geq \frac{\delta}{4}(\alpha+\beta)-\frac{\delta^2(\alpha+\beta)}{4(1+\delta)(M_n+3M_\eta+2t_n)^2}\\
				&\hspace{0.5in}+\frac{\delta(1-\delta)}{4(1+\delta)(M_n+3M_\eta+2t_n)^2}\cdot \frac{1}{n}\sum_{i=1}^n g^2_\eta(Z_i)  \Big) \cdot \mathbbm{1}(A_n)  \Big| Z_1^n \Big]  \Bigg\}/\P(A_n)\\
				&\leq 2 \E \Bigg\{  \E \Big[ \mathbbm{1} \Big(  \exists g \in \mathcal{G}_r(Z_1^n): \Big|\frac{1}{n}\sum_{i=1}^n U_i g(Z_i)\Big|\geq \frac{\delta\alpha}{4}-\frac{\delta^2\alpha}{4(1+\delta)(M_n+3M_\eta+2t_n)^2}\\
				&\hspace{0.5in}+\frac{\delta(1-\delta)}{4(1+\delta)(M_n+3M_\eta+2t_n)^2}\cdot \frac{1}{n}\sum_{i=1}^n g^2(Z_i)  \Big) \cdot \mathbbm{1}(A_n)  \Big| Z_1^n \Big]  \Bigg\}/\P(A_n)\\
				&\leq 2 \E \Bigg\{ N \Big(  \frac{\delta\beta}{5},\ \{g_\eta:\eta \in \F_\T\},\ \| \cdot \|_{Z_1^n,L_1}   \Big) \cdot \max_{g \in \mathcal{G}_r(Z_1^n)}  \P \Big( \Big|\frac{1}{n}\sum_{i=1}^n U_i g(Z_i)\Big|\geq \frac{\delta\alpha}{4}-\frac{\delta^2\alpha}{4(1+\delta)(M_n+3M_\eta+2t_n)^2}\\
				&\hspace{0.5in}+\frac{\delta(1-\delta)}{4(1+\delta)(M_n+3M_\eta+2t_n)^2}\cdot \frac{1}{n}\sum_{i=1}^n g^2(Z_i), A_n \Big| Z_1^n \Big)   \Bigg\}/\P(A_n).
			\end{align*}
		}
		
		\textbf{Step 5.}
		In this step, we aim to bound the inner conditional
		probability from the previous display using the Bernstein's inequality.
		
		Note that for any fixed $Z_1^n=z_1^n$, $-|g(z_i)|\leq U_i g(z_i) \leq |g(z_i)|$, $-\max_{i=1}^n|g(z_i)|\leq U_i g(z_i) \leq \max_{i=1}^n |g(z_i)|$. Define $q^2=q^2(z_1^n):=\frac{1}{n} \sum_{i=1}^n \Var (U_i g(z_i))=\frac{1}{n} \sum_{i=1}^n g^2(z_i)$, and 
		\[ B_1\coloneqq
		\frac{\delta\alpha}{4}-\frac{\delta^2\alpha}{4(1+\delta)(M_n+3M_\eta+2t_n)^2},\
		B_2 \coloneqq \frac{\delta(1-\delta)}{4(1+\delta)(M_n+3M_\eta+2t_n)^2}. \]
		Then applying the Bernstein's inequality, we obtain the following upper bound for every fixed $Z_1^n=z_1^n$:
		\begin{align*}
			&\P \Big(   \Big|\frac{1}{n} \sum_{i=1}^n U_i g(z_i)\Big | \geq B_1 +B_2 \cdot q^2  \Big) \leq 2 \exp \Big(  -\frac{n(B_1+B_2 \cdot q^2)^2}{2q^2+2(B_1+B_2\cdot q^2)\cdot 2\max_{i=1}^n|g(z_i)|/3} \Big).
		\end{align*}
		Then the inner conditional probability from the previous step
		has the following upper bound based on the Bernstein’s inequality and the ``freezing lemma'' \ref{lem:freezing}:
		\begin{align*}
			&\max_{g \in \mathcal{G}_r(Z_1^n)}  \P \Big( \Big|\frac{1}{n}\sum_{i=1}^n U_i g(Z_i)\Big|\geq \frac{\delta\alpha}{4}-\frac{\delta^2\alpha}{4(1+\delta)(M_n+3M_\eta+2t_n)^2} + \frac{\delta(1-\delta)\sum_{i=1}^n g^2(Z_i)}{4n(1+\delta)(M_n+3M_\eta+2t_n)^2} , A_n \Big| Z_1^n \Big)  \\
			&=\mathbbm{1}(A_n) \cdot \max_{g \in
				\mathcal{G}_r(Z_1^n)} \P \Big( \Big|\frac{1}{n}\sum_{i=1}^n
			U_i g(Z_i) \Big|\geq B_1+B_2\cdot q^2(Z_1^n) \Big| Z_1^n \Big)  \\
			&\leq \mathbbm{1}(A_n) \cdot \max_{g \in \mathcal{G}_r(Z_1^n)} 2 \exp \Big(  -\frac{n(B_1+B_2 \cdot q^2(Z_1^n))^2}{2q^2(Z_1^n)+2(B_1+B_2\cdot q^2(Z_1^n))\cdot 2\max_{i=1}^n|g(Z_i)|/3} \Big) \ \text{a.s.}
		\end{align*}	
		In the following, we use $N_1(\frac{\delta\beta}{5})$ to
		represent $N \Big(  \frac{\delta\beta}{5},\ \{g_\eta:\eta \in
		\F_\T\},\ \| \cdot \|_{Z_1^n,L_1}   \Big)$ for simplicity. Plugging this bound
		into the expectation with respect to $Z_1^n$ and applying the property
		of $A_n$, we obtain the following result:
		\begin{align*}
			&\E \Bigg\{  N_1(\frac{\delta\beta}{5}) \cdot \mathbbm{1}(A_n) \cdot \max_{g \in \mathcal{G}_r(Z_1^n)} 2 \exp \Big(  -\frac{n(B_1+B_2 \cdot q^2(Z_1^n))^2}{2q^2+2(B_1+B_2\cdot q^2(Z_1^n))\cdot 2\max_{i=1}^n|g(Z_i)|/3} \Big) \Bigg\}\\
			&\leq \E \Bigg\{  N_1(\frac{\delta\beta}{5}) \cdot \mathbbm{1}(A_n) \cdot \max_{g \in \mathcal{G}_r(Z_1^n)} 2 \exp \Big(  -\frac{n(B_1+B_2 \cdot q^2(Z_1^n))^2}{2q^2+4(B_1+B_2\cdot q^2(Z_1^n))\cdot B_0/3} \Big) \Bigg\}\\
			&=\E \Bigg\{ N_1(\frac{\delta\beta}{5}) \cdot \mathbbm{1}(A_n) \cdot \max_{g \in \mathcal{G}_r(Z_1^n)} 2 \exp \Big(  -\frac{nB_2^2}{4 B_0 B_2/3} \cdot \frac{(B_1/B_2+q^2(Z_1^n))^2}{B_1/B_2+(1+\frac{3}{2 B_0 B_2})q^2(Z_1^n)} \Big) \Bigg\}.
		\end{align*}
		It is easy to show that for $a,b,u>0$, $\frac{(a+u)^2}{a+bu}\geq \frac{(a+(b-2)a/b)^2}{a+b(b-2)a/b}=4a\cdot \frac{b-1}{b^2}$. Taking $a=\frac{B_1}{B_2}$, $b=1+\frac{3}{2 B_0 B_2}$, $u=q^2(Z_1^n)$, we have
		\begin{align*}
			&\E \Bigg\{ N_1(\frac{\delta\beta}{5}) \cdot \mathbbm{1}(A_n) \cdot \max_{g \in \mathcal{G}_r(Z_1^n)} 2 \exp \Big(  -\frac{nB_2^2}{4 B_0 B_2/3} \cdot \frac{(B_1/B_2+q^2(Z_1^n))^2}{B_1/B_2+(1+\frac{3}{2 B_0 B_2})q^2(Z_1^n)} \Big) \Bigg\}\\
			&\leq \E \Bigg\{ N_1(\frac{\delta\beta}{5}) \cdot \mathbbm{1}(A_n) \cdot  2 \exp \Big(  -18n \cdot \frac{B_1B_2}{(3+2 B_0 B_2)^2}\Big) \Bigg\}.
		\end{align*}
		Furthermore, based on $M_n\geq 1$, $M_\eta \geq 1$, $t_n>0$, we have
		\begin{align*}
			&B_1=\frac{\delta\alpha}{4}-\frac{\delta^2\alpha}{4(1+\delta)(M_n+3M_\eta+2t_n)^2}\geq \frac{\delta\alpha}{4} - \frac{\delta\alpha}{4(M_n+3M_\eta+2t_n)^2} \geq \frac{\delta\alpha}{4} - \frac{\delta\alpha}{64} = \frac{15\delta\alpha}{64}.
		\end{align*}
		Note that $B_0 \leq (M_n+3M_\eta+2t_n)^2$. Then, the last expectation is upper bounded by
		\begin{align*}
			&\E \Bigg\{ N_1(\frac{\delta\beta}{5})  \cdot \mathbbm{1}(A_n) \cdot  2 \exp \Big(  -18n \cdot \frac{15\delta\alpha}{64} \cdot \frac{\delta(1-\delta)}{4(1+\delta)(M_n+3M_\eta+2t_n)^2} \cdot \frac{1}{(3+2B_0 B_2)^2}\Big) \Bigg\}\\
			&\leq \E \Bigg\{ N_1(\frac{\delta\beta}{5}) \cdot \mathbbm{1}(A_n) \cdot  2 \exp \Big(  -18n \cdot \frac{15\delta\alpha}{64} \cdot \frac{\delta(1-\delta)}{4(1+\delta)(M_n+3M_\eta+2t_n)^2} \cdot \frac{1}{(3+\frac{1}{8})^2}\Big) \Bigg\}\\
			&\leq \E \Bigg\{ N_1(\frac{\delta\beta}{5}) \cdot \mathbbm{1}(A_n) \cdot  2 \exp \Big(  -\frac{\delta^2(1-\delta)\alpha n}{10(1+\delta) (M_n+3M_\eta+2t_n)^2 } \Big) \Bigg\}.
		\end{align*}
		
		Combining the results in Step 1, Step 2, and Step 5, when $n>\frac{8(M_n+3M_\eta+2t_n)^2}{\delta^2(\alpha+\beta)}$, we have
		\begin{align*}
			&\P \Big(  \exists \eta \in \F_\T: \E g_\eta(Z)-\frac{1}{n} \sum_{i=1}^n g_\eta(Z) \geq \delta (\alpha+\beta + \E g_\eta(Z))  \Big| A_n  \Big)\\
			&\leq \frac{32}{7} \cdot \E \Big[ N \Big( \frac{\delta \beta}{5},\  \big\{ g_\eta:\eta \in \F_\T \big\},\  \| \cdot \|_{Z_1^n, L_1} \Big) \Big| A_n \Big] \cdot \exp \Big(  -\frac{\delta^2(1-\delta)\alpha n}{10(1+\delta)(M_n+3M_\eta+2t_n)^2 } \Big)\\
			&\hspace{0.2in} + \frac{64}{7} \cdot \E \Big[ N \Big( \frac{\delta(\alpha+\beta)}{5},\  \big\{ g_\eta:\eta \in \F_\T \big\},\  \| \cdot \|_{Z_1^n, L_1} \Big) \Big| A_n \Big] \cdot \exp\Big\{- \frac{3(\alpha+\beta)\delta^2 n}{40B} \Big\},
		\end{align*}
		where $B = \max\big\{(2M_\eta + t_n)^4, (M_n + M_\eta + t_n)^4 \big\} \leq (M_n + 3M_\eta + 2t_n)^4$.

		\textbf{Step 6.}
		In the final step, we provide a more explicit bound for the
		covering number. 
		
		For any observed dataset $z_1^n \in A_n$, we have $|y_i|=|\eta_0(x_i)+\epsilon_i|\leq M_\eta + t_n$. 
		Let $f_1, \ldots, f_l$, $l=N(k,\ \F_\T,\ \| \cdot \|_{x_1^n,1})$, be an
		$L_1$ $k$-cover of $\F_\T$ on $x_1^n$. Then $\forall \eta \in
		\F_\T$, $\exists f_j$, s.t. $\frac{1}{n} \sum_{i=1}^n
		|\eta(x_i)-f_j(x_i)|<k$. We may assume \tech{$|f_j(x)|\leq
			M_n$ as $|\eta| \leq M_n$}.
		Then, 
		\begin{align*}
			\frac{1}{n}\sum_{i=1}^n |g_\eta(z_i)-g_{f_j}(z_i)| &= \frac{1}{n}\sum_{i=1}^n |\eta(x_i)+f_j(x_i) -2y_i| \cdot |\eta(x_i) - f_j(x_i)|\\
			& \leq 2(M_n + M_\eta +t_n)\cdot \frac{1}{n}\sum_{i=1}^n |\eta(x_i) - f_j(x_i)| \leq 2(M_n+M_\eta+t_n)\cdot k.
		\end{align*}
		Setting $k=\frac{\delta\beta}{10(M_n+M_\eta+t_n)}$, we can bound the
		covering number for the space $\big\{ g_\eta:\eta \in \F_\T \big\}$ by
		that for $\F_\T$ as 
		\[ N \Big( \frac{\delta \beta}{5},\  \big\{ g_\eta:\eta \in \F_\T \big\},\  \| \cdot \|_{Z_1^n, L_1} \Big)\cdot \mathbbm{1}(A_n) \leq  N \Big( \frac{\delta\beta}{10(M_n+M_\eta+t_n)},\  \F_\T,\  \| \cdot \|_{X_1^n, L_1} \Big)\cdot \mathbbm{1}(A_n), \]
		and similarly,
		\[ N\Big( \frac{\delta(\alpha+ \beta)}{5},\  \big\{ g_\eta:\eta \in \F_\T \big\},\  \| \cdot \|_{Z_1^n, L_1} \Big)\cdot \mathbbm{1}(A_n) \leq  N\Big( \frac{\delta(\alpha+\beta)}{10(M_n+M_\eta+t_n)},\  \F_\T,\  \| \cdot \|_{X_1^n, L_1} \Big)\cdot \mathbbm{1}(A_n). \]
		Then,
		\begin{align*}
			&\E \Big[ N\Big( \frac{\delta \beta}{5},\  \big\{ g_\eta:\eta \in \F_\T \big\},\  \| \cdot \|_{Z_1^n, L_1} \Big) \Big| A_n \Big] \leq \E \Big[ N\Big( \frac{\delta\beta}{10(M_n+M_\eta+t_n)},\  \F_\T,\  \| \cdot \|_{X_1^n, L_1} \Big) \cdot  \mathbbm{1}(A_n) \Big]/\P(A_n)\\
			&\leq \sup_{x_1^n \in (\mathbb{R}^d)^n} N\Big(
			\frac{\delta\beta}{10(M_n+M_\eta+t_n)},\  \F_\T,\  \| \cdot \|_{x_1^n, L_1}
			\Big) \cdot \E[\mathbbm{1}(A_n)]/\P(A_n) \\
			&= \sup_{x_1^n \in (\mathbb{R}^d)^n} N\Big( \frac{\delta\beta}{10(M_n+M_\eta+t_n)},\  \F_\T,\  \| \cdot \|_{x_1^n, L_1} \Big).
		\end{align*}
		
		Plugging the metric entropy bound into the result obtained in
		Step 5, when $n>\frac{8(M_n+3M_\eta+2t_n)^2}{\delta^2(\alpha+\beta)}$, we have
		\begin{align*}
			\eqref{eq:var_cond_step1} &\leq \frac{32}{7} \cdot  \sup_{x_1^n \in (\mathbb{R}^d)^n} N\Big( \frac{\delta\beta}{10(M_n+M_\eta+t_n)},\  \F_\T,\  \| \cdot \|_{x_1^n, L_1} \Big) \cdot \exp \Big(  -\frac{\delta^2(1-\delta)\alpha n}{10(1+\delta)(M_n+3M_\eta+2t_n)^2 } \Big)\\
			&\hspace{0.2in}+ \frac{64}{7} \cdot \sup_{x_1^n \in (\mathbb{R}^d)^n} N\Big( \frac{\delta\beta}{10(M_n+M_\eta+t_n)},\  \F_\T,\  \| \cdot \|_{x_1^n, L_1} \Big) \cdot \exp\Big\{- \frac{3(\alpha+\beta)\delta^2 n}{40(M_n+3M_\eta+2t_n)^4} \Big\}\\
			&\leq 14 \cdot \sup_{x_1^n \in (\mathbb{R}^d)^n} N\Big( \frac{\delta\beta}{10(M_n+M_\eta+t_n)},\  \F_\T,\  \| \cdot \|_{x_1^n, L_1} \Big) \cdot \exp \Big\{  -  \frac{\delta^2(1-\delta) \alpha n}{15(1+\delta)(M_n+3M_\eta+2t_n)^4}  \Big\}.
		\end{align*}
		And when $n \leq \frac{8(M_n+3M_\eta+2t_n)^2}{\delta^2(\alpha+\beta)}$, 
		\[ \exp \Big\{  -  \frac{\delta^2(1-\delta) \alpha n}{15(1+\delta)(M_n+3M_\eta+2t_n)^4}  \Big\} \geq \frac{1}{14}. \]
		
		Finally, we apply Lemma~\ref{lem:covering} to bound the metric
		entropy for $\F_\T$ as 
		\[\sup_{x_1^n \in (\mathbb{R}^d)^n} N\Big( \frac{\delta\beta}{10(M_n + M_\eta+t_n)},\  \F_\T,\  \| \cdot \|_{x_1^n,L_1} \Big) \leq \Big(  1+\frac{10M_n(M_n+ M_\eta+t_n)}{\delta\beta}  \Big)^t .\] 
		With this bound, we can obtain our final upper bound for the target probability,
		\begin{align*}
			&\P \Big(  \sup_{\eta \in \F_\T} \Big[ (1-\delta) \E g_\eta(Z)-\frac{1}{n} \sum_{i=1}^n g_\eta(Z) \Big] > \delta (\alpha+\beta)  \Big| A_n  \Big)\\
			&\leq 14 \cdot \Big(  1+\frac{10M_n(M_n+M_\eta+t_n)}{\delta\beta}  \Big)^t \cdot \exp \Big\{  - \frac{\delta^2(1-\delta) \alpha n}{15(1+\delta)(M_n+3M_\eta+2t_n)^4}  \Big\}.
		\end{align*}
		This finishes the proof. 
	\end{proof}

	\subsubsection{A lower bound for the CART empirical risk}
	We establish a lower bound for the empirical risk
	associated with the CART algorithm by combining
	the bounds for the bias term and the variance term, derived in
	Corollary~\ref{col:bias-upper} and Lemma~\ref{lem:variance_term},
	respectively. In addition, we provide risk lower bounds when 
	the tree-$\T$-supported regression function is close or bounded away from the
	best approximation in $\F_\T$ to the true regression function, namely,
	$\eta_\T$ defined in~\eqref{eq:bestapprox}. 
	
	In our proofs, we apply the following useful observation multiple
	times: for any fixed tree topology $\T = \{ \Omega_j \}_{j=1}^t$, 
	\begin{align}
		\label{eq:expectationtreedecomp}
		\E | \eta(X) - Y |^2 - \E |\eta_\T(X) - Y |^2
		= \E | \eta(X) - \eta_0(X)|^2 - \E |\eta_\T(X) - \eta_0(X) |^2
		= \| \eta - \eta_\T \|_X^2,
	\end{align}
	where the last inequality is based the facts that $\eta$ is a
	piecewise constant function on $\T$ and
	\begin{align*}
		\int_{\Omega_j}
		\big(\eta (x) - \eta_\T(x) \big) \big(\eta_\T(x) - \eta_0(x) \big) g_X(x) d\mu(x) = \big(\eta (x) -
		\eta_\T(x) \big) \int_{\Omega_j}
		\big(\eta_\T(x) - \eta_0(x) \big) g_X(x) d\mu (x) =0.
	\end{align*} 
	
	\begin{theorem}\label{thm:upper-likelihood}
		In the regression problem~\eqref{eq:regmodel}, assume that Conditions~\ref{cond:boundedness}, \ref{cond:tail}, and \ref{cond:marginal} hold. $\F_\T$ is as defined in~\eqref{eq:bestapprox}. We also assume that $\max(\sigma,1)\leq M_n = \Theta(\sqrt{\log n})$ and $M_\eta \geq \max(\sigma,1)$. Define $A_n$ and $t_n$ as those in \eqref{eq:truncation_an}. Then, for some constants $1-c_0 = c_{1} \in (0,1)$ and $0< \delta \leq \frac{1}{2}$, any $\alpha>0$, and any $\beta>0$, we have
		\begin{align}
			&\P \Big(  \inf\limits_{\eta\in \F_\T} \frac{1}{n} \sum_{i=1}^{n} (|Y_i-\eta(X_i)|^2 - |Y_i-\eta_0(X_i)|^2) < -\delta (\alpha+\beta) + (1-c_0) \| \eta_0 - \eta_\T \|_X^2  \Big| A_n  \Big)         \label{eq:upper-likelihood} \\
			&\leq 14 \Big(  1+\frac{10M_n(M_n+M_\eta+t_n)}{\delta\beta}  \Big)^t \cdot \exp \Big\{  - \frac{\delta^2(1-\delta) \alpha n}{15(1+\delta)(M_n+3M_\eta+2t_n)^4}  \Big\} + \exp \Big\{  -c_2^\prime n \| \eta_0 - \eta_\T \|_X^2  \Big\}. \notag
		\end{align}
		The constant $c_2^\prime>0$ is the same as that in Corollary~\ref{col:bias-upper}.
	\end{theorem}
	
	\begin{proof}
		With the empirical risk
		decomposition~\eqref{eq:decomposition-general},
		\begin{align}
			\eqref{eq:upper-likelihood}
			\nonumber &= \P \Big( \frac{1}{n}\sum_{i=1}^{n} (|Y_i-\eta_0(X_i)|^2 -
			|Y_i-\eta_\T(X_i)|^2) \\
			\nonumber  & \hspace{0.5in}
			+ \sup\limits_{\eta\in \F_\T} \frac{1}{n}
			\sum_{i=1}^{n} (|Y_i-\eta_\T(X_i)|^2 - |Y_i-\eta(X_i)|^2)> - c_1  \| \eta_0 - \eta_\T \|_X^2 
			+\delta (\alpha+\beta)  \Big| A_n  \Big)\\
			& \leq \P \Big( \frac{1}{n}\sum_{i=1}^{n} (|Y_i-\eta_0(X_i)|^2 -
			|Y_i-\eta_\T(X_i)|^2)  \geq - c_1  \| \eta_0 - \eta_\T \|_X^2
			\Big| A_n \Big) \label{eq:thm-upper-likelihood-2}\\
			& \hspace{0.5in}+ \P \Big(  \sup\limits_{\eta\in \F_\T} \frac{1}{n} \sum_{i=1}^{n} (|Y_i-\eta_\T(X_i)|^2 - |Y_i-\eta(X_i)|^2)
			>  \delta (\alpha+\beta)  \Big| A_n  \Big), \label{eq:thm-upper-likelihood-1}
		\end{align}
		where~\eqref{eq:thm-upper-likelihood-2} corresponds to a bound for the
		bias component and~\eqref{eq:thm-upper-likelihood-1} corresponds to a
		bound for the variance. In the following, we bound these two
		probabilities separately. 
		
		Applying Corollary~\ref{col:bias-upper}, we can
		bound~\eqref{eq:thm-upper-likelihood-2} as
		\begin{align*}
			\eqref{eq:thm-upper-likelihood-2}
			\leq \exp \left\{ -c_{2}^\prime n \| \eta_0 - \eta_\T \|_X^2 \right\}.
		\end{align*}
		
		For the variance component, with the observation that for any
		$\eta$-dependent quantities $A(\eta)$ and $B(\eta)$,
		$\sup_{\eta \in \F}(A(\eta)+B(\eta)) \geq \sup_{\eta \in \F} A(\eta) +
		\inf_{\eta \in \F}
		B(\eta)$, we have 
		\begin{align*}
			\eqref{eq:thm-upper-likelihood-1} & \leq \P \Big(  \sup\limits_{\eta\in \F_\T} \frac{1}{n} \sum_{i=1}^{n} (|Y_i-\eta_\T(X_i)|^2 - |Y_i-\eta(X_i)|^2) 
			+ (1-\delta) \inf_{\eta \in \F_\T} \| \eta - \eta_\T \|_X^2 > \delta (\alpha+\beta)  \Big| A_n  \Big)\\
			&\leq \P \Big(  \sup\limits_{\eta\in \F_\T} \Big[ \frac{1}{n} \sum_{i=1}^{n} (|Y_i-\eta_\T(X_i)|^2 - |Y_i-\eta(X_i)|^2) 
			+ (1-\delta) \| \eta - \eta_\T \|_X^2 \Big] > \delta (\alpha+\beta)  \Big| A_n  \Big).
		\end{align*}
		Using the relation~\eqref{eq:expectationtreedecomp} to replace
		$ (1-\delta) \| \eta - \eta_\T \|_X^2$, we can bound this probability by applying
		Lemma~\ref{lem:variance_term} as
		\begin{align*}
			\eqref{eq:thm-upper-likelihood-1}
			\leq 14 \cdot \Big(  1+\frac{10M_n(M_n+M_\eta+t_n)}{\delta\beta}  \Big)^t \cdot \exp \Big\{  - \frac{\delta^2(1-\delta) \alpha n}{15(1+\delta)(M_n+3M_\eta+2t_n)^4}  \Big\}.
		\end{align*}
		
		Combining the bounds for~\eqref{eq:thm-upper-likelihood-1}
		and~\eqref{eq:thm-upper-likelihood-2} together, we prove the desired
		result. 
	\end{proof}

	Next, we consider regression functions $\eta$ in $\F_\T$ that are bounded away
	from the best approximation $\eta_\T$ and provide a uniform lower bound for the empirical risk
	associated with these regression functions.
	
	\begin{corollary}\label{col:upper-likelihood-away}
		Assume that the setting is the same as that for
		Theorem~\ref{thm:upper-likelihood}. 
		In addition, we define $\mathcal{U}_\T$ as a collection of
		regression functions in $\F_\T$ that are bounded away from
		$\eta_\T$ 
		\begin{equation}
			\mathcal{U}_\T = \Big\{  \eta \in \F_\T : \| \eta - \eta_\T \|_X^2 \geq b \cdot V^2(n,t)  \Big\},\label{eq:UT}
		\end{equation}
		where $b \geq 1$, $V(n, t)$ is as defined in~\eqref{eq:Vdef}.
		Then, for constants $1 - c_0 = c_{1}\in(0,1)$ and
		$0<\delta\leq \frac{1}{2}$, and any $\alpha, \beta >0$ we have
		\begin{align*}
			& \P \Big(  \inf\limits_{\eta\in \mathcal{U}_\T} \frac{1}{n} \sum_{i=1}^{n} (|Y_i-\eta(X_i)|^2 - |Y_i-\eta_0(X_i)|^2) 
			< - \delta (\alpha+\beta) +  (1-\delta) bV^2(n,t) + (1-c_0)  \| \eta_0 - \eta_\T \|_X^2  \Big| A_n  \Big)\\
			&\leq 14 \Big(  1+\frac{10M_n(M_n+M_\eta+t_n)}{\delta\beta}  \Big)^t \cdot \exp \Big\{  - \frac{\delta^2(1-\delta) \alpha n}{15(1+\delta)(M_n+3M_\eta+2t_n)^4}  \Big\} + \exp \Big\{  -c_2^\prime n \| \eta_0 - \eta_\T \|_X^2  \Big\}.
		\end{align*}
	\end{corollary}

	\begin{proof}
		The proof follows exactly the same steps as those for showing
		Theorem~\ref{thm:upper-likelihood}. We first decompose the centered
		empirical risk into a bias component and a variance component
		according to~\eqref{eq:decomposition-general}. The bound for the
		bias component remains the same. For the variance part, as we mainly
		focus on the regression functions bounded away from $\eta_\T$ in
		this corollary, we
		switch to control the following probability:
		\begin{align}
			\label{eq:boundedawayvar}
			\P \Big(  \sup\limits_{\eta\in \mathcal{U}_\T} \frac{1}{n}\sum_{i=1}^{n} (|Y_i-\eta_\T(X_i)|^2 - |Y_i-\eta(X_i)|^2)
			>  \delta (\alpha+\beta) - (1-\delta) bV^2(n,t)  \Big| A_n  \Big).
		\end{align}
		Note that $\mathcal{U}_\T \subseteq \F_\T$. Thus, 
		\begin{align*}
			\eqref{eq:boundedawayvar}
			&\leq \P \Big(  \sup\limits_{\eta\in \mathcal{U}_\T}  \frac{1}{n}\sum_{i=1}^{n} (|Y_i-\eta_\T(X_i)|^2 - |Y_i-\eta(X_i)|^2) + (1-\delta) \inf_{\eta \in \mathcal{U}_\T} \| \eta - \eta_\T \|_X^2 
			>  \delta (\alpha+\beta)   \Big| A_n  \Big)\\
			&\leq \P \Big(  \sup\limits_{\eta\in \F_\T} \Big[  \frac{1}{n}\sum_{i=1}^{n} (|Y_i-\eta_\T(X_i)|^2 - |Y_i-\eta(X_i)|^2) +  (1-\delta)  \| \eta - \eta_\T \|_X^2 \Big]
			>  \delta (\alpha+\beta)   \Big| A_n  \Big).
		\end{align*}
		An application of Lemma~\ref{lem:variance_term} leads to the desired result.
	\end{proof}
	
	In addition, if we consider all regression functions in $\F_\T$ that
	are sufficiently close to $\eta_\T$, we can also derive a uniform
	lower bound for the empirical risk, which is summarized in the
	following corollary.
	
	\begin{corollary}
		\label{re:tree-upper-2}
		Under the same set of assumptions as for
		Corollary~\ref{col:upper-likelihood-away}, for constants $1 - c_0 = c_{1}\in(0,1)$ and
		$0<\delta\leq \frac{1}{2}$, and any $\alpha, \beta >0$, we
		have
		\begin{align*}
			&\P \Big(  \inf\limits_{\eta\in \F_\T \setminus \mathcal{U}_\T} \frac{1}{n} \sum_{i=1}^{n} (|Y_i-\eta(X_i)|^2 - |Y_i-\eta_0(X_i)|^2) 
			<  - \delta (\alpha+\beta) + (1-c_0) \| \eta_0 - \eta_\T \|_X^2  \Big| A_n  \Big)\\
			&\leq 14 \Big(  1+\frac{10M_n(M_n+M_\eta+t_n)}{\delta\beta}  \Big)^t \cdot \exp \Big\{  - \frac{\delta^2(1-\delta) \alpha n}{15(1+\delta)(M_n+3M_\eta+2t_n)^4}  \Big\} + \exp \Big\{  -c_2^\prime n \| \eta_0-\eta_\T \|_X^2  \Big\}.
		\end{align*}
	\end{corollary}
	\begin{proof}
		The proof still follows the same steps as for
		Theorem~\ref{thm:upper-likelihood}. After the bias-variance
		decomposition, the bound for the bias component remains the
		same. For the variance component, we now control the probability of observing a large variance as
		\begin{align*}
			&\P \Big(  \sup\limits_{\eta\in \F_\T \setminus \mathcal{U}_\T} \sum_{i=1}^{n} (|Y_i-\eta_\T(X_i)|^2 - |Y_i-\eta(X_i)|^2) 
			> n \delta (\alpha+\beta) \Big| A_n  \Big)\\
			&\leq \P \Big(  \sup\limits_{\eta\in \F_\T \setminus \mathcal{U}_\T} \frac{1}{n}\sum_{i=1}^{n} (|Y_i-\eta_\T(X_i)|^2 - |Y_i-\eta(X_i)|^2)
			+ (1-\delta) \inf_{\eta \in \F_\T \setminus \mathcal{U}_\T} \| \eta - \eta_\T \|_X^2 > \delta (\alpha+\beta)  \Big| A_n  \Big)\\
			&\leq \P \Big(  \sup\limits_{\eta\in \F_\T \setminus \mathcal{U}_\T} \Big[ \frac{1}{n}\sum_{i=1}^{n} (|Y_i-\eta_\T(X_i)|^2 - |Y_i-\eta(X_i)|^2)
			+ (1-\delta) \| \eta - \eta_\T \|_X^2 \Big] > \delta (\alpha+\beta)  \Big| A_n  \Big)\\
			&\leq 14 \cdot \Big(  1+\frac{10M_n(M_n+M_\eta+t_n)}{\delta\beta}  \Big)^t \cdot \exp \Big\{  - \frac{\delta^2(1-\delta) \alpha n}{15(1+\delta)(M_n+3M_\eta+2t_n)^4}  \Big\},
		\end{align*}
		where the last inequality follows from
		Lemma~\ref{lem:variance_term}. 
	\end{proof}

	\subsection{An Upper Bound for the Empirical Risk of the CART
		Regression Tree}\label{sec:lowerbound-likelihood}
	The purpose of this subsection is to establish an upper bound for the
	CART empirical risk. Under the regression model~\eqref{eq:regmodel},
	as the distribution of the error terms $\epsilon_i$'s is symmetric
	around zero, we expect the proof techniques for the upper bound to be
	very similar to the lower bound. Therefore, in the proofs presented in
	this subsection, we skip steps that are similar to those in Section
	\ref{sec:upperbound-likelihood}, while only focusing on the
	potentially different part. Throughout this subsection, we assume that $\T$ is a dyadic
	tree.

	The outline of the analysis of the empirical risk is still to first decompose the centered empirical
	risk via~\eqref{eq:decomposition-general}, followed by providing 
	bounds for the bias and the variance components, respectively. 
	
	\subsubsection{Bias}
	We first present the following result on the bias upper bound. 
	\begin{lemma}\label{lem:lowerbound-bias}
		In the regression problem~\eqref{eq:regmodel}, assume that Conditions~\ref{cond:boundedness}, \ref{cond:tail} and~\ref{cond:marginal} hold. Let $f$ be a function on $\Omega$, satisfying $\int_\Omega f^2g d\mu < \infty$ and $|f| \leq M_\eta$. Assume that $M_\eta \geq \sigma$. Define $A_n$ and $t_n$ as those in \eqref{eq:truncation_an}. Then, for constant $1-c_0=c_{1}\in(0,1)$,
		\[ \P \Big( \frac{1}{n} \sum_{i=1}^n (|Y_i-\eta_0(X_i)|^2 - |Y_i-f(X_i)|^2) \leq -(1+c_0) \| \eta_0-f \|_X^2 \Big| A_n \Big) \leq \exp \Big\{  -c_2^\prime n \| \eta_0 -f \|_X^2  \Big\}, \]
		where the constant $c_{2}^\prime>0$ is specified in the proof. 
	\end{lemma}
	\begin{proof}
		The proof is very similar to that of 
		Corollary~\ref{col:bias-upper}. In the proof of
		Corollary~\ref{col:bias-upper}, we define
		\begin{align*}
			W_i=\frac{1}{2\sigma^2} \Big[ (Y_i - \eta_0(X_i))^2 - (Y_i - f(X_i))^2 \Big]=\frac{1}{2\sigma^2}\left[ -(f(X_i)-\eta_0(X_i))^2+2\epsilon_i (f(X_i)-\eta_0(X_i)) \right]. 
		\end{align*}
		We apply the concentration inequality to bound the probability
		$
		\P \Big(  \sum_{i=1}^n (W_i - \E W_i) \geq t  \Big| A_n  \Big)
		$.
		The result of Corollary~\ref{col:bias-upper} is obtained by setting
		$t = \frac{c_0}{2 \sigma^2 } n \| \eta_0 - f\|_X^2$.
		
		For this lemma, as $W_i$ and $-W_i$ share the same moment bounds,
		the concentration inequality we obtained in
		Corollary~\ref{col:bias-upper} also applies to $-W_i$'s. This
		implies that the probability  $
		\P \Big(  \sum_{i=1}^n (W_i - \E W_i) \leq  -t  \Big| A_n  \Big)
		$ has a bound in the same form as that in
		Corollary~\ref{col:bias-upper}. By setting $t = \frac{c_0}{2 \sigma^2
		} n \| \eta_0 - f\|_X^2$, we obtain the target bound. 
	\end{proof}

	\subsubsection{Variance}
	
	Similarly to Lemma~\ref{lem:variance_term}, we can provide an upper
	bound for the variance component. 
	\begin{lemma}\label{lem:lowerbound-variance}
		In the regression problem~\eqref{eq:regmodel}, assume that Conditions~\ref{cond:boundedness}, \ref{cond:tail} and~\ref{cond:marginal} hold and $M_\eta \geq 1$. $\T$ is a tree with $t$ leaf nodes and $\eta_\T$ is as defined in~\eqref{eq:bestapprox}. $\F_\T$ is the collection of $\T$-supported regression functions bounded by $M_n$, where \tech{$M_n =\Theta(\sqrt{\log n}) \geq 1$}. Define $A_n$ and $t_n$ as those in \eqref{eq:truncation_an}. Then, for some constant $\delta \in (0, \frac{1}{2})$, any
		$\alpha>0$, and any $\beta>0$, we have 
		\begin{align*}
			&\P \Bigg(  \inf\limits_{\eta\in \F_\T} \left[ \frac{1}{n}\sum_{i=1}^{n} (|Y_i-\eta_\T(X_i)|^2 - |Y_i-\eta(X_i)|^2)
			+(1+\delta) \left(\E|\eta(X)-Y|^2 - \E|\eta_\T(X)-Y|^2 \right) \right] \\
			&< -\delta (\alpha+\beta)  \Big| A_n  \Bigg) \leq 14 \cdot \Big(  1+\frac{10M_n(M_n+M_\eta+t_n)}{\delta\beta}  \Big)^t \cdot \exp \Big\{  - \frac{\delta^2(1-\delta) \alpha n}{15(1+\delta)(M_n+3M_\eta+2t_n)^4}  \Big\}.
		\end{align*}
	\end{lemma}
	
	\begin{proof}
		The proof is almost the same as that of Lemma
		\ref{lem:variance_term}. We use the same notations as those in the
		proof of Lemma~\ref{lem:variance_term}. For example, the definitions
		of the function
		$g_\eta$ and the event $A_n^\prime$ remains the same. $Z$ denotes
		$(X,Y)$. $Z_1^{\prime n}$ is an i.i.d. copy of $Z_1^n$. Similarly,
		we pick $\eta_n \in \F_\T$, potentially depending on $Z_1^n$, such
		that,
		\begin{align*}
			\E \Big[g_{\eta_n}(Z) \Big| Z_1^n
			\Big]-\frac{1}{n}\sum_{i=1}^n g_{\eta_n}(Z_i)\leq -\delta
			(\alpha+\beta)-\delta \E \Big[g_{\eta_n}(Z) \Big|
			Z_1^n\Big],
		\end{align*}
		if such function exists. Otherwise $\eta_n$ is an arbitrary function in $\F_\T$.
		
		It suffices to make changes of Steps 1 to 3 in the proof of Lemma~\ref{lem:variance_term}.
		
		\textbf{Step 1.}
		In this step, it suffices to change the directions of some
		inequalities and add negative signs to some thresholds, while
		the proof idea remains the same as that in
		Lemma~\ref{lem:variance_term}. We hope to find an upper bound of the
		target probability based on the following observation: 
		\begin{align*}
			&\P\Big(\exists \eta \in \F_\T: \frac{1}{n}\sum_{i=1}^n g_\eta(Z_i^\prime)-\frac{1}{n}\sum_{i=1}^n g_\eta(Z_i)\leq -\frac{\delta}{2}(\alpha+\beta + \E g_\eta(Z))\Big|A_n,A_n^\prime\Big)\\
			&\geq \P\Big( \frac{1}{n}\sum_{i=1}^n g_{\eta_n}(Z_i^\prime)-\frac{1}{n}\sum_{i=1}^n g_{\eta_n}(Z_i)\leq - \frac{\delta}{2}(\alpha+\beta + \E[g_{\eta_n}(Z)|Z_1^n])\Big|A_n,A_n^\prime\Big)\\
			&\geq \frac{1}{\P(A_n)} \cdot \E \Bigg\{ \mathbbm{1}( \E[g_{\eta_n}(Z)|Z_1^n]-\frac{1}{n}\sum_{i=1}^n g_{\eta_n}(Z_i)\leq - \delta(\alpha+\beta + \E[g_{\eta_n}(Z)|Z_1^n]))\cdot \mathbbm{1}(A_n)  \\
			&\hspace{2.5cm}  \cdot \P\Big( \E[g_{\eta_n}(Z)|Z_1^n]-\frac{1}{n}\sum_{i=1}^n g_{\eta_n}(Z_i^\prime)\geq - \frac{\delta}{2}(\alpha+\beta + \E[g_{\eta_n}(Z)|Z_1^n]),A_n^\prime \Big| Z_1^n \Big)/P(A_n^\prime) \Bigg\}.
		\end{align*}
		Then, to bound the target probability, it suffices to derive an upper bound for the following
		quantity for every fixed $z_1^n$. 
		\begin{align}
			&\nonumber\P\Big( \E
			g_{\eta_n}(Z_1^\prime)-\frac{1}{n}\sum_{i=1}^n
			g_{\eta_n}(Z_i^\prime) < -
			\frac{\delta}{2}(\alpha+\beta + \E
			g_{\eta_n}(Z_1^\prime)) \Big| A_n^\prime \Big) \\
			&  = \P\Big( \frac{1}{n}\sum_{i=1}^n g_{\eta_n}(Z_i^\prime) - \E[g_{\eta_n}(Z_1^\prime)| A_n^{\prime}] >  \frac{\delta}{2}(\alpha+\beta + \E g_{\eta_n}(Z_1^\prime)) \Big| A_n^\prime \Big).\label{eq:lowerbound-variance-step1.1}
		\end{align}
		By applying the Chebyshev's inequality in a similar way as Step 1 of the proof of Lemma~\ref{lem:variance_term}, we have $\eqref{eq:lowerbound-variance-step1.1} \leq \frac{1}{8}$
		when $n>\frac{8(M_n+3M_\eta+2t_n)^2}{\delta^2(\alpha+\beta)}$
		for every fixed $z_1^n$. Then, in this step, we have shown 
		\begin{align*}
			&\P\Big( \exists \eta \in \F_\T: \E g_{\eta}(Z)-\frac{1}{n}\sum_{i=1}^n g_{\eta}(Z_i) \leq -\delta(\alpha+\beta + \E g_{\eta}(Z)) \Big| A_n \Big)\\
			&\leq \frac{8}{7} \cdot \P\Big(\exists \eta \in \F_\T: \frac{1}{n}\sum_{i=1}^n g_\eta(Z_i^\prime)-\frac{1}{n}\sum_{i=1}^n g_\eta(Z_i)\leq -\frac{\delta}{2}(\alpha+\beta + \E g_\eta(Z))\Big|A_n,A_n^\prime\Big).
		\end{align*}
		
		\textbf{Step 2.}
		Similarly to Step 2 in the proof of
		Lemma~\ref{lem:variance_term}, we decompose the probability at
		the end of Step 1 into two parts and bound each of them
		separately. The probability from Step 1 is upper bounded by
		\begin{align*}
			& \P \Big(\exists \eta \in \F_\T: \frac{1}{n}\sum_{i=1}^n g_\eta(Z_i^\prime)-\frac{1}{n}\sum_{i=1}^n g_\eta(Z_i) \leq - \frac{\delta}{2}(\alpha+\beta + \E g_\eta(Z)),\\
			&\hspace{0.5in}(1+\delta)\E[g^2_\eta(Z_1)|A_n]\geq (1-\delta)\frac{1}{n}\sum_{i=1}^n g^2_\eta(Z_i)-\delta(\alpha+\beta),\\
			&\hspace{0.5in}(1+\delta) \E[g^2_\eta(Z_1^\prime)|A_n^\prime]\geq (1-\delta)\frac{1}{n}\sum_{i=1}^n g^2_\eta(Z_i^\prime)-\delta(\alpha+\beta) \Big|A_n,A_n^\prime\Big)\\
			&+2\P \Big(  \exists \eta \in \F_\T: (1+\delta) \E[g^2_\eta(Z_1)|A_n]< (1-\delta)\frac{1}{n}\sum_{i=1}^n g^2_\eta(Z_i)-\delta(\alpha+\beta) \Big| A_n \Big)
		\end{align*}
		
		We can bound the first probability in the above display as 
		\begin{equation}
			\begin{aligned}
				&\P\Big(\exists \eta \in \F_\T: \frac{1}{n}\sum_{i=1}^n g_\eta(Z_i^\prime)-\frac{1}{n}\sum_{i=1}^n g_\eta(Z_i) \leq -\frac{\delta}{2}(\alpha+\beta)+\frac{\delta^2(\alpha+\beta)}{2(1+\delta)(M_n+3M_\eta+2t_n)^2}\\
				&\hspace{0.5in}-\frac{\delta(1-\delta)}{4(1+\delta)(M_n+3M_\eta+2t_n)^2}\cdot \frac{1}{n}\sum_{i=1}^n [g^2_\eta(Z_i)+g^2_\eta(Z_i^\prime)] \Big| A_n, A_n^\prime \Big).
			\end{aligned}
			\label{eq:lowerbound-variance-step2.1}
		\end{equation}
		This is because with similar argument as that for Step 2 in the proof of Lemma
		\ref{lem:variance_term}, 
		\begin{align*}
			&-\frac{\delta}{2} \E g_\eta(Z) \leq -\frac{\delta}{4}\cdot \frac{1}{(M_n+3M_\eta+2t_n)^2} \E [g^2_\eta(Z_1)|A_n]-\frac{\delta}{4}\cdot \frac{1}{(M_n+3M_\eta+2t_n)^2} \E [g^2_\eta(Z_1^\prime)|A_n^\prime].
		\end{align*}
		
		The second probability is under control based on Theorem \ref{lem:condtional11.6}. 
		
		\vspace{3mm}
		\textbf{Step 3.}
		Similarly, we introduce i.i.d. Rademacher random variables $U_1,\ldots,U_n$, uniformly distributed on
		$\{-1,1 \}$ and independent of $Z_1^n$ and $Z_1^{\prime
			n}$. Based on the facts that the joint distribution of
		$Z_1^n$, $Z_1^{\prime n}$ remains the same if we swap $Z_i$
		with $Z_i'$ whenever $U_i =-1$ and that the value of
		$\frac{1}{n}\sum_{i=1}^n [g^2_\eta(Z_i)+g^2_\eta(Z_i^\prime)]$
		is not changed after such swaps, we have
		\begin{align*}
			\eqref{eq:lowerbound-variance-step2.1} &= \P\Big(\exists \eta \in \F_\T: \frac{1}{n}\sum_{i=1}^n U_i ( g_\eta(Z_i^\prime)- g_\eta(Z_i) ) \leq -\frac{\delta}{2}(\alpha+\beta)+\frac{\delta^2(\alpha+\beta)}{2(1+\delta)(M_n+3M_\eta+2t_n)^2}\\
			&\hspace{0.5in}-\frac{\delta(1-\delta)}{4(1+\delta)(M_n+3M_\eta+2t_n)^2}\cdot \frac{1}{n}\sum_{i=1}^n [g^2_\eta(Z_i)+g^2_\eta(Z_i^\prime)] \Big| A_n, A_n^\prime \Big)\\
			&= \P\Big(\exists \eta \in \F_\T: \frac{1}{n}\sum_{i=1}^n U_i ( g_\eta(Z_i)- g_\eta(Z_i^\prime) ) \geq \frac{\delta}{2}(\alpha+\beta) - \frac{\delta^2(\alpha+\beta)}{2(1+\delta)(M_n+3M_\eta+2t_n)^2}\\
			&\hspace{0.5in} + \frac{\delta(1-\delta)}{4(1+\delta)(M_n+3M_\eta+t_n)^2}\cdot \frac{1}{n}\sum_{i=1}^n [g^2_\eta(Z_i)+g^2_\eta(Z_i^\prime)] \Big| A_n, A_n^\prime \Big)\\
			&\leq 2\P\Big(\exists \eta \in \F_\T: |\frac{1}{n}\sum_{i=1}^n U_i g_\eta(Z_i)|\geq \frac{\delta}{4}(\alpha+\beta)-\frac{\delta^2(\alpha+\beta)}{4(1+\delta)(M_n+3M_\eta+2t_n)^2}\\
			&\hspace{0.5in}+\frac{\delta(1-\delta)}{4(1+\delta)(M_n+3M_\eta+2t_n)^2}\cdot \frac{1}{n}\sum_{i=1}^n g^2_\eta(Z_i) \Big| A_n \Big).
		\end{align*}
		Thus, we obtain the same probability as that in Step 3 in the
		proof of Lemma~\ref{lem:variance_term}. Repeat the argument in
		Steps 4, 5, and 6 in the proof of
		Lemma~\ref{lem:variance_term}, we can conclude that 
		{\normalsize
			\begin{align*}
				&\P \Big(  \inf\limits_{\eta\in \F_\T}\Big[ \frac{1}{n}\sum_{i=1}^{n} (|Y_i-\eta_\T(X_i)|^2 - |Y_i-\eta(X_i)|^2)\\
				& \hspace{1in}		+(1+\delta)\left( \E |\eta(X)-Y|^2 -
				\E|\eta_\T(X)-Y|^2\right)\Big] 
				< -\delta (\alpha+\beta)  \Big| A_n  \Big)\\
				&\leq \P \Big(  \exists \eta \in \F_\T: \E g_\eta(Z)-\frac{1}{n} \sum_{i=1}^n g_\eta(Z) \leq - \delta (\alpha+\beta + \E g_\eta(Z))  \Big| A_n  \Big)\\
				&\leq 14 \cdot \Big(  1+\frac{10M_n(M_n+M_\eta+t_n)}{\delta\beta}  \Big)^t \cdot \exp \Big\{  - \frac{\delta^2(1-\delta) \alpha n}{15(1+\delta)(M_n+3M_\eta+2t_n)^4}  \Big\}.
			\end{align*}
		}
		In the final upper bound, $M_n$ and $t_n$ are usually of the
		order $\Theta(\sqrt{\log n})$. 
	\end{proof}

	\subsubsection{An upper bound for the CART empirical risk}
	
	Combining the results on the bias and the variance components, we
	provide an upper bound for the CART empirical risk that holds
	uniformly for all regression functions close to $\eta_\T$ in
	$\F_\T$. Given a tree topology $\T$, we still define  $\mathcal{U}_\T \coloneqq \big\{  \eta \in \F_\T: \| \eta - \eta_\T \|_X^2 \geq b \cdot V^2(n,t)  \big\} \subseteq \F_\T$.
	
	\begin{theorem}\label{thm:lower-likelihood}
		Under the same setting as that in Theorem~\ref{thm:upper-likelihood}, for some constants $1-c_0
		= c_{1} \in (0,1)$ and $0< \delta \leq \frac{1}{2}$, and any
		$\alpha>0$ and $\beta>0$, we have
		\begin{align*}
			&\P \Big(  \sup\limits_{\eta\in \F_\T \setminus \mathcal{U}_\T} \frac{1}{n} \sum_{i=1}^{n} (|Y_i-\eta(X_i)|^2 - |Y_i-\eta_0(X_i)|^2) 
			\\ & \hspace{1in}	>  \delta (\alpha+\beta) + (1+\delta)b V^2(n,t) + (1+c_0) \| \eta_0 - \eta_\T \|_X^2  \Big| A_n  \Big)\\
			&\leq 14 \Big(
			1+\frac{10M_n(M_n+M_\eta+t_n)}{\delta\beta}  \Big)^t  \exp
			\Big\{  - \frac{\delta^2(1-\delta) \alpha
				n}{15(1+\delta)(M_n+3M_\eta+2t_n)^4}  \Big\} \\
			& \hspace{1in}+ \exp \Big\{  -  \frac{c_2 n}{2\sigma^2} \| \eta_0 - \eta_\T \|_X^2  \Big\}.
		\end{align*}
	\end{theorem}

	\begin{proof}
		The proof follows the same steps as those used for showing
		Theorem~\ref{thm:upper-likelihood}. We can upper bound the target
		probability by the summation of the following two probabilities
		\begin{align*}
			&\P \big(  \sum_{i=1}^{n} (|Y_i-\eta_0(X_i)|^2 - |Y_i-\eta_\T(X_i)|^2)
			\leq  - (1+c_0)n \| \eta_0 - \eta_\T \|_X^2  \big| A_n
			\big)\\
			& \hspace{0.5in} +  \P \big(  \inf\limits_{\eta\in \F_\T \setminus \mathcal{U}_\T} \frac{1}{n} \sum_{i=1}^{n} (|Y_i-\eta_\T(X_i)|^2 - |Y_i-\eta(X_i)|^2)
			< -\delta (\alpha+\beta) -  (1+\delta)b V^2(n,t) \big| A_n  \big)
		\end{align*}
		We can bound the first probability by applying
		Lemma~\ref{lem:lowerbound-bias}. The second probability is bounded by
		\begin{align*}
			& \P \Big(  \inf\limits_{\eta\in \F_\T \setminus \mathcal{U}_\T} \frac{1}{n} \sum_{i=1}^{n} (|Y_i-\eta_\T(X_i)|^2 - |Y_i-\eta(X_i)|^2)
			< -\delta (\alpha+\beta) - (1+\delta) \sup_{\eta\in \F_\T \setminus \mathcal{U}_\T} \| \eta - \eta_\T \|_X^2\Big| A_n  \Big)\\
			&\leq \P \Big(  \inf\limits_{\eta\in \F_\T \setminus \mathcal{U}_\T} \Big[ \frac{1}{n} \sum_{i=1}^{n} (|Y_i-\eta_\T(X_i)|^2 - |Y_i-\eta(X_i)|^2) +  (1+\delta) \| \eta - \eta_\T \|_X^2\Big] 
			< - \delta (\alpha+\beta) \Big| A_n  \Big)\\
			&\leq \P \Big(  \inf\limits_{\eta\in \F_\T} \Big[ \frac{1}{n}\sum_{i=1}^{n} (|Y_i-\eta_\T(X_i)|^2 - |Y_i-\eta(X_i)|^2) +  (1+\delta) \| \eta - \eta_\T \|_X^2\Big] 
			<  -\delta (\alpha+\beta) \Big| A_n  \Big)\\
			&\leq 14 \cdot \Big(  1+\frac{10M_n(M_n+M_\eta+t_n)}{\delta\beta}  \Big)^t \cdot \exp \Big\{  - \frac{\delta^2(1-\delta) \alpha n}{15(1+\delta)(M_n+3M_\eta+2t_n)^4}  \Big\},
		\end{align*}
		where the last inequality follows from
		Lemma~\ref{lem:lowerbound-variance}. This finishes the proof. 
	\end{proof}

	\subsection{Convergence properties of the risk minimizer given a tree topology
		$\T$(Proof of Proposition~\ref{main:col:mle-approximation})}
	\label{subsec:cartMLEconvergence}
	In this subsection, provided a fixed tree topology, we study the convergence properties of the estimator
	obtained by minimizing the empirical risk. In specific, we demonstrate
	that this estimator converges to the best approximation $\eta_\T$ at a
	certain rate.
	
	Given a dyadic tree topology $\T=\{ \Omega_j \}_{j=1}^t$, 
	simple calculation shows that the estimator that minimizes
	the empirical risk has the following explicit form:
	\begin{align}
		\label{eq:deftreeest}
		\hat{\eta}_\T^{\text{\tiny CART}}
		\coloneqq
		\argmin_{\eta \text{{ is a $\T$-supported regression function}}} \frac{1}{n} \sum_{i=1}^n | Y_i - \eta(X_i) |^2
		=
		\sum_{j=1}^t \frac{\sum_{i: X_i \in \Omega_j } Y_i}{\sum_{i: X_i \in
				\Omega_j } 1} \cdot 
		\mathbbm{1}_{\Omega_j}. 
	\end{align}
	In the reminder part of this subsection, we establish
	convergence properties for dyadic trees. 
	When studying honest trees and honest forests,
	these results are useful for analyzing the properties of the
	estimators obtained in Step~\ref{step:1}.
	
	\begin{proposition}\label{col:mle-approximation}
		In the regression problem~\eqref{eq:regmodel}, assume that Conditions~\ref{cond:boundedness}, \ref{cond:tail} and \ref{cond:marginal} hold. $\T$ is a dyadic tree with $t$
		leaf nodes. $\eta_\T$ is the best approximation supported by $\T$ to $\eta_0$ under the integrated squared error loss. $A_n$ and $t_n$ are defined as in~\eqref{eq:truncation_an}. We also assume that $M_n\geq \max(\sigma,1)$, $M_\eta \geq \max(\sigma,1)$, and \tech{$M_{\eta} + 2t_n \leq M_n = \Theta(\sqrt{\log n})$}. For the estimator $\hat{\eta}_\T^{\text{\tiny CART}}$ defined in~\eqref{eq:deftreeest}, with $b\geq 1$ and $n$ sufficiently large, we have 
		\begin{align*}
			&\P \Bigg\{ \E_X \Big| \hat{\eta}_\T^{\text{\tiny CART}}(X) - \eta_\T(X) \Big|^2 \geq b\cdot V^2(n,t)  \Bigg| A_n \Bigg\}\\
			&\leq 14 \cdot \Big(  1+\frac{10M_n(M_n+M_\eta+t_n)}{\delta\beta}  \Big)^t \cdot \exp \Big\{  - \frac{\delta^2(1-\delta) \alpha n}{15(1+\delta)(M_n+3M_\eta+2t_n)^4}  \Big\},
		\end{align*}
		where $\delta$ is a constant in $(0, \frac{1}{2})$. $\alpha=b
		V^2(n,t)/2 $ and  $\beta=\frac{1}{n}$.
	\end{proposition}

	\begin{proof}
		Conditional on the event $A_n$, $\hat{\eta}_\T^{\text{\tiny CART}}$ is bounded by
		$M_\eta + t_n$. Therefore, the integrated squared error loss, $\E_X
		\Big| \hat{\eta}_\T^{\text{\tiny CART}}(X) - \eta_\T(X) \Big|^2$, is a well-defined
		random object and is measurable with respect to the measure induced
		by $D_n$. In addition, due to the boundedness of
		$Y_i$'s, when we choose $M_n \geq M_\eta + t_n$, conditional on the
		event $A_n$, the estimator $\hat{\eta}_\T^{\text{\tiny CART}}$ can be alternatively rewritten as
		\begin{align*}
			\mathbbm{1}_{\{D_n \in A_n\}} \hat{\eta}_\T^{\text{\tiny CART}}
			= \mathbbm{1}_{\{D_n \in A_n\}} \argmin_{\eta \in \F_\T} \frac{1}{n}
			\sum_{i=1}^n | Y_i - \eta(X_i) |^2. 
		\end{align*}

		With $\mathcal{U}_\T$ defined in~\eqref{eq:UT}, we can bound the
		target probability as
		\[\P \Bigg\{ \E_X \Big| \hat{\eta}_\T^{\text{\tiny CART}}(X) - \eta_\T(X) \Big|^2
		\geq b\cdot V^2(n,t)  \Bigg| A_n \Bigg\} \leq \P \Bigg\{
		\sup_{\eta \in \mathcal{U}_\T} \sum_{i=1}^n
		(|Y_i-\eta_\T(X_i)|^2 - |Y_i-\eta(X_i)|^2) \geq 0 \Bigg| A_n
		\Bigg\}.\]
		This is because, conditional on $A_n$, $\hat{\eta}_\T^{\text{\tiny CART}}$ lies in $\mathcal{U}_\T$
		\emph{implies} that the empirical risk associated with
		$\eta_\T$ is no smaller than that associated with any
		$\eta \in \mathcal{U}_\T$. 
		Corollary~\ref{col:upper-likelihood-away} shows that 
		\begin{align*}
			&\P \Big(  \sup\limits_{\eta\in \mathcal{U}_\T} \frac{1}{n}\sum_{i=1}^{n} (|Y_i-\eta_\T(X_i)|^2 - |Y_i-\eta(X_i)|^2)
			>  \delta (\alpha+\beta) - (1-\delta) bV^2(n,t)  \Big| A_n  \Big)\\
			&\leq 14 \cdot \Big(  1+\frac{10M_n(M_n+M_\eta+t_n)}{\delta\beta}  \Big)^t \cdot \exp \Big\{  - \frac{\delta^2(1-\delta) \alpha n}{15(1+\delta)(M_n+3M_\eta+2t_n)^4}  \Big\}.
		\end{align*}
		To bound the target probability, we may choose $\alpha$ and $\beta$, such that for any $b\geq 1$, $n \delta (\alpha+\beta) - n (1-\delta) bV^2(n,t)<0$.
		If we set $\alpha=\frac{b}{2}V^2(n,t)$ and
		$\beta=\frac{1}{n}$, this requirement is equivalent to
		\begin{align*}
			(\frac{1-\delta}{\delta}-\frac{1}{2})\cdot b\cdot (t \vee
			t_{\min})\log (t \vee t_{\min}) \cdot \log n >1.
		\end{align*}
		This holds when $n\geq N_1>0$. The choice of $N_1$ does
		not depend on number of leaf nodes $t$ or the tree structure
		$\T$, since $t_{\min}$ grows with $n$ through a
		deterministic relation. \tech{$N_1$ depends on the definition of $t_n$ and $M_n$, and also the constant $M_\eta$.}
	\end{proof}
	
	With this result, the proof of Proposition~\ref{main:col:mle-approximation} from the main paper follows immediately. 
	\begin{proof}[Proof of Proposition~\ref{main:col:mle-approximation}]
		We can show Proposition~\ref{main:col:mle-approximation} by applying Proposition~\ref{col:mle-approximation} to the first subset of data $D_n^{(0)}$.    
              \end{proof}

\subsection{Rate Lower Bound for the Oracle
    Estimator} \label{subsec:CARTlowerbound}
We review an existing result by~\cite{Saumard2012}
 on the rate lower bound for CART, in a special case when the tree partition is
  given. Note that when
  establishing oracle inequalities, we have viewed the tree or forest 
  topology that can best approximate the true regression function as
  the oracle information. Thus, this lower bound immediately implies 
  the risk lower bound for the oracle estimator. Below, we restate Corollary 6
 of~\cite{Saumard2012} in the present setting.

 \begin{lemma}
   \label{lemma:cartlowerbound}
   In the regression problem~\eqref{eq:regmodel} of moderately high dimensions, assume that conditions~\ref{cond:boundedness},
   \ref{cond:tail} and \ref{cond:marginal} hold. In addition, we
   assume that $\epsilon_i$'s are bounded by some constant $M$ and
   $\mathrm{Var}(\epsilon_i )\geq \sigma^2$. $\T$ is a given dyadic tree
   structure with $t$ leaf nodes of depth $\D$. For some constants $A_-$ and $A_+$, the number
   of leaf nodes $t$ satisfies
   \begin{align*}
     A_- (\log n)^2 \leq t \leq A_+ \frac{n}{(\log n)^2}. 
   \end{align*}
   For the tree $\T$, we also assume $t  \cdot \left( \min_j \int_{\Omega_j} g_X(x)
   d \mu(x)  \right)\geq c_{\T, g_X} >0$ and $t  \cdot \left( \max_j \int_{\Omega_j} g_X(x)
   d \mu(x)  \right)\leq c_{\T, g_X}^+ < +\infty. $
   $\eta_\T$ is as defined
   in~\eqref{eq:treeapprox}. $\hat{\eta}_\T^{\mbox{\tiny{CART}}}$ is
   as defined in~\eqref{eq:deftreeest}. Then, there exists a positive
   finite constant $A_0$, only depending on $\alpha$ that defines the target tail bound
   $n^{-\alpha}$, $A$, $\sigma^2$, $A_-$, $A_+$, $c_{\T, g_X}$, such
   that, by setting
   \begin{align*}
     \zeta_n = A_0 \max \Big \{
     \Big( \frac{\log n }{t} \Big)^{1/4}, \Big( \frac{t \log n}{n} \Big)^{1/4} \Big\},
   \end{align*}
   for all $n$ sufficiently large, we have the following risk lower
   bound 
   \begin{align*}
     	\P \Big\{ \E_X \Big| \hat{\eta}_\T^{\text{\tiny CART}}(X) -
        \eta_\T(X) \Big|^2 \geq (1 - \zeta_n) \sigma^2 (c_{\T, g_X}^+)^{-1}\cdot \frac{t}{n} \Big\}
			 \geq 1 - n^{-\alpha}. 
   \end{align*}
 \end{lemma}
 To apply this lemma in our setting, we need to verify several
 assumptions. First, since we primarily consider dyadic trees of depth
 $\D \in [\D_{\min},  u \D_{\max}]$ for some $u < 1$, the number of
 leaf nodes satisfies the condition $ A_- (\log n)^2 \leq t \leq A_+
 \frac{n}{(\log n)^2}$. In addition, as the marginal density for $X$
 is bounded from above and below, the constants $c_{\T, g_X} $ and
 $c_{\T, g_X} ^+$ are well defined. Therefore, if the error terms $\epsilon_i$
 are bounded, which is a special case of sub-Gaussian errors, we can
 directly apply this
 lemma to any given dyadic tree to establish risk lower bound.

To study the oracle estimator, we can view the ``best''
 tree partition at each depth $\D \in [\D_{\min},  u \D_{\max}]$ as a
 given tree topology. We expect the lower bound to hold uniformly over 
 all depths  $\D \in [\D_{\min},  u \D_{\max}]$, given the polynomial
 tail in~\ref{lemma:cartlowerbound}.

	\section{Analysis of Honest Trees}\label{app:fixed_tree}
	
	The purpose of this section is to analyze the empirical risk
	associated with the honest tree algorithm and to establish the oracle
	inequalities for honest trees. The risk is defined through a two-step procedure described in Section~\ref{sec:notations} of the main paper. Recall that given a tree topology $\T$, we use $\hat{\eta}_\T$ to denote the empirical risk minimizer based on the first subset of data $D_n^\0$. Then, the risk associated with $\T$ is as defined in~\eqref{eq:treeriskcentered}. Note that the honest tree empirical risk is slightly different from that of the CART regression tree, due to the sample splitting strategy.  The analysis of honest tree risk 
	relies on the following bias-variance decomposition:
	{\normalsize
		\begin{align}
			\label{eq:honesttreeriskdecomp}
			\begin{split}
				\wt{R}_n(\T)&=\frac{1}{ n_1} \sum_{i=n_0+1}^{n_0+ n_1} 
				\Big[|Y_i-\hat{\eta}_\T(X_i)|^2 -
				|Y_i-\eta_\T(X_i)|^2 \Big] \\
				& \hspace{1cm} +\frac{1}{ n_1} \sum_{i=n_0+1}^{n_0+ n_1}
				\Big [|Y_i-\eta_\T(X_i)|^2 - |Y_i-\eta_0(X_i)|^2 \Big].
			\end{split}
		\end{align}
	}

	\subsection{Uniform Convergence of Risk Minimizers(Proof of Lemma \ref{main:lem:tree-mle-concentration2})}\label{sec:uniform-tree}
	We first characterize the convergence properties of the risk minimizers
	introduced in Step~\ref{step:1} of risk evaluation using technical tools from
	Section~\ref{subsec:cartMLEconvergence}. In
	Section~\ref{subsec:cartMLEconvergence}, we have shown that given a
	tree topology $\T$, with probability tending to 1, the estimator $\hat{\eta}^{\text{CART}}_\T$ obtained by minimizing the
	empirical risk on a sample of size $n$ converges to $\eta_\T$
	defined via~\eqref{eq:bestapprox} at the rate $bV^2(n, t)$ for some
	$b \geq 1$. In this section, when studying honest trees, given a
	tree topology $\T$, the
	estimator $\hat{\eta}_\T$ from Step~\ref{step:1} can be equivalently
	viewed as a CART estimator obtained on a sample of size
	$n_0$. Therefore, we expect that for each tree $\T$, $\hat{\eta}_\T$
	converges to $\eta_\T$ at the rate $bV^2(n_0, t)$. In the following,
	we show that, with some appropriately chosen $b \geq 1$, this convergence holds {\em uniformly} for all possible
	tree structures of depth no larger than $\D_{\max}$ with high
	probability.

	For dyadic trees, let
	\begin{align*}
		\mathcal{C}_\D=\bigcup_{ \T \in \mathbb{T}_\D} \Big\{ D_n^{(0)}:
		\|\hat{\eta}_\T-\eta_\T \|_X^2\geq b\cdot V^2(n_0,2^\D)  \Big\}. 
	\end{align*}
	The set $\mathcal{C}_\D$ is a subset of the sample space on which, for
	{\em all} potential depth-$\D$ tree topologies, the estimated the
	regression function on leaf nodes obtained in Step~\ref{step:1} is
	close to the best approximation. We further define
	\begin{align}
		\label{eq:leafnodedyadic}
		\mathcal{B}_n=\Big( \bigcup_{\D=0}^{\D_{\max}} \mathcal{C}_\D \Big)^\complement.
	\end{align}
	The set $\mathcal{B}_n$ is the subset of the sample space where, for
	{\em all} tree topologies considered in the estimation procedure, the
	estimation on leaf nodes in Step~\ref{step:1} based on the first subset of
	data behaves reasonably well. The way we establish the uniform
	convergence property is to show that the event $\mathcal{B}_n$ occurs
	with probability tending to 1.
	
	The first lemma characterizes the complexity of the dyadic tree
	space.
	\begin{lemma}\label{lemma:dyadictreecomplexity}
		Let $\mathbb{T}_t^\prime$ denote the collection of all dyadic
		trees with at most $t$ leaf nodes, defined on the space of covariates $\Omega \subset
		\mathbb{R}^d$. Then, $\text{Card}(\mathbb{T}_t^\prime) \leq t!(d+1)^t$. 
	\end{lemma}
	\begin{proof}
		To grow a dyadic tree with $t$ leaf nodes, we need to apply recursive
		dyadic splits $t-1$ times. When we make the $j$th split, as we already
		obtained an intermediate tree structure with no more than $j$ leaf nodes, we can choose to split any of
		these $j$ nodes along any dimension or stop making a further
		split. There are no more than $j(d+1)$ such choices to
		make the $j$th split. Therefore, the number of possible ways to grow a
		dyadic tree by making $t-1$ recursive dyadic splits is bounded by $(t-1)!\cdot
		(d+1)^{t-1}<t! \cdot (d+1)^t$. This is also an upper bound for the number of
		different tree structures with $t$ leaf nodes. 
	\end{proof}
	
	Based on the observation that any depth-$\D$ tree has at most $2^\D$ leaf nodes, we have the following result on the complexity of the tree space of depth $\D$.
	\begin{corollary}\label{cor:dyadictreecomplexity}
		Let $\mathbb{T}_\D$ denote the collection of all depth-$\D$ dyadic
		trees, defined on the space of covariates $\Omega \subset
		\mathbb{R}^d$. Then $\text{Card}(\mathbb{T}_\D) \leq (2^\D)!(d+1)^{2^\D}$. 
	\end{corollary}
	
	The next lemma shows that, at any given depth $\D \leq \D_{\max}$, the event $\mathcal{C}_\D$ is very unlikely
	to occur.
	\begin{lemma}\label{lem:tree-mle-concentration1}
		In the regression problem~\eqref{eq:regmodel} of moderately high dimensions, assume that
		Conditions~\ref{cond:boundedness}, \ref{cond:tail} and \ref{cond:marginal} hold. $A_{n_0}$ and  $t_{n_0}$ are as defined in~\eqref{eq:errortruncation}. We also assume that $M_\eta \geq \max(\sigma,1)$, $M_{n_0} \geq \max(\sigma,1)$, and $M_{\eta} + 2t_{n_0} \leq M_{n_0}=\Theta(\sqrt{\log n})$.  We set $b = \Theta((\log n_0)^2 )$. Then, for the honest tree method with dyadic trees, at any given depth $\D \leq \D_{\max}$, for $n_0$ large enough and some constant $0<\delta\leq \frac{1}{2}$, we have
		\begin{align*}
			&\P\Big( \mathcal{C}_\D \Big| A_{n_0} \Big)\leq 14 \exp \Big\{ -\frac{\delta^2(1-\delta)}{60(1+\delta)(M_{n_0}+3M_\eta+2t_{n_0})^4} \cdot b V^2(n_0, 2^\D) \cdot n_0 \Big\}.
		\end{align*}
	\end{lemma}
	
	\begin{proof}
		Applying the Stirling's formula to the result of
		Corollary~\ref{cor:dyadictreecomplexity}, with $t= 2^\D$, the upper bound of number of depth-$\D$ trees is 
		\[t!(d+1)^t=\exp\{ t\log (d+1) + t\log t - t + O(\log t) \}.\]
		The leading term in the approximation is $t\log t = \log2
		\cdot \D \cdot 2^\D$.

		From the definition of $\mathcal{C}_\D$ and the union bound we have
		\begin{align*}
			&\P\Big( \mathcal{C}_\D \Big| A_{n_0} \Big)\leq \sum_{\T \in \mathbb{T}_\D} \P\Big( \| \hat{\eta}_\T-\eta_\T \|_X^2\geq b\cdot V^2(n_0,t) \Big| A_{n_0} \Big).
		\end{align*}
		Then, we apply Proposition~\ref{col:mle-approximation} to bound the probability
		$ \P\Big( \| \hat{\eta}_\T-\eta_\T \|_X^2\geq b\cdot
		V^2(n_0,t) \Big| A_{n_0} \Big)$. For any depth-$\D$ ($\D \leq \D_{\max}$) tree $\T$ and any $b\geq 1$,
		\begin{align*}
			&\P \Bigg\{ \E_X \Big| \hat{\eta}_\T(X) - \eta_\T(X) \Big|^2 \geq b\cdot V^2(n_0,t)  \Bigg| A_{n_0} \Bigg\}\\
			&\leq 14 \cdot \Big(  1+\frac{10M_{n_0}(M_{n_0}+M_\eta+t_{n_0})n_0}{\delta}  \Big)^t \cdot \exp \Big\{  - \frac{\delta^2(1-\delta) n_0 b V^2(n_0,t) }{30(1+\delta)(M_{n_0}+3M_\eta+2t_{n_0})^4}  \Big\}.
		\end{align*}
		This probabilistic result implies that for $n_0$ large enough and for any $0\leq \D \leq \D_{\max}$,
		\begin{align*}
			&\P\Big( \mathcal{C}_\D \Big| A_{n_0} \Big)\leq 14 t!(d+1)^t \cdot  \Big(  1+\frac{10M_{n_0}(M_{n_0}+M_\eta+t_{n_0})n_0}{\delta}  \Big)^t \cdot \exp \Big\{  - \frac{\delta^2(1-\delta) n_0 b V^2(n_0,t) }{30(1+\delta)(M_{n_0}+3M_\eta+2t_{n_0})^4}  \Big\}.
		\end{align*}
		Based on the definition of $V^2(n_0, t)$, after some calculation of comparing orders, we can show that when $n_0$ is large enough,
		\[ t!(d+1)^t \cdot  \Big(  1+\frac{10M_{n_0}(M_{n_0}+M_\eta+t_{n_0})n_0}{\delta}  \Big)^t \leq \exp \Big\{  \frac{\delta^2(1-\delta) n_0 b V^2(n_0,t) }{60(1+\delta)(M_{n_0}+3M_\eta+2t_{n_0})^4}  \Big\}. \]
		Therefore, $\P\Big( \mathcal{C}_\D \Big| A_{n_0} \Big)\leq 14 \exp \Big\{ -\frac{\delta^2(1-\delta)}{60(1+\delta)(M_{n_0}+3M_\eta+2t_{n_0})^4} \cdot b V^2(n_0, 2^\D) \cdot n_0 \Big\}$.
	\end{proof}
	
	The conclusion in this section is summarized in Lemma~\ref{main:lem:tree-mle-concentration2} of the main paper. The proof is as follows.
	
	\begin{proof}[Proof of Lemma~\ref{main:lem:tree-mle-concentration2}]
		The main proof strategy is to employ Lemma \ref{lem:tree-mle-concentration1} to show this result. Then, when $\D>\D_{\min}$ and $n_0$ is large enough,
		\begin{align*}
			\P\Big( \mathcal{C}_\D \Big| A_{n_0} \Big)
			&\leq 14 \exp \Big\{ -\frac{\delta^2 (1-\delta)}{60(1+\delta)} \cdot \frac{(\log n_0)^3}{(O(\sqrt{\log n_0})+4\sigma\sqrt{\log n_0})^4}  \cdot t\log t  \Big\}\\
			&\leq 14 \exp \Big\{ -\frac{\delta^2 (1-\delta)}{60(1+\delta)} \cdot k_0 \cdot \D \cdot 2^\D \cdot \log 2 \Big\},
		\end{align*}
		where $k_0$ is some positive constant, and $t=2^\D$. When $0\leq \D \leq \D_{\min}$ and $n_0$ is large enough, with $c(t_{n_0})
		=\frac{b}{(M_{n_0} + 3 M_\eta + 2 t_{n_0} )^4} = O(1)$, 
		\begin{align*}
			\P\Big( \mathcal{C}_\D \Big| A_{n_0} \Big) & \leq 14 \exp \Big\{ -\frac{\delta^2(1-\delta)}{60(1+\delta)(M_{n_0}+3M_\eta+2t_{n_0})^4} \cdot b V^2(n_0, t) \cdot n_0 \Big\}\\
			&= 14 \exp \Big\{ -\frac{\delta^2 (1-\delta)}{60(1+\delta)}
			\cdot c(t_{n_0}) \log n_0 \cdot t_{\min} \log t_{\min}   \Big\}.
		\end{align*}
		Note that
		\[  \P\Big( \bigcup_{\D=0}^{\D_{\max}}        \mathcal{C}_\D \Big|
		A_{n_0}\Big) \leq \sum_{\D=0}^{\D_{\max}} \P\Big(
		\mathcal{C}_\D \Big| A_{n_0}\Big) =
		\sum_{\D=0}^{\D_{\min}} \P\Big( \mathcal{C}_\D \Big|
		A_{n_0}\Big) + \sum_{\D=\D_{\min}+1}^{\D_{\max}} \P\Big(
		\mathcal{C}_\D \Big| A_{n_0}\Big).\]
		Taking into account the bounds for $\P\Big(
		\mathcal{C}_\D \Big| A_{n_0}\Big)$ we obtained above, with $\gamma= \frac{\delta^2 (1-\delta)}{60(1+\delta)} >0$, 
		\begin{align*}
			\P\Big( \bigcup_{\D=0}^{\D_{\max}} \mathcal{C}_\D \Big| A_{n_0}\Big) 
			&\leq 14 \sum_{\D=0}^{\D_{\min}} \exp \big\{ - \gamma
			\cdot c(t_{n_0}) t_{\min} \log(t_{\min}) \cdot \log n_0 \big\}
			\\
			& \hspace{1in}+ 14 \sum_{\D=\D_{\min}+1}^{\D_{\max}} \exp\big\{ -(\log 2)
			\gamma k_0 \D \cdot 2^\D \big\}.
		\end{align*}
		Applying Lemma~\ref{lem:sum-depth} to the second term, $\P\Big(
		\bigcup_{\D=0}^{\D_{\max}} \mathcal{C}_\D \Big| A_{n_0}\Big) $ is further bounded by
		\begin{align}
			\P\Big( \bigcup_{\D=0}^{\D_{\max}} \mathcal{C}_\D \Big| A_{n_0}\Big)
			& \leq 14(\D_{\min}+1)\exp \big\{ -\gamma \cdot c(t_{n_0}) t_{\min}
			\log(t_{\min}) \cdot \log n_0 \big\}\notag \\
			& \hspace{0.5in}+ 14(1+\frac{1}{(\log 2)\gamma k_0})  \exp \Big\{ - k_0 \cdot \frac{\delta^2 (1-\delta)}{60(1+\delta)} \cdot  t_{\min} \log t_{\min} \Big\}.\label{eq:lem-tree-mle-concentration2-sum}
		\end{align}
		It is easy to see that the right hand side of the above inequality
		decays to zero as $n, n_0 \rightarrow \infty$.	
		
		In combination with the result of Lemma~\ref{lemma:truncation} that $\lim_{n_0 \rightarrow
			+\infty} \P\big(  A_{n_0}^\complement \big) =0$, we can conclude that $\lim_{n_0\rightarrow +\infty} \P\Big( \mathcal{B}_n \Big)=1$.
	\end{proof}

	\subsection{Lower Bound for the Empirical Risk of Honest Trees(Proof of the Lower Bounds in Theorem~\ref{thm:treeriskbound})}
	\label{subsubsec:treerisklowerbound}
	
	The derivation of the lower bound is based on the
	decomposition~\eqref{eq:honesttreeriskdecomp}. We first modify
	Corollary~\ref{col:bias-upper} to bound the bias component.

	\begin{lemma}\label{lem:bias-upper-modified}
		In the regression problem~\eqref{eq:regmodel}, assume that
		Conditions~\ref{cond:boundedness}, \ref{cond:tail} and \ref{cond:marginal} hold and that $M_\eta \geq \sigma$. $\T$ is a dyadic tree with $t$ leaf nodes and $\eta_\T$ is as defined in~\eqref{eq:bestapprox}. Let $A_{n_1}$ and $t_{n_1}$ be as defined in~\eqref{eq:errortruncation}. Then for constant $1-c_0=c_{1}\in(0,1)$ and any $q>0$, we have
		\begin{align}
			&\P\Big( \frac{1}{n_1} \sum_{i=n_0+1}^n
			\Big[(Y_i-\eta_\T(X_i))^2 -  (Y_i-\eta_0(X_i))^2\Big] \leq
			(1-c_0) \| \eta_0 - \eta_\T \|_X^2 - 2\sigma^2 c_0  q V^2(n_1,t) \Big| A_{n_1} \Big)
			\notag	\\
			& \hspace{1in}\leq \exp \left( -2\sigma^2 c_{2}^\prime n_1 q V^2(n_1,t) \right), \label{eq:bias-upper-modified-1} 
		\end{align}
		where $c_2^\prime=\frac{c_0^2}{16M_\eta^2 c_0+64M_\eta^2}>0$. 
	\end{lemma}

	\begin{proof}
		The proof is almost the same as that of
		Corollary~\ref{col:bias-upper}.  With $W_i=\frac{1}{2\sigma^2}
		\Big[(Y_i-\eta_0(X_i))^2 - (Y_i-\eta_\T(X_i))^2 \Big]$, we have
		\begin{align}
			\eqref{eq:bias-upper-modified-1} &= \P\Big(
			\sum_{i=n_0+1}^n
			\Big[W_i -\E W_i
			\Big] \geq c_0 n_1 \Big( \frac{1}{2\sigma^2} \| \eta_0 - \eta_\T \|_X^2 + q V^2(n_1,t)  \Big) \Big| A_{n_1} \Big) \notag \\
			&\leq \P\Big( \sum_{i=n_0+1}^n \Big[W_i - \E W_i \Big]
			\geq c_0 n_1\cdot \max\Big( \frac{1}{2\sigma^2} \| \eta_0 - \eta_\T \|_X^2, q V^2(n_1,t)  \Big) \Big| A_{n_1} \Big). \label{eq:bias-upper-modified-2} 
		\end{align}
		Let $K \coloneqq \max\Big( \frac{1}{2\sigma^2} \| \eta_0 - \eta_\T
		\|_X^2, q V^2(n_1,t)  \Big) >0 $. We apply the Bernstein's
		inequality conditional  on $A_{n_1}$ as that in the proof of Corollary~\ref{col:bias-upper}, 
		\begin{align*}
			\eqref{eq:bias-upper-modified-2} &\leq  \exp\Big\{
			-\frac{c_0^2 n_1^2
				K^2}{c_0 n_1 K
				\cdot 8M_\eta^2/\sigma^2 + 2n_1 \cdot 16M_\eta^2 \cdot (\frac{1}{2\sigma^2} \| \eta_0 - \eta_\T \|_X^2) / \sigma^2} \Big\}\\
			&\leq \exp\Big\{ -\frac{c_0^2 n_1^2 K^2}{c_0 n_1 K
				\cdot 8M_\eta^2/\sigma^2 + 32n_1 M_\eta^2 K/\sigma^2} \Big\}\\
			&=\exp\Big\{ - 2 \sigma^2 c_2^\prime  \cdot n_1 K
			\Big\} \leq \exp\Big\{ -2 \sigma^2 c_2^\prime \cdot n_1 q V^2(n_1,t) \Big\},
		\end{align*}
		where $c_2^\prime=\frac{c_0^2}{16 M_\eta^2 c_0+64M_\eta^2}$.
	\end{proof}
	
	\begin{remark}\label{re:bias-upper-modified-re}
		Note that in Corollary~\ref{col:bias-upper}, we only require
		the regression function $f$ to be a function bounded by
		$M_\eta$. Therefore, in Lemma~\ref{lem:bias-upper-modified},
		if we replace the $\eta_\T$ by an arbitrary $f$ bounded by
		$M_\eta$, the result still holds. 
	\end{remark}

	At any given depth $\D \leq \D_{\max}$, we provide the following risk
	lower bound that holds for all trees of depth $\D$. 
	\begin{theorem}\label{thm:tree-D-risk-lower}
		
		In the regression problem~\eqref{eq:regmodel} of moderately high dimensions, assume that Conditions~\ref{cond:boundedness}, \ref{cond:tail} and \ref{cond:marginal} hold. Let $A_{n_0}$, $A_{n_1}$, $t_{n_0}$, and $t_{n_1}$ be as defined in \eqref{eq:errortruncation}. We also assume that $M_\eta \geq \max(\sigma,1)$, $M_{n_0} \geq \max(\sigma,1)$, and $M_{\eta} + 2t_{n_0} \leq M_{n_0}=\Theta(\sqrt{\log n})$. At any given depth $\D \leq \D_{\max}$, $\mathbb{T}_\D$ is the collection of all depth-$\D$ dyadic trees. Then, for some constants $1-c_0 = c_{1} \in (0,1)$ and $0< \delta \leq \frac{1}{2}$, $b=\Theta((\log n_0)^2 )\geq 1$, $n_0$ and $n_1$ large enough, and any $q\geq 1$, we have
		\begin{align}
			& \mathbbm{1}( D_n^{(0)} \in \mathcal{B}_n \cap A_{n_0}) \cdot \P\Big(  \exists \T \in \mathbb{T}_\D: \wt{R}_n(\T) < (1-c_0) \| \eta_0 - \eta_\T \|_X^2 - [2\sigma^2 c_0 q + \delta b]V^2(n_1,2^\D) \notag \\
			&\hspace{6cm}- (1-\delta) b V^2(n_0,2^\D) - \frac{\delta}{n_1}, A_{n_1} \Big| D_n^{(0)}  \Big)/\P(A_{n_1} ) \label{eq:tree-D-risk-lower-1} \\
			&\leq 14 \exp \Big\{  - \frac{\delta^2(1-\delta) n_1 b
				V^2(n_1,2^\D)}{30(1+\delta)(M_{n_0}+3M_\eta+2t_{n_1})^4}
			\Big\} + \exp \left\{ -2 \sigma^2 c_{2}^\prime n_1 q V^2(n_1,2^\D)/2 \right\},  \notag
		\end{align}
		where $c_2^\prime$ is the same as that in Lemma~\ref{lem:bias-upper-modified}.
	\end{theorem}

	\begin{proof}
		Let $t = 2^\D$. Based on the union bound and the estimate of the tree space
		complexity provided in Lemma~\ref{cor:dyadictreecomplexity}, 
		\begin{align*}
			\eqref{eq:tree-D-risk-lower-1} &\leq t! (d+1)^t \cdot \mathbbm{1}( D_n^{(0)} \in \mathcal{B}_n \cap A_{n_0}) \cdot \max_{\T \in \mathbb{T}_\D} \P\Big(\wt{R}_n(\T) < (1-c_0)  \| \eta_0 - \eta_\T \|_X^2 - 2\sigma^2 c_0 q V^2(n_1,2^\D)\\
			&\hspace{1.2in} -  \delta b V^2(n_1,2^\D)- (1-\delta) b V^2(n_0,2^\D) - \frac{\delta}{n_1}, A_{n_1} \Big| D_n^{(0)}  \Big)/\P(A_{n_1}).
		\end{align*}
		It suffices to provide a bound for the probability of observing very 
		low risk associated with an arbitrary depth-$\D$ tree. To simplify the
		notation, define $B_1= \delta (bV^2(n_1,t)+\frac{1}{n_1}) +
		(1-\delta)V^2(n_0,t)$, $B_2=-c_1 \| \eta_0 - \eta_\T \|_X^2 +
		2\sigma^2 c_0 q V^2(n_1,t)$. Then, for any depth-$\D$ tree
		$\T$, we can bound the probability of
		observing low empirical risk as 
		\begin{align}
			&\mathbbm{1}( D_n^{(0)} \in \mathcal{B}_n \cap A_{n_0})  \cdot \P\Big(  \wt{R}_n(\T) < -B_1-B_2, A_{n_1} \Big| D_n^{(0)}  \Big)/\P(A_{n_1}) \label{eq:tree-D-risk-lower-2} \\
			&\leq \mathbbm{1}( D_n^{(0)} \in \mathcal{B}_n \cap A_{n_0}) \P\Big( \frac{1}{n_1} \sum_{i=n_0+1}^{n_0+n_1} (|Y_i-\eta_\T(X_i)|^2-|Y_i-\hat{\eta}_\T(X_i)|^2)\notag\\
			&\hspace{10cm}> B_1 , A_{n_1} \Big| D_n^{(0)}  \Big)/\P(A_{n_1}) \label{eq:tree-D-risk-lower-3} \\
			&\hspace{0.4cm}+ \mathbbm{1}( D_n^{(0)} \in \mathcal{B}_n \cap A_{n_0}) \P\Big( \frac{1}{n_1} \sum_{i=n_0+1}^{n_0+n_1} (|Y_i-\eta_0(X_i)|^2-|Y_i-\eta_\T(X_i)|^2)> B_2 \Big| A_{n_1} \Big). \label{eq:tree-D-risk-lower-4}
		\end{align}
		
		For the first term~\eqref{eq:tree-D-risk-lower-3} on the right
		hand of the inequality, a useful observation is, when $D_n^{(0)} \in \mathcal{B}_n \cap A_{n_0}$,
		$\hat{\eta}_\T \in \F_\T \setminus \mathcal{U}_\T$, where
		$\mathcal{U}_\T = \{ \eta \in \F_\T: \| \eta - \eta_\T \|_X^2
		\geq b \cdot V^2(n_0, t) \}$.  Applying
		the argument in the proof of Corollary~\ref{re:tree-upper-2} to a dataset of size $n_1$,
		$\alpha = b V^2(n_1, t)$ and $\beta = \frac{1}{n_1}$, we can show that \tech{when
			$n_0$ is large enough}, 
		\begin{align*}
			\eqref{eq:tree-D-risk-lower-3} &\leq \mathbbm{1}( D_n^{(0)} \in \mathcal{B}_n \cap A_{n_0}) \cdot \P\Big(
			\sup_{\eta \in \F_\T \setminus \mathcal{U}_\T} \frac{1}{n_1} \sum_{i=n_0+1}^{n_0+n_1}
			(|Y_i-\eta_\T(X_i)|^2-|Y_i-\eta(X_i)|^2)>
			B_1 \Big|  A_{n_1} \Big) \\
			&\leq 14 \cdot \Big(  1+\frac{10M_{n_0}(M_{n_0}+M_\eta+t_{n_1})n_1}{\delta}  \Big)^t \cdot \exp \Big\{  - \frac{\delta^2(1-\delta) n_1 b V^2(n_1,t)}{15(1+\delta)(M_{n_0}+3M_\eta+2t_{n_1})^4}  \Big\},
		\end{align*}
		
		We can bound the probability~\eqref{eq:tree-D-risk-lower-4} by applying
		Lemma~\ref{lem:bias-upper-modified}.
		
		Combining these two bounds together, we can
		bound~\eqref{eq:tree-D-risk-lower-2} as 
		\begin{align*}
			&\eqref{eq:tree-D-risk-lower-2} \leq 14 \cdot
			\Big(
			1+\frac{10M_{n_0}(M_{n_0}+M_\eta+t_{n_1})n_1}{\delta}
			\Big)^t \cdot \exp \Big\{  -
			\frac{\delta^2(1-\delta) n_1
				bV^2(n_1,t)}{15(1+\delta)(M_{n_0}+3M_\eta+2t_{n_1})^4}
			\Big\} \\
			& \hspace{1in}+ \exp \left\{ - 2\sigma^2 c_{2}^\prime n_1 q V^2(n_1,t) \right\}.
		\end{align*}
		Using the Stirling's approximation,  the complexity of the
		tree space $\mathbb{T}_\D$ is $t! (d+1)^t=\exp\{ t\log (d+1) +
		t\log t - t + O(\log t) \}$, where $t=2^\D$.
		The leading term is $t\log t = \log2 \cdot (\D \cdot
		2^\D)$. Therefore, when $b=(\log n_0)^2$, $t_{n_1}=\sqrt{4\sigma^2
			\log n_1}$, after some calculation of comparing orders based on the denifition of $V^2(n,t)$, we can show that
		\begin{align*}
			t!(d+1)^t \cdot \Big(
			1+\frac{10M_{n_0}(M_{n_0}+M_\eta+t_{n_1})n_1}{\delta}
			\Big)^t \leq \exp \Big\{ 
			\frac{\delta^2(1-\delta) n_1
				bV^2(n_1,t)}{30(1+\delta)(M_{n_0}+3M_\eta+2t_{n_1})^4}
			\Big\},
		\end{align*}
		and
		\begin{align*}
			t!(d+1)^t  \leq \exp \left\{  2\sigma^2 c_{2}^\prime n_1 q V^2(n_1,t)/2 \right\}.
		\end{align*}
		As a result,
		\begin{align*}
			&\eqref{eq:tree-D-risk-lower-1} \leq 14 \exp \Big\{  -
			\frac{\delta^2(1-\delta) n_1 b
				V^2(n_1,2^\D)}{30(1+\delta)(M_{n_0}+3M_\eta+2t_{n_1})^4}
			\Big\} + \exp \left\{ -2 \sigma^2 c_{2}^\prime n_1 q V^2(n_1,2^\D)/2 \right\}.
		\end{align*}
		This is the desired bound for the probability of observing an unexpectedly low risk.
	\end{proof}

	Next, we strengthen the result of Theorem~\ref{thm:tree-D-risk-lower}
	by showing that the risk lower bound presented in
	Theorem~\ref{thm:tree-D-risk-lower} holds {\em uniformly} for all
	possible tree structures of any depth no larger than $\D_{\max}$, establishing the risk lower bound in Theorem~\ref{thm:treeriskbound}.

	\begin{proof}[Proof of the risk lower bound in Theorem~\ref{thm:treeriskbound}]
		From the union bound, we have
		\begin{align*}
			&\mathbbm{1}( D_n^{(0)} \in \mathcal{B}_n \cap A_{n_0}) \cdot \P\Bigg( \bigcup_{\D=0}^{\D_{\max}} \Big\{ \exists \T \in \mathbb{T}_\D:  \wt{R}_n(\T)< L \Big\} \Big|D_n^{(0)} \Bigg)\\
			&\leq \sum_{\D=0}^{\D_{\max}} \mathbbm{1}( D_n^{(0)} \in \mathcal{B}_n \cap A_{n_0}) \cdot \P\Big( \exists \T \in \mathbb{T}_\D:  \wt{R}_n(\T) < L, A_{n_1} \Big|D_n^{(0)} \Big)/\P(A_{n_1})+\P(A_{n_1}^\complement),
		\end{align*}
		where the lower bound $L\coloneqq (1-c_0) \| \eta_0 - \eta_\T \|_X^2 - [2\sigma^2 c_0 q + \delta b] V^2(n_1,2^\D) - (1-\delta) b V^2(n_0,2^\D) - \frac{\delta}{n_1}$.  With $t_{n_1}=\sqrt{4\sigma^2 \log n_1}$, we have $\lim_{n\rightarrow
			+\infty} \P(A_{n_1}^\complement)=0$. It remains to provide an
		upper bound for the first summation in the above display. From Theorem \ref{thm:tree-D-risk-lower}, we have
		{\small
			\begin{align*}
				&\sum_{\D=0}^{\D_{\max}} \mathbbm{1}( D_n^{(0)} \in \mathcal{B}_n \cap A_{n_0}) \cdot \P\Big( \exists \T \in \mathbb{T}_\D:  \wt{R}_n(\T) < L ,A_{n_1} \Big|D_n^{(0)} \Big)/\P(A_{n_1})\\
				&\leq \sum_{\D=0}^{\D_{\max}} \Big[14 \exp \Big\{  - \frac{\delta^2(1-\delta) n_1 b
					V^2(n_1,2^\D)}{30(1+\delta)(M_{n_0}+3M_\eta+2t_{n_1})^4}
				\Big\} + \exp \left\{ -2 \sigma^2 c_{2}^\prime n_1 q V^2(n_1,2^\D)/2 \right\} \Big].
			\end{align*}
		}
		To show that the limit of the above summation is $0$, we can apply the same argument of showing that the limit of \eqref{eq:lem-tree-mle-concentration2-sum} is $0$ as $n \rightarrow +\infty$ in Lemma \ref{main:lem:tree-mle-concentration2} to show that 
		\[ \lim_{n\rightarrow +\infty} \sum_{\D=0}^{\D_{\max}} 14 \exp \Big\{  - \frac{\delta^2(1-\delta) n_1 b
			V^2(n_1,2^\D)}{30(1+\delta)(M_{n_0}+3M_\eta+2t_{n_1})^4}
		\Big\} = 0.\]
		Next, for $a_1 \coloneqq 2\sigma^2 c_2^\prime q /2$, we have
		\begin{align*}
			&\sum_{\D=0}^{\D_{\max}} \exp \left\{ -2 \sigma^2 c_{2}^\prime n_1 q V^2(n_1,2^\D)/2 \right\}= \sum_{\D=0}^{\D_{\max}} \exp \left\{ -a_1 n_1 V^2(n_1,2^\D) \right\}\\
			&= \sum_{\D=0}^{\D_{\min}} \exp \left\{ -a_1 t_{\min} \log t_{\min} \cdot \log n_1 \right\} + \sum_{\D=\D_{\min}+1}^{\D_{\max}} \exp \left\{ -a_1  \D 2^\D \cdot \log n_1 \cdot \log 2 \right\}\\
			&\leq (\D_{\min}+1)\cdot  \exp \left\{ -a_1 t_{\min} \log t_{\min} \cdot \log n_1 \right\} + \sum_{\D=\D_{\min}+1}^{\D_{\max}} \exp \left\{ -a_1  \D 2^\D \cdot \log n_1 \cdot \log 2 \right\}.
		\end{align*}
		Similar to the proof of Lemma \ref{main:lem:tree-mle-concentration2}, by applying Lemma~\ref{lem:sum-depth}, it is easy to see that 
		\[ \lim_{n\rightarrow +\infty} \sum_{\D=\D_{\min}+1}^{\D_{\max}} \exp \left\{ -a_1  \D 2^\D \cdot \log n_1 \cdot \log 2 \right\} = 0.\]
		At the same time,
		\[ \lim_{n\rightarrow +\infty} (\D_{\min}+1)\cdot  \exp \left\{ -a_1 t_{\min} \log t_{\min} \cdot \log n_1 \right\} = 0.\]
		This finishes the proof.
	\end{proof}

	\subsection{Upper Bound for the Empirical Risk of Honest Trees(Proof of the Upper Bound in Theorem~\ref{thm:treeriskbound})}\label{sec:upper-risk-tree-section}
	
	The derivation of the upper bound is based on the
	decomposition~\eqref{eq:honesttreeriskdecomp}. We first modify
	Lemma \ref{lem:lowerbound-bias} to bound the bias component. 
	
	\begin{lemma}\label{lem:lowerbound-bias-2}
		In the regression problem~\eqref{eq:regmodel}, assume that
		Conditions~\ref{cond:boundedness}, \ref{cond:tail} and \ref{cond:marginal} hold and that $M_\eta \geq \sigma$. $\T$ is a dyadic tree with $t$ leaf nodes and $\eta_\T$ is as defined in~\eqref{eq:bestapprox}. Let $A_{n_1}$ and $t_{n_1}$ be as defined in~\eqref{eq:errortruncation}. Then for constant $1-c_0=c_{1}\in(0,1)$ and any $q>0$, we have
		{\small
			\begin{align}
				&\P \Big( \frac{1}{n_1} \sum_{i=n_0+ 1}^n (|Y_i-\eta_0(X_i)|^2 - |Y_i-\eta_\T(X_i)|^2) \leq -(1 + c_0) \| \eta_0 - \eta_\T \|_X^2 - c_0 \cdot 2\sigma^2 q V^2(n,t_0)\Big| A_{n_1} \Big) \label{eq:lem-lowerbound-bias-2-1}\\
				&\leq \exp \Big\{  -c_2 n_1 q V^2(n_1,t_0)  \Big\},\notag
			\end{align}
		}
		where the constant $c_{2}>0$ is specified in the proof.
	\end{lemma}

	\begin{proof}
		We use the same notation of $W_i$ with $f=\eta_\T$ as in the proof of Lemma \ref{lem:lowerbound-bias}. Then, let $U_i =-W_i$, we have
		\begin{align*}
			\eqref{eq:lem-lowerbound-bias-2-1} &= \P\Big( \sum_{i=n_0+1}^n (W_i - \E W_i) \leq - c_0 n_1 \big[ \frac{1}{2\sigma^2} \| \eta_0 - \eta_\T \|_X^2 + q V^2(n_1,t_0) \big] \Big| A_{n_1} \Big)\\
			&\leq \P\Big( \sum_{i=n_0+1}^n (W_i - \E W_i) \leq -c_0 n_1 \cdot \max \big( \frac{1}{2\sigma^2} \| \eta_0 - \eta_\T \|_X^2 , q V^2(n_1,t_0) \big) \Big| A_{n_1} \Big)\\
			&= \P\Big( \sum_{i=n_0+1}^n (U_i - \E U_i) \geq c_0 n_1 \cdot \max \big( \frac{1}{2\sigma^2} \| \eta_0 - \eta_\T \|_X^2 , q V^2(n_1,t_0) \big) \Big| A_{n_1} \Big).
		\end{align*}
		Note that $W_i$ and $U_i$ share the same moment bounds,
		then we can apply the same conditional Bernstein as that in Lemma \ref{lem:bias-upper-modified}, and thus we have $\eqref{eq:lem-lowerbound-bias-2-1} \leq \exp \big\{  -c_2 n q V^2(n,t_0)  \big\}$,
		where $c_2=\frac{c_0^2}{8M_\eta^2 c_0+32 M_\eta^2}\sigma^2$.
	\end{proof}

	Next, at any given depth $\D \leq \D_{\max}$, we provide the following risk
	upper bound that holds for all trees of depth $\D$. 
	
	\begin{theorem}\label{thm:risk-upper-dyadic-fixed-depth}
		In the regression problem~\eqref{eq:regmodel} of moderately high dimensions, assume that Conditions~\ref{cond:boundedness}, \ref{cond:tail} and \ref{cond:marginal} hold. Let $A_{n_0}$, $A_{n_1}$, $t_{n_0}$, and $t_{n_1}$ be as defined in \eqref{eq:errortruncation}. We also assume that $M_\eta \geq \max(\sigma,1)$, $M_{n_0} \geq \max(\sigma,1)$, and $M_{\eta} + 2t_{n_0} \leq M_{n_0}=\Theta(\sqrt{\log n})$. At any given depth $\D \leq \D_{\max}$, $\mathbb{T}_\D$ is the collection of all depth-$\D$ dyadic trees. $t=2^\D$. Then, for some constants $1-c_0 = c_{1} \in (0,1)$ and $0< \delta \leq \frac{1}{2}$, $b=\Theta((\log n_0)^2 )\geq 1$, $n_0$ and $n_1$ large enough, and any $q\geq 1$, we have
		\begin{align*}
			&\mathbbm{1}( D_n^{(0)} \in \mathcal{B}_n \cap A_{n_0}) \cdot \P\Big(  \exists \T \in \mathbb{T}_\D: \wt{R}_n(\T) > (1+c_0) \| \eta_0 - \eta_\T \|_X^2 + (1+\delta) b V^2(n_0,t) \\
			&\hspace{6cm}+ [2\sigma^2 c_0 q + \delta b] V^2(n_1,t) +\frac{\delta}{n_1}, A_{n_1} \Big| D_n^{(0)}  \Big)/\P(A_{n_1})\\
			&\leq 14 \exp \Big\{  - \frac{\delta^2(1-\delta) n_1 b V^2(n_1,t)}{30(1+\delta)(M_{n_0}+3M_\eta+2t_{n_1})^4}  \Big\} + \exp \big\{ -c_{2} n_1 q V^2(n_1,t)/2 \big\},
		\end{align*}
		where $c_2$ is the same as that in Lemma \ref{lem:lowerbound-bias-2}.
	\end{theorem}

	\begin{proof}
		Define $B_1 = - (1+\delta) b V^2(n_0,t) - \delta b V^2(n_1,t) - \frac{\delta}{n_1}$, $B_2 = -(1+c_0) \| \eta_0 - \eta_\T \|_X^2 - c_0 \cdot 2\sigma^2 q V^2(n_1,t)$. Note that $-B_1 - B_2$ is the upper bound we aim to show. Then, from the decomposition \eqref{eq:honesttreeriskdecomp} and the union bound, for any depth- $\D$ tree $\T$, we can bound the probability of observing a high empirical risk as
		\begin{align}
			&\mathbbm{1}( D_n^{(0)} \in \mathcal{B}_n \cap A_{n_0}) \cdot \P\Big( \wt{R}_n(\T) > - B_1 - B_2, A_{n_1} \Big| D_n^{(0)}  \Big)/\P(A_{n_1}) \label{eq:thm-uniform-D-tree-1} \\
			&\leq \mathbbm{1}( D_n^{(0)} \in \mathcal{B}_n \cap A_{n_0}) \P\Big( \frac{1}{n_1} \sum_{i=n_0+1}^{n_0+n_1} (|Y_i - \eta_\T(X_i)|^2 - |Y_i - \hat{\eta}_\T(X_i)|^2) \notag\\
			&\hspace{8cm}< B_1, A_{n_1} \Big| D_n^{(0)}  \Big)/\P(A_{n_1}) \label{eq:thm-uniform-D-tree-2} \\
			&\hspace{0.4cm}+ \mathbbm{1}( D_n^{(0)} \in \mathcal{B}_n \cap A_{n_0}) \cdot \P\Big(\frac{1}{n_1} \sum_{i=n_0+1}^{n_0+n_1} ( |Y_i - \eta_0(X_i)|^2 - |Y_i - \eta_\T(X_i)|^2) < B_2 \Big| A_{n_1}  \Big).\label{eq:thm-uniform-D-tree-3}
		\end{align}
		
		For the first probability in the above bound, from Theorem \ref{thm:lower-likelihood} we have
		\begin{align*}
			\eqref{eq:thm-uniform-D-tree-2} &\leq \P\Big( \inf_{\eta \in \mathcal{H}_\T} \frac{1}{n_1} \sum_{i=n_0+1}^{n_0+n_1} (|Y_i - \eta_\T(X_i)|^2 - |Y_i - \eta(X_i)|^2) < - (1+\delta) b V^2(n_0,t)  -  \delta b V^2(n_1,t) - \frac{\delta}{n_1} \Big| A_{n_1} \Big)\\
			&\leq 14 \cdot \Big(  1+\frac{10M_{n_0}(M_{n_0}+M_\eta+t_{n_1})n_1}{\delta}  \Big)^t \cdot \exp \Big\{  - \frac{\delta^2(1-\delta) n_1 b V^2(n_1,t)}{15(1+\delta)(M_{n_0}+3M_\eta+2t_{n_1})^4}  \Big\},
		\end{align*}
		where $\mathcal{H}_\T= \Big\{  \eta \in \F_\T: \| \eta - \eta_\T \|_X^2 < b \cdot V^2(n_0,t)  \Big\}$, and the first inequality holds since when $\mathbbm{1}( \{D_n^{(0)} \in \mathcal{B}_n\} \cap A_{n_0})=1$, we have $\hat{\eta}_\T \in \mathcal{H}_\T$.
		
		For the second probability, we can apply Lemma \ref{lem:lowerbound-bias-2}. 
		
		Combining these two bounds together, we have
		{\small
			\begin{align*}
				&\eqref{eq:thm-uniform-D-tree-1} \leq 14 \Big(  1+\frac{10M_{n_0}(M_{n_0}+M_\eta+t_{n_1})n_1}{\delta}  \Big)^t  \exp \Big\{  - \frac{\delta^2(1-\delta) n_1 b V^2(n_1,t)}{15(1+\delta)(M_{n_0}+3M_\eta+2t_{n_1})^4}  \Big\} + \exp \big\{  -c_2 n_1 q V^2(n_1,t)  \big\}.
			\end{align*}
		}
		Then, the rest of the proof is the same as Theorem \ref{thm:tree-D-risk-lower}, since the estimate of the tree space
		complexity provided in Lemma~\ref{cor:dyadictreecomplexity} is the same as in Theorem \ref{thm:tree-D-risk-lower}, and the above bound for  \eqref{eq:thm-uniform-D-tree-1} is the same as that for \eqref{eq:tree-D-risk-lower-2} in Theorem \ref{thm:tree-D-risk-lower}.
	\end{proof}

	Next, we strengthen the result of Theorem~\ref{thm:risk-upper-dyadic-fixed-depth}
	by showing that the risk lower bound presented in
	Theorem~\ref{thm:risk-upper-dyadic-fixed-depth} holds {\em uniformly} for all
	possible tree structures of any depth no larger than $\D_{\max}$.
	
	\begin{proof}[Proof of the risk upper bound in Theorem~\ref{thm:treeriskbound}]
		From the union bound, we have
		\begin{align*}
			&\mathbbm{1}( D_n^{(0)} \in \mathcal{B}_n \cap A_{n_0}) \cdot \P\Bigg( \bigcup_{\D=0}^{\D_{\max}} \Big\{ \exists \T \in \mathbb{T}_\D:  \wt{R}_n(\T) > U \Big\} \Big|D_n^{(0)} \Bigg)\\
			&\leq \sum_{\D=0}^{\D_{\max}} \mathbbm{1}( D_n^{(0)} \in \mathcal{B}_n \cap A_{n_0}) \cdot \P\Big( \exists \T \in \mathbb{T}_\D:  \wt{R}_n(\T) > U, A_{n_1} \Big|D_n^{(0)} \Big)/\P(A_{n_1})+\P(A_{n_1}^\complement),
		\end{align*}
		where the upper bound $U \coloneqq (1+c_0) \| \eta_0 - \eta_\T \|_X^2 + (1+\delta) b V^2(n_0,t) + [2\sigma^2 c_0 q + \delta b] V^2(n_1,t) +\frac{\delta}{n_1}$.  With $t_{n_1}=\sqrt{4\sigma^2 \log n_1}$, $\lim_{n\rightarrow
			+\infty} \P(A_{n_1}^\complement)=0$. It remains to provide an
		upper bound for the first summation in the above display. From Theorem \ref{thm:risk-upper-dyadic-fixed-depth}, we have
		{\small
			\begin{align*}
				&\sum_{\D=0}^{\D_{\max}} \mathbbm{1}( D_n^{(0)} \in \mathcal{B}_n \cap A_{n_0}) \cdot \P\Big( \exists \T \in \mathbb{T}_\D:  \wt{R}_n(\T) > U ,A_{n_1} \Big|D_n^{(0)} \Big)/\P(A_{n_1})\\
				&\leq \sum_{\D=0}^{\D_{\max}} \Big[14 \exp \Big\{  - \frac{\delta^2(1-\delta) n_1 b
					V^2(n_1,2^\D)}{30(1+\delta)(M_{n_0}+3M_\eta+2t_{n_1})^4}
				\Big\} + \exp \left\{ -2 \sigma^2 c_{2}^\prime n_1 q V^2(n_1,2^\D)/2 \right\} \Big].
			\end{align*}
		}
		Then, to show the right hand side decays to zero, the proof is the same as the argument to show the uniform risk lower bound for dyadic trees.
	\end{proof}

	\subsection{Oracle Inequality for Honest Trees(Proof of Theorem~\ref{main:thm:oracle-tree})}\label{sec:oracle-honest-tree}
	Recall that at any depth $0\leq \D \leq \D_{\max}$, $\wh{\T}_\D$ is the tree partition in $\mathbb{T}_\D^\prime$ that minimizes the empirical risk globally: 
	\[\wh{\T}_\D = \argmin_{\T \in \mathbb{T}^\prime_\D} \wt{R}_n (\T) = \argmin_{\T \in \mathbb{T}^\prime_\D} \frac{1}{n_1} \sum_{i=n_0+1}^{n_0+n_1} \Big[ |Y_i-\hat{\eta}_\T(X_i)|^2 - |Y_i-\eta_0(X_i)|^2\Big]. \]
	The corresponding estimator for the regression function, $\hat{\eta}_\D \coloneqq \hat{\eta}_{\wh{\T}_\D}$, is a piece-wise constant estimator supported by $\wh{\T}_\D$, with conditional means on leaf nodes estimated based on $D_n^\0$ through empirical risk minimization.
	$\T^\star_\D$ is the tree partition in $\mathbb{T}_\D^\prime$ that can best approximate $\eta_0$ in the sense that  
	\[\T^\star_\D = \argmin_{\T \in \mathbb{T}^\prime_\D} \| \eta_0 - \eta_\T \|_X^2. \]
	As $\wh{\T}_\D$ is the global minimizer, we immediately have $\wt{R}_n(\wh{\T}_\D) \leq \wt{R}_n(\T^\star_\D)$. This fact is key to establishing oracle inequalities. In addition, the following observation is useful in the proof. For any fixed tree partition $\T$, 
	\[\| \eta_0-\hat{\eta}_\T \|_X^2 = \| \eta_0 - \eta_\T \|_X^2 + \| \eta_\T - \hat{\eta}_\T \|_X^2.\]
	
	To show the oracle inequality for the prediction error of the estimator $\hat{\eta}_\D = \hat{\eta}_{\wh{\T}_\D}$, we first show an intermediate result. The result can be viewed as an oracle-type inequality that reveals how well we can learn a tree-topology from data. Specifically, we introduce the estimator $\eta_{\wh{\T}_\D}$, where ${\wh{\T}_\D}$ is the tree topology learned through empirical risk minimization and $\eta_{\wh{\T}_\D}$ is the best approximation to $\eta_0$ supported by ${\wh{\T}_\D}$. Note that compared to the fully accessible estimator $\hat{\eta}_\D$ introduced above, with both tree topology and conditional means on leaf nodes estimated from data, the ``partially'' estimated regression function $\eta_{\wh{\T}_\D}$ only has randomness arising from tree topology learning.	
	
	To simplify the notation, we have introduced the variance related quantities 
	\begin{align*}
		V_1 \coloneqq [2\sigma^2 c_0 q + \delta b]V^2(n_1,2^\D) + (1-\delta) b V^2(n_0,2^\D)+ \frac{\delta}{n_1},\\
		V_2 \coloneqq  [2\sigma^2 c_0 q + \delta b] V^2(n_1,2^\D) + (1+\delta) b V^2(n_0,2^\D)  +\frac{\delta}{n_1}.
	\end{align*}
	With this notation, we have the following oracle-type  inequality for $\eta_{\wh{\T}_\D}$.
	\begin{theorem}\label{thm:oracle-tree2}
		In the regression problem~\eqref{eq:regmodel} of moderately high dimensions, assume that Conditions~\ref{cond:boundedness}, \ref{cond:tail} and \ref{cond:marginal} hold. Let $A_{n_0}$, $A_{n_1}$, $t_{n_0}$, and $t_{n_1}$ be as defined in \eqref{eq:errortruncation}. We also assume that $M_\eta \geq \max(\sigma,1)$, $M_{n_0} \geq \max(\sigma,1)$, and $M_{\eta} + 2t_{n_0} \leq M_{n_0}=\Theta(\sqrt{\log n})$. At any depth $\D \leq \D_{\max}$, $\wh{\T}_\D$ and $\T^\star_\D$ are as defined at the beginning of this section. Then, for some constants $0<1-c_0=c_1<1$ and $0<\delta \leq \frac{1}{2}$, $b=\Theta((\log n_0)^2)\geq 1$, and any $q\geq 1$, we have
		\[ \lim_{n \rightarrow +\infty} \P\Big( 
		\bigcap_{\D=1}^{\D_{\max}} \Big \{ D_n: \|
		\eta_{\wh{\T}_\D}-\eta_0 \|^2_X  \leq \frac{1+c_0}{1-c_0}
		\cdot \| \eta_{\T_\D^\star}-\eta_0 \|^2_X +  s_n(\D) \Big\} \Big) =1, \]
		where 
		\[s_n(\D) = \frac{V_1 + V_2}{1-c_0} =\frac{(4\sigma^2 c_0 q +
			2\delta b)}{1-c_0}V^2(n_1, 2^\D) +\frac{2 b}{1-c_0} V^2(n_0, 2^\D)  + \frac{2\delta}{(1-c_0) n_1}.\]
	\end{theorem}
	
	\begin{proof}
		We define the following three events:
		\begin{eqnarray*}
			A_{0, \D} &=& \Big\{ D_n: \| \eta_{\wh{\T}_\D} - \eta_0 \|_X^2  >
			\frac{1+c_0}{1-c_0} \cdot \|\eta_{\T^\star_\D}-\eta_0 \|^2_X +
			s_n(\D) \Big\}\\ 
			&=& \Big\{D_n: (1-c_0) \| \eta_{\wh{\T}_\D} - \eta_0 \|^2_X - V_1 >  (1+c_0) \|
			\eta_{\T^\star_\D}-\eta_0 \|^2_X +V_2\Big\},\\
			A_{1, \D}&=& \Big \{ D_n: \wt{R}_n(\wh{\T}_\D) <  (1-c_0) \|
			\eta_{\wh{\T}_\D} - \eta_0 \|^2_X  - V_1 \Big \}, \\
			A_{2, \D}&=& \Big \{D_n:
			\wt{R}_n(\T^\star_\D) > (1+c_0) \| \eta_{\T^\star_\D} - \eta_0 \|^2_X +
			V_2 \Big \}.
		\end{eqnarray*}
		Our target is to show $\lim_{n \rightarrow +\infty}
		\P(\cup_{\D=0}^{\D_{\max}}A_{0, \D})
		=0$. To do so, we first show that $A_{0, \D} \subset A_{1,\D} \cup
		A_{2, \D}$. Then, based on the properties of the empirical risk
		established before, we show $\lim_{n \rightarrow +\infty}
		\P\big( \cup_{\D=0}^{\D_{\max}} (A_{1,\D} \cup
		A_{2, \D})  \big)
		=0$.
		
		We show $A_{0, \D} \subset A_{1,\D} \cup
		A_{2, \D}$ by contradiction. If
		this does not hold, then there exists a dataset $\omega$, such that $\omega \in A_{0, \D}$ and $\omega
		\notin (A_{1,\D} \cup
		A_{2, \D})$. This implies that on this dataset,
		\begin{eqnarray*}
			\wt{R}_n(\wh{\T}_\D)(\omega) &\geq&  (1-c_0) \| \eta_{\wh{\T}_\D} -
			\eta_0 \|^2_X (\omega) - V_1, \\
			\wt{R}_n(\T^\star_\D)(\omega) &\leq&  (1+c_0) \| \eta_{\T^\star_\D} - \eta_0
			\|^2_X +V_2, \\
			(1-c_0) \| \eta_{\wh{\T}_\D} - \eta_0 \|^2_X - V_1 &>& (1+c_0)  \|
			\eta_{\T^\star_\D} - \eta_0 \|^2_X +V_2. 
		\end{eqnarray*}
		These three inequalities implies that $\wt{R}_n(\wh{\T}_\D)(\omega) >
		\wt{R}_n(\T^\star_\D)(\omega)$, which contradicts with the definition of
		$\wh{\T}_\D$ as the global minimizer of the risk function in
		the space $\mathbb{T}_\D^\prime$, satisfying
		that $\wt{R}_n(\wh{\T}_\D) \leq \wt{R}_n(\T^\star_\D)$.
		Therefore, $A_{0, \D} \subset A_{1,\D} \cup A_{2, \D}$. 
		
		Now applying the tower property and the dominated convergence
		theorem, 
		\begin{align*}
			&\P\Big( \| \eta_{\wh{\T}_\D} - \eta_0 \|^2_X  >
			\frac{1+c_0}{1-c_0} \cdot \| \eta_{\T^\star_\D} - \eta_0
			\|^2_X +  s_n(\D) \text{ for some } \D \leq \D_{\max} \Big)\\
			&=\E \Big[ \P\Big( \| \eta_{\wh{\T}_\D} - \eta_0
			\|^2_X  > \frac{1+c_0}{1-c_0} \cdot \| \eta_{\T^\star_\D} -
			\eta_0 \|^2_X +  s_n(\D) \text{ for some } \D \leq
			\D_{\max} \Big| D_n^{(0)} \Big) \Big]\\
			&\leq \E \bigg[ \mathbbm{1}( D_n^{(0)} \in \mathcal{B}_n \cap A_{n_0}) \cdot \P\Big(  \bigcup_{\D=0}^{\D_{\max}}
			A_{0, \D} \Big| D_n^{(0)} \Big) \bigg] + \P(\mathcal{B}_n^\complement) +\P(A_{n_0}^\complement).
		\end{align*}
		In Lemma \ref{main:lem:tree-mle-concentration2}, we have shown that
		$\lim_{n_0 \rightarrow \infty} \P(\mathcal{B}_n^\complement) =0$. Also, we have shown that $\lim_{n_0 \rightarrow \infty} \P(A_{n_0}^\complement)=0$. For the first
		term, based on the fact that $A_{0, \D} \subset A_{1,\D} \cup A_{2, \D}$, we
		obtain,
		\begin{align}
			\label{eq:oraclebounds1}
			\nonumber
			& \E \bigg[ \mathbbm{1}( D_n^{(0)} \in \mathcal{B}_n \cap A_{n_0}) \cdot \P\Big(
			\bigcup_{\D=0}^{\D_{\max}}
			A_{0, \D}  \Big| D_n^{(0)}
			\Big) \bigg]\\
			& \leq
			\E \Big[ \mathbbm{1}( D_n^{(0)} \in \mathcal{B}_n \cap A_{n_0}) \cdot \P\Big( \bigcup_{\D=0}^{\D_{\max}}
			A_{1, \D} \Big| D_n^\0 \Big)
			\Big]\notag\\
			&\hspace{1cm}+
			\E \Big[ \mathbbm{1}( D_n^{(0)} \in \mathcal{B}_n \cap A_{n_0}) \cdot \P\Big( \bigcup_{\D=0}^{\D_{\max}}
			A_{2, \D} \Big | D_n^\0 \Big)
			\Big].
		\end{align}
		It suffices to bound the two probabilities in~\eqref{eq:oraclebounds1}.
		
		To bound the first term, we employ the lower bound for the
		empirical risk provided by Theorem~\ref{thm:treeriskbound}. At any depth $\D$,  
		$\wh{\T}_\D$ is a tree topology of depth no larger than
		$\D$. This implies that 
		\begin{align*}
			\P\Big(A_{1, \D} \Big | D_n^{\0} \Big)& =\P\Big( \wt{R}_n(\wh{\T}_\D) <  (1-c_0) \|
			\eta_{\wh{\T}_\D} - \eta_0 \|^2_X  - V_1  \Big | D_n^\0  \Big)\\
			& \leq
			\P \Big( \exists\ \T' \mbox{ of depth } \D' \leq \D:
			\wt{R}_n(\T') < (1-c_0) \| \eta_0 - \eta_{\T'} \|_X^2  -V_1 \Big| D_n^{(0)}  \Big).
		\end{align*}
		Note that $V^2(n,2^{\D})$ in the definition of $V_1$ is an increasing function in $\D$. For any
		tree $\T'$ of depth $\D' \leq \D$, $V^2(n,2^{\D'}) \leq
		V^2(n,2^{\D})$. Therefore,
		\begin{align*}
			&\mathbbm{1}( D_n^{(0)} \in \mathcal{B}_n \cap A_{n_0})
			\P\Big( \wt{R}_n(\wh{\T}_\D) <  (1-c_0) \|
			\eta_{\wh{\T}_\D} - \eta_0 \|^2_X  - V_1  \text{ for
				some } \D \leq \D_{\max} \Big | D_n^\0  \Big)\\
			& \hspace{1cm} \leq
			\mathbbm{1}( D_n^{(0)} \in \mathcal{B}_n \cap A_{n_0}) \P \Big(
			\bigcup_{\D=0}^{\D_{\max}} \Big \{ \exists\ \T'
			\mbox{ of depth } \D' \leq \D:
			\wt{R}_n(\T') < (1-c_0) \| \eta_0 - \eta_{\T'} \|_X^2 \\
			&\hspace{2in} - (2\sigma^2 c_0 q + \delta
			b)V^2(n_1,2^{\D'}) - (1-\delta) b V^2(n_0,2^{\D'}) -
			\frac{\delta}{n_1}  \Big \} \Big| D_n^{(0)}  \Big).
		\end{align*}
		In Theorem~\ref{thm:treeriskbound}, we have established a lower bound
		holding 
		{\em simultaneously} for all trees with depth no more than
		$\D_{\max}$. Consequently, the quantity in the above display 
		converges to 0 in probability. Applying the dominated convergence
		theorem, we conclude that $	\E \Big[ \mathbbm{1}( D_n^{(0)} \in \mathcal{B}_n \cap A_{n_0}) \cdot \P\Big(
		\bigcup_{\D=0}^{\D_{\max}}A_{1, \D} \Big| D_n^\0 \Big) \Big] \rightarrow 0$. Similarly, we can show that the second term on the right hand
		side of~\eqref{eq:oraclebounds1} converges to 0 using the upper
		bound of the empirical risk presented in
		Theorem~\ref{thm:treeriskbound}.
		
		Therefore, $\P( \cup_{\D=0}^{\D_{\max}}A_{0, \D}) \rightarrow 0$ as $n \rightarrow \infty$. This
		finishes the proof.
	\end{proof}
	
	With this intermediate result, we next provide the proof of Theorem~\ref{main:thm:oracle-tree}.
	
	\begin{proof}[Proof of Theorem~\ref{main:thm:oracle-tree}]
		Similar to the proof for Theorem~\ref{thm:oracle-tree2}, we bound the probability of the compliment event after conditioning on
		the event $\mathcal{B}_n$.
		\begin{align}
			\label{eq:oraclebounds3}		
			&\P\Big( \bigcup_{\D=0}^{\D_{\max}} \Big \{ \| \hat{\eta}_{\D} -
			\eta_0 \|^2_X  > \frac{1+c_0}{1-c_0} \cdot \|
			\eta_{\T^\star_\D} - \eta_0 \|^2_X +  r_n(\D) \Big \} \Big)\\
			& \nonumber \leq \E \bigg[ \mathbbm{1}( D_n^{(0)} \in \mathcal{B}_n \cap A_{n_0}) \cdot \P\Big(
			\bigcup_{\D=0}^{\D_{\max}} \Big \{ \| \hat{\eta}_{\D} -
			\eta_0 \|^2_X  > \frac{1+c_0}{1-c_0} \cdot \|
			\eta_{\T^\star_\D} - \eta_0 \|^2_X +  r_n(\D) \Big \} \Big| D_n^{(0)}
			\Big) \bigg]\\
			&\hspace{1cm}+ \P (\mathcal{B}_n^\complement) + \P(A_{n_0}^\complement).
		\end{align}
		In Lemma \ref{main:lem:tree-mle-concentration2}, we have shown that
		$\lim_{n_0 \rightarrow \infty} \P(\mathcal{B}_n^\complement) =0$. Also, we have shown that $\lim_{n_0 \rightarrow \infty} \P(A_{n_0}^\complement)=0$. Then, it suffices to bound the first term
		on the right hand side of~\eqref{eq:oraclebounds3}. 
		
		A useful observation is that, for any tree topology $\T$, if
		$\eta_{\T}'$ is any regression function supported by $\T$, then 
		\[\| \eta_0- \eta_\T' \|_X^2 = \| \eta_0 - \eta_\T \|_X^2 + \| \eta_\T
		- \eta_\T' \|_X^2.\]
		This type of the decomposition also applies to the tree estimator
		$\hat{\eta}_\D$. Therefore, for $\wh{\T}_\D$ and the best approximation $\eta_{\wh{\T}_\D}$ defined in
		this section, we have
		\begin{eqnarray*}
			\| \eta_0- \hat{\eta}_\D \|_X^2 = \| \eta_0 - \eta_{\wh{\T}_\D} \|_X^2 + \| \eta_{\wh{\T}_\D}
			- \hat{\eta}_\D \|_X^2.
		\end{eqnarray*}
		Based on this relation and the definition of the quantity $r_n(\D)$,
		we have 
		\begin{align}
			\label{eq:oraclebounds}
			\nonumber
			&\mathbbm{1}( D_n^{(0)} \in \mathcal{B}_n \cap A_{n_0}) \cdot
			\P\Big(  \bigcup_{\D=0}^{\D_{\max}} \Big \{\| \hat{\eta}_\D -\eta_0 \|_X^2  > \frac{1+c_0}{1-c_0}
			\cdot \|\eta_{\T^\star_\D}-\eta_0 \|_X^2 + r_n(\D) \Big \} \Big| D_n^{(0)}\Big)\\
			\nonumber
			&= \mathbbm{1}( D_n^{(0)} \in \mathcal{B}_n \cap A_{n_0})
			\P\Big( \bigcup_{\D=0}^{\D_{\max}} \Big \{ \| \eta_{\wh{\T}_\D} - \eta_0 \|_X^2 +
			\| \eta_{\wh{\T}_\D} - \hat{\eta}_\D \|_X^2
			> \frac{1+c_0}{1-c_0} \cdot \|\eta_{\T^\star_\D}-\eta_0 \|_X^2 +
			r_n(\D) \Big \}\Big| D_n^{(0)} \Big)\\
			\nonumber
			& \leq \mathbbm{1}( D_n^{(0)} \in \mathcal{B}_n \cap A_{n_0})
			\P\Big(  \bigcup_{\D=0}^{\D_{\max}} \Big \{\| \eta_{\wh{\T}_\D} - \eta_0 \|_X^2 
			> \frac{1+c_0}{1-c_0} \cdot \|\eta_{\T^\star_\D}-\eta_0 \|_X^2 +
			\frac{V_1+V_2}{1-c_0} \Big \}\Big| D_n^{(0)} \Big) \\
			\nonumber
			& \hspace{2cm}
			+\mathbbm{1}( D_n^{(0)} \in \mathcal{B}_n \cap A_{n_0})
			\P\Big(  \bigcup_{\D=0}^{\D_{\max}} \Big \{
			\| \eta_{\wh{\T}_\D} - \hat{\eta}_\D \|_X^2
			> b V^2(n_0, 2^\D) \Big \}\Big| D_n^{(0)} \Big). 
		\end{align}
		We can bound the first term on the right hand side of the last
		inequality based on the proof of Theorem~\ref{thm:oracle-tree2}. In
		particular, we have shown this by
		providing a bound for~\eqref{eq:oraclebounds1}. For the second term, given the facts
		that $\wh{\T}_\D$ is a tree topology of depth no larger than
		$\D_{\max}$ and $\hat{\eta}_\D = \hat{\eta}_{\wh{\T}_\D}$ is
		constructed directly using the leaf node estimation result,
		which is learned based on the first subset of data $D_n^\0$,
		we can further 
		bound it by 
		\begin{eqnarray*}
			\mathbbm{1}( D_n^{(0)} \in \mathcal{B}_n \cap A_{n_0}) \cdot
			\P\Big(  
			\exists \ \T \mbox{ of depth no more than } \D_{\max}, \| \eta_{\T}
			- \hat{\eta}_{\T} \|_X^2
			> b V^2(n_0, 2^\D) \Big| D_n^{(0)} \Big). 
		\end{eqnarray*}
		According to the definition of the event $\mathcal{B}_n$, this is
		zero. 
		
		Applying the dominated convergence theorem, we conclude
		that~\eqref{eq:oraclebounds3} converges to zero. 
	\end{proof}

	\section{Pruning of Honest Trees}\label{sec:tree-pruning}
	
	Similarly to the pruning of honest forests discussed in the main paper, we formulate the pruning of honest trees as a regularized empirical risk minimization problem.
	\[ \wh{\T}^\ast \coloneqq \argmin_{\T \text{ is of depth } \D \leq
		\D_{\max}} n_1 R_n(\T) + \alpha \cdot \D \cdot 2^\D =
	\argmin_{\T \text{ is of depth } \D \leq \D_{\max}} n_1 \wt{R}_n(\T) + \alpha \cdot \D \cdot 2^\D.
	\]
	Note that the term $\D \cdot 2^\D$ in the optimization problem approximately corresponds to the 
	logarithm of the number of possible tree structures of depth $\D$ or
	shallower than $\D$. In this sense, the second term can be viewed as a
	penalty on tree complexity. By solving this optimization problem, we hope to achieve a
	cost-complexity pruning by learning the tree structure $\wh{\T}^\ast$
	that fits the data, while being protected from overfitting thanks to the
	penalty term $\alpha \cdot \D \cdot 2^\D$. $\alpha$ is an important tunning
	parameter in this problem, and the choice of $\alpha$ critically
	influences the effectiveness of pruning. We discuss this choice when
	presenting the theoretical results on pruning. In our analysis, we denote the depth of $\wh{\T}^\ast$ as $\wh{\D}^\ast$.
	
	As pruning is a reflection of the bias-variance tradeoff, the
	theoretical analysis of the pruning procedure relies on the approximation bias
	for the true regression function. To flexibly characterize the
	approximation error, we introduce the following condition.
	
	\begin{conditionp}{Tree Approximation}
		\label{cond:approx}
		At any depth $\D$ sufficiently large, one can always find a depth-$\D$ tree $\T$, such that $\| \eta_0 - \eta_\T \|_X \leq c_{\text{appr}} \cdot 2^{-r \D}$, where $r >0$ and $c_{\text{appr}}>0$. $r$ and $c_\text{appr}$  may grow slowly with $n$. In particular, we assume $\log c_{\text{appr}} = O(\log \log n)$ and $r\leq \log\log n$.
	\end{conditionp}
	
	\noindent When the true regression function lies in different function spaces,
	we can calculate the values of $c_{\text{appr}}$ and $r$
	explicitly. 
	
	We first study the effect of pruning on depth and show that the pruned tree cannot be too deep. If the true regression function can
	be approximated by tree-supported ones at the rate exactly matching
	$2^{-r \D}$, then the ``optimal'' bias-variance tradeoff is expected
	to occur at depth
	\[ \D^\star = \lfloor \log_2 (c_{\text{appr}}^2 \cdot n/ \log
	n)^{1/(2r+1)} \rfloor. \]
	This depth plays an important role in the theoretical analysis. At this depth, $\T^\star$ is the tree topology that can best approximate $\eta_0$ with respect to the integrated squared error loss in the sense that
	\[\T^\star = \argmin_{\T \in \mathbb{T}_{\D^\star} } \| \eta_0 - \eta_\T \|_X^2. \]

	\begin{lemma}\label{lem:tree-pruning-lem1}
		In the regression problem~\eqref{eq:regmodel} of moderately high dimensions, assume that Conditions~\ref{cond:boundedness}, \ref{cond:tail}, \ref{cond:marginal}, and \ref{cond:approx} hold. Let $A_{n_0}$, $A_{n_1}$, $t_{n_0}$, and $t_{n_1}$ be as defined in \eqref{eq:errortruncation}. We also assume that $M_\eta \geq \max(\sigma,1)$, $M_{n_0} \geq \max(\sigma,1)$, and $M_{\eta} + 2t_{n_0} \leq M_{n_0}=\Theta(\sqrt{\log n})$. With dyadic trees, the event $\mathcal{B}_n$ is as defined in~\eqref{eq:leafnodedyadic}. When the tuning parameter satisfies $\alpha = \Theta\big((\log n)^3\big)$, for some integer $\xi_n = O(1)$,  
		\[ \lim_{n \rightarrow +\infty} \mathbbm{1}( D_n^{(0)} \in \mathcal{B}_n \cap A_{n_0}) \cdot \P\big\{ \wh{\D}^\ast > \D^\star + \xi_n \big| D_n^{(0)} \big\} = 0. \]
	\end{lemma} 
	
	\begin{proof}
		Let $V_1$ and $V_2$ be the same as those defined in
		Section~\ref{sec:oracle-honest-tree}. Note that both of them 
		depend on the tree depth $\D$. In the proof, we explicitly
		write $V_1$ and $V_2$ as $V_1(\D)$ and $V_2(\D)$,
		respectively. We define the following two events
		\begin{align*}
			A_1 & \coloneqq \Big\{ \wt{R}_n(\T^\star) \leq (1+c_0) \cdot
			\| \eta_0-\eta_{\T^\star} \|_X^2 + V_2(\D^\star)
			\Big\}, \\
			A_2 & \coloneqq \Big\{ \wt{R}_n(\wh{\T}^\ast) \geq (1-c_0) \cdot \| \eta_0-\eta_{\wh{\T}^\ast} \|_X^2 - V_1(\wh{\D}^\ast) \Big\}.
		\end{align*}
		Provided the empirical risk bounds that hold uniformly for
		{\em all} tree topologies of depth smaller than $\D_{\max}$,
		we expect that $\lim_{n \rightarrow \infty} \P( A_1 \cap A_2)
		\rightarrow 1$. Our proof strategy is to show that the event $A_1 \cap A_2$ implies that
		$\wh{\D}^\ast$ cannot be too deep.
		
		As $\wh{\T}^\ast$ is the solution to the
		complexity-regularized optimization problem, $n_1
		\wt{R}_n(\wh{\T}^\ast) + \alpha \wh{\D}^\ast \cdot
		2^{\wh{\D}^\ast} \leq n_1 \wt{R}_n(\T^\star) + \alpha
		\D^\star \cdot 2^{\D^\star}$. This implies that
		\begin{align*}
			A_1 \cap A_2 &\subseteq \Big\{ n_1 (1-c_0) \cdot \|
			\eta_0-\eta_{\wh{\T}^\ast} \|_X^2 - n_1
			V_1(\wh{\D}^\ast) + \alpha \wh{\D}^\ast \cdot 2^{\wh{\D}^\ast} \\
			&\hspace{0.5in} \leq n_1 (1+c_0) \cdot \|
			\eta_0-\eta_{\T^\star} \|_X^2 + n_1 V_2(\D^\star) + \alpha
			\D^\star \cdot 2^{\D^\star} \Big\}.
		\end{align*}
		Taking into account the assumption $\| \eta_0 - \eta_{\T^\star} \|_X^2 \leq
		c_{\text{appr}}^2 \cdot 2^{-2r \D^\star}$ from
		Condition~\ref{cond:approx}, the event $A_1 \cap A_2$ further implies
		\begin{align*}
			A_1 \cap A_2  \subseteq \big\{ \alpha \wh{\D}^\ast \cdot
			2^{\wh{\D}^\ast} - n_1 V_1(\wh{\D}^\ast) \leq n_1 (1+c_0)
			c_{\text{appr}}^2 \cdot 2^{-2r \D^\star} + n_1 V_2(\D^\star)
			+ \alpha \D^\star \cdot 2^{\D^\star} \big\} \eqqcolon A.
		\end{align*}
		In the following, our aim is to show that $A =\big\{ \wh{\D}^\ast
		\geq \D_{\min}, A \big\} \cup \big\{ \wh{\D}^\ast < \D_{\min},
		A \big\}$ implies that $\wh{\D}^\ast$ cannot be too deep.

		We first focus on the event $\big\{ \wh{\D}^\ast \geq \D_{\min}, A \big\}$. 
		From the definition of $V_1(\D)$ and $V_2(\D) $, and that fact that
		$\wh{\D}^\ast \geq \D_{\min}$, we have 
		\[n_1 V_2(\D^\star) \leq \D^\star \cdot 2^{\D^\star} \cdot \big[ (2\sigma^2 c_0 q +\delta b)\log n_1 + M_0 (1+\delta) b \log n_0 \big] +\delta, \]
		\[n_1 V_1(\wh{\D}^\ast) \leq \wh{\D}^\ast \cdot 2^{\wh{\D}^\ast} \cdot \big[ (2\sigma^2 c_0 q +\delta b)\log n_1 + M_0 (1-\delta) b \log n_0 \big] +\delta, \]
		where $b=(\log n_0)^2$ and $n_1/n_0 \leq M_0$ for some
		constant $M_0$. For the term $2^{-2r \D^\star}$, 
		\begin{align*}
			2^{-2r \D^\star} & \leq 2^{-2r \big[ \log_2 (c_{\text{appr}}^2 n/\log n)^{1/(2r+1)} - 1 \big] } = 2^{2r} \cdot c_{\text{appr}}^{-4r/(2r+1)} \cdot (n/\log n)^{-2r/(2r+1)}\\
			&\leq 2^{2r}\cdot c_{\text{appr}}^{-2} \cdot \frac{\log n}{n} \cdot 2^{\D^\star+1},
		\end{align*}
		where the last inequality follows from $2^{\D^\star+1} \geq
		\big( c_{\text{appr}}^{2} \cdot \frac{n}{\log n}
		\big)^{1/(2r+1)}$. Note that from $\log c_{\text{appr}} = O(\log \log n)$ and the definition of $\D^\star$, we have $\D^\star =\Theta(\frac{\log n}{2r+1})$. Then the inequality suggests that we can find some constant $c_8>0$ and $0<c_{\text{bias}}=c_8\cdot (2r+1)\cdot 2^{2r}\lesssim \log \log n \cdot (\log n)^{2\log 2}$, such that 
		\[ n_1(1+c_0) c_{\text{appr}}^{2} \cdot 2^{-2r \D^\star} \leq
		c_{\text{bias}} \cdot \D^\star \cdot 2^{\D^\star}. \]
		Combining the bounds for $V_1(\wh{\D}^\ast)$, $V_2(\D^\star)$,
		and $2^{- 2 r \D^\star}$ together, we can show that  
		\begin{align*}
			\big\{ \wh{\D}^\ast \geq \D_{\min}, A \big\} &
			\subseteq \Big\{ \wh{\D}^\ast \geq \D_{\min}, \wh{\D}^\ast \cdot 2^{\wh{\D}^\ast} \cdot  \big[\alpha - (2\sigma^2 c_0 q +\delta b)\log n_1 - M_0 (1-\delta) b \log n_0 \big]\\
			& \hspace{0.3in} \leq \D^\star \cdot 2^{\D^\star} \big[ \alpha + c_{\text{bias}} + (2\sigma^2 c_0 q +\delta b)\log n_1 + M_0 (1+\delta) b \log n_0 \big] + 2 \delta \Big\}.
		\end{align*}
		If we set $\alpha = (2\sigma^2 c_0 q +\delta b)\log n_1 + 2 M_0
		(1-\delta) b \log n_0 = \Theta\big( (\log n)^3 \big)$, then the event above
		implies that $\wh{\D}^\ast$ is close to $\D^\star$. The reasoning is
		as follows. To simplify the notations, define  
		\[k \coloneqq  \frac{ c_{\text{bias}} + \alpha + (2\sigma^2 c_0 q +\delta b)\log n_1 + M_0 (1+\delta) b \log n_0 }{\alpha - (2\sigma^2 c_0 q +\delta b)\log n_1 - M_0 (1-\delta) b \log n_0} = O(1), \]
		and $f(x)=x\cdot 2^x$. Then 
		\begin{align*}
			\big\{ \wh{\D}^\ast \geq \D_{\min}, A \big\} & \subseteq \big\{ \wh{\D}^\ast \geq \D_{\min},  f(\wh{\D}^\ast) \leq k \cdot f(\D^\star) + \frac{2\delta}{M_0 (1-\delta) b \log n_0} \big\}\\
			&\subseteq \big\{ \wh{\D}^\ast \geq \D_{\min},  f(\wh{\D}^\ast) \leq (k+1) \cdot f(\D^\star) \big\}.
		\end{align*}
		We may pick $a_n = \log_2 (k+1) + 1$, then $\lceil a_n \rceil \geq \log_2 (k+1) +1$, and $2^{\lceil a_n \rceil} \geq 2^{a_n} >k+1$. When $\wh{\D}^\ast \geq \D_{\min}$ and $f(\wh{\D}^\ast) \leq (k+1) \cdot f(\D^\star)$ hold, if $\wh{\D}^\ast > \D^\star + \lceil a_n \rceil$, then 
		\begin{align*}
			f(\wh{\D}^\ast) & > f(\D^\star + \lceil a_n \rceil)  = 2^{\lceil a_n \rceil} \cdot (1+\frac{\lceil a_n \rceil}{\D^\star}) \cdot f(\D^\star)>(k+1)\cdot f(\D^\star),
		\end{align*}
		which conflicts with $f(\wh{\D}^\ast) \leq (k+1) \cdot
		f(\D^\star)$. Therefore, $\big\{ \wh{\D}^\ast \geq \D_{\min},
		f(\wh{\D}^\ast) \leq (k+1) \cdot f(\D^\star) \big\} \subseteq
		\big\{ \wh{\D}^\ast \geq \D_{\min}, \wh{\D}^\ast \leq \D^\star
		+ \lceil a_n \rceil \big\} $, and  $\big\{ \wh{\D}^\ast \geq \D_{\min}, A \big\} \subseteq \big\{ \wh{\D}^\ast \geq \D_{\min}, \wh{\D}^\ast \leq \D^\star + \lceil a_n \rceil \big\}$.
		
		Second, regarding the event $\big\{ \wh{\D}^\ast < \D_{\min}, A
		\big\}$, as we have carefully chosen $\D_{\min}$ such that
		$\D_{\min} < \D^\star$, it is easy to see that $\big\{ \wh{\D}^\ast < \D_{\min}, A
		\big\} \subset \big\{ \wh{\D}^\ast < \D^\star\}$.

		Combining the argument for the two cases together, there
		exists $\xi_n=\lceil \log_2 (k+1) + 1 \rceil = O(1)$, such
		that
		\begin{align*}
			A_1 \cap A_2 \subseteq \Big\{ \wh{\D}^\ast \leq  \D^\star + \xi_n \Big\}.
		\end{align*}     
		Then when $n$ is large enough, 
		\begin{align*}
			&\mathbbm{1}( D_n^{(0)} \in \mathcal{B}_n \cap A_{n_0}) \cdot \P\big\{ \wh{\D}^\ast > \D^\star + \xi_n \big| D_n^{(0)} \big\}\\
			&\leq \mathbbm{1}( D_n^{(0)} \in \mathcal{B}_n \cap A_{n_0}) \P \big\{ A_1^\complement \big| D_n^{(0)} \big\} + \mathbbm{1}( D_n^{(0)} \in \mathcal{B}_n \cap A_{n_0}) \P \big\{ A_2^\complement \big| D_n^{(0)} \big\} \rightarrow 0,
		\end{align*}
		where the limit follows from the risk lower and upper bound
		presented in Theorem~\ref{thm:treeriskbound}.
	\end{proof}
	
	Among trees of appropriate depth, we introduce the following subset as a collection of trees that cannot approximate the true regression function well: 
	\[\mathcal{C}^\prime = \Big\{ \text{tree } \T: \text{depth of } \T \leq \D^\star + \xi_n, \text{ and } \| \eta_0 - \eta_\T \|_X \geq L_n \cdot c_{\text{appr}}^{1/(2r+1)} \cdot (n/ \log n)^{-r/(2r+1)}  \Big\},\]
	where $L_n$ increases at most as polynomials of $\log n$. Our next step is to
	show that, after pruning the tree, it is very unlikely to obtain a solution
	$\wh{\T}^\ast \in \mathcal{C}^\prime $.
	
	\begin{lemma}\label{lem:tree-pruning-lem2}
		Under the same assumptions as those for
		Lemma~\ref{lem:tree-pruning-lem1}, when the tuning parameter satisfies $\alpha = \Theta\big((\log n)^3\big)$,  
		\begin{align*}
			\lim_{n \rightarrow +\infty} \mathbbm{1}( D_n^{(0)} \in \mathcal{B}_n \cap A_{n_0}) \cdot \P\big\{ \wh{\T}^\ast \in \mathcal{C}^\prime \big| D_n^{(0)} \big\} = 0.
		\end{align*} 
	\end{lemma}

	\begin{proof}
		With $V_1(\D)$ and $V_2(\D)$ the same as those in the proof of
		Lemma~\ref{lem:tree-pruning-lem1}, we define the following two
		events, where the empirical risk bounds hold {\em simultaneously} for
		all tree structures of depth $\D \leq \D_{\max}$:
		\begin{align*}
			A_1 &= \bigcap_{\D=0}^{\D_{\max}} \Big\{ \forall \T \in
			\mathbb{T}_\D: \wt{R}_n(\T) \geq (1-c_0) \| \eta_0 - \eta_\T
			\|_X^2 - V_1(\D) \Big\},\\
			A_2 &= \bigcap_{\D=0}^{\D_{\max}} \Big\{ \forall \T \in
			\mathbb{T}_\D: \wt{R}_n(\T) \leq (1+c_0) \| \eta_0 - \eta_\T
			\|_X^2 + V_2(\D) \Big\}.
		\end{align*}
		Similar to the argument in the proof of
		Lemma~\ref{lem:tree-pruning-lem1}, we expect the event $A_1 \cap
		A_2$ to occur with probability tending to one.
		In terms of tree pruning, if a tree topology $\T$ has a regularized empirical risk larger than that
		associated with $\T^\star$, then this tree can {\em not} be the
		solution to the optimization problem in tree pruning. With $\D(\T)$
		denoting the depth of a tree $\T$, we can rewrite this observation as 
		\begin{align*}
			A \coloneqq \Big\{ \forall \T \in \mathcal{C}^\prime, n_1
			\wt{R}_n(\T)+\alpha \D(\T) \cdot 2^{\D(\T)} > n_1 \wt{R}_n(\T^\star) +
			\alpha \D^\star \cdot 2^{\D^\star} \Big\}
			\subset \big\{ \wh{\T}^\ast \notin \mathcal{C}^\prime \big\}. 
		\end{align*}
		Therefore, it suffices to show $A_1 \cap A_2 \subset A$.

		For any dataset $D_n \in A_1 \cap A_2$, the lower bound stated
		in the event $A_1$ implies that, for any $\T \in
		\mathcal{C}^\prime$,
		\begin{align}
			\label{eq:pruning-lower}
			\nonumber n_1 \wt{R}_n(\T) + \alpha \D(\T) \cdot 2^{\D(\T)} &
			\geq n_1 (1-c_0) \|\eta_0-\eta_\T\|_X^2 - n_1 V_1(\D(\T)) + \alpha \D(\T) \cdot 2^{\D(\T)}\\
			&\geq n_1 (1-c_0) L_n^2 \cdot c_{\text{appr}}^{2/(2r+1)} (n/\log n)^{-2r/(2r+1)} - n_1 V_1(\D^\star+ \xi_n),
		\end{align}
		where the last inequality is obtained based on the
		assumptions that for any $\T \in
		\mathcal{C}^\prime$, $\eta_\T$ is bounded away from $\eta_0$
		and the tree depth is no larger than $\D^\star + \xi_n$. The
		upper bound specified by the event $A_2$ implies that
		\begin{align}
			\label{eq:pruning-upper}
			n_1 \wt{R}_n(\T^\star) + \alpha \D^\star \cdot 2^{\D^\star} \leq
			n_1 (1+c_0) \| \eta_0 - \eta_{\T^\star} \|_X^2 + n_1
			V_2(\D^\star) + \alpha \D^\star \cdot 2^{\D^\star}.
		\end{align}
		To show  $A_1 \cap A_2 \subset A$, it is sufficient to show
		that we can choose a sequence $\{L_n\}_{n \geq 1}$, that
		increases at most as polynomials of $\log n$, such
		that~$\eqref{eq:pruning-lower} \geq
		\eqref{eq:pruning-upper}$.

		We estimate the order of each term in~\eqref{eq:pruning-lower}
		and~\eqref{eq:pruning-upper} as follows.
		\begin{enumerate}
			\item Based on the argument in the proof of
			Lemma~\ref{lem:tree-pruning-lem1},
			\begin{align*}
				n_1(1+c_0) \| \eta_0 - \eta_{\T^\star} \|_X^2 &\lesssim (2r+1) 2^{2r} \cdot \frac{\log n}{2r+1} \cdot c_{\text{appr}}^{ 2/(2r+1)} n^{1/(2r+1)}  (\log
				n)^{-1/(2r+1)}\\
				&\lesssim c_{\text{appr}}^{ 2/(2r+1)}\cdot n^{1/(2r+1)} \cdot (\log
				n)^{2\log 2+1-1/(2r+1)}
			\end{align*}
			which is at most at the order of $c_{\text{appr}}^{ 2/(2r+1)}\cdot n^{1/(2r+1)} \cdot (\log
			n)^{2\log 2+1-1/(2r+1)}$;
			\item The term $\alpha \D^\star 2^{\D^\star}$ is at most at the order
			of $c_{\text{appr}}^{ 2/(2r+1)}\cdot n^{1/(2r+1)} \cdot (\log n)^{4-1/(2r+1)}$, since
			$\alpha=\Theta\big( (\log n)^3 \big)$ and $\frac{1}{2r+1}\leq 1$;
			\item $n_1 V_2(\D^\star) \leq \D^\star 2^{\D^\star} \cdot
			[(2\sigma^2 c_0 q+ \delta b)\log n_1 + M_0 (1 + \delta)b
			\log n_0] + \delta$. The upper bound for $n_1
			V_2(\D^\star)$ is at most as the order of $c_{\text{appr}}^{ 2/(2r+1)}\cdot n^{1/(2r+1)} \cdot (\log n)^{4-1/(2r+1)}$; 
			\item The term $n_1 V_1(\D^\star + \xi_n)$ is still at most at the
			order of $c_{\text{appr}}^{ 2/(2r+1)}\cdot n^{1/(2r+1)} \cdot (\log n)^{4-1/(2r+1)}$.
		\end{enumerate}
		
		\noindent   Therefore, if we choose the sequence $\{L_n\}_{n \geq 1}$ that increases at least as fast
		as $(\log n)^{3/2}$, then~$\eqref{eq:pruning-lower} \geq
		\eqref{eq:pruning-upper}$. As an example, we may choose $L_n =
		O (\log^2 n)$.

		With such a sequence of $\{L_n \}_{n \geq 1}$, when $n$ is large enough, 
		\begin{align*}
			&\mathbbm{1}( D_n^{(0)} \in \mathcal{B}_n \cap A_{n_0}) \cdot \P\big\{ \wh{\T}^\ast \in \mathcal{C}^\prime \big| D_n^{(0)} \big\}\\
			&\leq \mathbbm{1}( D_n^{(0)} \in \mathcal{B}_n \cap A_{n_0})
			\P\Big\{ \exists \T \in \mathcal{C}^\prime,\text{ such that
			} n_1 \wt{R}_n(\T)+\alpha \D(\T) 2^{\D(\T)} \leq n_1 \wt{R}_n(\T^\star) + \alpha \D^\star 2^{\D^\star} \Big| D_n^{(0)}\Big\}\\
			&\leq \mathbbm{1}( D_n^{(0)} \in \mathcal{B}_n \cap A_{n_0}) \P\big\{ A_1^\complement \cup A_2^\complement \big| D_n^{(0)} \big\}\\
			&\leq \mathbbm{1}( D_n^{(0)} \in \mathcal{B}_n \cap A_{n_0}) \P\big\{ A_1^\complement  \big| D_n^{(0)} \big\} + \mathbbm{1}( D_n^{(0)} \in \mathcal{B}_n \cap A_{n_0}) \P\big\{  A_2^\complement \big| D_n^{(0)} \big\} \rightarrow 0,
		\end{align*}
		where the limit follows from the empirical risk bounds for honest trees presented in Theorem~\ref{thm:treeriskbound}.
	\end{proof}
	
	Combining Lemma \ref{lem:tree-pruning-lem1} and Lemma \ref{lem:tree-pruning-lem2}, we first characterize  the effectiveness of the tree pruning procedure by showing that after pruning, the honest tree method can learn a promising tree partition from the data. The result is rigorously presented in the following lemma. 
	
	\begin{lemma}\label{thm:tree-pruning-thm1}
		Under the same assumptions as for Lemma~\ref{lem:tree-pruning-lem1}, define  
		\[\mathcal{C} = \Big\{ \text{tree } \T: \text{ } \| \eta_0 - \eta_\T \|_X \geq L_n \cdot c_{\text{appr}}^{1/(2r+1)} \cdot (n/ \log n)^{-r/(2r+1)}  \Big\},\]
		where $L_n$ increases at most as polynomials of $\log n$.  When the tuning parameter satisfies $\alpha = \Theta\big((\log n)^3\big)$, 
		\[ \lim_{n \rightarrow + \infty } \mathbbm{1}( D_n^{(0)} \in
		\mathcal{B}_n \cap A_{n_0} ) \cdot \P\big\{ \wh{\T}^\ast \in \mathcal{C}
		\big| D_n^{(0)} \big\} = 0. \]
		Consequently, 
		\[ \lim_{n \rightarrow + \infty }  \P\big\{ \wh{\T}^\ast \in \mathcal{C}  \big\} = 0. \]
	\end{lemma}

	\begin{proof}
		From the definition of $\mathcal{C}$ and $\mathcal{C}^\prime$, we have
		\[ \big\{ \wh{\T}^\ast \in \mathcal{C}  \big\} \subseteq \big\{ \wh{\T}^\ast \in \mathcal{C}^\prime  \big\} \cup \big\{ \wh{\D}^\ast > \D^\star + \xi_n \big\}. \]
		As a result, we have
		\begin{align*}
			& \mathbbm{1}( D_n^{(0)} \in \mathcal{B}_n \cap A_{n_0}) \cdot \P\big\{ \wh{\T}^\ast \in \mathcal{C} \big| D_n^{(0)} \big\} \\
			& \leq \mathbbm{1}( D_n^{(0)} \in \mathcal{B}_n \cap A_{n_0}) \cdot \P\big\{ \wh{\T}^\ast \in \mathcal{C}^\prime \big| D_n^{(0)} \big\} + \mathbbm{1}( D_n^{(0)} \in \mathcal{B}_n \cap A_{n_0}) \cdot \P\big\{ \wh{\D}^\ast > \D^\star + \xi_n \big| D_n^{(0)} \big\}.
		\end{align*}
		Then, with Lemma \ref{lem:tree-pruning-lem1} and Lemma \ref{lem:tree-pruning-lem2}, the limit of the right hand side is zero as $n \rightarrow \infty$.
		
		With this result, based on the tower property, the dominated convergence theorem, Lemma~\ref{main:lem:tree-mle-concentration2}, and Lemma \ref{lemma:truncation}, we can conclude that $\lim_{n \rightarrow + \infty }  \P\big\{ \wh{\T}^\ast \in \mathcal{C}  \big\} = 0$.
	\end{proof}

	Next, we provide an approximation result to characterize how well the true regression function $\eta_0$ lying in the isotropic H\"{o}lder space can be approximated by dyadic trees. This result contributes to the verification of Condition~\ref{cond:approx}.
	
	\begin{lemma}\label{lem:tree-pruning-bound}
		In the regression problem \eqref{eq:regmodel}, assume that Conditions \ref{cond:boundedness} and \ref{cond:marginal} hold. For the regression function $\eta_0$ liying in the isotropic H\"{o}lder space $\mathcal{H}^\beta(\Omega, L)$ with $0<\beta \leq 1$, at any depth $\D$, there exists a depth-$\D$ tree partition such that 
		\[ \| \eta_0 - \eta_\T \|_X \leq 2dL \cdot 2^{-\beta \D /d}, \]
		where $d$ is the dimension of the problem.
	\end{lemma}
	
	\begin{proof}
		At any depth $\D$, let $k_1 = k_2 = \ldots = k_d = \lfloor \frac{\D}{d} \rfloor$, and we may add one to some $k_l$ to make $k_1 + \ldots + k_d = \D$. Let $\T$ be a dyadic tree with the edge length of each leaf node being $2^{-k_l}$ along the dimension $l$. With this construction, the volumes of all leaf nodes in $\T$ are the same. 
		
		Next, we provide a bound for $\| \eta_0 - \eta_\T \|_\infty$. Suppose that the point $x^\prime \in \Omega_j$, where $\Omega_j$ is a leaf node of $\T$, 
		\begin{align*}
			|\eta_\T(x^\prime) - \eta_0(x^\prime)| 
			&=\Bigg| \frac{ \int_{\Omega_j} \big( \eta_0(x) - \eta_0(x^\prime) \big) g_X(x) dx }{\int_{\Omega_j} g(x)dx} \Bigg|\\
			&\leq  \frac{ \int_{\Omega_j} \big| \eta_0(x) - \eta_0(x^\prime) \big| g_X(x) dx }{\int_{\Omega_j} g(x)dx}.
		\end{align*}
		As $g_X$ is bounded from below and above, to bound $\| \eta_0 - \eta_\T \|_\infty$, it suffices to bound $|\eta_0(x) - \eta_0(x^\prime)|$ for $x, x^\prime \in \Omega_j$. For any $x$ and $x^\prime$ in the same leaf node, as $\eta_0$ is H\"older continuous, $|\eta_0(x) - \eta_0(x^\prime)|\leq L \cdot \| x-x^\prime \|_2^\beta$. Note that for any nonnegative concave function $f$ with $f(0)=0$, we have $f(a+b)\leq f(a)+f(b)$. If we set $f(x)=x^{\beta/2}$, then
		\begin{align*}
			|\eta_0(x) - \eta_0(x^\prime)| &\leq L \cdot \| x-x^\prime \|_2^\beta = L\cdot \Bigg[ \sqrt{\sum_{l=1}^d (x_l-x^\prime_l)^2 } \Bigg]^\beta
			\leq L \cdot \sum_{l=1}^d |x_l-x^\prime_l|^{2\cdot \beta/2}. 
		\end{align*}
		The edge length of the leaf node $\Omega_j$ along the dimension $l$ is exactly $2^{-k_l}$, which is bounded by $2^{-(\D/d-1)}$. Therefore,
		\[ \| \eta_0 -\eta_\T \|_X \leq \| \eta_0-\eta_\T \|_\infty \leq 2dL \cdot 2^{-\beta \D/d},\]
		provided that the marginal density $g_X$ is bounded from below and above. 
	\end{proof}
	
	For regression functions lying in the isotropic H\"{o}lder space, we formally justify the effectiveness of tree pruning in the following theorem. 
	
	\begin{theorem}\label{thm:tree-pruning-thm2}
		In the regression problem~\eqref{eq:regmodel} of moderately high dimensions, assume that Conditions~\ref{cond:boundedness}, \ref{cond:tail}, \ref{cond:marginal}, and \ref{cond:approx} hold. Let $A_{n_0}$, $A_{n_1}$, $t_{n_0}$, and $t_{n_1}$ be as defined in \eqref{eq:errortruncation}. We also assume that $M_\eta \geq \max(\sigma,1)$, $M_{n_0} \geq \max(\sigma,1)$, and $M_{\eta} + 2t_{n_0} \leq M_{n_0}=\Theta(\sqrt{\log n})$. In the honest tree method, we consider dyadic partitions. The regression function $\eta_0$ lies in the isotropic H{\"o}lder space $\mathcal{H}^\beta (\Omega, L)$ with $0<\beta \leq 1$, \writing{that is, $\eta_0 \in \big\{ f:\Omega \rightarrow \mathbb{R}; |f(x)-f(y)|\leq L\cdot \| x-y \|_2^\beta \big\}$}. When the tuning parameter $\alpha$ in the tree pruning procedure satisfies $\alpha = \Theta\big( (\log n)^3\big)$, for some sequence $L_n$ that increases at most as polynomials of $\log n$, the pruned tree partition satisfies 
		\[ \lim_{n \rightarrow +\infty} \P\bigg\{ \wh{\T}^\ast \in \big\{ \T: \| \eta_0 - \eta_\T \|_X \geq L_n \cdot (2dL)^{d/(2\beta+d)} \cdot (n/ \log n)^{-\beta/ (2\beta+d)} \big\}  \bigg\} = 0.  \]
	\end{theorem}
	
	\begin{proof}
		We can apply Lemma~\ref{thm:tree-pruning-thm1}  to show this theorem. It only remains to verify Condition~\ref{cond:approx}.
		
		Note that Lemma~\ref{lem:tree-pruning-bound} implies that Condition~\ref{cond:approx} is satisfied with $c_{\text{appr}}= 2dL$, and $r=\frac{\beta}{d}$. Therefore, a direct application of Lemma~\ref{thm:tree-pruning-thm1}  with $c_{\text{appr}}= 2dL$ and $r=\frac{\beta}{d}$
		provides us the desired results.
	\end{proof}

	\section{Analysis of Honest Forests}\label{sec:risk}
	In this section, we provide proofs for the results on honest forests.  
	We consider forests constructed from dyadic trees. To characterize the complexity of the forest space and to obtain uniform results,  
	we consider a case where the
	complexity of the forest space roughly matches that of the tree space. More specifically, we assume that
	the number of possible depth-$\D$ forest topologies is upper bounded by $\exp \{ c_f \cdot \D \cdot 2^{\D} \}$ for some constant $c_f>0$, and the number of trees within a depth-$\D$ forest is at most at the order of $o(\exp\{ 2^\D\})$. In this case, the variance associated with the honest forest empirical risk is approximately at the order of 
	\[V^2(n,t)=\frac{(t \vee t_{\min})\log (t \vee t_{\min})}{n/ \log
		n},\]
	which matches that for honest trees.
	
	Next, we clarify several notation. A forest is of depth $\D$ if each tree within the forest is of depth at most $\D$ and there is at least one depth-$\D$ tree in this forest. We also define
	\[\D_{\max}= \lfloor \log_2(n/\log n) \rfloor,\ \D_{\min}= \lfloor \log_2(n/\log n)^{1/10} \rfloor,\ t_{\min}=2^{\D_{\min}},\ t_{\max}=2^{\D_{\max}}.\]
	Given a depth-$\D$ forest $\newforest=\big\{ \T_l \big\}_{l=1}^L$, we use the notation $\hat{\eta}_l=\hat{\eta}_{\T_l}$ to denote the tree estimator obtained based on the first subset of data $D_n^{(0)}$. Then, the ensemble-level estimate is defined as $\hat{\eta}_\newforest=\frac{1}{L}\sum_{l=1}^L \hat{\eta}_l$.
	\subsection{Uniform Convergence of the Risk Minimizers}\label{subsec:uniform-property-mle-forests}

	First, we characterize the convergence properties of the risk minimizers introduced in Step~\ref{step:1}. Our analysis relies mainly on the technical tools in Section~\ref{subsec:cartMLEconvergence}. In the following, we show that, with some appropriately chosen $b \geq 1$, the convergence holds {\em uniformly} for all tree estimators within any forest of depth no larger than $\D_{\max}$ with high probability.
	
	Let $\mathbb{F}_\D$ denotes the collection of forest topologies of depth
	$\D$ that are constructed from dyadic trees, and we have $\text{card}(\mathbb{F}_\D)\leq \exp\{c_f \cdot \D \cdot 2^\D \}$ from Condition \ref{cond:complexity}.
		We define 
		\[\bar{\mathcal{C}}_\D=\bigcup_{\{\T_l\}_{l=1}^L \in \mathbb{F}_\D} \Big\{ D_n^{(0)}: \exists 1\leq l \leq L,\  \text{s.t. }  \| \hat{\eta}_l-\eta_l \|_X^2\geq b\cdot V^2(n_0,2^\D)  \Big\},\]
		and 
		\[\bar{\mathcal{B}}_n=\Big( \bigcup_{\D=0}^{\D_{\max}} \bar{\mathcal{C}}_\D \Big)^\complement.\]
		In this subsection, we aim to show that 
		\[\lim_{n_0\rightarrow +\infty} \P\Big( \bar{\mathcal{B}}_n \Big)=1.\]

		First, we show a bound for the probability of the event
		$\bar{\mathcal{C}}_\D$ conditional on $A_{n_0}$.
		
		\begin{lemma}\label{lem:mle-concentration1}
			In the regression problem \eqref{eq:regmodel} of moderately high dimensions, assume that the
			Conditions \ref{cond:boundedness}, \ref{cond:tail}, \ref{cond:complexity}, and
			\ref{cond:marginal} hold. $t_{n_0}$ and $A_{n_0}$ are as defined in \eqref{eq:errortruncation}. In addition, we assume that $M_\eta\geq\max(\sigma,1)$, $M_{n_0}\geq \max(\sigma,1)$, and $\Theta(\sqrt{\log n})=M_{n_0} \geq M_\eta + 2t_{n_0} $.  
			Let
			$t=2^\D$. Setting $b = \Theta((\log n_0)^2 )$, at any given depth $\D \leq \D_{\max}$, for $n_0$ large enough and some constant $0<\delta\leq \frac{1}{2}$,
			\begin{align}
				&\P\Big( \bar{\mathcal{C}}_\D \Big| A_{n_0} \Big)\leq 14 \exp \Big\{ -\frac{\delta^2(1-\delta)}{60(1+\delta)(M_{n_0}+3M_\eta+2t_{n_0})^4} \cdot b V^2(n_0, t) \cdot n_0 \Big\},\label{eq:lem-mle-concentration1-vtilde-1}
			\end{align}
		\end{lemma}
	
	\begin{proof}
		First, from the definition of $\bar{\mathcal{C}}_\D$ and the union bound we have
		\begin{align*}
			&\P\Big( \bar{\mathcal{C}}_\D \Big| A_{n_0} \Big)\leq \sum_{\{\T_l\}_{l=1}^L \in \mathbb{F}_\D} \sum_{l=1}^L \P\Big( \| \hat{\eta}_l-\eta_l \|_X^2\geq b\cdot V^2(n_0,t) \Big| A_{n_0} \Big).
		\end{align*}
		Then, we apply Proposition~\ref{col:mle-approximation} to bound the probability
		$ \P\Big( \| \hat{\eta}_l-\eta_l \|_X^2\geq b\cdot
		V^2(n_0,t) \Big| A_{n_0} \Big)$. Note that the convergence result of
		Proposition~\ref{col:mle-approximation} holds when $n_0$ is
		large enough and does not depend on the specific tree
		structure. For any depth-$\D$ ($\D \leq \D_{\max}$) tree $\T_l$ and any $b\geq 1$,
		\begin{align*}
			&\P \Bigg\{ \E_X \Big| \hat{\eta}_l(X) - \eta_l(X) \Big|^2 \geq b\cdot V^2(n_0,t)  \Bigg| A_{n_0} \Bigg\}\\
			&\leq 14 \cdot \Big(  1+\frac{10M_{n_0}(M_{n_0}+M_\eta+t_{n_0})n_0}{\delta}  \Big)^t \cdot \exp \Big\{  - \frac{\delta^2(1-\delta) n_0 b V^2(n_0,t) }{30(1+\delta)(M_{n_0}+3M_\eta+2t_{n_0})^4}  \Big\}.
		\end{align*}
		This probabilistic result implies that for $n_0$ large enough and for any $0\leq \D \leq \D_{\max}$,
		{\scriptsize
			\begin{align*}
				&\P\Big( \bar{\mathcal{C}}_\D \Big| A_{n_0} \Big)\leq 14\exp\{c_f \cdot \D\cdot 2^\D + 2^\D\} \cdot  \Big(  1+\frac{10M_{n_0}(M_{n_0}+M_\eta+t_{n_0})n_0}{\delta}  \Big)^t \cdot \exp \Big\{  - \frac{\delta^2(1-\delta) n_0 b V^2(n_0,t) }{30(1+\delta)(M_{n_0}+3M_\eta+2t_{n_0})^4}  \Big\}.
			\end{align*}
		}
		Based on the definition of $V^2(n_0, t)$, after some calculation, we can show that when $n_0$ is large enough,
		\[  \exp\{c_f \cdot \D\cdot 2^\D + 2^\D\}       \cdot  \Big(
		1+\frac{10M_{n_0}(M_{n_0}+M_\eta+t_{n_0})n_0}{\delta}  \Big)^t \leq
		\exp \Big\{   \frac{\delta^2(1-\delta) n_0 b V^2(n_0,t)
		}{60(1+\delta)(M_{n_0}+3M_\eta+2t_{n_0})^4}  \Big\}. \]
		Therefore, $	
		\P\Big( \bar{\mathcal{C}}_\D \Big| A_{n_0} \Big)\leq 14 \exp \Big\{  - \frac{\delta^2(1-\delta) n_0 b V^2(n_0,t) }{60(1+\delta)(M_{n_0}+3M_\eta+2t_{n_0})^4}  \Big\}$.
	\end{proof}

	In the following lemma we show that the convergence holds {\em
		uniformly} for all trees in any forest of any depth between 0 and
	$\D_{\max}$.

	\begin{lemma}\label{lem:mle-concentration2}
		The setup is the same as
		Lemma~\ref{lem:mle-concentration1}. We take $b=\Theta\left( (\log n_0)^2\right)$. Then, 
		\[\lim_{n_0\rightarrow +\infty} \P\Big( \bar{\mathcal{B}}_n \Big)=1.\]
	\end{lemma}

	\begin{proof}
		Lemma~\ref{lem:mle-concentration1} claims that when $n_0$ is
		large enough, for $0<\delta\leq \frac{1}{2}$, $b=\Theta\left( (\log
		n_0)^2\right)$, at any depth $0\leq\D\leq \D_{\max}$, \eqref{eq:lem-mle-concentration1-vtilde-1} holds. Then, when $\D>\D_{\min}$ and $n_0$ is large enough,
		\begin{align*}
			\P\Big( \bar{\mathcal{C}}_\D \Big| A_{n_0} \Big) 
			&\leq 14 \exp \Big\{ -\frac{\delta^2 (1-\delta)}{60(1+\delta)} \cdot \frac{(\log n_0)^3}{(\Theta(\sqrt{\log n_0})+4\sigma\sqrt{\log n_0})^4}  \cdot t\log t  \Big\}\\
			&\leq 14 \exp \Big\{ -\frac{\delta^2 (1-\delta)}{60(1+\delta)} \cdot k_0 \cdot \D \cdot 2^\D \cdot \log 2 \Big\},
		\end{align*}
		where $k_0$ is some positive constant.
		When $0\leq \D \leq \D_{\min}$ and $n_0$ is large enough, with $c(t_{n_0})
		= \frac{b}{(M_{n_0} + 3 M_\eta + 2 t_n )^4} = O(1)$, 
		\begin{align*}
			\P\Big( \bar{\mathcal{C}}_\D \Big| A_{n_0} \Big) & \leq 14 \exp \Big\{ -\frac{\delta^2(1-\delta)}{60(1+\delta)(M_{n_0}+3M_\eta+2t_n)^4} \cdot b V^2(n_0, t) \cdot n_0 \Big\}\\
			&=14 \exp \Big\{ -\frac{\delta^2 (1-\delta)}{60(1+\delta)} \cdot c(t_{n_0}) \log n_0  \cdot t_{\min} \log t_{\min}   \Big\}.
		\end{align*}
		Note that
		\[  \P\Big( \bigcup_{\D=0}^{\D_{\max}} \bar{\mathcal{C}}_\D \Big|
		A_{n_0}\Big) \leq \sum_{\D=0}^{\D_{\max}} \P\Big(
		\bar{\mathcal{C}}_\D \Big| A_{n_0}\Big) =
		\sum_{\D=0}^{\D_{\min}} \P\Big( \bar{\mathcal{C}}_\D\Big|
		A_{n_0}\Big) + \sum_{\D=\D_{\min}+1}^{\D_{\max}} \P\Big(
		\bar{\mathcal{C}}_\D \Big| A_{n_0}\Big).\]
		Plugging in the bounds for $\P\Big(
		\bar{\mathcal{C}}_\D \Big| A_{n_0}\Big)$ we obtained above, 
		with $\gamma= \frac{\delta^2 (1-\delta)}{60(1+\delta)} >0$, 
		\begin{align*}
			\P\Big( \bigcup_{\D=0}^{\D_{\max}} \bar{\mathcal{C}}_\D \Big| A_{n_0}\Big) 
			&\leq 14 \sum_{\D=0}^{\D_{\min}} \exp \big\{ - \gamma
			\cdot c(t_{n_0}) t_{\min} \log(t_{\min}) \cdot \log n_0 \big\}
			\\
			& \hspace{1in}+ 14 \sum_{\D=\D_{\min}+1}^{\D_{\max}} \exp\big\{ -(\log 2)
			\gamma k_0 \D \cdot 2^\D \big\}.
		\end{align*}
		Applying Lemma~\ref{lem:sum-depth} to the second term, $\P\Big(
		\bigcup_{\D=0}^{\D_{\max}} \bar{\mathcal{C}}_\D \Big| A_{n_0}\Big) $ is
		further bounded by
		\begin{align*}
			\P\Big( \bigcup_{\D=0}^{\D_{\max}} \bar{\mathcal{C}}_\D \Big| A_{n_0}\Big)
			& \leq 14(\D_{\min}+1)\exp \big\{ -b\cdot c(t_{n_0}) t_{\min}
			\log(t_{\min}) \cdot \log n_0 \big\} \\
			& \hspace{0.5in}+ 14(1+\frac{1}{(\log 2)\gamma k_0})  \exp \Big\{ - k_0 \cdot \frac{\delta^2 (1-\delta)}{60(1+\delta)} \cdot  t_{\min} \log t_{\min} \Big\}.
		\end{align*}
		It is easy to see that the right hand side of the above inequality
		decays to zero as $n, n_0 \rightarrow \infty$.	
		.
		
		In combination with the result of Lemma~\ref{lemma:truncation} that $\lim_{n_0 \rightarrow
			+\infty} \P\big(  A_{n_0}^\complement \big) =0$, we can conclude $\lim_{n_0\rightarrow +\infty} \P\Big( \bar{\mathcal{B}}_n \Big)=1$.
	\end{proof}

	\subsection{Lower Bound for the Empirical Risk of Honest Forests(Proof of the Lower Bound in Theorem~\ref{thm:forestriskbound})}\label{sec:lower-risk}
	The goal of this section is to derive lower bounds for the centered
	empirical risk for honest forests. With estimators for the regression
	function on leaf nodes derived based on the first subset of data $D_n^{(0)}$, the centered empirical risk
	evaluated on the second subset $D_n^{(1)}=\{(X_i,Y_i),\ n_0+1\leq i \leq n_0+n_1\}$ is 
	\begin{align*}
		&\wt{R}_n(\newforest) \coloneqq \frac{1}{n_1} \sum_{i=n_0+1}^{n_0+n_1} \Big[ |Y_i-\hat{\eta}_\newforest(X_i)|^2 - |Y_i-\eta_0(X_i)|^2\Big],
	\end{align*}
	where $\newforest=\big\{ \T_l \big\}_{l=1}^L$ is a depth-$\D$ forest,
	and the forest-level estimator $\hat{\eta}_\newforest
	\coloneqq\frac{1}{L} \sum_{l=1}^L \hat{\eta}_l$ is unweighted average
	of the tree-level estimator $\hat{\eta}_l=\hat{\eta}_{\T_l}$, which is
	a CART estimator supported by the tree $\T_l$ minimizing the
	CART empirical risk on $D_n^{(0)}$.
	Notice that we have the following useful decomposition for the
	centered empirical risk for honest forests
	\begin{equation}
		\begin{aligned}
			\wt{R}_n(\newforest)&=\frac{1}{n_1} \sum_{i=n_0+1}^{n_0 + n_1} |Y_i-\hat{\eta}_\newforest(X_i)|^2 - \frac{1}{n_1} \sum_{i=n_0+1}^{n_0 + n_1} |Y_i-\eta_\newforest(X_i)|^2 \\
			&\hspace{0.25in} + \frac{1}{n_1} \sum_{i=n_0+1}^{n_0 + n_1} |Y_i-\eta_\newforest(X_i)|^2 - \frac{1}{n_1} \sum_{i=n_0+1}^{n_0 + n_1} |Y_i-\eta_0(X_i)|^2, 
		\end{aligned}
		\label{eq:decom-general}
	\end{equation}
	where $\eta_\newforest=\frac{1}{L}\sum_{l=1}^L \eta_l$, and
	$\eta_l=\eta_{\T_l}$ is the best approximation of $\eta_0$ supported
	by tree $\T_l$. Based on this decomposition, the term $\frac{1}{n_1}
	\sum_{i=n_0+1}^{n_0 + n_1} |Y_i-\eta_\newforest(X_i)|^2 -
	\frac{1}{n_1} \sum_{i=n_0+1}^{n_0 + n_1} |Y_i-\eta_0(X_i)|^2$ mainly captures the bias, and the term $\frac{1}{n_1} \sum_{i=n_0+1}^{n_0 + n_1} |Y_i-\hat{\eta}_\newforest(X_i)|^2 - \frac{1}{n_1} \sum_{i=n_0+1}^{n_0 + n_1} |Y_i-\eta_\newforest(X_i)|^2$ reflects the variance.
	
	To deal with unboundedness of $Y_i$'s, we introduce a truncation and
	define
	\begin{align*}
		A_{n_1} \coloneqq \bigcap_{n=n_0+1}^{n_0+ n_1} \{ | \epsilon_i |
		\leq t_{n_1} \}, \text{ where } t_{n_1}=\sqrt{4\sigma^2 \log n_1}.
	\end{align*}
	
	This section is organized as follows. We first provide bounds for the
	bias- and variance-related terms 
	in
	Sections~\ref{sec:forest-lower-bias}
	and~\ref{sec:forest-lower-variance}, respectively. 
	Then, we use these tools to derive risk lower bounds in Section~\ref{subsubsec:forest-risk-lower}.

	\subsubsection{Bounds for Bias Terms}\label{sec:forest-lower-bias}
	In the following, Lemma \ref{lem:risk-lower-bias1},
	Corollary~\ref{col:risk-lower-bias1-cond}, and
	Remark~\ref{re:risk-lower-bias1-cond-modified} provide bounds for the
	bias term in the decomposition \eqref{eq:decom-general}. In addition,
	Lemma \ref{lem:risk-lower-bias2} and Remark
	\ref{re:risk-lower-bias2-modified} provide a bound for
	$\sum_{i=n_0+1}^{n_0+n_1} [\eta_0(X_i) - \eta_\newforest(X_i)]^2$,
	which will be useful later in the analysis of risk lower bounds for
	forests.

	\begin{lemma}\label{lem:risk-lower-bias1}
		In the regression model \eqref{eq:regmodel}, assume that Conditions \ref{cond:boundedness}, \ref{cond:tail} and \ref{cond:marginal} hold. In addition, we assume that $M_\eta \geq \sigma$. $\newforest=\big\{ \T_l \big\}_{l=1}^L \in \mathbb{F}_\D$ is a depth-$\D$ forest. For some constant $1-c_0=c_{1}\in(0,1)$,
		{\small
			\begin{equation}
				\mathbb{P} \left( \frac{1}{n_1}
				\sum_{i=n_0+1}^{n_0+n_1}
				(|Y_i-\eta_0(X_i)|^2-
				|Y_i-\eta_\newforest(X_i)|^2)  \geq -
				(1-c_0) \| \eta_0-\eta_\newforest \|_X^2
				\right)   \leq  \exp \left\{ -c_2^\prime n_1 \| \eta_0-\eta_\newforest \|_X^2  \right\},
				\label{eq:lem-risk-lower-bias1}
			\end{equation}
		}
		where the constant $c_{2}^\prime$ is specified in the proof.
	\end{lemma}
	
	\begin{proof}
		The proof is the same as that of Lemma \ref{lem:bias_term}.
		For $n_0+1 \leq i \leq n_0+n_1$, we still have
		\begin{align*}
			\E(|Y_i-\eta_0(X_i)|^2- |Y_i-\eta_\newforest(X_i)|^2) &=\frac{1}{2\sigma^2} \E\Big[ -|\eta_\newforest(X_i)-\eta_0(X_i)|^2 + 2\epsilon_i (\eta_\newforest(X_i)-\eta_0(X_i)) \Big]\\
			&=-\frac{1}{2\sigma^2} \| \eta_\newforest - \eta_0 \|_X^2.
		\end{align*}
		Note that $|\eta_l|\leq M_\eta$ still implies
		$|\eta_\newforest|\leq M_\eta$. With the same
		reasoning as that in the proof of Lemma \ref{lem:bias_term}, the moment condition of
		the Bernstein's inequality is satisfied. As a result, we can
		obtain an upper bound, exactly in the form
		of~\eqref{eq:lem-risk-lower-bias1}, where the constant
		$c_{2}^\prime$ is the same as that in Lemma~\ref{lem:bias_term}.
	\end{proof}
	
	\begin{corollary}\label{col:risk-lower-bias1-cond}
		Under the same assumptions as those for Lemma
		\ref{lem:risk-lower-bias1}, with the event $A_{n_1}$ as defined
		in~\eqref{eq:errortruncation}, for some constant $1-c_0=c_{1}\in(0,1)$,
		\begin{align*}
			& \mathbb{P} \left( \frac{1}{n_1} \sum_{i=n_0+1}^{n_0+n_1}
			(|Y_i-\eta_0(X_i)|^2- |Y_i-\eta_\newforest(X_i)|^2) \geq
			-(1-c_0)  \| \eta_0-\eta_\newforest \|_X^2 \Big|A_{n_1}
			\right)   \\
			& \hspace{2cm}\leq  \exp \left\{ -c_2^\prime n_1  \| \eta_0-\eta_\newforest \|_X^2  \right\},
		\end{align*}
		where the constant $c_{2}^\prime$ is specified in the proof.
	\end{corollary}
	
	\begin{proof}
		The proof is the same as that of Corollary \ref{col:bias-upper}.
	\end{proof}
	
	\begin{remark}\label{re:risk-lower-bias1-cond-modified}
		
		The bias component has the following looser bound, which is useful for
		establishing the empirical risk bound. Let $K=\max
		\big(\frac{1}{2\sigma^2} \| \eta_0-\eta_\newforest \|_X^2, q
		V^2(n_1, t) \big)$ and $W_i \coloneqq |Y_i - \eta_0(X_i)|^2  -|
		Y_i - \eta_\newforest(X_i)|^2$. With the same argument as that in the proof
		of Corollary~\ref{col:bias-upper}, we can show the following result by
		applying the Bernstein's inequality, 
		\begin{align}
			&\notag \P\Big( \frac{1}{n_1}
			\sum_{i=n_0+1}^{n_0+n_1} (|Y_i-\eta_0(X_i)|^2-
			|Y_i-\eta_\newforest(X_i)|^2) \\
			& \hspace{1in} \geq c_0  \big[\| \eta_0-\eta_\newforest \|_X^2 + 2 \sigma^2 q V^2(n_1, t)\big] - \| \eta_0-\eta_\newforest \|_X^2 \Big|A_{n_1} \Big) \label{eq:re-risk-lower-bias1-cond-modified-1} \\
			&\leq \P\Big( \sum_{i=n_0+1}^{n_0+n_1} (W_i - \E W_i) \geq c_0 n_1 \cdot \max \big(\frac{1}{2\sigma^2} \| \eta_0-\eta_\newforest \|_X^2, q V^2(n_1, t) \big) \Big|A_{n_1} \Big) \notag \\
			&\leq \exp\Big\{ -\frac{c_0^2 n_1^2 K^2}{c_0
				n_1 K \cdot 8M_\eta^2/\sigma^2 + 32n_1 M_\eta^2
				K/\sigma^2} \Big\} \leq \exp\Big\{ -c_2 \cdot n_1 q
			V^2(n_1,t) \Big\}, \notag
		\end{align}
		where the constant $c_2 = \frac{c_0^2\sigma^2}{8M_\eta^2c_0 +32M_\eta^2}$ remains the same.
	\end{remark}
	
	Next, we present additional results of the bound for the term
	$\frac{1}{n_1} \sum_{i=n_0+1}^{n_0+n_1} [\eta_0(X_i) -
	\eta_\newforest(X_i)]^2$ that will be useful later in the analysis of
	empirical risk. 
	
	\begin{lemma}\label{lem:risk-lower-bias2}
		In the regression problem~\eqref{eq:regmodel}, assume that the
		Conditions~\ref{cond:boundedness}, \ref{cond:tail}
		and~\ref{cond:marginal} hold. In addition, we assume that $M_\eta \geq
		\sigma$. $\newforest=\big\{ \T_l \big\}_{l=1}^L \in \mathbb{F}_\D$ is
		a depth-$\D$ forest. Then, for some constant $c_{5}>1$, we have 
		\begin{align*}
			& \P \Bigg( \frac{1}{n_1} \sum_{i=n_0+1}^{n_0+n_1} [\eta_0(X_i) - \eta_\newforest(X_i)]^2 \geq c_5  \| \eta_0 - \eta_\newforest \|_X^2 \Bigg) \leq \exp \Big\{ - c_6 n_1 \| \eta_0 - \eta_\newforest \|_X^2 \Big\},
		\end{align*}
		where the constant $c_6=\frac{(c_5-1)^2}{8M_\eta^2(c_5+1)}>0$.
	\end{lemma}
	
	\begin{proof}
		$\eta_\newforest$ is bounded by $M_\eta$, as 
		$|\eta_\newforest(X_i)|= \Big|\frac{1}{L}\sum_{l=1}^L \eta_l(X_i) \Big| \leq \max_{1\leq l \leq L} |\eta_l(X_i)| \leq M_\eta.$	
		Define $W_i \coloneqq [\eta_0(X_i) - \eta_\newforest(X_i)]^2$. $W_i$'s
		satisfy the moment condition for the Bernstein's inequality. This is because
		\begin{align*}
			\E|W_i|^k \leq (2M_\eta)^{2k-2} \cdot \E[\eta_0(X_i) - \eta_\newforest(X_i)]^2  \leq k! \cdot (4M_\eta^2)^{k-2} \cdot 8M_\eta^2 \| \eta_0 - \eta_\newforest \|_X^2/2.
		\end{align*}
		Then, applying the Bernstein's inequality with the moment
		condition, for any $t_0>0$, we have
		\begin{align*}
			&\P \Big( \sum_{i=n_0+1}^{n_0+n_1} W_i \geq t_0 +  n_1 \| \eta_0 - \eta_\newforest \|_X^2\Big) \leq \exp \Big\{ -\frac{t_0^2}{8M_\eta^2t_0 + 16 n_1 M_\eta^2 \| \eta_0 - \eta_\newforest \|_X^2} \Big\}.
		\end{align*}
		We set $t_0= (c_5-1) \cdot  n_1 \| \eta_0 - \eta_\newforest
		\|_X^2 >0$ in the above inequality, where the constant $c_5>1$. As a result,
		\begin{align*}
			\P \Big( \sum_{i=n_0+1}^{n_0+n_1} W_i \geq t_0 +  n_1 \| \eta_0 - \eta_\newforest \|_X^2 \Big) &=\P \Big( \sum_{i=n_0+1}^{n_0+n_1} [\eta_0(X_i) - \eta_\newforest(X_i)]^2 \geq c_5 n_1 \| \eta_0 - \eta_\newforest \|_X^2 \Big)\\
			&\leq \exp \Big\{ - \frac{(c_5-1)^2 }{8M_\eta^2(c_5+1)} \cdot n_1 \| \eta_0 - \eta_\newforest \|_X^2 \Big\}.
		\end{align*}
		This finishes the proof. 
	\end{proof}
	
	\begin{remark}\label{re:risk-lower-bias2-modified}
		Similar to Remark \ref{re:risk-lower-bias1-cond-modified}, we
		can provide a looser bound by modifying the proof of
		Lemma~\ref{lem:risk-lower-bias2}. 
		We still define $W_i \coloneqq [\eta_0(X_i) -
		\eta_\newforest(X_i)]^2$. Let $K = \max
		\big(\frac{1}{2\sigma^2} \| \eta_0 - \eta_\newforest
		\|_X^2,q_2 V^2(n_1,t) \big)$. We can show the following
		result by applying the Bernstein's inequality under the same
		moment condition as that in Lemma~\ref{lem:risk-lower-bias2}, 
		\begin{align*}
			&	\P\Big( \sum_{i=n_0+1}^{n_0+n_1} W_i \geq
			(c_5-1) n_1 \Big[ \| \eta_0 - \eta_\newforest \|_X^2 + 2\sigma^2 q_2 V^2(n_1,t) \Big]+
			n_1 \| \eta_0 - \eta_\newforest \|_X^2 \Big) \\
			& \hspace{1in}  \leq \P\Big( \sum_{i=n_0+1}^{n_0+n_1} (W_i- \E W_i) \geq 2(c_5-1) \sigma^2 n_1 \max(\frac{1}{2\sigma^2} \| \eta_0 - \eta_\newforest \|_X^2,q_2 V^2(n_1,t)) \Big)\\
			&\hspace{1in} \leq \exp\Big\{ -\frac{(c_5-1)^2 4\sigma^4 n_1^2 K^2}{16M_\eta^2 \sigma^2 (c_5-1)n_1 K + 16 n_1 M_\eta^2 \| \eta_0 - \eta_\newforest \|_X^2} \Big\}\\
			&\hspace{1in} \leq \exp\Big\{ -\frac{(c_5-1)^2 \sigma^2}{4M_\eta^2(c_5+1)} \cdot n_1 q_2 V^2(n_1,t)  \Big\}.
		\end{align*}
		To conclude, under the same assumptions as those for Lemma
		\ref{lem:risk-lower-bias2}, for some constants $c_5>1$ and $q_2\geq 1$,
		\begin{align*}
			& \P \Big( \frac{1}{n_1} \sum_{i=n_0+1}^{n_0+n_1}
			[\eta_0(X_i) - \eta_\newforest(X_i)]^2 \geq c_5 \| \eta_0 -
			\eta_\newforest \|_X^2 + (c_5-1)2\sigma^2 q_2
			V^2(n_1,t) \Big) \\
			& \hspace{1in} \leq \exp \big\{ - c_6 n_1 q_2 V^2(n_1,t)\big\},
		\end{align*}
		where $c_6=\frac{(c_5-1)^2 \sigma^2}{4M_\eta^2(c_5+1)}>0$.
	\end{remark}
	
	\subsubsection{Bounds for Variance Terms}\label{sec:forest-lower-variance}
	
	Next, in Lemma~\ref{lem:risk-lower-variance1} and Lemma~\ref{lem:risk-lower-variance2}, we provide two results on the
	empirical processes indexed by the tree-supported regression
	functions. These results are useful later in the analysis of empirical
	risk for honest forests. 
	
	We frequently use the following notation in
	Lemmas~\ref{lem:risk-lower-variance1}
	and~\ref{lem:risk-lower-variance2}. $\F_\T$
	is the class of piece-wise constant regression functions supported by
	tree $\T$ and bounded by $M_{\eta}+2t_{n_0}\leq M_{n_0} = \Theta(\sqrt{\log n_0})$. We define $
	\mathcal{U}_\T$ to be a subset of regression functions in $\F_\T$
	that are bounded away from the best approximation $\eta_\T$, 
	\begin{align}
		\label{eq:treeboundedaway}
		\mathcal{U}_\T := \Big\{  \eta \in \F_\T : \| \eta - \eta_\T \|_X^2 \geq b \cdot V^2(n_0,t)  \Big\}. 
	\end{align}
	where $b \geq 1$ and $V^2(n_0,t)$ is as defined
	in Condition~\ref{cond:complexity}.

	We first study the empirical process $(1/\sqrt{n}) \sum_{i=n_0+1}^{n_0+n_1}
	\epsilon_i \cdot 2 (\eta(X_i) - \eta_{\T_l}(X_i))$. 
	\begin{lemma}\label{lem:risk-lower-variance1}
		In the regression model \eqref{eq:regmodel}, assume that the
		Conditions \ref{cond:boundedness}, \ref{cond:tail} and
		\ref{cond:marginal} hold. Define $h_\eta(X_i) \coloneqq 2(\eta(X_i)-\eta_l(X_i))$,
		where $\eta_l=\eta_{\T_l}$ is the best approximation to
		$\eta_0$ supported by the tree $\T_l$ of depth $\D$. The function
		class $\mathcal{U}_l = \mathcal{U}_{\T_l}$ is as
		defined in~\eqref{eq:treeboundedaway}. Regarding the
		empirical process indexed by $\eta \in \F_l \setminus
		\mathcal{U}_l \subset \F_l$, for any $0<\delta\leq \frac{1}{2}$, $\alpha=b V^2(n_0,t)$, and any $\beta>0$, we have 
		\begin{align}
			\label{eq:lem-risk-lower-variance1-1}
			&\P \Big(  \exists \eta \in \F_l \setminus \mathcal{U}_l: \frac{1}{n_1} \sum_{i=n_0+1}^{n_0+n_1} \epsilon_i  h_\eta(X_i) \geq  \delta (\alpha+\beta)\Big| A_{n_1}  \Big)\\
			&\leq  N(\frac{\delta \beta}{3 t_{n_1} },\ \F_l \setminus
			\mathcal{U}_l,\  \| \cdot \|_{\infty})  \cdot \exp\Big\{
			-\frac{3 \delta^2 \alpha n_1}{24\sigma^2 + 8 \delta
				t_{n_1} (M_{n_0} + M_\eta)} \Big\}. \notag
		\end{align}
	\end{lemma}

	\begin{proof}
		Since the distribution of $\epsilon_i$'s is symmetric around
		$0$, $\E[\epsilon_i h_\eta(X_i)]=0$, and the distribution of 
		$\epsilon_i$'s is still symmetric around zero conditional on $A_{n_1}$. This
		further implies that 
		\[ \E[\epsilon_i h_\eta(X_i)|A_{n_1} ]=\E[\epsilon_i h_\eta(X_i)|\sigma( A_{n_1} )]=0.\]
		
		Let $\mathcal{G}_r$ be an $L_\infty$ internal $r$-cover of
		$\F_l \setminus \mathcal{U}_l$. Then, for any $ \eta \in \F_l
		\setminus \mathcal{U}_l$, there exists $ f \in \F_l \setminus
		\mathcal{U}_l$, such that $\sup_{x} |\eta(x)-f(x)|<r$. Conditional
		on the event $A_{n_1}$, we have
		\begin{align*}
			\frac{1}{n_1} \sum_{i=n_0+1}^{n_0+n_1} \epsilon_i h_\eta(X_i) &= \frac{1}{n_1} \sum_{i=n_0+1}^{n_0+n_1} \epsilon_i h_f(X_i)+\frac{1}{n_1} \sum_{i=n_0+1}^{n_0+n_1} \epsilon_i [h_\eta(X_i)-h_f(X_i)]\\
			&\leq \frac{1}{n_1} \sum_{i=n_0+1}^{n_0+n_1}
			\epsilon_i h_f(X_i)+ t_{n_1} \cdot 2r.
		\end{align*}
		Now we set $r=\frac{\delta \beta}{ 3t_{n_1} }$, which ensures
		that $-2 t_{n_1} r + \delta\beta \geq 0$. As a result,
		\begin{align*}
			&\eqref{eq:lem-risk-lower-variance1-1} \leq N(\frac{\delta \beta}{3 t_{n_1} },\ \F_l \setminus \mathcal{U}_l,\  \| \cdot \|_{\infty}) \cdot \max_{f\in \mathcal{G}_r} \P \Big( \frac{1}{n_1} \sum_{i=n_0+1}^{n_0+n_1} \epsilon_i \cdot h_f(X_i) \geq  \delta \alpha \Big| A_{n_1} \Big).
		\end{align*}
		
		Next, we follow the proof for the Bernstein's inequality to
		provide an upper bound for the probability $\P \big(
		\frac{1}{n_1} \sum_{i=n_0+1}^{n_0+n_1} \epsilon_i \cdot
		h_f(X_i) \geq  \delta \alpha \big| A_{n_1} \big)$. Let $W_i
		\coloneqq 2\epsilon_i(f(X_i)-\eta_l(X_i))$ and $B_n \coloneqq
		M_{n_0} + M_\eta$. Then, $ |W_i | \leq 2 t_{n_1} (M_{n_0}
		+ M_\eta) = 2 t_{n_1}  B_n $. 
		For any $s>0$, applying the Markov's inequality, 
		\begin{align*}
			&\P \Big( \frac{1}{n_1} \sum_{i=n_0+1}^{n_0+n_1} W_i
			\geq \delta \alpha \Big | A_{n_1} \Big) = \P \Big( s
			\sum_{i=n_0+1}^{n_0+n_1} W_i - s n_1\delta \alpha \geq 0
			\Big | A_{n_1} \Big)\\
			&= \P \Big( s \sum_{i=n_0+1}^{n_0+n_1} W_i \geq s
			n_1\delta \alpha \Big | \sigma( A_{n_1} )\Big)\ \text{a.s. on } A_{n_1} \\
			&\leq \exp\{-sn_1 \delta \alpha \}\cdot \E
			\Big[e^{s\sum W_i}\Big | \sigma(A_{n_1} )\Big] =
			\exp\{-sn_1 \delta \alpha \}\cdot \E\Big[e^{s\sum W_i}\Big | A_{n_1} \Big]\ \text{a.s. on } A_{n_1}.
		\end{align*}
		Given the independence among $W_i$'s, we can further bound the
		right hand side of the above inequality as 
		\begin{align}
			&\P \Big( \frac{1}{n_1} \sum_{i=n_0+1}^{n_0+n_1} W_i
			\geq \delta \alpha \Big| A_{n_1} \Big) \leq \exp\{-s n_1
			\delta \alpha \}\cdot \prod_{i=n_0+1}^{n_0+n_1} \E \Big[
			e^{s W_i} \Big| |\epsilon_i|\leq t_{n_1} \Big] \text{ a.s. on } A_{n_1}.\label{eq:lem-risk-lower-variance1-2}
		\end{align}
		To bound $\E \Big[
		e^{s W_i} \Big| |\epsilon_i|\leq t_{n_1} \Big] $, with the
		Taylor's expansion, for some appropriated chose $s >0 $, 
		\begin{align*}
			\mathbbm{1}(|\epsilon_i|\leq t_{n_1} ) e^{sW_i}&=\mathbbm{1} (|\epsilon_i|\leq t_{n_1})\Big[1+sW_i+\sum_{j=2}^{+\infty} \frac{(sW_i)^j}{j!} \Big]\\
			&\leq \mathbbm{1} (|\epsilon_i|\leq t_{n_1})
			\Big[1+sW_i+\sum_{j=2}^{+\infty} \frac{s^2 W_i^2 (s \cdot 4  t_{n_1} B_n)^{j-2}}{2\cdot 3^{j-2}} \Big]\\
			&= \mathbbm{1} (|\epsilon_i|\leq t_{n_1}) \Big[1+sW_i+\frac{s^2 W_i^2}{2}\cdot \frac{1}{1-s\cdot 4 t_{n_1} B_n/3} \Big].
		\end{align*}
		A sufficient condition that ensures the expansion in the above
		display to hold is $ s \cdot 4 t_{n_1} B_n/3 <1$. 
		Plugging this in~\eqref{eq:lem-risk-lower-variance1-2}, when $
		s \cdot 4 t_{n_1} B_n/3 <1$, we have the following bound: 
		\begin{align}
			\eqref{eq:lem-risk-lower-variance1-2} &\leq \exp\{-s n_1 \delta \alpha \} \cdot \prod_{i=n_0+1}^{n_0+n_1} \E \Big[ \mathbbm{1}(|\epsilon_i|\leq t_{n_1}) (1+sW_i+\frac{s^2 W_i^2}{2}\cdot \frac{1}{1-s\cdot 4 t_{n_1} B_n/3} ) \Big]/ \P(|\epsilon_i|\leq t_{n_1}) \notag\\
			&\leq \exp\{-sn_1 \delta \alpha \} \cdot \prod_{i=n_0+1}^{n_0+n_1} \Big[ 1+ \frac{s^2}{2}\cdot \frac{1}{1-s\cdot 4 t_{n_1} B_n/3} \cdot \Var \Big(W_i\Big| |\epsilon_i|\leq t_{n_1} \Big)\Big] \notag\\
			&\leq \exp\{-s n_1 \delta \alpha \} \cdot \prod_{i=n_0+1}^{n_0+n_1} \exp\Big[ \frac{s^2}{2}\cdot \frac{1}{1-s\cdot 4 t_{n_1} B_n/3} \cdot \Var \Big(W_i\Big| |\epsilon_i|\leq t_{n_1}\Big)\Big]. \label{eq:lem-risk-lower-variance1-3}
		\end{align}
		Based on the definition of $\F_l
		\setminus \mathcal{U}_l$, for any $W_i$ with $f \in \F_l
		\setminus \mathcal{U}_l$,
		\begin{align*}
			&q^2 \coloneqq \frac{1}{n_1} \sum_{i=n_0+1}^{n_0+n_1} \Var (W_i|A_{n_1} ) \leq 4\sigma^2 \E|f(X_i)-\eta_l(X_i)|^2 \leq 4\sigma^2 b V^2(n_0,t)= 4\sigma^2 \alpha. 
		\end{align*}
		Replacing $\sum_{i=n_0+1}^{n_0+n_1} \Var (W_i|A_{n_1} )$ by
		$n_1 q^2$, we obtain
		\begin{align}
			\label{eq:lem-risk-lower-variance1-4}
			\eqref{eq:lem-risk-lower-variance1-3}
			= \exp \Big\{ -s n_1 \delta \alpha+\frac{s^2 n_1 q^2}{2(1-s\cdot 4 t_{n_1} B_n/3)} \Big\}. 
		\end{align}
		We set $s=\frac{\delta\alpha}{4 \delta\alpha \cdot  t_{n_1} B_n/3+q^2}$,
		then we have the following by plugging the selected $s$ in \eqref{eq:lem-risk-lower-variance1-4}:
		\begin{align*}
			&\P \Big( \frac{1}{n_1} \sum_{i=n_0+1}^{n_0+n_1} \epsilon_i \cdot h_f(X_i) \geq  \delta \alpha \Big| A_{n_1} \Big)\\
			&\leq \exp \Big\{ -\frac{n_1\delta^2 \alpha^2}{2q^2 + 2\delta\alpha\cdot 4 t_{n_1} B_n/3} \Big\}\\
			&\leq \exp \Big\{ -\frac{n_1\delta^2 \alpha^2}{8 \sigma^2 \alpha + 8\delta\alpha  t_{n_1} B_n/3} \Big\} = \exp \Big\{ -\frac{3n_1\delta^2 \alpha}{24 \sigma^2 + 8 \delta  t_{n_1} (M_{n_0} + M_\eta)} \Big\},
		\end{align*}
		where the second inequality follows from the bound that $q^2 \leq
		4 \sigma^2 \alpha$.
	\end{proof}
	
	The next lemma focuses on another empirical process involved
	in the analysis of empirical risk. 
	
	\begin{lemma}\label{lem:risk-lower-variance2}
		In the regression problem \eqref{eq:regmodel}, assume that the
		Conditions \ref{cond:boundedness}, \ref{cond:tail}, and
		\ref{cond:marginal} hold. In addition, we assume that $M_\eta
		\geq 1$ and $M_{n_0} \geq 1$. Let $g_\eta(X_i) \coloneqq
		\frac{2}{c}\cdot |\eta(X_i)-\eta_l(X_i)|^2$, where
		$\eta_l=\eta_{\T_l}$ is the best approximation of $\eta_0$
		supported by the tree $\T_l$ of depth $\D$ and $c>0$ is a
		constant. The event $A_{n_1}$ is as defined
		in~\eqref{eq:errortruncation}. \tech{$\mathcal{H}_l$ is an
			arbitrary subset of $\F_l$}. For any $0<\delta\leq \frac{1}{2}$, any $\alpha>0$, and any $\beta>0$, we have 
		\begin{align}
			&\P \Big(  \exists \eta \in \mathcal{H}_l: \frac{1}{n_1} \sum_{i=n_0+1}^{n_0+n_1} g_\eta(X_i) -\E g_\eta(X) \geq  \delta (\alpha+\beta) +\delta \E g_\eta(X) \Big| A_{n_1}  \Big) \label{eq:lem-risk-lower-variance2-1}\\
			&\leq 24 \sup_{x_{n_0+1}^{n_0+n_1} \in
				(\mathbb{R}^{d})^{n_1}} N(\frac{c \delta \beta}{40 (M_\eta
				+ M_{n_0})},\ \mathcal{H}_l,\  \| \cdot
			\|_{x_{n_0+1}^{n_0+n_1},L_1}) \cdot \exp\Big\{
			-\frac{c\delta^2(1-\delta)\alpha n_1}{27 (M_\eta +
				M_{n_0})^2 (1+\delta)^2} \Big\}, \notag
		\end{align}
		where $\| \cdot
		\|_{x_{n_0+1}^{n_0+n_1},L_1}$ denotes the empirical $L_1$-norm on the dataset $x_{n_0+1}^{n_0+n_1}$.
	\end{lemma}

	\begin{proof}
		The proof is similar to that of Lemma
		\ref{lem:variance_term}. To simplify the notation, we set
		$n=n_0+n_1$ in the proof, and in this lemma we split the full
		dataset into two subsets $D_n^{(0)}$ and $D_n^{(1)}$. 
		
		We would choose a function $\eta_n$, potentially depending on
		$X_{n_0+1}^n$, such that  
		\[\frac{1}{n_1} \sum_{i=n_0+1}^n g_{\eta_n}(X_i) -\E[g_{\eta_n}(X)|X_{n_0+1}^n] \geq  \delta (\alpha+\beta) +\delta \E[g_{\eta_n}(X)|X_{n_0+1}^n],\]
		if such a function exists. Otherwise, we set $\eta_n$ to be an arbitrary function in $\mathcal{H}_l$.
		
		As $A_{n_1}$ is an event independent of $X_i$'s, the probability
		in~\eqref{eq:lem-risk-lower-variance2-1} is equal to the
		unconditional one. Thus, it suffices to
		show the upper bound for the unconditional probability. 
		
		\textbf{Step 1.} 
		We begin by establishing a bound for the probability in
		\eqref{eq:lem-risk-lower-variance2-1} after introducing an i.i.d copy
		$X^{\prime n}_{n_0+1}$ of $X^{n}_{n_0+1}$. The derivation of
		such a bound is similar to
		that in the proof of Lemma \ref{lem:variance_term}.
		\begin{align*}
			&\P\Big(\exists \eta \in \mathcal{H}_l: \frac{1}{n_1}\sum_{i=n_0+1}^n g_\eta(X_i)-\frac{1}{n_1}\sum_{i=n_0+1}^n g_\eta(X_i^\prime)\geq \frac{\delta}{2}(\alpha+\beta+\E g_\eta(X)) \Big)\\
			&\geq \P\Big( \frac{1}{n_1}\sum_{i=n_0+1}^n g_{\eta_n}(X_i)-\frac{1}{n_1} \sum_{i=n_0+1}^n g_{\eta_n}(X_i^\prime) \geq \frac{\delta}{2}(\alpha+\beta+\E[g_{\eta_n}(X)|X_{n_0+1}^n])\Big)\\
			&\geq \E\Bigg\{ \mathbbm{1}\Big( \frac{1}{n_1}\sum_{i=n_0+1}^n g_{\eta_n}(X_i)-\E[g_{\eta_n}(X)|X_{n_0+1}^n] \geq \delta(\alpha+\beta+\E[g_{\eta_n}(X)|X_{n_0+1}^n]) \Big) \\
			&\hspace{0.4in} \cdot \P\Big( \frac{1}{n_1}\sum_{i=n_0+1}^n g_{\eta_n}(X_i^\prime) -\E[g_{\eta_n}(X)|X_{n_0+1}^n]\leq \frac{\delta}{2}(\alpha+\beta+\E[g_{\eta_n}(X)|X_{n_0+1}^n]) \Big| X_{n_0+1}^n  \Big)  \Bigg\}.
		\end{align*}
		With this result, providing an upper bound for the target
		probability~\eqref{eq:lem-risk-lower-variance2-1} is
		equivalent to providing an upper for the following probability
		\begin{align}
			&\P\Big( \frac{1}{n_1}\sum_{i=n_0+1}^n
			g_{\eta_n}(X_i^\prime) -\E[g_{\eta_n}(X)|X_{n_0+1}^n] >
			\frac{\delta}{2}(\alpha+\beta+\E[g_{\eta_n}(X)|X_{n_0+1}^n])
			\Big| X_{n_0+1}^n
			\Big). \label{eq:lem-risk-lower-variance2-step1-1}
		\end{align}
		Let $B \coloneqq M_{n_0} + M_\eta$. As $0\leq g_{\eta_n} \leq
		2(M_{n_0}+ M_\eta)^2/c = 2 B^2 /c$, an application of Lemma
		11.2 in the book \cite{GyorfiKohlerKrzyzakWalk2002} shows that
		$\eqref{eq:lem-risk-lower-variance2-step1-1} < \frac{2 B^2}{c
			n_1 \delta^2 (\alpha+\beta)}$.
		This implies that, for $n_1>\frac{4 B^2}{c \delta^2 (\alpha+\beta)}$, \eqref{eq:lem-risk-lower-variance2-step1-1} is smaller than $\frac{1}{2}$. Therefore, when $n_1>\frac{4 B^2}{c \delta^2 (\alpha+\beta)}$, 
		\begin{align*}
			&\eqref{eq:lem-risk-lower-variance2-1} \leq 2 \cdot \P\Big(\exists \eta \in \mathcal{H}_l: \frac{1}{n_1}\sum_{i=n_0+1}^n g_\eta(X_i)-\frac{1}{n_1}\sum_{i=n_0+1}^n g_\eta(X_i^\prime)\geq \frac{\delta}{2}(\alpha+\beta+\E g_\eta(X)) \Big).
		\end{align*}
		
		\textbf{Step 2.}
		In this step, we aim to further provide an upper bound for 
		\begin{align}
			\P\Big(\exists \eta \in \mathcal{H}_l: \frac{1}{n_1}\sum_{i=n_0+1}^n g_\eta(X_i)-\frac{1}{n_1}\sum_{i=n_0+1}^n g_\eta(X_i^\prime)\geq \frac{\delta}{2}(\alpha+\beta+\E g_\eta(X)) \Big). \label{eq:lem-risk-lower-variance2-step2-1}
		\end{align}
		We can decompose the probability \eqref{eq:lem-risk-lower-variance2-step2-1}
		into the following two parts based on the fact that $X_{n_0+1}^n$
		and $X_{n_0+1}^{\prime n}$ follow the same distribution:
		\begin{align*}
			\eqref{eq:lem-risk-lower-variance2-step2-1} &\leq \P\Big(\exists \eta \in \mathcal{H}_l: \frac{1}{n_1}\sum_{i=n_0+1}^n g_\eta(X_i)-\frac{1}{n_1}\sum_{i=n_0+1}^n g_\eta(X_i^\prime)\geq \frac{\delta}{2}(\alpha+\beta+ \E g_\eta(X))\\ 
			&\hspace{0.6in} \frac{1}{n_1}\sum_{i=n_0+1}^n g_\eta(X_i) - \E g_\eta(X)\leq \delta(\alpha+\beta +  \frac{1}{n_1}\sum_{i=n_0+1}^n g_\eta(X_i) +\E g_\eta(X)),\\
			&\hspace{0.6in} \frac{1}{n_1}\sum_{i=n_0+1}^n g_\eta(X_i^\prime) - \E g_\eta(X)\leq \delta(\alpha+\beta +  \frac{1}{n_1}\sum_{i=n_0+1}^n g_\eta(X_i^\prime) + \E g_\eta(X)) \Big)\\
			&\hspace{0.15in}+ 2\P \Big( \exists \eta \in \mathcal{H}_l: \frac{\frac{1}{n_1}\sum_{i=n_0+1}^n g_\eta(X_i) - \E g_\eta(X)}{\alpha+\beta +  \frac{1}{n_1}\sum_{i=n_0+1}^n g_\eta(X_i) + \E g_\eta(X)} > \delta \Big).
		\end{align*}
		
		For the first part, note that
		\[ \frac{1}{n_1}\sum_{i = n_0+1}^n g_\eta(X_i) - \E g_\eta(X)\leq \delta(\alpha+\beta +  \frac{1}{n_1}\sum_{i = n_0+1}^n g_\eta(X_i) +\E g_\eta(X)) \]
		is equivalent to
		\[\E g_\eta(X)\geq \frac{1-\delta}{1+\delta}\cdot \frac{1}{n_1}\sum_{i=n_0+1}^n g_\eta(X_i)-\frac{\delta(\alpha+\beta)}{1+\delta}.\]
		Thus, the first part is upper bounded by:
		\begin{align}
			\nonumber &\P\Big(\exists \eta \in \mathcal{H}_l:
			\frac{1}{n_1}\sum_{i=n_0+1}^n
			\big(g_\eta(X_i)-g_\eta(X_i^\prime) \big) \\
			& \hspace{1in} \geq \frac{\delta}{2}(\alpha+\beta)-\frac{\delta^2(\alpha+\beta)}{2(1+\delta)}+ \frac{\delta(1-\delta)}{4(1+\delta)}\frac{1}{n_1}\sum_{i=n_0+1}^n (g_\eta(X_i)+g_\eta(X_i^\prime)) \Big).\label{eq:lem-risk-lower-variance2-2}
		\end{align}

		To bound the second part, we apply \tech{Theorem 11.6 from the
			book \cite{GyorfiKohlerKrzyzakWalk2002}}. As $0 \leq g_\eta
		\leq 2 B^2 /c$, the second part is upper bounded by 
		\[8 \E N\Big(\frac{\delta(\alpha+\beta)}{5},\ \{g_\eta:\eta \in \mathcal{H}_l \},\ \| \cdot \|_{X_{n_0+1}^n,\  L_1} \Big) \cdot \exp\Big\{ -\frac{3\delta^2(\alpha+\beta)n_1}{80 B^2/c} \Big\}.\]
		
		\textbf{Step 3.}
		In this step, we continue bounding the probability in~\eqref{eq:lem-risk-lower-variance2-2}.
		We introduce i.i.d. Rademacher random variables $U_{n_0+1}^n$  independent of $X_{n_0+1}^n$ and $X_{n_0+1}^{\prime n}$. 
		Note that the joint distribution of $X_{n_0+1}^n$,
		$X_{n_0+1}^{\prime n}$ remains the same is we interchange
		$X_i$ with $X_i^\prime$ when $U_i =-1$, so is the value of
		$\frac{1}{n_1}\sum_{i=n_0+1}^n
		[g_\eta(X_i)+g_\eta(X_i^\prime)]$. Based on this
		distributional symmetry, 
		\begin{align}
			\nonumber \eqref{eq:lem-risk-lower-variance2-2} &=
			\P\Big(\exists
			\eta
			\in
			\mathcal{H}_l:
			\frac{1}{n_1}\sum_{i=n_0+1}^n
			U_i(g_\eta(X_i)-g_\eta(X_i^\prime))
			\\
			& \hspace{1in}\geq \frac{\delta}{2}(\alpha+\beta)-\frac{\delta^2(\alpha+\beta)}{2(1+\delta)}+  \frac{\delta(1-\delta)}{4(1+\delta)n_1}\sum_{i=n_0+1}^n (g_\eta(X_i)+g_\eta(X_i^\prime)) \Big) \notag \\
			&\leq 2\P\Big(\exists \eta \in \mathcal{H}_l:
			\Big| \frac{1}{n_1}\sum_{i=  n_0+1}^n U_i
			g_\eta(X_i) \Big| \nonumber \\
			& \hspace{1in} \geq \frac{\delta}{4}(\alpha+\beta)-\frac{\delta^2(\alpha+\beta)}{4(1+\delta)} + \frac{\delta(1-\delta)}{4(1+\delta)}\frac{1}{n_1}\sum_{i=n_0+1}^n g_\eta(X_i) \Big). \label{eq:lem-risk-lower-variance2-3}
		\end{align}
		
		\textbf{Step 4.} 
		In this step, we continue providing an upper bound for the
		probability from Step 3. Our strategy is to bound the
		probability in~\eqref{eq:lem-risk-lower-variance2-3} conditional
		on $X_{n_0+1}^n = x_{n_0+1}^n$.
		
		Let $\mathcal{G}_r$ be an $L_1$ $r$-cover of $\{g_\eta:\eta
		\in \mathcal{H}_l \}$ on $x_{n_0+1}^n$. Then, for any $\eta
		\in \mathcal{H}_l$, there exists $ g \in \mathcal{G}_r$, such
		that  
		\[\frac{1}{n_1}\sum_{i=n_0+1}^n |g(x_i) - g_\eta(x_i)|<r. \]
		We may assume that $0\leq g \leq 2 B_n^2/c$, as
		$\mathcal{G}_r$  is an internal $r$-cover. Then, we have 
		\begin{align*}
			\Big| \frac{1}{n_1} \sum_{i=n_0+1}^n U_i g_\eta(x_i) \Big|&=\Big| \frac{1}{n_1} \sum_{i=n_0+1}^n U_i g(x_i) + \frac{1}{n_1} \sum_{i=n_0+1}^n U_i [g_\eta(x_i)-g(x_i)] \Big|\\
			&\leq \Big| \frac{1}{n_1} \sum_{i=n_0+1}^n U_i g(x_i) \Big| + \frac{1}{n_1}\sum_{i=n_0+1}^n |g(x_i) - g_\eta(x_i)|\\
			& < \Big| \frac{1}{n_1} \sum_{i=n_0+1}^n U_i g(x_i) \Big| + r,
		\end{align*}
		and
		\begin{align*}
			\frac{1}{n_1} \sum_{i=n_0+1}^n g_\eta(x_i)&=\frac{1}{n_1} \sum_{i=n_0+1}^n g(x_i) + \frac{1}{n_1} \sum_{i=n_0+1}^n (g_\eta(x_i)-g(x_i))\\
			&\geq \frac{1}{n_1} \sum_{i=n_0+1}^n g(x_i) - \frac{1}{n_1} \sum_{i=n_0+1}^n |g_\eta(x_i) - g(x_i)|\\
			& > \frac{1}{n_1} \sum_{i=n_0+1}^n g(x_i) - r.
		\end{align*}
		By applying the above two bounds, we have 
		\begin{align*}
			&	\eqref{eq:lem-risk-lower-variance2-3} \leq
			2\P\Big(\exists g \in \mathcal{G}_r: \Big|
			\frac{1}{n_1}\sum_{i=n_0+1}^n U_i g(x_i) \Big| \\
			& \hspace{1in}  \geq -r + \frac{\delta}{4}(\alpha+\beta)-\frac{\delta^2(\alpha+\beta)}{4(1+\delta)} - \frac{\delta(1-\delta)}{4(1+\delta)}r + \frac{\delta(1-\delta)}{4(1+\delta)}\frac{1}{n_1}\sum_{i=n_0+1}^n g(x_i) \Big).
		\end{align*}
		
		Next, take $r=k\delta \beta$. We pick  $k=\frac{1}{10}$ to
		ensure $-r + \frac{\delta\beta}{4} - \frac{\delta^2
			\beta}{4(1+\delta)} - \frac{\delta(1-\delta)}{4(1+\delta)}r
		\geq 0$, which is equivalent to $\frac{1}{4}-k \geq
		\frac{\delta+k\delta(1-\delta)}{4(1+\delta)}$. The latter
		inequality holds as
		$\frac{\delta+k\delta(1-\delta)}{4(1+\delta)} \leq
		\frac{1/2+k/4}{4}$ for $0<\delta\leq \frac{1}{2}$. Then,
		\begin{align*}
			\eqref{eq:lem-risk-lower-variance2-3} &\leq 2 \P\Big(\exists g \in \mathcal{G}_r: \Big| \frac{1}{n_1}\sum_{i=n_0+1}^n U_i g(x_i) \Big| \geq \frac{\delta\alpha}{4}-\frac{\delta^2 \alpha}{4(1+\delta)} + \frac{\delta(1-\delta)}{4(1+\delta)}\frac{1}{n_1}\sum_{i=n_0+1}^n g(x_i) \Big)\\
			&\leq 2 |\mathcal{G}_{\frac{\delta\beta}{10}}|\cdot \max_{g \in \mathcal{G}_{\frac{\delta\beta}{10}}} \P\Big(\Big| \frac{1}{n_1}\sum_{i=n_0+1}^n U_i g(x_i) \Big| \geq \frac{\delta\alpha}{4}-\frac{\delta^2 \alpha}{4(1+\delta)} + \frac{\delta(1-\delta)}{4(1+\delta)}\frac{1}{n_1}\sum_{i=n_0+1}^n g(x_i) \Big).
		\end{align*}
		
		\textbf{Step 5.}
		In this step, we apply the Hoeffding's inequality to bound the
		probability from Step 4. 
		
		Let $V_i=U_i g(x_i)$, then $\E V_i=0$ and $-g(x_i)\leq V_i \leq
		g(x_i) \leq 2 B^2/c$. Define $B_1 \coloneqq
		\frac{\delta\alpha}{4}-\frac{\delta^2 \alpha}{4(1+\delta)}$ and $B_2
		\coloneqq \frac{\delta(1-\delta)}{4(1+\delta)}$. We can bound the probability from Step 4 as
		\begin{align*}
			& \P\Big(\Big| \frac{1}{n_1}\sum_{i=n_0+1}^n U_i g(x_i) \Big| \geq \frac{\delta\alpha}{4}-\frac{\delta^2 \alpha}{4(1+\delta)} + \frac{\delta(1-\delta)}{4(1+\delta)}\frac{1}{n_1}\sum_{i=n_0+1}^n g(x_i) \Big)\\
			& = \P \Big( \Big| \frac{1}{n_1}\sum_{n_0+1}^n V_i \Big| \geq B_1 + B_2 \cdot \frac{1}{n_1}\sum_{i=n_0+1}^n g(x_i)\Big) \\
			& \leq 2\exp \Big\{ -\frac{2n_1(B_1 + B_2 \frac{1}{n_1}\sum_{i=n_0+1}^n g(x_i))^2}{\frac{1}{n_1}\sum_{i=n_0+1}^n (2g(x_i))^2} \Big\}\\
			&\leq 2\exp \Big\{ -\frac{c n_1^2(B_1 + B_2 \frac{1}{n_1}\sum_{i=n_0+1}^n g(x_i))^2}{4 B^2 \sum_{i=n_0+1}^n g(x_i)} \Big\} \\
			&= 2\exp \Big\{ -\frac{c n_1^2B_2^2}{4 B^2 n_1^2}  \cdot \frac{ \big[\sum_{i=n_0+1}^n g(x_i)+n_1\delta\alpha/(\delta(1-\delta)) \big]^2}{\sum_{i=n_0+1}^n g(x_i)}\Big\}\\
			&\leq 2\exp \Big\{ -\frac{c n_1^2B_2^2}{4 B^2 n_1^2}  \cdot 4\frac{n_1\delta\alpha}{\delta(1-\delta)}\Big\} = 2\exp \Big\{ -\frac{ c\delta^2(1-\delta) \alpha n_1}{16 B^2 (1+\delta)^2}  \Big\},
		\end{align*}
		where the first inequality follows from the Hoeffding's inequality, and the last inequality follows from the fact that $\frac{(a+y)^2}{y}\geq \frac{(a+a)^2}{a}=4a,\ \forall a>0,y>0$.
		
		Combining all the results from Step 1 to Step 4 and what we
		have shown in Step 5, we can conclude that when $n_1 > \frac{4 B^2}{c\delta^2(\alpha+\beta)}$,
		\begin{align*}
			\eqref{eq:lem-risk-lower-variance2-1} &\leq 16 \E N(\frac{\delta(\alpha+\beta)}{5},\ \{g_\eta:\eta \in \mathcal{H}_l \},\ \| \cdot \|_{X_{n_0+1}^n,\ L_1}) \cdot \exp\Big\{ -\frac{3\delta^2(\alpha+\beta)n_1}{80 B^2/c} \Big\}\\
			&\hspace{0.2in} + 8 \E N(\frac{\delta \beta}{10},\ \{g_\eta:\eta \in \mathcal{H}_l \},\ \| \cdot \|_{X_{n_0+1}^n,\ L_1}) \cdot \exp \Big\{ -\frac{ c\delta^2(1-\delta) \alpha n_1}{16 B^2 (1+\delta)^2}  \Big\}.
		\end{align*}
		
		\textbf{Step 6.}
		In this step, we provide a more explicit bound for the
		covering numbers in the previous step. 
		
		Let $f_1, \cdots, f_l$, $l=N(k,\ \mathcal{H}_l,\ \| \cdot
		\|_{x_{n_0+1}^n,\ L_1})$, be an empirical $L_1$ $k$-cover of
		$\mathcal{H}_l$ on $x_{n_0+1}^n$. Then, for any $\eta \in
		\mathcal{H}_l$, there exists $f_j$, such that $\frac{1}{n_1}
		\sum_{i=n_0+1}^n |\eta(x_i)-f_j(x_i)|<k$. We may assume
		$|f_j(x)|\leq M_{n_0}$ as we have considered an internal covering.
		Then, the cover of the space $\mathcal{H}_l$ also defines a
		cover of the space $\{g_\eta:\eta \in \mathcal{H}_l \}$ in the
		sense that 
		\begin{align*}
			&\frac{1}{n_1} \sum_{i=n_0+1}^n \Big| g_\eta(x_i)-g_{f_j}(x_i) \Big| = \frac{2}{c n_1} \sum_{i=n_0+1}^n |\eta(x_i)-f_j(x_i)|\cdot |\eta(x_i)+f_j(x_i)-2\eta_l(x_i)| \leq \frac{4 B}{c} \cdot k.
		\end{align*}
		With $k=\frac{c \delta \beta}{40 B}$, a bound for the covering
		number of the space $\{g_\eta:\eta \in \mathcal{H}_l \}$ is 
		\[ N(\frac{\delta \beta}{10},\ \{g_\eta:\eta \in \mathcal{H}_l \},\ \| \cdot \|_{x_{n_0+1}^n,\ L_1}) \leq N(\frac{c \delta \beta}{40 B},\ \mathcal{H}_l ,\ \| \cdot \|_{x_{n_0+1}^n,\ L_1}). \]
		Thus, when $n_1 > \frac{4 B^2}{c\delta^2(\alpha+\beta)}$, we have
		\begin{align*}
			\eqref{eq:lem-risk-lower-variance2-1} &\leq 16 \sup_{x_{n_0+1}^n \in (\mathbb{R}^{d})^{n_1} } N(\frac{c\delta \beta}{40 B},\ \mathcal{H}_l,\ \| \cdot \|_{x_{n_0+1}^n,\ L_1}) \cdot \exp\Big\{ -\frac{3c\delta^2(\alpha+\beta)n_1}{80 B^2 } \Big\}\\
			&\hspace{0.2in} + 8 \sup_{x_{n_0+1}^n \in (\mathbb{R}^{d})^{n_1} } N(\frac{c\delta \beta}{40 B},\ \mathcal{H}_l,\ \| \cdot \|_{x_{n_0+1}^n,\ L_1}) \cdot \exp \Big\{ -\frac{ c\delta^2(1-\delta)\alpha n_1}{16 B^2 (1+\delta)^2}  \Big\}\\
			&\leq 24 \sup_{x_{n_0+1}^n \in (\mathbb{R}^{d})^{n_1}} N(\frac{c\delta \beta}{40 B},\ \mathcal{H}_l,\  \| \cdot \|_{x_{n_0+1}^n,\ L_1}) \cdot \exp\Big\{ -\frac{c \delta^2(1-\delta)\alpha n_1}{27 B^2 (1+\delta)^2} \Big\}.
		\end{align*}
		
		Finally, note that when $n_1\leq \frac{4
			B^2}{c\delta^2(\alpha+\beta)}$, $24 \exp\big\{ -\frac{c
			\delta^2(1-\delta)\alpha n_1}{27 B^2 (1+\delta)^2} \big\}
		\geq 1$, which is a trivial bound for any
		probability. Therefore, the result of the lemma holds for any
		$n_1$. 
	\end{proof}
	
	\subsubsection{Lower Bounds for the Empirical Risk}\label{subsubsec:forest-risk-lower}
	
	In this subsection, we provide uniform risk lower bounds for honest
	forests. Throughout this section, we assume that $M_1\leq n_1/n_0\leq M_2$ for some constants $M_1$ and $M_2$.
	
	Let $\newforest=\big\{ \T_l \big\}_{l=1}^L$ be a depth-$\D$ forest constructed from dyadic trees.
	To obtain the risk
	lower bound associated with $\newforest$, our strategy is to further
	decompose the variance term $\sum_{i=n_0+1}^{n_0+n_1}
	|Y_i-\hat{\eta}_\newforest(X_i)|^2 - |Y_i-\eta_\newforest(X_i)|^2$
	in~\eqref{eq:decom-general}. For each
	$|Y_i-\hat{\eta}_\newforest(X_i)|^2 - |Y_i-\eta_\newforest(X_i)|^2$
	appeared in the summation, 
	\begin{align*}
		&\nonumber |Y_i-\hat{\eta}_\newforest(X_i)|^2 - |Y_i-\eta_\newforest(X_i)|^2 \\
		&\nonumber = \hat{\eta}^2_\newforest(X_i)  - 2Y_i \cdot \hat{\eta}_\newforest(X_i) -\eta^2_\newforest(X_i) +2Y_i \cdot \eta_\newforest(X_i)  \\
		&\nonumber =2 (Y_i- \eta_0(X_i))\eta_\newforest(X_i)  -
		2 (Y_i- \eta_0(X_i))\hat{\eta}_\newforest(X_i) - 2\eta_0(X_i)(\hat{\eta}_\newforest(X_i)- \eta_\newforest(X_i))+\hat{\eta}^2_\newforest(X_i)- \eta^2_\newforest(X_i)\\
		&\nonumber =- 2\epsilon_i \cdot \frac{1}{L}\sum_{l=1}^L (\hat{\eta}_l(X_i)- \eta_l(X_i) ) - 2(\eta_0(X_i)- \eta_\newforest(X_i))  (\hat{\eta}_\newforest(X_i)- \eta_\newforest(X_i))  + (\hat{\eta}_\newforest(X_i)- \eta_\newforest(X_i))^2\\
		&\nonumber \geq- \frac{1}{L}\sum_{l=1}^L 2\epsilon_i \cdot (\hat{\eta}_l(X_i)-\eta_l(X_i))- \gamma(\eta_0(X_i)- \eta_\newforest(X_i))^2 - \tech{\frac{1}{\gamma}} (\hat{\eta}_\newforest(X_i)- \eta_\newforest(X_i))^2\\
		&\geq- \frac{1}{L}\sum_{l=1}^L 2\epsilon_i \cdot (\hat{\eta}_l(X_i)-\eta_l(X_i))- \gamma(\eta_0(X_i)- \eta_\newforest(X_i))^2 -\frac{1}{\gamma L}\sum_{l=1}^L  (\hat{\eta}_l(X_i)-\eta_l(X_i))^2,
	\end{align*}
	where $\gamma>0$ is some constant. This implies that
	{\small
		\begin{align}
			\label{eq:upper-bound-one-sample}
			& \nonumber \sum_{i=n_0+1}^{n_0+n_1}
			|Y_i-\hat{\eta}_\newforest(X_i)|^2 - |Y_i-\eta_\newforest(X_i)|^2\\
			& \geq
			- \frac{1}{L}\sum_{l=1}^L\sum_{i=n_0+1}^{n_0+n_1} 2\epsilon_i \cdot
			(\hat{\eta}_l(X_i)-\eta_l(X_i))- \gamma\sum_{i=n_0+1}^{n_0+n_1}
			(\eta_0(X_i)- \eta_\newforest(X_i))^2\notag\\
			&\hspace{2cm} -\frac{1}{\gamma L}\sum_{l=1}^L  \sum_{i=n_0+1}^{n_0+n_1} (\hat{\eta}_l(X_i)-\eta_l(X_i))^2.
		\end{align}
	}
	To provide a lower bound for the variance component in the
	decomposition~\eqref{eq:decom-general}, the
	inequality~\eqref{eq:upper-bound-one-sample} implies that it suffices to
	provide a lower bound for each term on the right hand side. This is done by applying
	the corresponding bias bounds and empirical process results obtained
	in the previous section. To establish a bound that holds {\em
		simultaneously} for all forest topologies, we first provide risk lower
	bounds holding for all forests of any given depth $\D$ in
	\writing{Theorem~\ref{thm:risk-lower-all-depth-D}},
	followed by a uniformity-over-all-depths argument of the risk lower bound in \writing{Theorem~\ref{thm:forestriskbound}.}
	
	Next, we present the following risk lower bound for forests of dyadic trees at any fixed depth $\D$:
	
	\begin{theorem}\label{thm:risk-lower-all-depth-D}
		In the regression problem \eqref{eq:regmodel} of moderately high dimension, assume that the
		Conditions~\ref{cond:boundedness}, \ref{cond:tail}, \ref{cond:complexity},  and~\ref{cond:marginal} hold. $t_{n_0}$, $A_{n_1}$, and $A_{n_0}$ are defined in \eqref{eq:errortruncation}. In addition, we assume that $M_\eta\geq\max(\sigma,1)$, $M_{n_0}\geq \max(\sigma,1)$, and $\Theta(\log n)=M_{n_0} \geq M_\eta + 2t_{n_0} $.   
		Let $t=2^\D$. Setting $b = \Theta((\log n_0)^2 )$, at any given depth $\D \leq \D_{\max}$, for $n_1$ is large enough, $0<c_0=1-c_1<1$, $c_5>1$, $0<\delta\leq \frac{1}{2}$, any $q\geq 1$, any $q_2\geq 1$, and any $\gamma>0$ satisfying $1-c_0-\gamma c_5>0$, we have  
		\begin{align}
			&\mathbbm{1}( D_n^{(0)} \in \bar{\mathcal{B}}_n \cap A_{n_0})\cdot \P \Big( \exists \newforest \in \mathbb{F}_{\D}: \wt{R}_n(\newforest)<(1-c_0-\gamma \cdot c_5) \| \eta_0-\eta_\newforest \|_X^2 - (\delta+\frac{1+\delta}{\gamma}) b V^2(n_0,t) \notag\\
			&\hspace{0.4in} - [b\frac{\delta}{\gamma} + 2\sigma^2 c_0 q + 2\sigma^2 \gamma (c_5-1) q_2] V^2(n_1,t) - \delta(\frac{1}{n_0}+\frac{1}{\gamma n_1}),A_{n_1} \Big| D_n^{(0)} \Big)/\P( A_{n_1} ) \label{eq:thm-risk-lower-all-depth-D-result}\\
			&\leq \exp\Big\{ -c_2 n_1 q V^2(n_1,t)/2 \Big\} + \exp \Big\{ - c_6 n_1 q_2 V^2(n_1,t)/2\Big\} + 24\exp\Big\{ -\frac{\delta^2(1-\delta) n_1 b V^2(n_1,t) }{27 (M_\eta+M_{n_0})^2 (1+\delta)^2} \Big\} \notag\\
			&\hspace{0.4in} + \exp \Big\{ -\frac{ \delta^2 n_1 b V^2(n_0,t) }{24\sigma^2 + 8\delta (M_\eta+M_{n_0}) t_{n_1}}   \Big\}, \notag
		\end{align}
		where $c_2$ and $c_6$ are specified in
		Remarks~\ref{re:risk-lower-bias1-cond-modified}
		and~\ref{re:risk-lower-bias2-modified}, respectively.
	\end{theorem}
	
	\begin{proof}
		To simplify the notation, we write $n=n_0+n_1$, as for forests
		constructed from dyadic trees, we split the full data into two
		subsets $D_n^{(0)}$ and $D_n^{(1)}$ to evaluate the empirical
		risk. Define
		\begin{align*}
			L_1 &\coloneqq  (c_0-1) \| \eta_0 - \eta_\newforest \|_X^2
			+ 2\sigma^2 c_0 q  V^2(n_1,t),\\
			L_2 &\coloneqq \gamma c_5 \| \eta_0 - \eta_\newforest \|_X^2
			+  \delta \big[ b V^2(n_0,t)+ \frac{1}{n_0} \big] +
			\frac{1+\delta}{\gamma} b V^2(n_0,t) \\
			& \hspace{1in} + \delta\big[\frac{1}{\gamma}b V^2(n_1,t)+ \frac{1}{\gamma n_1} \big] +2\sigma^2 \gamma (c_5-1)q_2 V^2(n_1,t). 
		\end{align*}
		Then, the risk lower bound we aim to show is $-L_1 -L_2$.
		Based on the union bound and Condition \ref{cond:complexity}, 
		\begin{align*}
			&\P\Big( \exists \newforest \in \mathbb{F}_\D: \wt{R}_n(\newforest) < -L_1 -L_2 ,A_{n_1} \Big| D_n^{(0)} \Big)/\P(A_{n_1} )\\
			& \hspace{1in} \leq \exp\{c_f \cdot \D\cdot 2^\D\} \cdot \max_{\newforest \in \mathbb{F}_\D } \P\Big(\wt{R}_n(\newforest) < -L_1 -L_2 ,A_{n_1} \Big| D_n^{(0)} \Big)/\P( A_{n_1} ).
		\end{align*}
		To establish the risk lower bound, we first show that the following
		event is unlikely to occur conditional on $D_n^{(0)}\in
		\bar{\mathcal{B}}_n$: 
		\[ \P\Big(\wt{R}_n(\newforest) < -L_1 -L_2 ,A_{n_1} \Big|
		D_n^{(0)} \Big)/\P( A_{n_1} ). \]
		
		For any depth-$\D$ forest $\newforest$, the decomposition of the
		centered risk~\eqref{eq:decom-general} implies that 
		\begin{align}
			&\mathbbm{1}( D_n^{(0)} \in \bar{\mathcal{B}}_n \cap A_{n_0}) \P\Big(\wt{R}_n(\newforest)< -L_1 -L_2 ,A_{n_1} \Big| D_n^{(0)} \Big)/\P( A_{n_1} ) \notag\\
			&\leq \mathbbm{1}( D_n^{(0)} \in \bar{\mathcal{B}}_n \cap A_{n_0}) \P \Big(  \frac{1}{n_1} \sum_{i=n_0+1}^n (|Y_i-\eta_0|^2 - |Y_i-\eta_\newforest|^2 ) \geq L_1 ,A_{n_1} \Big| D_n^{(0)} \Big)/\P( A_{n_1} ) \label{eq:thm-risk-lower-all-depth-D-1}\\
			&+\mathbbm{1}( D_n^{(0)} \in \bar{\mathcal{B}}_n \cap A_{n_0}) \P\Big( \frac{1}{n_1} \sum_{i=n_0+1}^n (|Y_i-\eta_\newforest|^2 - |Y_i-\hat{\eta}_\newforest|^2) > L_2 ,A_{n_1} \Big| D_n^{(0)} \Big)/\P( A_{n_1} ). \label{eq:thm-risk-lower-all-depth-D-2}
		\end{align}
		For the quantity in~\eqref{eq:thm-risk-lower-all-depth-D-1}, 
		applying Remark \ref{re:risk-lower-bias1-cond-modified},
		\begin{align*}
			\eqref{eq:thm-risk-lower-all-depth-D-1} \leq \exp\big\{ -c_2
			\cdot n_1 q V^2(n_1,t) \big\}, 
		\end{align*}
		where $c_2 = \frac{c_0^2 \sigma^2}{8 M_\eta^2c_0 +32 M_\eta^2}>0.$
		For the second term~\eqref{eq:thm-risk-lower-all-depth-D-2},
		the inequality~\eqref{eq:upper-bound-one-sample} leads to the
		following 
		further decomposition:  
		{\scriptsize
			\begin{align}
				\eqref{eq:thm-risk-lower-all-depth-D-2} &\leq \mathbbm{1}( D_n^{(0)} \in \bar{\mathcal{B}}_n \cap A_{n_0}) \P\Big(\frac{1}{L}\sum_{l=1}^L
				\frac{1}{n_1} \sum_{i=n_0+1}^n 2\epsilon_i \cdot (\hat{\eta}_l(X_i)-\eta_l(X_i)) + \frac{1}{n_1} \sum_{i=n_0+1}^n  \gamma(\eta_0(X_i)- \eta_\newforest(X_i))^2 \notag \\
				&\hspace{1in} + \frac{1}{L}\sum_{l=1}^L \frac{1}{n_1} \sum_{i=n_0+1}^n \frac{1}{\gamma}(\hat{\eta}_l(X_i)-\eta_l(X_i))^2 > L_2   ,A_{n_1} \Big| D_n^{(0)} \Big)/\P( A_{n_1} ) \notag \\
				&\leq \mathbbm{1}( D_n^{(0)} \in \bar{\mathcal{B}}_n \cap A_{n_0})\Big[ L\cdot \max_{1\leq l \leq L} \P \Big( \frac{1}{n_1} \sum_{i=n_0+1}^n  2
				\epsilon_i \cdot (\hat{\eta}_l(X_i)-\eta_l(X_i)) > \delta(b V^2(n_0,t)+1/n_0) ,A_{n_1} \Big| D_n^{(0)} \Big)/\P(A_{n_1}) \label{eq:thm-risk-lower-all-depth-D-3a} \\
				&\hspace{0.1in}+  
				\P\Big( \frac{1}{n_1} \sum_{n_0+1}^n  (\eta_0(X_i)- \eta_\newforest(X_i))^2 >  c_5 \| \eta_0-\eta_\newforest \|_X^2 + 2\sigma^2 (c_5-1)q_2 V^2(n_1,t) ,A_{n_1} \Big| D_n^{(0)} \Big)/\P(A_{n_1}) \label{eq:thm-risk-lower-all-depth-D-3}\\
				&\hspace{0.1in}+ L \max_{1\leq l \leq L} \P\Big( \frac{1}{n_1} \sum_{n_0+1}^n \frac{1}{\gamma}(\hat{\eta}_l(X_i)-\eta_l(X_i))^2 > \delta(\frac{1}{\gamma} b V^2(n_1,t)+\frac{1}{\gamma n_1}) + \frac{1+\delta}{\gamma}b V^2(n_0,t)  \Big| D_n^{(0)} \Big)\Big], \label{eq:thm-risk-lower-all-depth-D-3b}
			\end{align}
		}
		where $L=o(\exp\{2^\D\}) $. The probability
		in~\eqref{eq:thm-risk-lower-all-depth-D-3b} is in a form
		without conditioning on $A_{n_1}$, as the corresponding event
		is independent of $\{Y_i\}_{n_0+1 \leq i \leq n}$. In the following, we provide a
		bound for each term
		in~\eqref{eq:thm-risk-lower-all-depth-D-3a},
		\eqref{eq:thm-risk-lower-all-depth-D-3}, and \eqref{eq:thm-risk-lower-all-depth-D-3b}. 
		
		To bound~\eqref{eq:thm-risk-lower-all-depth-D-3a}, for each
		tree $\T_l$, define $\mathcal{U}_l = \big\{  \eta \in
		\F_l : \| \eta - \eta_l \|_X^2 \geq b \cdot V^2(n_0,t)
		\big\}$ with  $b=\Theta((\log n_0)^2)$. Based on the definition of
		$\bar{\mathcal{B}}_n$, when $ D_n^{(0)} \in \bar{\mathcal{B}}_n \cap A_{n_0}$, $\hat{\eta}_l \in \F_l \setminus
		\mathcal{U}_l$. Thus, 
		\begin{align*}
			& \mathbbm{1}( D_n^{(0)} \in \bar{\mathcal{B}}_n \cap A_{n_0}) \P \Big( \frac{1}{n_1} \sum_{i=n_0+1}^n  2
			\epsilon_i \cdot (\hat{\eta}_l(X_i)-\eta_l(X_i)) > \delta(b V^2(n_0,t)+1/n_0) ,A_{n_1} \Big| D_n^{(0)} \Big)/\P(A_{n_1}) \\
			&\leq \P \Big( \sup_{\eta \in \F_l \setminus \mathcal{U}_l} \frac{1}{n_1} \sum_{i=n_0+1}^n  2
			\epsilon_i \cdot (\hat{\eta}_l(X_i)-\eta_l(X_i)) > \delta(b V^2(n_0,t)+1/n_0) \Big| A_{n_1} \Big),
		\end{align*}
		Each tree $\T_l$ at most has $t=2^\D$ leaf nodes. 
		Applying Lemma \ref{lem:risk-lower-variance1} and Lemma
		\ref{lem:covering} with $\alpha=b\cdot V^2(n_0,t)$ and
		$\beta=\frac{1}{n_0}$, we obtain 
		\begin{align*}
			& \P \Big( \sup_{\eta \in \F_l \setminus \mathcal{U}_l} \frac{1}{n_1} \sum_{i=n_0+1}^n  2
			\epsilon_i \cdot (\hat{\eta}_l(X_i)-\eta_l(X_i)) > \delta(b V^2(n_0,t)+1/n_0) \Big| A_{n_1} \Big)\\
			&\leq \Big( 1+\frac{3 M_{n_0} t_{n_1} n_0}{\delta} \Big)^t \cdot \exp \Big\{ -\frac{3 \delta^2}{24\sigma^2+ 8\delta (M_{n_0}+M_\eta) t_{n_1} } \cdot b V^2(n_0,t) \cdot n_1 \Big\}.
		\end{align*}
		This upper bound holds for any depth-$\D$ tree. In combination
		with the assumption that $L \leq \exp\{2^\D\}$, 
		\begin{align*}
			\eqref{eq:thm-risk-lower-all-depth-D-3a}
			\leq \exp\{2^\D\} \cdot \Big( 1+\frac{3 M_{n_0} t_{n_1} n_0}{\delta} \Big)^t \cdot \exp \Big\{ -\frac{3 \delta^2}{24\sigma^2+ 8\delta (M_{n_0}+M_\eta) t_{n_1} } \cdot b V^2(n_0,t) \cdot n_1 \Big\}.
		\end{align*}
		
		To bound~\eqref{eq:thm-risk-lower-all-depth-D-3},
		Remark~\ref{re:risk-lower-bias2-modified} demonstrates that for any depth-$\D$ forest $\newforest$, we have $\eqref{eq:thm-risk-lower-all-depth-D-3} \leq \exp \big\{ - c_6\cdot n_1 q_2 V^2(n_1,t)\big\}$,
		where the constants $c_5>1$, $q_2\geq 1$, and $c_6=\frac{(c_5-1)^2 \sigma^2}{4 M_\eta^2(c_5+1)}>0$.
		
		To bound~\eqref{eq:thm-risk-lower-all-depth-D-3b}, we can apply
		Lemma~\ref{lem:risk-lower-variance2}. For each tree $\T_l$, with
		$\mathcal{U}$ defined the same as above,  $ D_n^{(0)} \in \bar{\mathcal{B}}_n \cap A_{n_0}$ still implies that $\hat{\eta}_l \in \F_l \setminus
		\mathcal{U}_l$. Then, 
		\begin{align}
			&\mathbbm{1}( D_n^{(0)} \in \bar{\mathcal{B}}_n \cap A_{n_0})\P\Big(
			\frac{1}{n_1} \sum_{i=n_0+1}^n
			\frac{1}{\gamma}(\hat{\eta}_l(X_i)-\eta_l(X_i))^2 >
			\delta(\alpha_2+\beta_2) + \frac{1+\delta}{\gamma}b
			V^2(n_0,t) \Big| D_n^{(0)} \Big) \notag \\
			&\leq \P\Big( \sup_{\eta \in \F_l \setminus \mathcal{U}_l} \frac{1}{n_1} \sum_{i=n_0+1}^n \frac{1}{\gamma}(\eta(X_i)-\eta_l(X_i))^2 >  \delta(\alpha_2+\beta_2) + \frac{1+\delta}{\gamma}b V^2(n_0,t) \Big), \label{eq:thm-risk-lower-all-depth-D-4}
		\end{align}
		where $\alpha_2$ and $\beta_2$ are some positive constants to be
		specified later. The tree $\T_l$ in a depth-$\D$ forest at most has
		$t=2^\D$ leaf nodes.  
		Provided this observation, we apply Lemma \ref{lem:risk-lower-variance2} with $c=2\gamma$, then
		\begin{align*}
			\eqref{eq:thm-risk-lower-all-depth-D-4} &\leq \P \Big( \sup_{\eta \in \F_l \setminus \mathcal{U}_l} \Big[ \frac{1}{n_1} \sum_{i=n_0+1}^n \frac{1}{\gamma} (\eta(X_i)-\eta_l(X_i))^2 \Big] -\frac{1+\delta}{\gamma} \sup_{\eta \in \F_l \setminus \mathcal{U}_l}  \| \eta-\eta_l \|_X^2 > \delta(\alpha_2+\beta_2) \Big)\\
			&= \P \Big( \sup_{\eta \in \F_l \setminus \mathcal{U}_l} \Big[ \frac{1}{n_1} \sum_{i=n_0+1}^n \frac{1}{\gamma} (\eta(X_i)-\eta_l(X_i))^2 \Big] + \inf_{\eta \in \F_l \setminus \mathcal{U}_l} \Big[ -(1+\delta)\frac{1}{\gamma}\| \eta-\eta_l \|_X^2 \Big] > \delta(\alpha_2+\beta_2) \Big)\\
			&\leq \P \Big( \sup_{\eta \in \F_l \setminus \mathcal{U}_l} \Big[ \frac{1}{n_1} \sum_{i=n_0+1}^n \frac{1}{\gamma} (\eta(X_i)-\eta_l(X_i))^2 -(1+\delta)\frac{1}{\gamma} \| \eta-\eta_l \|_X^2 \Big] > \delta(\alpha_2+\beta_2) \Big)\\
			&\leq 24 \sup_{x_{n_0+1}^n \in (\mathbb{R}^{d})^{n_1}} N(\frac{\gamma \delta \beta_2}{20 (M_\eta+M_{n_0})},\ \F_l \setminus \mathcal{U}_l,\  \| \cdot \|_{x_{n_0+1}^n,\ L_1}) \cdot \exp\Big\{ -\frac{2\gamma \delta^2(1-\delta)\alpha_2 n_1}{27 (M_\eta+M_{n_0})^2 (1+\delta)^2} \Big\},
		\end{align*}
		where the first inequality follows from the fact that for any
		$\eta \in \F_l \setminus \mathcal{U}_l$, $\| \eta - \eta_l
		\|_X^2 < b \cdot V^2 (n_0, t)$. 
		We take $\alpha_2=\frac{1}{\gamma} b V^2(n_1,t)$ and
		$\beta_2=\frac{1}{\gamma n_1}$. Together with the bound for
		the covering number presented in Lemma~\ref{lem:covering} and
		the assumption that $L \leq \exp\{2^\D\}$, 
		\begin{align*}
			\eqref{eq:thm-risk-lower-all-depth-D-3b}
			\leq \exp\{2^\D\} \cdot 24 \Big( 1 + \frac{20 M_{n_0}(M_\eta+M_{n_0}) n_1}{\delta} \Big)^t \cdot \exp\Big\{ -\frac{2 \delta^2(1-\delta) b V^2(n_1,t) n_1}{27 (M_\eta+M_{n_0})^2 (1+\delta)^2} \Big\}.
		\end{align*} 

		Now, combining the bounds
		for~\eqref{eq:thm-risk-lower-all-depth-D-3a},
		\eqref{eq:thm-risk-lower-all-depth-D-3},
		\eqref{eq:thm-risk-lower-all-depth-D-3b}, and the bias
		component~\eqref{eq:thm-risk-lower-all-depth-D-1}, we have
		\begin{equation}
			\begin{aligned}
				\eqref{eq:thm-risk-lower-all-depth-D-result} &\leq \exp\Big\{ c_f \cdot \D \cdot 2^\D  \Big\} \cdot \Bigg[ \exp\Big\{ -c_2 \cdot n_1 q V^2(n_1,t) \Big\} + \exp \Big\{ - c_6\cdot n_1 q_2 V^2(n_1,t)\Big\} \\
				&\hspace{0.2in} + 24 \exp\Big\{  2^\D  \Big\} \Big( 1 + \frac{20 M_{n_0}(M_{n_0}+M_\eta) n_1}{\delta} \Big)^t \cdot \exp\Big\{ -\frac{2 \delta^2(1-\delta) b V^2(n_1,t) n_1}{27   (M_{n_0}+M_\eta)^2 (1+\delta)^2} \Big\}\\
				&\hspace{0.2in} + \exp\Big\{  2^\D  \Big\} \Big( 1+\frac{6 M_{n_0}
					\sigma \sqrt{\log n_1} \cdot  n_0}{\delta}
				\Big)^t \cdot \exp \Big\{ -\frac{3 \delta^2 \cdot b V^2(n_0,t) \cdot n_1}{24\sigma^2 + 16 \delta (M_{n_0}+M_\eta) \sigma \sqrt{\log n_1}} \Big\} \Bigg].
			\end{aligned}
			\label{eq:thm-risk-lower-all-depth-D-result-4parts}
		\end{equation}
		
		Next, we aim to show that each of the four terms
		in~\eqref{eq:thm-risk-lower-all-depth-D-result-4parts} decays to
		zero exponentially fast. To show this, we focus on two
		prototypical terms and the argument for the other two terms is
		similar. 
		
		First, we aim to show that when $n_1$ is large enough, for any $0\leq \D\leq \D_{\max}$, and any $q\geq 1$,
		\begin{equation}
			\exp\Big\{ c_f \cdot \D \cdot 2^\D  \Big\} \leq \exp\Big\{  c_2 q n_1 V^2(n_1,t) /2  \Big\}.
			\label{eq:thm-risk-lower-all-depth-D-part1}
		\end{equation}
		When $0\leq \D \leq \D_{\min}$, we have $t\leq t_{\min}$. From the definition of $t_{\min}$, we have
		\begin{align*}
			&\exp\Big\{ c_f \cdot \D \cdot 2^\D \Big\}=\exp\Big\{ c_f^\prime \cdot t\log t  \Big\} \leq \exp\Big\{ c_f^\prime \cdot t_{\min}\log t_{\min} \Big\}\leq \exp\Big\{ c_f^\prime \cdot 0.1 n^{0.1} (\log n)^{0.9}\Big\},
		\end{align*}
		and
		\begin{align*}
			&\exp\Big\{  c_2 q n_1 V^2(n_1,t) /2 \Big\} \geq \exp\Big\{ \frac{c_2}{2} q \log n_1 \cdot \frac{1}{2} \cdot \frac{n^{0.1}}{(\log n)^{0.1}} \cdot  (0.1\log n-0.1\log\log n -\log 2) \Big\},
		\end{align*}
		where $c_f^\prime=c_f/\log 2$. The leading term in the above upper bound for the LHS of \eqref{eq:thm-risk-lower-all-depth-D-part1} is $\exp\{n^{0.1} (\log n)^{0.9} \}$,
		and the leading term in the above lower bound for the RHS of \eqref{eq:thm-risk-lower-all-depth-D-part1} is $\exp\{ q\log n_1 \cdot n^{0.1} \cdot (\log n)^{0.9} \}$. Note that $n^{0.1} (\log n)^{0.9}=o(q\log n_1 \cdot n^{0.1} \cdot (\log n)^{0.9})$. As a result, $\exists N_1>0$, s.t. when $n_1\geq N_1$, for any $0\leq \D \leq \D_{\min}$, and any $q\geq 1$, \eqref{eq:thm-risk-lower-all-depth-D-part1} holds. Next, when $n_1$ is large enough, for any $\D_{\min} <\D\leq \D_{\max}$, i.e. $t\geq t_{\min}$, and any $q\geq 1$, we show that \eqref{eq:thm-risk-lower-all-depth-D-part1} still holds. Note that when $t\geq t_{\min}$,
		\begin{align*}
			&\exp\Big\{ c_f \cdot \D \cdot 2^\D \Big\}=\exp\Big\{ c_f^\prime \cdot t\log t  \Big\},
		\end{align*}
		and
		\begin{align*}
			&\exp\Big\{  c_2 q n_1 V^2(n_1,t) /2 \Big\}=\exp\Big\{  \frac{c_2}{2} q \log n_1 \cdot t \log t \Big\}.
		\end{align*}
		where $c_f^\prime=c_f/\log 2$. Note that $c_f^\prime \cdot t\log t=o(c_2 q \log n_1 \cdot t \log t)$. As a result, $\exists N_2>0$, s.t. when $n_1\geq N_2$, for any $\D_{\min} < \D \leq \D_{\max}$, and any $q\geq 1$,  \eqref{eq:thm-risk-lower-all-depth-D-part1} holds.
		Therefore, we can take $N_3=\max(N_1,N_2)$ which does not depend on $\mathbb{F}_\D$. When $n\geq N_3$, for any $0\leq \D\leq \D_{\max}$, and any $q>0$, \eqref{eq:thm-risk-lower-all-depth-D-part1} holds.
		
		Second, we aim to show that when $n_1$ is large enough, for any $0\leq \D \leq \D_{\max}$, 
		{\small
			\begin{align}
				&\exp\Big\{ c_f \cdot \D \cdot 2^\D   \Big\}\cdot \exp\big\{ 2^\D   \big\} \Big( 1+\frac{6 M_{n_0} \sigma \sqrt{\log n_1} \cdot  n_0}{\delta} \Big)^t \leq \exp \Big\{ \frac{2 \delta^2 b V^2(n_0,t) n_1}{24\sigma^2 + 16 \delta (M_{n_0}+M_\eta) \sigma \sqrt{\log n_1}}  \Big\}. \label{eq:thm-risk-lower-all-depth-D-part2}
			\end{align}
		}
		We divide it into two cases: $0\leq \D \leq \D_{\min}$, and $\D_{\min} < \D \leq \D_{\max}$. When $0\leq \D \leq \D_{\min}$, i.e. $t\leq t_{\min}$, we define $a_1=2\delta^2 \cdot M_1$, $a_2=24\sigma^2$, and $a_3=16\delta \sigma$. The LHS of \eqref{eq:thm-risk-lower-all-depth-D-part2} is upper bounded by
		\begin{align}
			&\exp\Big\{ t_{\min} + c_f^\prime \cdot t_{\min} \log t_{\min} + t_{\min} \log(1+\frac{6M_{n_0} \sigma \sqrt{\log n_1} \cdot  n_0}{\delta}) \Big\},\label{eq:thm-risk-lower-all-depth-D-part2-1}
		\end{align}
		and the RHS of \eqref{eq:thm-risk-lower-all-depth-D-part2} is lower bounded by
		\begin{align}
			&\exp\Big\{(\log n_0)^3 \cdot  \frac{a_1}{a_2+a_3 (M_{n_0}+M_\eta)\sqrt{\log n_1}}  \cdot \frac{1}{2} \cdot \frac{n^{0.1}}{(\log n)^{0.1}} (0.1\log n-0.1\log\log n -\log 2)\Big\}.\label{eq:thm-risk-lower-all-depth-D-part2-2}
		\end{align}
		The leading term in \eqref{eq:thm-risk-lower-all-depth-D-part2-1} is $\exp\{ t_{\min} \log t_{\min} \}\leq \exp\{ n^{0.1} (\log n)^{0.9} \}$, and the leading term in \eqref{eq:thm-risk-lower-all-depth-D-part2-2} is $ \exp \big\{ \frac{n^{0.1} (\log n)^{0.9} \cdot (\log n_0)^3}{\Theta(\sqrt{\log n_0}) \cdot \sqrt{\log n_1}} \big\}$. Note that
		\[n^{0.1} (\log n)^{0.9}=o\Big(\frac{n^{0.1} (\log n)^{0.9} \cdot (\log n_0)^3}{\Theta(\sqrt{\log n_0}) \sqrt{\log n_1}} \Big),\]
		then $\exists N_4>0$ that does not depend on $\mathbb{F}_\D$, s.t. when $n_1 > N_4$, for any $0\leq \D \leq \D_{\min}$, \eqref{eq:thm-risk-lower-all-depth-D-part2} holds. Next, when $\D_{\min}< \D \leq \D_{\max}$, i.e. when $t\geq t_{\min}$, it holds for some positive constants $a$ and $a^\prime$ that
		the LHS of \eqref{eq:thm-risk-lower-all-depth-D-part2} is upper bounded by
		\begin{align*}
			&\exp\Big\{ t + c_f^\prime \cdot t \log t + at\log\log n_1 + a^\prime \log \log n_0 + t\log n_0 \Big\},
		\end{align*}
		and the RHS of \eqref{eq:thm-risk-lower-all-depth-D-part2} is lower bounded by 
		\begin{align*}
			&\exp\Big\{ \frac{a_1}{a_2+a_3(M_\eta+M_{n_0})\sqrt{\log n_1}} (\log n_0)^3 \cdot  t\log t\Big\}.
		\end{align*}
		Note that
		\[c_f^\prime \cdot t \log t=o\Big(\frac{(\log n_0)^3 \cdot t\log t }{a_2+a_3(M_\eta+M_{n_0}) \sqrt{\log n_1}} \Big),\]
		and
		\[ t \log n_0=o \Big(\frac{(\log n_0)^3 \cdot t\log t }{a_2+a_3(M_\eta+M_{n_0}) \sqrt{\log n_1}} \Big),\]
		then $\exists N_5>0$, s.t. when $n_1\geq N_5$, for any $\D_{\min}< \D \leq \D_{\max}$, \eqref{eq:thm-risk-lower-all-depth-D-part2} holds. As a result, take $N_6=\max(N_4, N_5)$, when $n_1\geq N_6$, for any $0\leq \D \leq \D_{\max}$, \eqref{eq:thm-risk-lower-all-depth-D-part2} holds.
		
		By similar arguments, we also have the following bounds for the other two parts in \eqref{eq:thm-risk-lower-all-depth-D-result-4parts}:
		\[ \exp\Big\{ c_f \cdot \D \cdot 2^\D  \Big\} \leq \exp\Big\{  c_6 q_2 n_1 V^2(n_1,t) /2  \Big\}, \]
		and
		\begin{align*}
			&\exp\Big\{ c_f \cdot \D \cdot 2^\D  \Big\} \cdot 24 \exp\{ 2^\D \} \Big( 1 + \frac{20 M_{n_0}(M_{n_0}+M_\eta) n_1}{\delta} \Big)^t \cdot \exp\Big\{ -\frac{2 \delta^2(1-\delta) b V^2(n_1,t) n_1}{27 (M_{n_0}+M_\eta)^2 (1+\delta)^2} \Big\}\\
			&\leq 24\exp\Big\{ -\frac{\delta^2(1-\delta) b V^2(n_1,t) n_1}{27 (M_\eta+M_{n_0})^2 (1+\delta)^2} \Big\} .
		\end{align*}
		
		To conclude, when $n_1$ is large enough, we have
		\begin{align*}
			\eqref{eq:thm-risk-lower-all-depth-D-result} &\leq \exp\Big\{ -c_2 \cdot n_1 qV^2(n_1,t)/2 \Big\} + \exp \Big\{ - c_6\cdot n_1 q_2 V^2(n_1,t)/2\Big\}  \\
			&\hspace{0.2in} + 24\exp\Big\{ -\frac{\delta^2(1-\delta) b V^2(n_1,t) n_1}{27 (M_\eta+M_{n_0})^2 (1+\delta)^2} \Big\} + \exp \Big\{ -\frac{ \delta^2}{24\sigma^2 + 8 \delta (M_\eta+M_{n_0}) t_{n_1}} \cdot bV^2(n_0,t) \cdot n_1 \Big\}.
		\end{align*}
		Proved.
	\end{proof}

	In Theorem~\ref{thm:risk-lower-all-depth-D},
	we have shown that given the forest depth $\D \leq \D_{\max}$, we can establish
	empirical risk lower bounds for honest forests for {\em all}
	depth-$\D$ forests with high probability. With a tail probability
	decaying exponentially fast, we proceed to show that these risk lower
	bounds hold {\em uniformly}
	for any forest of any depth no larger than $\D_{\max}$ with high probability. That is, the risk lower bounds hold {\em uniformly} for any forest of any depth no larger than $\D_{\max}$ with high probability.
	
	\begin{proof}[Proof of the lower bound in Theorem~\ref{thm:forestriskbound}]
		In the proof, similar to that in the proof
		Theorem~\ref{thm:risk-lower-all-depth-D}, we write $n=n_0+n_1$ and
		introduce $L_1$ and $L_2$ to simplify the notation. With these
		notation, the uniform risk lower bound we aim to establish is $-L_1
		-L_2$.
		
		Applying the union bound, we have
		\begin{align*}
			&\mathbbm{1}( D_n^{(0)} \in \bar{\mathcal{B}}_n \cap A_{n_0}) \cdot \P\Bigg( \bigcup_{\D=0}^{\D_{\max}} \Big\{ \exists \newforest \in \mathbb{F}_\D:  \wt{R}_n(\newforest)< -L_1 -L_2 \Big\} \Big|D_n^{(0)} \Bigg)\\
			&\leq \sum_{\D=0}^{\D_{\max}} \mathbbm{1}( D_n^{(0)} \in \bar{\mathcal{B}}_n \cap A_{n_0}) \P\Big( \exists \newforest \in \mathbb{F}_\D:  \wt{R}_n(\newforest) < -L_1 -L_2 ,A_{n_1} \Big|D_n^{(0)} \Big)/\P(A_{n_1})+\P(A_{n_1}^\complement).
		\end{align*}
		With $t_{n_1}=\sqrt{4\sigma^2 \log n_1}$, $\lim_{n\rightarrow
			+\infty} \P(A_{n_1}^\complement)=0$. It remains to provide an
		upper bound for the first term in the above display. 
		
		We can decompose the first term in the above upper bound into
		the following two parts, 
		\begin{align}
			\nonumber    &\mathbbm{1}( D_n^{(0)} \in \bar{\mathcal{B}}_n \cap A_{n_0})
			\sum_{\D=0}^{\D_{\max}} \P\Big( \exists \newforest \in
			\mathbb{F}_\D:  \wt{R}_n(\newforest) < -L_1 -L_2 ,A_{n_1}
			\Big|D_n^{(0)} \Big)/\P(A_{n_1}) \\
			&= \mathbbm{1}( D_n^{(0)} \in \bar{\mathcal{B}}_n \cap A_{n_0}) \cdot
			\sum_{\D=0}^{\D_{\min}} \P\Big( \exists \newforest \in
			\mathbb{F}_\D:  \wt{R}_n(\newforest) < -L_1 -L_2 ,A_{n_1}
			\Big|D_n^{(0)} \Big)/\P(A_{n_1}) \label{eq:honest-forest-uniform-risk-lower-1}\\
			& \hspace{0.6cm}+ \mathbbm{1}( D_n^{(0)} \in \bar{\mathcal{B}}_n \cap A_{n_0})
			\cdot \sum_{\D=\D_{\min}+1}^{\D_{\max}} \P\Big( \exists
			\newforest \in \mathbb{F}_\D:  \wt{R}_n(\newforest) < -L_1
			-L_2 ,A_{n_1} \Big|D_n^{(0)} \Big)/\P(A_{n_1}). \label{eq:honest-forest-uniform-risk-lower-2}
		\end{align}
		In the following, we provide upper bounds
		for~\eqref{eq:honest-forest-uniform-risk-lower-1}
		and~\eqref{eq:honest-forest-uniform-risk-lower-2} separately. In
		our argument, we simplify the notation, and define 
		\[a_1=c_2 q/2,\  a_2=c_6 q_2/2,\
		a_3=\frac{\delta^2(1-\delta)}{27(1+\delta)^2},\
		g(t_{n_1})=M_1\cdot \frac{\delta^2}{24\sigma^2+8\delta
			(M_\eta+M_{n_0}) t_{n_1}}.\]
		
		To bound~\eqref{eq:honest-forest-uniform-risk-lower-1},
		applying Theorem~\ref{thm:risk-lower-all-depth-D}, 
		\begin{align*}
			\eqref{eq:honest-forest-uniform-risk-lower-1}	&\leq \sum_{\D=0}^{\D_{\min}} \Big[ \exp\Big\{ -c_2 n_1 q V^2(n_1,t)/2 \Big\} + \exp \Big\{ - c_6 n_1 q_2 V^2(n_1,t)/2\Big\} \\
			&\hspace{0.5in} + 24\exp\Big\{
			-\frac{\delta^2(1-\delta) b V^2(n_1,t) n_1}{27
				(M_\eta+M_{n_0})^2 (1+\delta)^2} \Big\}
			+ \exp \Big\{ -\frac{ \delta^2 \cdot b V^2(n_0,t) \cdot n_1 }{24\sigma^2 + 8 \delta (M_\eta+M_{n_0}) t_{n_1}} \Big\} \Big]\\
			&\leq (\D_{\min}+1) \Big(  \exp\{-a_1 t_{\min} \log t_{\min} \cdot \log n_1 \} + \exp\{-a_2 t_{\min} \log t_{\min} \cdot \log n_1 \} \\
			&\hspace{0.5cm}+ 24 \exp\{- a_3 \frac{(\log
				n_0)^2  t_{\min} \log t_{\min} \cdot \log
				n_1}{(M_\eta+M_{n_0})^2} \} +  \exp \big\{-
			g(t_{n_1}) (\log n_0)^2 t_{\min} \log t_{\min} \cdot \log n_0 \big\} \Big).
		\end{align*}
		With this upper bound and the choices $\D_{\min}$ and $t_{\min}$,
		after simple calculation, we can show
		that~\eqref{eq:honest-forest-uniform-risk-lower-1} decays to zero
		as $n \rightarrow \infty$.

		To bound~\eqref{eq:honest-forest-uniform-risk-lower-2}, we apply
		Theorem \ref{thm:risk-lower-all-depth-D} again and obtain that,
		when $n_1$ is large enough, 
		\begin{align*}
			\eqref{eq:honest-forest-uniform-risk-lower-2}
			&\leq \sum_{\D=\D_{\min}+1}^{\D_{\max}} \Bigg[ \exp\{-a_1 t\log t \cdot \log n_1\} +  \exp\{-a_2 t\log t \cdot \log n_1\} \\
			& \hspace{0.5cm} + 24 \exp\{-\frac{(\log n_0)^2 \cdot
				a_3 t\log t \cdot \log n_1}{(M_\eta+M_{n_0})^2}\}+  \exp \Big\{-\frac{M_1 \delta^2 (\log n_0)^2 \cdot t\log t \cdot \log n_0}{24\sigma^2 + 16 \delta \sigma (M_\eta+M_{n_0}) \sqrt{\log n_1} }  \Big\} \Bigg].
		\end{align*}

		With this upper bound, the result of
		Lemma~\ref{lem:sum-depth} implies that
		\eqref{eq:honest-forest-uniform-risk-lower-2} also converges
		to zero as $n \rightarrow \infty$.

		Finally, combining the bounds
		for~\eqref{eq:honest-forest-uniform-risk-lower-1},
		\eqref{eq:honest-forest-uniform-risk-lower-2}, and
		$\P(A_{n_1}^\complement)$, 
		we obtain the desired result.
	\end{proof}

	\subsection{Upper Bound for the Empirical Risk of Honest Forests(Proof of the Upper Bound in Theorem~\ref{thm:forestriskbound})}\label{sec:upper-risk}
	
	In this subsection, we establish risk upper bounds for honest forests.  The structure of this section is organized in this way: Lemma \ref{lem:risk-upper-bias1-cond-modified} provides a upper bound for the bias term $\sum_{i=n_0+1}^{n_0+n_1} (|Y_i-\eta_0(X_i)|^2 - |Y_i-\eta_\newforest(X_i)|^2)$, and Lemma \ref{lem:risk-upper-variance1} provides an empirical process result that will be useful in the derivation of the risk upper bound. Theorem \ref{col:risk-upper-one-vtilde} provides the risk lower bound for forests of dyadic trees at a given depth. Based on this result, Theorem \ref{thm:forestriskbound} further provides the risk upper bound that holds uniformly for all forests of any depth. 
	
	First, we derive the following upper bound for $|Y_i-\hat{\eta}_\newforest(X_i)|^2 - |Y_i-\eta_\newforest(X_i)|^2$ that appears in the decomposition \eqref{eq:decom-general} and it will be useful later in the analysis of  risk upper bound:
	{\scriptsize
		\begin{equation}
			\begin{aligned}
				&|Y_i-\hat{\eta}_\newforest(X_i)|^2 - |Y_i-\eta_\newforest(X_i)|^2\\
				&=-2(Y_i- \eta_0(X_i)) \Big[ \hat{\eta}_\newforest(X_i) - \eta_\newforest(X_i) \Big] - 2(\eta_0(X_i)- \eta_\newforest(X_i)) \cdot (\hat{\eta}_\newforest(X_i)- \eta_\newforest(X_i)) + (\hat{\eta}_\newforest(X_i)- \eta_\newforest(X_i))^2\\
				&\leq - 2(Y_i- \eta_0(X_i)) \Big[ \hat{\eta}_\newforest(X_i) - \eta_\newforest(X_i) \Big] + \gamma (\eta_0(X_i) - \eta_\newforest(X_i))^2 + (\frac{1}{\gamma}+1) \cdot (\hat{\eta}_\newforest(X_i)- \eta_\newforest(X_i))^2,
			\end{aligned}
			\label{eq:forest-risk-upper-bound-one-sample}
		\end{equation}
	}
	where the last inequality holds because for $\gamma>0$, we have $2ab\geq -(\gamma a^2 +\frac{1}{\gamma} b^2)$.
	Note that
	\[(\hat{\eta}_\newforest(X_i)- \eta_\newforest(X_i))^2=(\frac{1}{L} \sum_{l=1}^L (\hat{\eta}_l(X_i) - \eta_l(X_i)))^2\leq \frac{1}{L} \sum_{l=1}^L (\hat{\eta}_l(X_i) - \eta_l(X_i))^2,\]
	then we have
	\begin{align*}
		&\eqref{eq:forest-risk-upper-bound-one-sample} \leq -\frac{1}{L}\sum_{l=1}^L 2(Y_i-\eta_0(X_i))\cdot (\hat{\eta}_l(X_i)-\eta_l(X_i)) + \gamma(\eta_0(X_i)-\eta_\newforest(X_i))^2 + \frac{\gamma+1}{\gamma L}  \sum_{l=1}^L (\hat{\eta}_l (X_i)- \eta_l(X_i) )^2.
	\end{align*}
	
	Throughout this section, we assume that $M_1\leq n_1/n_0\leq M_2$ for some constants $M_1$ and $M_2$.
	The following lemma is an upper bound for the bias term $\sum_{i=n_0+1}^{n_0+n_1} (|Y_i-\eta_0|^2 - |Y_i-\eta_\newforest|^2)$ that is similar to remark \ref{re:risk-lower-bias1-cond-modified}.
	
	\begin{lemma}\label{lem:risk-upper-bias1-cond-modified}
		In the regression model \eqref{eq:regmodel}, assume that Conditions \ref{cond:boundedness}, \ref{cond:tail}, and \ref{cond:marginal} hold. In addition, assume that $M_\eta \geq \sigma$. $\newforest=\big\{ \T_l \big\}_{l=1}^L \in \mathbb{F}_\D$ is a depth-$\D$ forest. $A_{n_1}$ is as defined in \eqref{eq:errortruncation}. Then, for some constant $c_{0}\in(0,1)$ and any $q\geq 1$, we have
		\begin{equation}
			\begin{aligned}
				&\mathbb{P} \left( \frac{1}{n_1} \sum_{i=n_0+1}^{n_0+n_1} (|Y_i-\eta_0|^2 - |Y_i-\eta_\newforest|^2) < -(c_{0}+1) \|\eta_0-\eta_\newforest \|_X^2 - 2\sigma^2 c_0 qV^2(n_1,t) \Big| A_{n_1} \right)\\
				&\hspace{3cm}\leq  \exp \left\{ -c_{2}n_1 q  V^2(n_1,t)  \right\}.
			\end{aligned}
			\label{eq:risk-upper-bias1-cond-modified-vbar-result}
		\end{equation}
	\end{lemma}

	\begin{proof}
		Define $W_i= \frac{1}{2\sigma^2} \cdot \Big[ -(\eta_0(X_i)-\eta_\newforest(X_i))^2 + 2\epsilon_i (\eta_\newforest(X_i)-\eta_0(X_i)) \Big]$. Note that $\E W_i=-\frac{1}{2\sigma^2} \| \eta_0-\eta_\newforest \|_X^2$.
		
		Let $U_i=-W_i$. Since $W_i$ and $U_i$ share the same moment bounds, then from the moment bounds in the proof of Lemma \ref{lem:lowerbound-bias}, we have 
		\begin{align*}
			& \E \Big( |U_i|^k \Big| A_{n_1} \Big) = \E \Big( |W_i|^k \Big| A_{n_1} \Big) \leq k!\cdot (\frac{4 M_\eta^2}{\sigma^2})^{k-2} \cdot \frac{8 M_\eta^2}{\sigma^4} \cdot \| \eta_\newforest-\eta_0 \|_X^{2} / 2.
		\end{align*}	
		Let $K \coloneqq \max \big(\frac{1}{2\sigma^2} \| \eta_0-\eta_\newforest \|_X^2, q V^2(n_1,t) \big)$, then applying the same argument of conditional Bernstein's inequality as in the proof of Lemma \ref{lem:lowerbound-bias} with $R=\frac{4 M_\eta^2}{\sigma^2}$ and $q_i^2=\frac{8 M_\eta^2}{\sigma^4} \cdot \| \eta_0-\eta_\newforest \|_X^2$, we have
		\begin{align*}
			\eqref{eq:risk-upper-bias1-cond-modified-vbar-result} &\leq \P\Big( \sum_{i=n_0+1}^{n_0+n_1} (U_i- \E U_i) \geq c_0 n_1 \cdot \max \big(\frac{1}{2\sigma^2} \| \eta_0-\eta_\newforest \|_X^2, q V^2(n_1,t) \big)  \Big| A_{n_1} \Big)\\
			&\leq \exp\Big\{ -\frac{c_0^2 n_1^2 K^2}{c_0 n_1 K \cdot 8 M_\eta^2/\sigma^2 + 2n_1 \cdot 8 M_\eta^2 \| \eta_0- \eta_\newforest \|^2_X/\sigma^4} \Big\}\leq \exp\Big\{ -c_2 \cdot n_1 q V^2(n_1,t) \Big\},
		\end{align*}
		where $c_2 = \frac{c_0^2\sigma^2}{8 M_\eta^2 c_0 +32 M_\eta^2}>0$.
	\end{proof}

	Next, we show an empirical process result of $(1/\sqrt{n}) \sum_{i=n_0+1}^{n_0+n_1}
	\epsilon_i \cdot 2 (\eta(X_i) - \eta_{\T_l}(X_i))$, which is similar to Lemma \ref{lem:risk-lower-variance1}.
	
	\begin{lemma}\label{lem:risk-upper-variance1}
		In the same setting as in Lemma~\ref{lem:risk-lower-variance1}, for any $0<\delta\leq \frac{1}{2}$, $\alpha=b V^2(n_0,t)$, and any $\beta>0$, we have
		\begin{align}
			&\P \Big(  \exists \eta \in \F_l \setminus \mathcal{U}_l: \frac{1}{n_1} \sum_{i=n_0+1}^{n_0+n_1} \epsilon_i \cdot h_\eta(X_i) \leq   -\delta (\alpha+\beta)\Big| A_{n_1}  \Big)\label{eq:lem-risk-upper-variance1-result1}\\
			& \leq  N(\frac{\delta \beta}{3 t_{n_1} },\ \F_l \setminus \mathcal{U}_l,\  \| \cdot \|_{\infty}) \cdot \exp\Big\{ -\frac{3 \delta^2 \alpha n_1}{24\sigma^2 + 8\delta (M_\eta+M_{n_0}) t_{n_1} } \Big\}.\notag
		\end{align}
	\end{lemma}

	\begin{proof}
		Let $\mathcal{G}_r$ be an $L_\infty$ internal $r$-cover of $\F_l \setminus \mathcal{U}_l$. Then, for $\forall \eta \in \F_l \setminus \mathcal{U}_l$, $\exists f \in \F_l \setminus \mathcal{U}_l$, s.t. $\sup_{x} |\eta(x)-f(x)|<r$. Conditional
		on the event $A_{n_1}$, we have the following lower bound for $\frac{1}{n_1} \sum_{i=n_0+1}^{n_0 + n_1} \epsilon_i h_\eta(X_i)$:
		\begin{align*}
			&\frac{1}{n_1} \sum_{i=n_0+1}^{n_0 + n_1} \epsilon_i h_\eta(X_i)=\frac{1}{n_1} \sum_{i=n_0+1}^{n_0 + n_1} \epsilon_i h_f(X_i)+\frac{1}{n_1} \sum_{i=n_0+1}^{n_0 + n_1} \epsilon_i [h_\eta(X_i)-h_f(X_i)] \geq \frac{1}{n_1} \sum_{i=n_0+1}^{n_0 + n_1} \epsilon_i h_f(X_i)  - 2 t_{n_1} r.
		\end{align*}
		Now, we set $r=\frac{\delta \beta}{3t_{n_1}}$, and this ensures that $-2 t_{n_1} r + \delta\beta \geq 0$. As a result,
		\begin{align*}
			\eqref{eq:lem-risk-upper-variance1-result1} \leq N(\frac{\delta \beta}{3 t_{n_1} },\ \F_l \setminus \mathcal{U}_l,\  \| \cdot \|_{\infty}) \cdot \max_{f\in \mathcal{G}_r} \P \Big( \frac{1}{n_1} \sum_{i=n_0+1}^{n_0 + n_1} \epsilon_i \cdot h_f(X_i) \leq - \delta \alpha \Big| A_{n_1} \Big).
		\end{align*}
		
		For the next step, we aim to bound the probability $\P \big( \frac{1}{n_1} \sum_{i=n_0+1}^{n_0 + n_1} \epsilon_i \cdot h_f(X_i) \leq - \delta \alpha \big| A_{n_1} \big)$ for any $f \in \mathcal{G}_r$.
		Let $W_i \coloneqq 2\epsilon_i (f(X_i)-\eta_l(X_i))$ and $U_i \coloneqq -W_i$, then based on the definition of $\F_l
		\setminus \mathcal{U}_l$, for any $U_i$ with $f \in \F_l
		\setminus \mathcal{U}_l$,
		\begin{align*}
			&q^2 \coloneqq \frac{1}{n_1} \sum_{i=n_0+1}^{n_0 + n_1} \Var( U_i|A_{n_1} ) \leq \frac{1}{n_1} \sum_{i=n_0+1}^{n_0 + n_1} \E[W_i^2|A_{n_1} ] \leq 4\sigma^2 \| f-\eta_l \|_X^2\leq 4\sigma^2 b V^2(n_0,t)= 4 \sigma^2 \alpha.
		\end{align*}
		Note that the argument of conditional Bernstein's inequality in the proof of Lemma \ref{lem:risk-lower-variance1} also applies for $\frac{1}{n_1} \sum_{i=n_0+1}^{n_0+n_1} U_i$. Thus, we have
		\begin{align*}
			&\P \Big( \frac{1}{n_1} \sum_{i=n_0+1}^{n_0 + n_1} W_i \leq - \delta \alpha \Big| A_{n_1} \Big) = \P \Big( \frac{1}{n_1} \sum_{i=n_0+1}^{n_0 + n_1} U_i \geq  \delta \alpha \Big| A_{n_1} \Big) \leq \exp \Big\{ -\frac{3n_1\delta^2 \alpha}{24 \sigma^2 + 8 \delta\cdot t_{n_1} (M_\eta+M_{n_0})} \Big\}.
		\end{align*}
	\end{proof}
	
	Next, we present the following risk upper bound for forest of dyadic trees at a given depth.
	
	\begin{theorem}\label{col:risk-upper-one-vtilde}
		Under the same assumptions as those of Theorem \ref{thm:risk-lower-all-depth-D}, we set $ 1 \leq b=\Theta((\log n_0)^2)$. At any depth $0\leq \D \leq \D_{\max}$, when $n_1$ is large enough, for $0<c_0<1$, $c_5>1$, $0<\delta\leq \frac{1}{2}$, any $q\geq 1$, any $q_2\geq 1$, any $\gamma>0$, we have
		\begin{align}
			&\mathbbm{1}( D_n^{(0)} \in \bar{\mathcal{B}}_n \cap A_{n_0})\cdot \P\Big(\exists \newforest \in \mathbb{F}_{\D}:\wt{R}_n(\newforest)>(1 +c_0 + \gamma c_5) \| \eta_0-\eta_\newforest \|_X^2 +  (\delta+\frac{(1+\delta)(\gamma+1)}{\gamma}) b V^2(n_0,t)\notag\\
			&\hspace{1cm} + [b\frac{(\gamma+1)\delta}{\gamma} + 2\sigma^2 c_0 q + 2\sigma^2 \gamma(c_5-1)q_2] V^2(n_1,t) + \delta (\frac{1}{n_0}+\frac{\gamma+1}{\gamma n_1}), A_{n_1} \Big| D_n^{(0)} \Big)/ \P(A_{n_1})\label{eq:col:risk-upper-one-vtilde-final}\\
			&\leq \exp\Big\{ -c_2 \cdot n_1 q V^2(n_1,t)/2 \Big\} + \exp \Big\{ - c_6\cdot n_1 q_2 V^2(n_1,t)/2\Big\} + 24\exp\Big\{ -\frac{\delta^2(1-\delta) b V^2(n_1,t) n_1}{27 (M_\eta+M_{n_0})^2 (1+\delta)^2} \Big\} \notag \\
			&\hspace{0.2in} + \exp \Big\{ -\frac{ \delta^2}{24\sigma^2 + 8 \delta (M_\eta+M_{n_0}) t_{n_1}} \cdot b V^2(n_0,t) \cdot n_1 \Big\}\notag,
		\end{align}
		where $c_2$ and $c_6$ are specified as before.
	\end{theorem}
	
	\begin{proof}
		The proof is similar to Theorem \ref{thm:risk-lower-all-depth-D}. To simplify the notation, we write $n=n_0+n_1$, as in this case we split the full data into two
		subsets $D_n^{(0)}$ and $D_n^{(1)}$ to evaluate the empirical
		risk. Define 
		\[ U_1 \coloneqq (c_0 + 1) \| \eta_0-\eta_\newforest \|_X^2 + 2\sigma^2 c_0 q V^2(n_1,t), \]
		and 
		\begin{align*}
			U_2 &\coloneqq \gamma c_5 \| \eta_0-\eta_\newforest \|_X^2 + 2\sigma^2 \gamma (c_5-1) q_2 V^2(n_1,t) + \frac{\delta (\gamma+1)}{\gamma} (b V^2(n_1,t)+\frac{1}{n_1})\\
			&\hspace{2cm}+ \frac{(1+\delta)(\gamma+1)}{\gamma} b V^2(n_0,t) + \delta (b V^2(n_0,t)+\frac{1}{n_0}).
		\end{align*}
		Note that $U_1 + U_2$ is the risk upper bound we aim to show. 
		
		First, from the union bound, we have
		\begin{align*}
			&\mathbbm{1}( D_n^{(0)} \in \bar{\mathcal{B}}_n \cap A_{n_0})\cdot \P\Big( \exists \newforest \in \mathbb{F}_\D: \wt{R}_n(\newforest) > U_1 + U_2 ,A_{n_1} \Big| D_n^{(0)} \Big)/\P(A_{n_1})\\
			&\leq  \exp\{ c_f \cdot \D\cdot 2^\D \} \cdot \max_{\newforest \in \mathbb{F}_\D } \mathbbm{1}(D_n^{(0)}\in \bar{\mathcal{B}}_n \cap A_{n_0} )\cdot \P\Big(\wt{R}_n(\newforest) > U_1 + U_2 ,A_{n_1} \Big| D_n^{(0)} \Big)/\P(A_{n_1}).
		\end{align*}
		
		To establish the risk upper bound, we first bound the 
		probability $\P\Big(\wt{R}_n(\newforest) > U_1 +U_2 ,A_{n_1} \Big|
		D_n^{(0)} \Big)/\P( A_{n_1} )$ conditional on $D_n^{(0)}\in
		\bar{\mathcal{B}}_n$ and $A_{n_0}$ for any $\newforest = \{ \T_l \}_{l=1}^L$.
		From the decomposition of centered  risk \eqref{eq:decom-general} and the union bound, we have
		\begin{align}
			&\mathbbm{1}( D_n^{(0)} \in \bar{\mathcal{B}}_n \cap A_{n_0}) \P\Big(\wt{R}_n(\newforest)> U_1 + U_2 ,A_{n_1} \Big| D_n^{(0)} \Big)/\P(A_{n_1})\notag\\
			&\leq \mathbbm{1}( D_n^{(0)} \in \bar{\mathcal{B}}_n \cap A_{n_0}) \P\Big( \frac{1}{n_1} \sum_{i=n_0+1}^n (|Y_i-\eta_0(X_i)|^2 - |Y_i-\eta_\newforest(X_i)|^2) \notag\\
			&\hspace{9cm}< -U_1  ,A_{n_1} \Big| D_n^{(0)} \Big)/\P(A_{n_1}) \label{eq:risk-upper-one-prob1}\\
			&+ \mathbbm{1}( D_n^{(0)} \in \bar{\mathcal{B}}_n \cap A_{n_0}) \P\Big( \frac{1}{n_1} \sum_{i=n_0+1}^n (|Y_i-\eta_\newforest(X_i)|^2 - |Y_i-\hat{\eta}_\newforest(X_i)|^2) \notag\\
			&\hspace{9cm}< -U_2 , A_{n_1} \Big| D_n^{(0)} \Big)/\P(A_{n_1}).\label{eq:risk-upper-one-prob2}
		\end{align}
		For the first probability in the upper bound above, we can apply Lemma \ref{lem:risk-upper-bias1-cond-modified}, then it is upper bounded by $\exp\big\{ -c_2 \cdot n_1 q V^2(n_1,t) \big\}$, where $c_2 = \frac{c_0^2\sigma^2}{8 M_\eta^2c_0 +32 M_\eta^2}>0$.
		For the second probability \eqref{eq:risk-upper-one-prob2}, the inequality  \eqref{eq:forest-risk-upper-bound-one-sample} and the union bound leads to the following upper bound
		{\scriptsize
			\begin{align}
				&\mathbbm{1}( D_n^{(0)} \in \bar{\mathcal{B}}_n \cap A_{n_0}) \P\Big( \frac{1}{L} \sum_{l=1}^L \frac{1}{n_1} \sum_{i=n_0+1}^n 2\epsilon_i (\hat{\eta}_l(X_i)-\eta_l(X_i)) -  \frac{1}{n_1} \sum_{i=n_0+1}^n \gamma(\eta_0-\eta_\newforest)^2 - \frac{1}{L} \sum_{l=1}^L \frac{1}{n_1} \sum_{i=n_0+1}^n \frac{\gamma+1}{\gamma} (\hat{\eta}_l - \eta_l)^2  \notag\\
				&\hspace{4cm}< -U_2 , A_{n_1} \Big| D_n^{(0)} \Big)/\P(A_{n_1})\notag\\
				&\leq \mathbbm{1}( D_n^{(0)} \in \bar{\mathcal{B}}_n \cap A_{n_0}) \Bigg[ L\cdot \max_{1\leq l \leq L} \P \Big( \frac{1}{n_1} \sum_{i=n_0+1}^n  2\epsilon_i \cdot (\hat{\eta}_l(X_i)-\eta_l(X_i)) < - \delta(b V^2(n_0,t)+1/n_0) ,A_{n_1} \Big| D_n^{(0)} \Big)/\P(A_{n_1})\label{eq:col:risk-upper-one-vtilde-p1}\\
				&\hspace{0.1in}+ \P\Big( \frac{1}{n_1} \sum_{i=n_0+1}^n  \gamma(\eta_0(X_i)- \eta_\newforest(X_i))^2 >   \gamma c_5 \| \eta_0-\eta_\newforest \|_X^2  + 2\sigma^2 \gamma (c_5-1)q_2 V^2(n_1,t) ,A_{n_1} \Big| D_n^{(0)} \Big)/\P(A_{n_1})\label{eq:col:risk-upper-one-vtilde-p2}\\
				&\hspace{0.1in} + L \max_{1\leq l \leq L} \P\Big( \frac{1}{n_1} \sum_{i=n_0+1}^n \frac{\gamma+1}{\gamma}(\hat{\eta}_l(X_i)-\eta_l(X_i))^2 > \delta \frac{\gamma + 1}{\gamma}( b V^2(n_1,t)+\frac{1}{n_1})\notag\\
				&\hspace{7cm} + \frac{(1+\delta)(\gamma+1)}{\gamma}b V^2(n_0,t),A_{n_1} \Big| D_n^{(0)} \Big)/\P(A_{n_1})\Bigg]\label{eq:col:risk-upper-one-vtilde-p3}.
			\end{align}
		}
		Now, the above bound contains three parts, and we aim to bound each one of them following similar steps in Theorem \ref{thm:risk-lower-all-depth-D}: For the first term \eqref{eq:col:risk-upper-one-vtilde-p1}, we can apply Lemma \ref{lem:risk-upper-variance1} with $\alpha=b\cdot V^2(n_0,t)$ and $\beta=\frac{1}{n_0}$, and Lemma \ref{lem:covering} to bound the covering number. Thus, we have:
		\begin{align*}
			&\mathbbm{1}( D_n^{(0)} \in \bar{\mathcal{B}}_n \cap A_{n_0})\cdot \P \Big( \frac{1}{n_1} \sum_{i=n_0+1}^n  2(Y_i-\eta_0(X_i))\cdot (\hat{\eta}_l(X_i)-\eta_l(X_i)) < -\delta(b V^2(n_0,t)+1/n_0) \Big| A_{n_1} \Big)\\
			&\leq \Big( 1+\frac{3M_{n_0} t_{n_1} n_0}{\delta} \Big)^t \cdot \exp \Big\{ -\frac{3 \delta^2}{24\sigma^2+ 8 \delta (M_\eta+M_{n_0}) t_{n_1} } \cdot b V^2(n_0,t) \cdot n_1 \Big\}.
		\end{align*}
		
		For the second term \eqref{eq:col:risk-upper-one-vtilde-p2}, by applying Remark \ref{re:risk-lower-bias2-modified}, it is upper bounded by $\exp \big\{ - c_6 n_1 q_2 V^2(n_1,t)\big\}$,
		where the constants $c_5>1$, $q_2\geq 1$, and $c_6=\frac{(c_5-1)^2 \sigma^2}{4M_\eta^2(c_5+1)}>0$.
		
		For the third term \eqref{eq:col:risk-upper-one-vtilde-p3}, we can apply Lemma \ref{lem:risk-lower-variance2} with $c=\frac{2\gamma}{\gamma+1}$, $\alpha=\frac{\gamma+1}{\gamma} b V^2(n_1,t)$, and $\beta=\frac{\gamma+1}{\gamma n_1}$. Then, the target probability is upper bounded by $24 \big( 1 + \frac{20 M_{n_0} (M_\eta+M_{n_0}) n_1}{\delta} \big)^t \cdot \exp\big\{ -\frac{2 \delta^2(1-\delta) b V^2(n_1,t) n_1}{27 (M_\eta+M_{n_0})^2 (1+\delta)^2} \big\}$. The third part is finished.
		
		Now, combining all bounds in the above three parts and the bound for \eqref{eq:risk-upper-one-prob1}, we can show that $
		\eqref{eq:col:risk-upper-one-vtilde-final} \leq \eqref{eq:thm-risk-lower-all-depth-D-result-4parts}$.
		Then, with the same argument of showing that each of the four terms
		in~\eqref{eq:thm-risk-lower-all-depth-D-result-4parts} decays to
		zero exponentially fast in the proof of Theorem \ref{thm:risk-lower-all-depth-D}, we obtain the desired result.
	\end{proof}
	
	Next, we show that the risk lower bound shown in Theorem \ref{col:risk-upper-one-vtilde} holds uniformly, which corresponds to the upper bound in Theorem~\ref{thm:forestriskbound}.

	\begin{proof}[Proof of the risk upper bound in Theorem~\ref{thm:forestriskbound}]
		To simplify the notation, we write $n=n_0+n_1$, as in this case we split the full data into two
		subsets $D_n^{(0)}$ and $D_n^{(1)}$ to evaluate the empirical
		risk. $U_1$ and $U_2$ are defined as those in Theorem \ref{col:risk-upper-one-vtilde}. Note that $U_1 + U_2$ is the risk upper bound we aim to show. 
		
		Applying the union bound, we have
		\begin{align*}
			&\mathbbm{1}( D_n^{(0)} \in \bar{\mathcal{B}}_n \cap A_{n_0}) \cdot \P\Bigg( \bigcup_{\D=0}^{\D_{\max}} \Big\{ \exists \newforest \in \mathbb{F}_\D:  \wt{R}_n(\newforest)> U_1 + U_2 \Big\} \Big|D_n^{(0)} \Bigg)\\
			&\leq \sum_{\D=0}^{\D_{\max}} \mathbbm{1}( D_n^{(0)} \in \bar{\mathcal{B}}_n \cap A_{n_0}) \cdot \P\Big( \exists \newforest \in \mathbb{F}_\D:  \wt{R}_n(\newforest) > U_1 + U_2 ,A_{n_1} \Big|D_n^{(0)} \Big)/\P(A_{n_1})+\P(A_{n_1}^\complement).
		\end{align*}
		We have shown that $\lim_{n_1 \rightarrow +\infty} \P(A_{n_1}^\complement) = 0$ from Lemma \ref{lemma:truncation}. Then we aim to show that the limit of the above summation in the bound is $0$ as well.It remains to show that the first summation in the bound decays to zero as well.
		
		With Theorem~\ref{col:risk-upper-one-vtilde}, applying the same argument used in the proof of the uniform risk lower bound, the summation decays to zero as $n \rightarrow +\infty$. This finished the proof. 
	\end{proof}

	\subsection{Oracle Inequality for Honest Forests(Proof of Theorem~\ref{main:thm:oracle-forest})}\label{sec:oracle-forest}
	
	In this subsection, we provide the proof of Theorem~\ref{main:thm:oracle-forest}. Our proof depends on the uniform risk lower and upper bounds for honest forests. In Theorem~\ref{main:thm:oracle-forest}, we consider forests with dyadic trees.
	
	First, we introduce several notation. At any depth $0\leq \D \leq \D_{\max}$, we use  $\mathbb{F}_\D^\prime$ to denote the collection of forests of depth at most $\D$ constructed from dyadic trees. We introduce the superscript prime to distinguish $\mathbb{F}_\D^\prime$ from the notation $\mathbb{F}_\D$, which denotes the collection of forests of depth exactly $\D$. Recall that at depth
	$\D$, the forest structure that minimizes the empirical risk is
	\[ \wh{\newforest}_\D = \argmin_{\newforest \in \mathbb{F}_\D^\prime} \wt{R}_n
	(\newforest) = \argmin_{\newforest \in \mathbb{F}_\D^\prime} \frac{1}{n_1} \sum_{i=n_0+1}^{n_0+n_1} \Big[ |Y_i-\hat{\eta}_\newforest(X_i)|^2 - |Y_i-\eta_0(X_i)|^2\Big], \]
	where $\hat{\eta}_\newforest = \frac{1}{L} \sum_{l=1}^L \hat{\eta}_l$ and $\hat{\eta}_l$ is the tree estimator supported by $\T_l$ with conditional means on leaf nodes estimated based on $D_n^\0$ through empirical risk minimization. With the forest topology $\wh{\newforest}_\D$ learned from the data, our depth-$\D$ forest estimator for the regression function is $\hat{\eta}_\D \coloneqq \hat{\eta}_{\wh{\newforest}_\D}$, where the regression function supported by $\wh{\newforest}_\D$ is further estimated by averaging the tree estimators obtained based on $D_n^\0$. To characterize the bias, we consider the depth-$\D$ approximation 
	\[\newforest^\star_\D = \argmin_{\newforest \in \mathbb{F}_\D^\prime} \| \eta_0 - \eta_\newforest \|_X^2,\]
	where $\eta_\newforest=\frac{1}{L}\sum_{l=1}^L \eta_l$ and
	$\eta_l=\eta_{\T_l}$ is the best approximation to $\eta_0$ under the KL divergence supported by the tree $\T_l$. With $\wh{\newforest}_\D$ and $\newforest^\star_\D$ defined above, the following observation will be useful later in the derivation of oracle inequalities. As $\wh{\newforest}_\D$ minimizes the empirical risk, we always have
	\[\wt{R}_n(\wh{\newforest}_\D) \leq \wt{R}_n(\newforest^\star_\D). \]
	
	To simplify the notation, we introduce the following the variance terms
	{\small
		\begin{align*}
			&\bar{V}_1:= (\delta+\frac{1+\delta}{\gamma}) b V^2(n_0,2^\D) + [b\frac{\delta}{\gamma} + 2\sigma^2 c_0 q + 2\sigma^2 \gamma(c_5-1)q_2] V^2(n_1,2^\D) + \delta(\frac{1}{n_0}+\frac{1}{\gamma n_1}),
		\end{align*}
	}
	and
	{\small 
		\begin{align*}
			\bar{V}_2:= (\delta+\frac{(1+\delta)(\gamma+1)}{\gamma}) b V^2(n_0,2^\D) + [b\frac{(\gamma+1)\delta}{\gamma} + 2\sigma^2 c_0 q + 2\sigma^2 \gamma(c_5-1) q_2] V^2(n_1,2^\D) + \delta (\frac{1}{n_0}+\frac{\gamma+1}{\gamma n_1}).
		\end{align*}
	}
	These are the variance-related terms in the risk lower bound and risk upper bound shown in Theorem \ref{thm:forestriskbound}.

	To show the oracle inequalities presented in Theorem~\ref{main:thm:oracle-forest}, we first show an intermediate result which can be viewed as the oracle-type inequality for the ``estimator" $\eta_{\wh{\newforest}_\D}$. $\eta_{\wh{\newforest}_\D}$ is defined as the forest approximation to $\eta_0$ of the form~\eqref{eq:forestapprox} supported by $\wh{\newforest}_\D$. Note that the difference between $\hat{\eta}_\D$ and $\eta_{\wh{\newforest}_\D}$ lies mainly in whether the regression function supported by $\wh{\newforest}_\D$ is estimated from the data or not. $\eta_{\wh{\newforest}_\D}$ is not accessible in practice, as only the forest topology $\wh{\newforest}_\D$ is learned from the data, while the regression function is defined as the average of best approximations to $\eta_0$ supported by trees in $\wh{\newforest}_\D$. In contrast, to construct $\hat{\eta}_\D$, the regression function is estimated as the average of tree estimators that minimizes the CART risk on $D_n^{(0)}$.
	
	\begin{lemma}\label{thm:oracle-forest-app}
		Under the same assumptions as those for Theorem~\ref{thm:risk-lower-all-depth-D}, at any forest depth $\D \leq \D_{\max}$, $\wh{\newforest}_\D$ and $\newforest^\star_\D$ are as defined above. For $0<c_0<1$, $c_5>1$, $0<\delta\leq \frac{1}{2}$, $b=\Theta((\log n_0)^2 )$, any $q\geq 1$, any $q_2 \geq 1$, and any $\gamma>0$ that satisfy $1-c_0-\gamma c_5>0$, we have
		\[ \lim_{n \rightarrow +\infty} \P\Big( \bigcap_{\D=0}^{\D_{\max}} \Big \{ D_n: \| \eta_{\wh{\newforest}_\D} - \eta_0 \|_X^2 \leq \frac{1+c_0+\gamma c_5}{1-c_0-\gamma c_5} \cdot \| \eta_{\newforest^\star_\D} - \eta_0 \|_X^2 + \bar{s}_n(\D) \Big\} \Big) =1, \]
		where 
		\begin{align*}
			&\bar{s}_n(\D):= \frac{\bar{V}_1+\bar{V}_2}{1-c_0-\gamma c_5} = \frac{\delta}{1-c_0-\gamma c_5}\cdot (\frac{2}{n_0} + \frac{\gamma+2}{\gamma n_1}) + \frac{\big[ 2\delta + (1+\delta)(\gamma+2)/\gamma \big]bV^2(n_0,2^\D)}{1-c_0-\gamma c_5} \\
			&\hspace{6cm} +  \frac{\big[ b(\gamma+2)\delta/ \gamma +4\sigma^2 c_0 q + 4 \sigma^2 \gamma(c_5-1)q_2 \big]V^2(n_1,2^\D)}{1-c_0-\gamma c_5}.
		\end{align*}
	\end{lemma}
	
	\begin{proof}
		We define the following three events:
		\begin{eqnarray*}
			A_{0,\D} &=& \Big\{ D_n: \| \eta_0 - \eta_{\wh{\newforest}_\D} \|^2_X > \frac{1+c_0+\gamma c_5}{1-c_0-\gamma c_5} \cdot \| \eta_0 - \eta_{\newforest^\star_\D} \|^2_X + \bar{s}_n(\D)  \Big\},\\ 
			A_{1,\D}&=& \Big \{ D_n: \wt{R}_n(\wh{\newforest}_\D) <  (1-c_0-\gamma c_5) \| \eta_0 - \eta_{\wh{\newforest}_\D} \|^2_X -\bar{V}_1 \Big \}, \\
			A_{2,\D}&=& \Big \{D_n:
			\wt{R}_n(\newforest^\star_\D) >  (1+c_0+\gamma c_5) \| \eta_0 - \eta_{\newforest^\star_\D} \|^2_X + \bar{V}_2 \Big \}.
		\end{eqnarray*}
		Our target is to show $\lim_{n \rightarrow +\infty}
		\P(\cup_{\D=0}^{\D_{\max}}A_{0, \D})
		=0$. To do so, we first show that $A_{0, \D} \subset A_{1,\D} \cup
		A_{2, \D}$. Then, based on the properties of the empirical risk
		established before, we show $\lim_{n \rightarrow +\infty}
		\P\big (\cup_{\D=0}^{\D_{\max}} \big(A_{1,\D} \cup
		A_{2, \D} \big) \big)
		=0$.
		
		We show $A_{0, \D} \subset A_{1,\D} \cup
		A_{2, \D}$ by contradiction. If this does not hold, then $\exists \omega$, s.t. $\omega \in A_{0,\D}$, $\omega \in (A_{1,\D} \cup A_{2,\D})^\complement$ . Then, this implies that
		\[\wt{R}_n(\wh{\newforest}_\D)(\omega) \geq  (1-c_0-\gamma c_5) \| \eta_0 - \eta_{\wh{\newforest}_\D} \|^2_X(\omega) -\bar{V}_1,\]
		\[\wt{R}_n(\newforest^\star_\D)(\omega) \leq  (1+c_0+\gamma c_5) \| \eta_0 - \eta_{\newforest^\star_\D} \|^2_X + \bar{V}_2,\]
		and
		\[(1-c_0-\gamma c_5) \| \eta_0 - \eta_{\wh{\newforest}_\D} \|^2_X(\omega) -\bar{V}_1 > (1+c_0+\gamma c_5) \| \eta_0 - \eta_{\newforest^\star_\D} \|^2_X + \bar{V}_2,\]
		hold, then we have $\wt{R}_n(\wh{\newforest}_\D)(\omega) > \wt{R}_n(\newforest^\star_\D)(\omega)$, which contradicts with $\wt{R}_n(\wh{\newforest}_\D) \leq \wt{R}_n(\newforest^\star_\D)$. As a result, we have $A_{0, \D} \subset A_{1,\D} \cup
		A_{2, \D}$. 
		
		Now applying the tower property, 
		\begin{align*}
			&\P\Big( \| \eta_{\wh{\newforest}_\D} - \eta_0 \|^2_X  >
			\frac{1+c_0+\gamma c_5}{1-c_0-\gamma c_5} \cdot \| \eta_{\newforest^\star_\D} - \eta_0
			\|^2_X +  \bar{s}_n(\D) \text{ for some } \D \leq \D_{\max} \Big)\\
			&=\E \Big[ \P\Big( \| \eta_{\wh{\newforest}_\D} - \eta_0 \|^2_X  >
			\frac{1+c_0+\gamma c_5}{1-c_0-\gamma c_5} \cdot \| \eta_{\newforest^\star_\D} - \eta_0
			\|^2_X +  \bar{s}_n(\D) \text{ for some } \D \leq \D_{\max}  \Big| D_n^{(0)} \Big) \Big]\\
			&\leq \E \bigg[ \mathbbm{1}( D_n^{(0)} \in \bar{\mathcal{B}}_n \cap A_{n_0}) \cdot \P\Big(  \bigcup_{\D=0}^{\D_{\max}}
			A_{0, \D} \Big| D_n^{(0)} \Big) \bigg] + \P(\bar{\mathcal{B}}_n^\complement) +\P(A_{n_0}^\complement).
		\end{align*}
		In Lemma \ref{lem:mle-concentration2}, we have shown that
		$\lim_{n_0 \rightarrow \infty} \P(\bar{\mathcal{B}}_n^\complement) =0$. Also, we have shown that $\lim_{n_0 \rightarrow \infty} \P(A_{n_0}^\complement) =0$. For the first
		term, based on the fact that $A_{0, \D} \subset A_{1,\D} \cup A_{2, \D}$, we
		obtain,
		\begin{align*}
			\nonumber
			& \E \bigg[ \mathbbm{1}( D_n^{(0)} \in \bar{\mathcal{B}}_n \cap A_{n_0}) \cdot \P\Big(
			\bigcup_{\D=0}^{\D_{\max}}
			A_{0, \D}  \Big| D_n^{(0)}
			\Big) \bigg]\\
			&  \leq
			\E \Big[ \mathbbm{1}( D_n^{(0)} \in \bar{\mathcal{B}}_n \cap A_{n_0}) \cdot \P\Big( \bigcup_{\D=0}^{\D_{\max}}
			A_{1, \D} \Big| D_n^\0 \Big)
			\Big] +
			\E \Big[ \mathbbm{1}( D_n^{(0)} \in \bar{\mathcal{B}}_n \cap A_{n_0}) \cdot \P\Big( \bigcup_{\D=0}^{\D_{\max}}
			A_{2, \D} \Big | D_n^\0 \Big)
			\Big].
		\end{align*}
		
		It suffices to bound two terms above on the right hand side.
		
		To bound the first term, we employ the lower bound for the
		empirical risk provided by Theorem~\ref{thm:forestriskbound}. At any depth $\D$,  
		$\wh{\newforest}_\D$ is a forest of depth no larger than
		$\D$. This implies that 
		\begin{align*}
			\P\Big(A_{1, \D} \Big | D_n^{\0} \Big)& =\P\Big( \wt{R}_n(\wh{\newforest}_\D) <  (1-c_0-\gamma c_5) \|
			\eta_{\wh{\newforest}_\D} - \eta_0 \|^2_X  - \bar{V}_1  \Big | D_n^\0  \Big)\\
			& \leq
			\P \Big( \exists\ \newforest' \mbox{ of depth } \D' \leq \D:
			\wt{R}_n(\newforest') < (1-c_0-\gamma c_5) \| \eta_0 - \eta_{\newforest'} \|_X^2  -\bar{V}_1 \Big| D_n^{(0)}  \Big).
		\end{align*}
		Note that $V^2(n,2^{\D})$ in the definition of $\bar{V}_1$ is an increasing function in $\D$. For any
		forest $\newforest'$ of depth $\D' \leq \D$, $V^2(n,2^{\D'}) \leq
		V^2(n,2^{\D})$. Therefore,
		\begin{align*}
			&\mathbbm{1}( D_n^{(0)} \in \bar{\mathcal{B}}_n \cap A_{n_0})
			\P\Big( \wt{R}_n(\wh{\newforest}_\D) <  (1-c_0-\gamma c_5) \|
			\eta_{\wh{\newforest}_\D} - \eta_0 \|^2_X  - \bar{V}_1  \text{ for
				some } \D \leq \D_{\max} \Big | D_n^\0  \Big)\\
			&\leq
			\mathbbm{1}( D_n^{(0)} \in \bar{\mathcal{B}}_n \cap A_{n_0}) \P \Big(
			\bigcup_{\D=0}^{\D_{\max}} \Big \{ \exists\ \newforest'
			\mbox{ of depth } \D' \leq \D:
			\wt{R}_n(\newforest') < (1-c_0-\gamma c_5) \| \eta_0 - \eta_{\newforest'} \|_X^2  - \bar{V}_1  \Big \} \Big| D_n^{(0)}  \Big).
		\end{align*}
		In Theorem~\ref{thm:forestriskbound}, we have established a lower bound
		holding 
		{\em simultaneously} for all forests with depth no more than
		$\D_{\max}$. Consequently, the quantity in the above display 
		converges to 0 in probability. Applying the dominated convergence
		theorem, we conclude that $	\E \Big[ \mathbbm{1}( D_n^{(0)} \in \bar{\mathcal{B}}_n \cap A_{n_0}) \cdot \P\Big(
		\bigcup_{\D=0}^{\D_{\max}}A_{1, \D} \Big| D_n^\0 \Big) \Big] \rightarrow 0$. 
		
		Similarly, we can show that the second term converges to 0 using the upper
		bound of the empirical risk.
		
		Therefore, $\P( \cup_{\D=0}^{\D_{\max}}A_{0, \D}) \rightarrow 0$ as $n \rightarrow \infty$. This
		finishes the proof.
	\end{proof}

	Next, we provide the proof of Theorem~\ref{main:thm:oracle-forest}.

	\begin{proof}[Proof of Theorem~\ref{main:thm:oracle-forest}]
		Based on the tower property, we calculate the probability that the oracle inequality does not hold as 
		\begin{align*}
			& \P\Big( \bigcup_{\D=0}^{\D_{\max}} \Big \{ \| \hat{\eta}_\D - \eta_0 \|_X^2 > (1+k) \frac{1+c_0+\gamma c_5}{1-c_0-\gamma c_5} \cdot \| \eta_{\newforest^\star_\D} - \eta_0 \|_X^2 + \bar{r}_n(\D) \Big\} \Big)\\
			& = \E  \Bigg[\P\Big( \bigcup_{\D=0}^{\D_{\max}} \Big \{ \| \eta_0 - \hat{\eta}_\D \|^2_X > (1+k) \frac{1+c_0+\gamma c_5}{1-c_0-\gamma c_5} \cdot \| \eta_{\newforest^\star_\D} - \eta_0 \|_X^2 + \bar{r}_n(\D) \Big\} \Big| D_n^{(0)}\Big) \Bigg]\\
			& \leq  \E  \Bigg[\mathbbm{1}( D_n^{(0)} \in \bar{\mathcal{B}}_n \cap A_{n_0}) \cdot \P\Big( \bigcup_{\D=0}^{\D_{\max}} \Big \{ \| \eta_0 - \hat{\eta}_\D \|^2_X > (1+k) \frac{1+c_0+\gamma c_5}{1-c_0-\gamma c_5}  \| \eta_{\newforest^\star_\D} - \eta_0 \|_X^2 + \bar{r}_n(\D) \Big\} \Big| D_n^{(0)}\Big) \Bigg]\\
			&\hspace{1cm}+ \P(\bar{\mathcal{B}}_n^{\complement}) +\P(A_{n_0}^\complement).
		\end{align*}
		In Lemma \ref{lem:mle-concentration2}, we have shown that
		$\lim_{n_0 \rightarrow \infty} \P(\bar{\mathcal{B}}_n^\complement) =0$. Also, we have shown that $\lim_{n_0 \rightarrow \infty} \P(A_{n_0}^\complement) =0$. Then, it suffices to bound the first term on the right hand side of the last inequality.
		
		For any forest $\newforest=\{\T_l\}_{l=1}^L$ of depth at most $\D$, with the inequality between the arithmetic mean and the geometric mean, for any $k >0$, 
		\begin{align*}
			|\eta_0(x)-\hat{\eta}_\newforest(x)|^2 &=  |\eta_0(x)-\eta_\newforest(x)|^2  +2(\eta_0(x)- \eta_\newforest(x)) (\hat{\eta}_\newforest(x)- \eta_\newforest(x)) + |\hat{\eta}_\newforest(x)- \eta_\newforest(x)|^2\\
			&\leq  (1+k) \cdot |\eta_0(x)- \eta_\newforest(x)|^2 + (\frac{1}{k}+1) |\hat{\eta}_\newforest(x)- \eta_\newforest(x)|^2,
		\end{align*}
		For the term $ |\hat{\eta}_\newforest(x)- \eta_\newforest(x)|^2$, as
		$\hat{\eta}_\newforest(x)$ is an average of tree estimators, 
		\begin{align*}
			&|\hat{\eta}_\newforest(x)-
			\eta_\newforest(x)|^2=\Big(\frac{1}{L} \sum_{l=1}^L
			|\hat{\eta}_l (x)- \eta_l(x)| \Big)^2\leq \frac{1}{L} \sum_{l=1}^L |\hat{\eta}_l(x) - \eta_l(x)|^2,
		\end{align*}
		Thus, when $\| \hat{\eta}_l - \eta_l\|_X^2 < b V(n_0, 2^\D)$, we have
		\begin{align*}
			& \| \eta_0 - \hat{\eta}_\newforest \|_X^2 \leq (1+k) \|\eta_0 - \eta_\newforest \|_X^2  + (\frac{1}{k}+1) \cdot b V^2(n_0, 2^\D).
		\end{align*}
		As $\wh{\newforest}_\D$ is also a depth-$\D$ forest, when
		$D_n^{(0)} \in
		\bar{\mathcal{B}}_n \cap A_{n_0}$, 
		\begin{align*}
			& \| \eta_0 - \hat{\eta}_{\wh{\newforest}_\D} \|_X^2 \leq (1+k) \|\eta_0 - \eta_{\wh{\newforest}_\D}\|_X^2  + (\frac{1}{k}+1) \cdot bV^2(n_0, 2^\D).
		\end{align*}
		With this observation,
		\begin{align*}
			&\mathbbm{1}( D_n^{(0)} \in \bar{\mathcal{B}}_n \cap A_{n_0}) \cdot  \P\Big( \bigcup_{\D=0}^{\D_{\max}} \Big \{ \| \eta_0 - \hat{\eta}_\D \|^2_X > (1+k)\Big[\frac{1+c_0+\gamma c_5}{1-c_0-\gamma c_5} \cdot \| \eta_0 - \eta_{\newforest^\star_\D} \|^2_X + \frac{\bar{V}_1+\bar{V}_2}{1-c_0-\gamma c_5} \Big]\\
			& \hspace{4cm}+ (1+\frac{1}{k})b V^2(n_0, 2^\D) \Big\} \Big| D_n^{(0)}\Big)\\
			&\leq \mathbbm{1}( D_n^{(0)} \in \bar{\mathcal{B}}_n \cap A_{n_0}) \cdot \P\Big( \bigcup_{\D=0}^{\D_{\max}} \Big \{ \| \eta_0 - \eta_{\wh{\newforest}_\D} \|^2_X > \frac{1+c_0+\gamma c_5}{1-c_0-\gamma c_5} \cdot \| \eta_0 - \eta_{\newforest^\star_\D} \|^2_X + \frac{\bar{V}_1+\bar{V}_2}{1-c_0-\gamma c_5} \Big\} \Big| D_n^{(0)}\Big).
		\end{align*}
		We have shown in the proof of Lemma~\ref{thm:oracle-forest-app} that the expectation of the right hand side of the inequality decays to zero as $n \rightarrow +\infty$. This finishes the proof. 
	\end{proof}

	\section{Pruning of Honest Forests(Proof of Theorem~\ref{main:thm:forest-pruning-thm1})}\label{sec:forestpruning}
	
	In this section, we provide the proof of the forest pruning result  presented in Section~\ref{sec:pruning}.
	
	Recall that in the empirical risk bounds, we have shown that the variance associated with the risk for a forest of depth $\D$ is approximately at the order  $V^2(n,2^\D) = \frac{ (t_{\min}\vee 2^\D) \log (t_{\min}\vee 2^\D)}{n/ \log n}$, which roughly matches that of the dyadic trees.
	Under the same Condition \ref{cond:complexity}, we then formulate the pruning of honest forests as solving the following
	regularized empirical risk minimization problem:
	\[ \wh{\newforest}^\ast :=  \argmin_{ \substack{ \newforest \ \text{is of depth} \ \D, \\ 0\leq \D \leq \D_{\max} } } \Big\{ n_1 \wt{R}_n(\newforest) + \alpha \cdot \D\cdot 2^{\D} \Big\}. \]
	As a result, we can achieve a
	cost-complexity pruning by learning the forest topology $\wh{\newforest}^\ast$
	that fits to data, while being protected from overfitting because of the
	penalty term $\alpha \cdot \D  \cdot 2^{ \D}$. $\alpha$ is an important tuning
	parameter in this problem, and the choice of $\alpha$ critically
	influences the effectiveness of pruning. We discuss this choice when
	presenting the theoretical results on pruning. For the remaining part of the
	this section, we denote the depth of $\wh{\newforest}^\ast$ as $\wh{\D}^\ast$.

	As pruning is a reflection of the bias-variance tradeoff, the
	theoretical analysis of the pruning procedure relies on the approximation bias
	for the true regression function. To flexibly characterize the
	approximation error, we introduce the following condition for forests.
	
	\begin{conditionp}{Forest Approximation}
		\label{cond:approx-forest}
		For any depth $\D$ large enough, one can always find a depth-$\D$ forest $\newforest$, such that $\| \eta_0 - \eta_\newforest \|_X \leq c_{\text{appr}} \cdot 2^{-r \D}$, where $r >0$ and $c_{\text{appr}}>0$. $r$ and $c_\text{appr}$  may grow slowly with $n$. In particular, we assume $\log c_{\text{appr}} = O(\log \log n)$ and $r\leq \log\log n$.
	\end{conditionp}

	We first study the forest depth after pruning and show that the depth
	$\wh{\D}^\ast$ cannot be too deep. If the true regression function can
	be approximated by forest-supported ones at the rate exactly matching
	$2^{-r \D}$, then the ``optimal'' bias-variance tradeoff is expected
	to occur at depth
	\[\D^\star := \lfloor \log_2 (c_{\text{appr}}^2 \cdot n/ \log n)^{1/(2r+1 )} \rfloor. \]
	We may assume that $\tech{\frac{1}{2r+1} \geq  \frac{1}{10}}$, making $\D_{\min} \leq \D^\star$. \tech{When this does not hold, we can always modify the definition of $\D_{\min}$, choosing an exponent smaller than $\frac{1}{2r+1}$ instead of $\frac{1}{10}$.} We also introduce the forest topology that can best approximate $\eta_0$
	with respect to the integrated squared error loss at this depth $\D^\star$,
	\[\newforest^\star = \argmin_{\newforest \text{ is of depth} \ \D^\star } \| \eta_0 - \eta_\newforest \|_X^2. \]

	For the first step, we present a result similar to Lemma \ref{lem:tree-pruning-lem1} but in the forest pruning setting, which shows that $\wh{\D}^\ast$ cannot be too deep.
	
	\begin{lemma}\label{lem:forest-pruning-lem1}
		In the regression problem~\eqref{eq:regmodel} of moderately high dimension, assume that
		Conditions~\ref{cond:boundedness},  \ref{cond:tail},
	 \ref{cond:marginal}, \ref{cond:complexity}, and \ref{cond:approx-forest} hold. $A_{n_0}$, $A_{n_1}$, $t_{n_0}$, and $t_{n_1}$ are as defined in~\eqref{eq:errortruncation}. We also assume that $M_\eta \geq \max(\sigma,1)$, $M_{n_0} \geq \max(\sigma,1)$, and $M_{\eta} + 2t_{n_0} \leq M_{n_0}=\Theta(\sqrt{\log n})$.  In the honest forest method, we consider forests of dyadic trees. When the tuning parameter $\alpha$ satisfies $ \alpha = \Theta( (\log n)^3)$, for some integer $\xi_n = O(1)$, we have 
		\[ \lim_{n \rightarrow +\infty} \mathbbm{1}( D_n^{(0)} \in \bar{\mathcal{B}}_n \cap A_{n_0}) \cdot \P\big\{ \wh{\D}^\ast > \D^\star + \xi_n \big| D_n^{(0)} \big\} = 0. \]
	\end{lemma}

	\begin{proof}
		Let variance terms $\bar{V}_1(\D)$ and $\bar{V}_2(\D)$ be defined as those in section \ref{sec:oracle-forest}. Define the events that risk upper and lower bounds are satisfied for $\newforest^\star$ and $\wh{\newforest}^\ast$, respectively:
		\[A_1 := \big\{ \wt{R}_n(\newforest^\star) \leq (1+c_0+\gamma c_5) \cdot \| \eta_0-\eta_{\newforest^\star} \|_X^2 + V_2(\D^\star) \big\}, \]
		\[ A_2 := \big\{ \wt{R}_n(\wh{\newforest}^\ast) \geq (1-c_0 -\gamma c_5) \cdot \| \eta_0-\eta_{ \wh{\newforest}^\ast } \|_X^2 - V_1(\wh{\D}^\ast) \big\}, \]
		where $c_0$, $\gamma$, and $c_5$ are the same constants as those in Theorem \ref{thm:forestriskbound}. Provided the empirical risk bounds that hold uniformly for {\em all} forest topologies of depth smaller than $\D_{\max}$, we expect that $\lim_{n \rightarrow \infty} \P( A_1 \cap A_2) \rightarrow 1$. Our proof strategy is to show that the event $A_1 \cap A_2$ implies that $\wh{\D}^\ast$ cannot be too deep.
		
		Note that we have 
		{\small
			\begin{align*}
				A_1 \cap A_2 &\subseteq \big\{ n_1 (1-c_0-\gamma c_5) \cdot \| \eta_0-\eta_{\wh{\newforest}^\ast} \|_X^2 - n_1 \bar{V}_1(\wh{\D}^\ast) + \alpha \wh{\D}^{\ast} 2^{ \wh{\D}^\ast } \\
				&\hspace{0.5in} \leq n_1 (1+c_0+\gamma c_5) \cdot \| \eta_0-\eta_{\newforest^\star} \|_X^2 + n_1 \bar{V}_2(\D^\star) + \alpha \D^\star 2^{\D^\star} \big\}\\
				&\subseteq \big\{ \alpha \wh{\D}^\ast 2^{\wh{\D}^\ast} - n_1 \bar{V}_1(\wh{\D}^\ast) \leq n_1 (1+c_0+\gamma c_5) c_{\text{appr}}^2 2^{-2r \D^\star} + n_1 \bar{V}_2(\D^\star) + \alpha \D^\star 2^{\D^\star} \big\},
			\end{align*}
		}
		where the first inclusion follows from the definition of $A_1$ and $A_2$, and the fact that $n_1 \cdot \wt{R}_n(\wh{\newforest}^\ast) + \alpha \cdot \wh{\D}^\ast \cdot 2^{\wh{\D}^\ast} \leq n_1 \cdot \wt{R}_n(\newforest^\star) + \alpha \cdot \D^\star \cdot 2^{ \D^\star}$. The second inclusion follows from the fact that $\| \eta_0 - \eta_{\newforest^\star} \|_X^2 \leq c_{\text{appr}}^2 \cdot 2^{-2r \D^\star}$ based on the condition \ref{cond:approx-forest}.
		Next, we further upper bound the term $n_1 (1+c_0+\gamma c_5) c_{\text{appr}}^2 2^{-2r \D^\star}$. Note that from the definition of $\D^\star$,
		\[ 2^{(\D^\star + 1)} \geq 2^{ \log_2(n \cdot c_{\text{appr}}^2/ \log n)^{1/(2r+1)}} = (c_{\text{appr}}^2 \cdot n/ \log n)^{\frac{1}{2r+1}}, \]
		then 
		\begin{align*}
			2^{-2r \D^\star} &\leq 2^{-2r \big[\log_2(n \cdot c_{\text{appr}}^2/ \log n)^{1/(2r+1)} -1 \big] } = 2^{2r} \cdot c_{\text{appr}}^{-\frac{4r}{2r+1}} \cdot (n/ \log n)^{-\frac{2r}{2r+1}}\\
			&\leq  2^{2r} \cdot c_{\text{appr}}^{-\frac{4r}{2r+1}} \cdot c_{\text{appr}}^{-\frac{2}{2r+1}} \cdot \frac{\log n}{n} \cdot 2^{(\D^\star + 1)} = 2^{2r} \cdot c_{\text{appr}}^{-2} \cdot \frac{\log n}{n} \cdot 2^{(\D^\star + 1)}.
		\end{align*}
		Since $\D^\star$ is of the order $\frac{\log n}{2r+\tau_1+\tau_2}$, for some constant $c_9>0$ and $0<c_{\text{bias}}=c_9 \cdot (2r+1) \cdot 2^{2r}$, the following holds when $n$ is large enough
		\[n_1 (1+c_0+\gamma c_5) c_{\text{appr}}^2 \cdot 2^{-2r \D^\star} \leq c_{\text{bias}} \cdot \D^\star \cdot 2^{\D^\star}.\]
		Applying this upper bound for $n_1 (1+c_0+\gamma c_5) c_{\text{appr}}^2 \cdot 2^{-2r \D^\star}$, further we have 
		\[A_1 \cap A_2 \subseteq \big\{ \alpha \wh{\D}^\ast 2^{\wh{\D}^\ast} - n_1 \bar{V}_1(\wh{\D}^\ast) \leq c_{\text{bias}} \cdot \D^\star \cdot 2^{\D^\star} + n_1 \bar{V}_2(\D^\star) + \alpha \D^\star 2^{\D^\star} \big\}. \]
		For the simplicity of notation, we denote the event $\big\{ \alpha \wh{\D}^\ast 2^{\wh{\D}^\ast} - n_1 \bar{V}_1(\wh{\D}^\ast) \leq c_{\text{bias}} \cdot \D^\star \cdot 2^{\D^\star} + n_1 \bar{V}_2(\D^\star) + \alpha \D^\star 2^{\D^\star} \big\}$ by $A$. Then from set operation, we have the following
		\begin{align*}
			& A_1 \cap A_2 \subseteq \big\{ \wh{\D}^\ast \geq \D_{\min}, A \big\} \cup \big\{ \wh{\D}^\ast < \D_{\min}, A \big\},
		\end{align*}
		here $\big\{ \wh{\D}^\ast \geq \D_{\min}, A \big\}=\big\{ \wh{\D}^\ast \geq \D_{\min} \big\} \cap A$. Then, we aim to show that  $A =\big\{ \wh{\D}^\ast
		\geq \D_{\min}, A \big\} \cup \big\{ \wh{\D}^\ast < \D_{\min},
		A \big\}$ implies that $\wh{\D}^\ast$ cannot be too deep. 
		
		First, we focus on the event $\big\{ \wh{\D}^\ast \geq \D_{\min}, A \big\}$. From the definition of $V^2$, when $\D \geq \D_{\min}$, we have $V^2(n,2^\D) =\frac{\log n}{n} \cdot \D 2^\D \cdot \log 2$.
		Note that $b=(\log n_0)^2$, and $n_1/n_0 \leq M_0$ for constant $M_0$. Then for any $\D$,
		\begin{align*}
			n_1 \bar{V}_1(\D) &\leq  (\delta+\frac{1+\delta}{\gamma}) b M_0 \log n_0 \cdot \D 2^{\D} + [b\frac{\delta}{\gamma} + 2\sigma^2 c_0 q + 2\sigma^2 \gamma(c_5-1)q_2] \log n_1 \cdot \D 2^{\D} + M_0 \delta + \frac{\delta}{\gamma}\\
			& = \D 2^{\D} \cdot B_1 +  M_0 \delta + \frac{\delta}{\gamma},
		\end{align*}
		where $B_1 := M_0 (\delta+\frac{1+\delta}{\gamma}) \cdot b \log n_0 + [b\frac{\delta}{\gamma} + 2\sigma^2 c_0 q + 2\sigma^2 \gamma(c_5-1)q_2] \log n_1$. Similarly, 
		\begin{align*}
			n_1 \bar{V}_2(\D) &\leq \D 2^{\D} \cdot B_2 +  M_0 \delta + \frac{\delta(1+\gamma)}{\gamma},
		\end{align*}
		where $B_2 :=  M_0 (\delta+\frac{(1+\delta)(1+\gamma)}{\gamma}) \cdot b \log n_0 + [b\frac{\delta(1+\gamma)}{\gamma} + 2\sigma^2 c_0 q + 2\sigma^2 \gamma (c_5-1) q_2] \log n_1$. With these two upper bounds and the selection of $\alpha = 2 M_0 (\delta+\frac{1+\delta}{\gamma}) \cdot b \log n_0 +  [b\frac{\delta}{\gamma} + 2\sigma^2 c_0 q + 2\sigma^2 \gamma(c_5-1)q_2] \log n_1$ at the order of $(\log n)^3$, we have
		\begin{align*}
			\big\{ \wh{\D}^\ast \geq \D_{\min}, A \big\} &\subseteq \Big\{  \wh{\D}^\ast \geq \D_{\min}, \wh{\D}^\ast 2^{\wh{\D}^\ast } \cdot [\alpha -B_1] - \delta(M_0 + \frac{1}{\gamma}) \\
			&\hspace{2cm} \leq \D^\star 2^{\D^\star } \cdot [\alpha+c_{\text{\bias}} + B_2 ] + (M_0+\frac{1+\gamma}{\gamma})\delta  \Big\}\\
			& = \Big\{  \wh{\D}^\ast \geq \D_{\min}, \wh{\D}^\ast 2^{\wh{\D}^\ast } \leq \frac{\alpha+c_{\text{\bias}} + B_2}{\alpha -B_1} \cdot (\D^\star)^{\tau_0} 2^{\D^\star } + \frac{\delta(2M_0 + (\gamma+2)/\gamma)}{\alpha - B_1}  \Big\}.
		\end{align*}
		Then we pick $k:=\frac{\alpha+c_{\text\bias} + B_2}{\alpha -B_1} =O(1)$. Let $f(\D):= \D \cdot 2^{ \D}$.  When $n$ is large enough, we then have
		\begin{align*}
			\big\{ \wh{\D}^\ast \geq \D_{\min}, A \big\} &\subseteq  \{ \wh{\D}^\ast \geq \D_{\min}, f(\wh{\D}^\ast) \leq k \cdot f(\D^\star) + \frac{\delta(2M_0 + (\gamma+2)/\gamma)}{\alpha - B_1}   \} \\
			&\subseteq \{ \wh{\D}^\ast \geq \D_{\min}, f(\wh{\D}^\ast) \leq (k+1) \cdot f(\D^\star) \}.
		\end{align*}
		Pick $a_n = \lceil \log_2(k+1) \rceil =O(1)$. Next, we show that
		\[ \{ \wh{\D}^\ast \geq \D_{\min}, f(\wh{\D}^\ast) \leq (k+1) \cdot f(\D^\star) \} \subseteq \{ \wh{\D}^\ast \geq \D_{\min}, \wh{\D}^\ast \leq \D^\star + a_n\}\]
		by contradiction. Suppose that $\wh{\D}^\ast > \D^\star + a_n$ holds, then $\wh{\D}^\ast - \D^\star \geq a_n+1$, and 
		\begin{align*}
			\frac{f( \wh{\D}^\ast )}{f(\D^\star)} &= \Big( \frac{\wh{\D}^\ast}{\D^\star} \Big) \cdot 2^{(\wh{\D}^\ast- \D^\star)} \geq 2^{(\wh{\D}^\ast - \D^\star)} \geq 2^{(a_n+1)}.
		\end{align*}
		Note that $a_n \geq \log_2(k+1)$, then $2^{(a_n+1)}> 2^{a_n}\geq k+1$. As a result, $f(\wh{\D}^\ast) > (k+1) \cdot f(\D^\star)$, and this leads to a contradiction. As a result, when $n$ is large enough, we have
		\begin{align*}
			\big\{ \wh{\D}^\ast \geq \D_{\min}, A \big\} & \subseteq \{ \wh{\D}^\ast \geq \D_{\min}, f(\wh{\D}^\ast) \leq (k+1) \cdot f(\D^\star) \}\\
			& \subseteq \{ \wh{\D}^\ast \geq \D_{\min}, \wh{\D}^\ast \leq \D^\star + a_n\}.
		\end{align*}
		
		Second, we focus on the event $\big\{ \wh{\D}^\ast < \D_{\min}, A \big\}$. As we have carefully \tech{chosen $\D_{\min}$ such that
			$\D_{\min} < \D^\star$} , it is easy to see that $\big\{ \wh{\D}^\ast < \D_{\min}, A
		\big\} \subset \big\{ \wh{\D}^\ast < \D^\star\}$.
		
		Combining the above two cases, we pick $\xi_n=\Big\lceil \log_2(k+1) \Big\rceil = O(1)$. Then we have 
		\begin{align*}
			A_1 \cap A_2 & \subseteq \big\{ \wh{\D}^\ast \geq \D_{\min}, A \big\} \cup \big\{ \wh{\D}^\ast < \D_{\min}, A \big\} \\
			&\subseteq \Big\{ \wh{\D}^\ast \geq \D_{\min}, \wh{\D}^\ast \leq  \D^\star + \xi_n \Big\} \cup \Big\{ \wh{\D}^\ast < \D_{\min}, \wh{\D}^\ast \leq  \D^\star + \xi_n \Big\}\\
			&= \Big\{ \wh{\D}^\ast \leq  \D^\star + \xi_n \Big\}.
		\end{align*}
		Finally, when $n \rightarrow +\infty$, 
		\begin{align*}
			&\mathbbm{1}( D_n^{(0)} \in \bar{\mathcal{B}}_n \cap A_{n_0}) \cdot \P\big\{ \wh{\D}^\ast > \D^\star + \xi_n \big| D_n^{(0)} \big\}\\
			&\leq \mathbbm{1}( D_n^{(0)} \in \bar{\mathcal{B}}_n \cap A_{n_0}) \P \big\{ A_1^\complement \big| D_n^{(0)} \big\} + \mathbbm{1}( D_n^{(0)} \in \bar{\mathcal{B}}_n \cap A_{n_0}) \P \big\{ A_2^\complement \big| D_n^{(0)} \big\} \rightarrow 0,
		\end{align*}
		where the limit follows from risk uniform lower bound and uniform upper bound provided in Theorem~\ref{thm:forestriskbound}.
	\end{proof}
	
	Next, we present a similar result to Lemma \ref{lem:tree-pruning-lem2} in the forest pruning setting. Among forests of appropriate depth, we introduce the following subset as a collection of forests that cannot approximate the true regression function well: 
	\[\mathcal{C}^\prime_f = \Big\{ \text{forest } \newforest: \text{depth of } \newforest \leq \D^\star + \xi_n, \text{ and } \| \eta_0 - \eta_\newforest \|_X \geq L_n \cdot c_{\text{appr}}^{1/(2r+1)} (n/ \log n)^{-r/(2r+1)}  \Big\},\]
	where $L_n$ increases at most as polynomials of $\log n$. Our next step is to
	show that, after pruning the forest, it is very unlikely to obtain a solution
	$\wh{\newforest}^\ast \in \mathcal{C}^\prime_f$.
	
	\begin{lemma}\label{lem:forest-pruning-lem2}
		Under the same assumptions as those in Lemma \ref{lem:forest-pruning-lem1}. $\mathcal{C}^\prime_f$ is defined as above. Then, we have 
		\begin{align*}
			\lim_{n \rightarrow +\infty} \mathbbm{1}( D_n^{(0)} \in \bar{\mathcal{B}}_n \cap A_{n_0}) \cdot \P\big\{ \wh{\newforest}^\ast \in \mathcal{C}^\prime_f \big| D_n^{(0)} \big\} = 0.
		\end{align*} 
	\end{lemma}
	
	\begin{proof}
		Define events that uniform risk lower and upper bounds for forests are satisfied respectively:
		\[A_1 = \bigcap_{\D=0}^{\D_{\max}} \big\{ \forall \newforest \in \mathbb{F}_\D: \wt{R}_n(\newforest) \geq (1-c_0-\gamma c_5) \| \eta_0 - \eta_\newforest \|_X^2 - \bar{V}_1(\D) \big\}, \]
		\[ A_2 = \bigcap_{\D=0}^{\D_{\max}} \big\{ \forall \newforest \in \mathbb{F}_\D: \wt{R}_n(\newforest) \leq (1+c_0+\gamma c_5) \| \eta_0 - \eta_\newforest \|_X^2 + \bar{V}_2(\D) \big\}, \]
		where $\bar{V}_1(\D)$ and $\bar{V}_2(\D)$ are defined as in Lemma \ref{lem:forest-pruning-lem1}. We expect the event $A_1 \cap A_2$ to occur with probability tending to one. In terms of forest pruning, if a forest topology $\T$ has a regularized empirical risk larger than that associated with $\newforest^\star$, then this forest can {\em not} be the
		solution to the optimization problem in forest pruning. With $\D(\newforest)$
		denoting the depth of a forest $\newforest$, we can rewrite this observation as 
		\begin{align*}
			A \coloneqq \Big\{ \forall \newforest \in \mathcal{C}^\prime_f, n_1 \wt{R}_n(\newforest)+\alpha \D(\newforest) 2^{\D(\newforest)} > n_1 \wt{R}_n(\newforest^\star) + \alpha \D^\star 2^{\D^\star} \Big\}
			\subset \big\{ \wh{\newforest}^\ast \notin \mathcal{C}^\prime_f \big\}. 
		\end{align*}
		Therefore, it suffices to show $A_1 \cap A_2 \subset A$.
		
		For any dataset $D_n \in A_1 \cap A_2$, the lower bound stated in the event $A_1$ implies that, for any $\newforest \in \mathcal{C}^\prime_f$, 
		\begin{align}
			& n_1 \wt{R}_n(\newforest)+\alpha \D(\newforest) 2^{\D(\newforest)}\notag\\
			&\geq n_1 (1-c_0-\gamma c_5) \| \eta_0 - \eta_\newforest \|_X^2 - n_1 \bar{V}_1(\D(\newforest)) + \alpha \D(\newforest) 2^{\D(\newforest)}\notag\\
			&\geq n_1 (1-c_0-\gamma c_5) \cdot L_n^2 \cdot c_{\text{appr}}^{\frac{2}{2r+1}} \cdot (n/ \log n)^{-\frac{2r}{2r+1}} - n_1 \bar{V}_1(\D^\star + \xi_n),\label{eq:lem-forest-pruning-lem2-bound1}
		\end{align}
		where the last inequality is obtained based on the assumptions that for any $\newforest \in
		\mathcal{C}^\prime_f$, $\eta_\newforest$ is bounded away from $\eta_0$ and the tree depth is no larger than $\D^\star + \xi_n$. The upper bound specified by the event $A_2$ implies that 
		\begin{align}
			& n_1 \wt{R}_n(\newforest^\star) + \alpha \D^\star 2^{\D^\star}\notag \\
			&\leq n_1 (1+c_0+\gamma c_5) \| \eta_0 - \eta_{\newforest^\star} \|_X^2 + n_1 \bar{V}_2(\D^\star) + \alpha \D^\star 2^{\D^\star}. \label{eq:lem-forest-pruning-lem2-bound2}
		\end{align}
		To show  $A_1 \cap A_2 \subset A$, it is sufficient to show that we can choose a sequence $\{L_n\}_{n \geq 1}$, that increases at most as polynomials of $\log n$, such that $\eqref{eq:lem-forest-pruning-lem2-bound1} \geq \eqref{eq:lem-forest-pruning-lem2-bound2}$.
		
		We estimate the order of each term in~\eqref{eq:lem-forest-pruning-lem2-bound1}
		and~\eqref{eq:lem-forest-pruning-lem2-bound2} as follows.
		
		\begin{enumerate}
			\item From the proof of Lemma \ref{lem:forest-pruning-lem1}, when $n$ is large enough, we have
			\begin{align*}
				&n_1 (1+c_0+\gamma c_5) \| \eta_0 - \eta_{\newforest^\star} \|_X^2 \leq c_{\text{bias}} \cdot \D^\star \cdot 2^{\D^\star}\\
				&\lesssim (2r+1) 2^{2r} \Big( \frac{\log n}{2r+1} \Big) \cdot \Big( \frac{c_{\text{appr}}^2 \cdot n}{\log n} \Big)^{1/(2r+1)}\\
				&\lesssim c_{\text{appr}}^{\frac{2}{2r+1}} \cdot n^{\frac{1}{2r+1}} \cdot (\log n)^{2\log 2+1 - \frac{1}{2r+1}},
			\end{align*}
			
			\item Since $\alpha$ is at the same order as $(\log n)^3$, the term $\alpha \D^\star 2^{\D^\star}$ is at most at the order of 
			\[c_{\text{appr}}^{\frac{2}{2r+1}} \cdot n^{\frac{1}{2r+1}} \cdot (\log n)^{1 + 3 - \frac{1}{2r+1}}. \]
			
			\item Consider the term $n_1 \bar{V}_2(\D^\star)$. From the proof of Lemma \ref{lem:forest-pruning-lem1}, we have
			\[ n_1 \bar{V}_2(\D^\star) \leq  \D^\star 2^{\D^\star} \cdot B_2 + (M_0 + \frac{1+\gamma}{\gamma})\delta,\]
			where $B_2$ is the same as in Lemma \ref{lem:forest-pruning-lem1}, and $B_2$ is at the same order as $(\log n)^3$. Then the upper bound for $n_1 V_2(\D^\star)$ above is at most at the order of
			\[ c_{\text{appr}}^{\frac{2}{2r+1}} \cdot n^{\frac{1}{2r+1}} \cdot (\log n)^{1 + 3 - \frac{1}{2r+1}}. \]
			
			\item Similarly from the proof of Lemma \ref{lem:forest-pruning-lem1}, we have
			\[ n_1 \bar{V}_1(\D^\star+\xi_n) \leq  (\D^\star+\xi_n) 2^{(\D^\star+\xi_n)} \cdot B_1 + (M_0 + \frac{1}{\gamma})\delta,\]
			where $B_1$ is the same as in Lemma \ref{lem:forest-pruning-lem1}, and $B_1$ is at the same order as $(\log n)^3$. Notice that $\xi_n = O(1)$, then the bound for $n_1 \bar{V}_1(\D^\star+\xi_n)$ is at the same order as 
			\[ c_{\text{appr}}^{\frac{2}{2r+1}} \cdot n^{\frac{1}{2r+1}} \cdot (\log n)^{1 + 3 - \frac{1}{2r+1}}. \]
		\end{enumerate}
		
		Therefore, if we choose the sequence $\{L_n\}_{n \geq 1}$ that increases at least as fast as $(\log n)^{\frac{3}{2}}$, then $\eqref{eq:lem-forest-pruning-lem2-bound1} \geq \eqref{eq:lem-forest-pruning-lem2-bound2}$.
		
		From the selection of $L_n$ above, we now have when $n$ is large enough, 
		\[ A_1 \cap A_2 \subseteq \Big\{ \forall \newforest \in \mathcal{C}^\prime_f, n_1 \wt{R}_n(\newforest)+\alpha \D(\newforest) 2^{\D(\newforest)} > n_1 \wt{R}_n(\newforest^\star) + \alpha \D^\star 2^{\D^\star} \Big\}. \]
		Finally, with such a sequence of $\{M_n \}_{n \geq 1}$, when $n$ is large enough, 
		\begin{align*}
			&\mathbbm{1}( D_n^{(0)} \in \bar{\mathcal{B}}_n \cap A_{n_0}) \cdot \P\big\{ \wh{\newforest}^\ast \in \mathcal{C}^\prime_f \big| D_n^{(0)} \big\}\\
			&\leq \mathbbm{1}( D_n^{(0)} \in \bar{\mathcal{B}}_n \cap A_{n_0}) \P\Big\{ \exists \newforest \in \mathcal{C}^\prime_f,\text{ s.t. } n_1 \wt{R}_n(\newforest) + \alpha \D(\newforest) 2^{\D(\newforest)} \leq n_1 \wt{R}_n(\newforest^\star) + \alpha \D^\star 2^{\D^\star} \Big| D_n^{(0)}\Big\}\\
			&\leq \mathbbm{1}( D_n^{(0)} \in \bar{\mathcal{B}}_n \cap A_{n_0}) \P\big\{ A_1^\complement \cup A_2^\complement \big| D_n^{(0)} \big\}\\
			&\leq \mathbbm{1}( D_n^{(0)} \in \bar{\mathcal{B}}_n \cap A_{n_0}) \P\big\{ A_1^\complement  \big| D_n^{(0)} \big\} + \mathbbm{1}( D_n^{(0)} \in \bar{\mathcal{B}}_n \cap A_{n_0}) \P\big\{  A_2^\complement \big| D_n^{(0)} \big\} \rightarrow 0,
		\end{align*}
		where the limit follows from forest uniform risk lower and upper bounds provided in Theorem~\ref{thm:forestriskbound}.
	\end{proof}

	Combining Lemma~\ref{lem:forest-pruning-lem1} and Lemma~\ref{lem:forest-pruning-lem2}, we can provide the proof of Theorem~\ref{main:thm:forest-pruning-thm1}.

	\begin{proof}[Proof of Theorem~\ref{main:thm:forest-pruning-thm1}]
		From the definition of $\mathcal{C}_f$ and $\mathcal{C}^\prime_f$, we have
		\[ \big\{ \wh{\newforest}^\ast \in \mathcal{C}_f  \big\} \subseteq \big\{ \wh{\newforest}^\ast \in \mathcal{C}^\prime_f  \big\} \cup \big\{ \wh{\D}^\ast > \D^\star + \xi_n \big\}. \]
		As a result, we have
		\begin{align*}
			& \mathbbm{1}( D_n^{(0)} \in \bar{\mathcal{B}}_n\cap A_{n_0}) \cdot \P\big\{ \wh{\newforest}^\ast\in \mathcal{C}_f \big| D_n^{(0)} \big\} \\
			& \leq \mathbbm{1}( D_n^{(0)} \in \bar{\mathcal{B}}_n \cap A_{n_0}) \cdot \P\big\{ \wh{\newforest}^\ast \in \mathcal{C}^\prime_f \big| D_n^{(0)} \big\} + \mathbbm{1}( D_n^{(0)} \in \bar{\mathcal{B}}_n \cap A_{n_0}) \cdot \P\big\{ \wh{\D}^\ast > \D^\star + \xi_n \big| D_n^{(0)} \big\}.
		\end{align*}
		From Lemma \ref{lem:forest-pruning-lem1} and Lemma \ref{lem:forest-pruning-lem2}, the limit of the above upper bound is $0$.
		
		Then, based on tower property, dominated convergence theorem, and Lemma \ref{lem:mle-concentration2} we have 
		\[ \lim_{n \rightarrow + \infty }  \P\big\{ \wh{\newforest}^\ast \in \mathcal{C}_f  \big\} = 0. \]
	\end{proof}

	Finally, we present a simple example when the true regression function $\eta_0$ lies in the isotropic H\"{o}lder space $\mathcal{C}^\beta (\Omega, L)$ with $0<\beta \leq 1$, i.e. $\eta_0 \in \big\{ f:\mathbb{R}^d \rightarrow \mathbb{R}; |f(x)-f(y)|\leq L\cdot \| x-y \|_2^\beta \big\}$.
	
	\begin{theorem}\label{thm:forest-pruning-thm2}
		In the regression problem~\eqref{eq:regmodel}, assume that
		Conditions~\ref{cond:boundedness}, ~\ref{cond:tail}, \ref{cond:complexity}, and \ref{cond:marginal} hold. $t_{n_0}$, $A_{n_1}$, and $A_{n_0}$ are defined in \eqref{eq:errortruncation}. In addition, we assume that $M_\eta\geq\max(\sigma,1)$, $M_{n_0}\geq \max(\sigma,1)$, and $\Theta(\log n)=M_{n_0} \geq M_\eta + 2t_{n_0} $.   Assume that $\eta_0$ lies in the isotropic H\"{o}lder space $\mathcal{C}^\beta (\Omega, L)$ with $0<\beta \leq 1$, i.e. $\eta_0 \in \big\{ f:\mathbb{R}^d \rightarrow \mathbb{R}; |f(x)-f(y)|\leq L\cdot \| x-y \|_2^\beta \big\}$. Then for parameter $\alpha$ at the same order as $(\log n)^3$, and some sequence $L_n$ as polynomial of $\log n$, we have 
		\[ \lim_{n \rightarrow +\infty} \mathbbm{1}( D_n^{(0)} \in \bar{\mathcal{B}}_n \cap A_{n_0}) \cdot \P\big\{ \wh{\newforest}^\ast \in \{ \newforest: \| \eta_0 - \eta_\newforest \|_X \geq L_n \cdot (2dL)^{ \frac{d}{2\beta + d} } \cdot (n/ \log n)^{- \frac{\beta}{2\beta+d}  } \} \big| D_n^{(0)} \big\} = 0.  \]
		Consequently, we have
		\[ \lim_{n \rightarrow +\infty} \P\bigg\{ \wh{\newforest}^\ast \in \big\{ \newforest: \| \eta_0 - \eta_\newforest \|_X \geq L_n \cdot (2dL)^{ \frac{d}{2\beta + d} } \cdot (n/ \log n)^{-\frac{\beta}{2\beta+d} } \big\}  \bigg\} = 0.  \]
	\end{theorem}

	\begin{proof}
		For this result, we verify the approximation condition, and thus we can apply Theorem~\ref{main:thm:forest-pruning-thm1} directly. To verify the approximation condition for forest, notice that tree already approximates well when $\eta_0$ lies in $\mathcal{C}^\beta (\Omega, L)$ with $0<\beta \leq 1$. As a result, from the proof of Theorem \ref{thm:tree-pruning-thm2}, the condition \ref{cond:approx-forest} is satisfied with $c_{\text{appr}}= 2dL$, and $r=\frac{\beta}{d}$. 

        Thus, from tower property, dominated convergence theorem, and Lemma \ref{lem:mle-concentration2}, we have
		\[ \lim_{n \rightarrow +\infty} \P\bigg\{ \wh{\newforest}^\ast \in \big\{ \newforest: \| \eta_0 - \eta_\newforest \|_X \geq L_n \cdot (2dL)^{ \frac{d}{2\beta + d} } \cdot (n/ \log n)^{-\frac{\beta}{2\beta+d} } \big\}  \bigg\} = 0.  \]
	\end{proof}
	
	\begin{remark}\label{re:forest-pruning-re}
		The results of Theorem~\ref{thm:forest-pruning-thm2} obviously hold when the dimension $d$ is fixed. This shows Example~\ref{eg:Hspace} in the main text. 
		
		To show the result of Example~\ref{eg:variablesreen} in the main text, when verifying Condition~\ref{cond:approx-forest}, it suffices to only consider the effective dimension $d_0$ when applying Theorem~\ref{thm:forest-pruning-thm2}. Suppose that $S \subseteq \{1,\ldots, d \}$ is the set of effective dimensions, and $|S| = d_0$.  Let $x_S \in \mathbb{R}^{d_0}$ denote the sub-vector of $x$ corresponding to the coordinates in $S$. By only making splits using the variables in $S$, we can construct a dyadic tree of depth $\D$, such that $\| \eta_0-\eta_\T  \|_X \leq 2d_0 L \cdot 2^{-\beta\D/d_0}$. The forest is expected to achieve the same approximation rate. This shows Example~\ref{eg:variablesreen}. 
	\end{remark}

	\section{Auxiliary Lemmas}\label{app:auxiliary}
	In this section, we introduce several technical lemmas.
	
	First, we present the following lemma that bounds the covering number of the class of piecewise constant functions supported by a tree topology with respect to the sup-norm.
	\begin{lemma}\label{lem:covering}
		Given a tree topology $\T=\big\{  \Omega_j  \big\}_{j=1}^t$, let $\F_\T$ be the function class consisting of piecewise constant functions bounded by $M_{n_0}=\Theta(\sqrt{\log n_0})$ and supported by the tree $\T$. Then, we have:
		\[  N\Big(\epsilon,\ \F_\T,\ \| \cdot \|_\infty \Big)\leq \Big( 1+\frac{ M_{n_0} }{\epsilon} \Big)^t.\]
	\end{lemma}
	
	\begin{proof}
		Any $h\in \F_\T$ is a piecewise-constant function supported by $\T$ and bounded by $M_{n_0}$. We can write the function $h$ as $h=\sum_{j=1}^t a_j \cdot \mathbbm{1}_{\Omega_j}$, where $a_j$'s are some constants and $|a_j|\leq M_{n_0}$, for all $j$.
		
		Note that given the tree topology $\T$, there is a one-to-one correspondence between $h\in \F_\T$ and the $t$-dimensional vector $a\coloneqq (a_1,a_2,\cdots,a_t)\in \mathbb{R}^t$. For any $ h_a$, $h_b\in \F_\T$, where $h_a=\sum_{j=1}^t a_j \cdot \mathbbm{1}_{\Omega_j}$ and $h_b=\sum_{j=1}^t b_j \cdot \mathbbm{1}_{\Omega_j}$,
		\begin{align*}
			\|h_a-h_b\|_{\infty} = \sup_{x\in \Omega} |\sum_{j=1}^t (a_j-b_j)\cdot \mathbbm{1}_{\Omega_j}(x)| = \max_{1\leq j \leq t} |a_j-b_j| = \|a-b\|_{\infty},
		\end{align*}
		where $\| \cdot \|_\infty$ on the right hand side of the equation is the sup-norm on the vector space $\mathbb{R}^t$. Therefore, with $V_{M_{n_0}}=\big\{ u\in \mathbb{R}^t: |u_i|\leq M_{n_0},\ \forall 1\leq i \leq t \big\}$, 
		$
		N\Big(\epsilon,\ V_{M_{n_0}},\ \| \cdot \|_\infty \Big) = N\Big(\epsilon,\ \F_\T,\ \| \cdot \|_\infty \Big).
		$.

		It remains to bound the entropy $ N\Big(\epsilon,\ V_{M_{n_0}},\ \| \cdot \|_\infty \Big)$. For each dimension $i$, we can use $\lceil \frac{2M_{n_0}}{2\epsilon} \rceil \leq \frac{M_{n_0}}{\epsilon}+1$ intervals of length $2\epsilon$ to cover $[-M_{n_0},M_{n_0}]$. With $t$ dimensions in total, 
		\[ N\Big(\epsilon,\ V_{M_{n_0}},\ \| \cdot \|_\infty \Big) \leq \Big( 1+\frac{M_{n_0}}{\epsilon} \Big)^t. \]
		This finished the proof. 
	\end{proof}
	
	Next, we will introduce the ``freezing'' lemma, which is very useful
	for handling conditional expectation.
	\begin{lemma}\label{lem:freezing}
		(Freezing Lemma) Let $(\Omega,\F, \P)$ be a probability space. Let $(\Omega_1,\F_1)$, $(\Omega_2,\F_2)$ be two measurable spaces. Let $f:\Omega_1 \times \Omega_2 \rightarrow [0,\infty]$, $V:\Omega \rightarrow \Omega_1$, $W:\Omega \rightarrow \Omega_2$ be three measurable functions. If $V$ and $W$ are $\P$-independent, then 
		\[ \E[f(V,W)|V]= \Big[ \E[f(v,W)] \Big]_{v=V} \quad \text{almost surely,}\]
		where the right hand side is the composition 
		\[ \Big[ \E[f(v,W)] \Big]_{v=V}  =  \Big( v \mapsto \E[f(v,W)] \Big) \circ V . \]
	\end{lemma}
	
	\begin{proof}
		See the proof for lemma 8 in \cite{cesari2021nearestneighborcharacterizationlebesgue}.
	\end{proof}

	\begin{lemma}\label{lem:condtional11.6}
		Assume that the setup is the same as that in Lemma
		\ref{lem:variance_term}. In addition, let $Z=(X,Y)$, $Z_i=(X_i,Y_i)$, and
		$g_\eta(X,Y)=|\eta(X)-Y|^2-|\eta_\T(X)-Y|^2$. 
		We define $A \coloneqq \big\{  |\epsilon|\leq t_n \big\}= \big\{  |Y
		- \eta(X) |\leq t_n \big\}$. $B \coloneqq \max\big((2M_\eta + t_n)^4, (M_n + M_\eta + t_n)^4 \big)$.
		Then, we have
		\begin{align*}
			&\P \Bigg\{  \exists \eta \in \F_\T: \frac{\sum_{i=1}^n g^2_\eta(Z_i)/n - \E[g^2_\eta(Z)|A]}{\alpha+\beta+\sum_{i=1}^n g^2_\eta(Z_i)/n + \E[g^2_\eta(Z)|A]} >\delta \Bigg| A_n \Bigg\}\\
			& \hspace{0.5cm} \leq 4 \E \Big[ \writing{N \Big( \frac{\delta(\alpha+\beta)}{5},\  \big\{ g_\eta:\eta \in \F_\T \big\},\  \| \cdot \|_{Z_1^n, L_1} \Big)} \Big| A_n \Big] \cdot \exp\Big\{ -\frac{3(\alpha+\beta)\delta^2 n}{40 B} \Big\},
		\end{align*}
		where $\alpha$, $\beta$, and $\delta$ are the same as those in Lemma \ref{lem:variance_term}. 
	\end{lemma}
	
	\begin{proof}
		This lemma is an extension of Theorem 11.6 in
		\cite{GyorfiKohlerKrzyzakWalk2002} conditional on the event
		$A_n$. Similar to the proof in
		\cite{GyorfiKohlerKrzyzakWalk2002}, our proof is finished in
		three steps. 
		
		\textbf{Step 1.}	
		Let $B  \coloneqq \max\big((2M_\eta + t_n)^4, (M_n + M_\eta + t_n)^4
		\big) \leq (M_n+3M_\eta+2t_n)^4 \eqqcolon B^\prime$. Then, when the
		event $A$ holds, $g^2_\eta(Z)\cdot \mathbbm{1}(A)\leq
		B^\prime$. This is because for $\epsilon \in A$,
		\[ -(2M_\eta + t_n)^2 \leq -|\eta_\T(X)-Y|^2\leq g_\eta(Z)\leq
		|\eta(X)-Y|^2 \leq (M_n + M_\eta + t_n)^2.\]
		
		With the notation $\E[g^2_\eta(Z)|A,Z_1^n] \coloneqq \E[g^2_\eta(Z)\cdot
		\mathbbm{1}(A)|Z_1^n]/\P(A)$, we may pick a function $\eta_n
		\in \F_\T$ (if such a function exists), potentially depending on $Z_1^n$,
		such that,  
		\[ \frac{1}{n} \sum_{i=1}^n g^2_{\eta_n}(Z_i)-
		\E[g^2_{\eta_n}(Z)|A,Z_1^n]>\delta \Big(\alpha+\beta+\frac{1}{n}
		\sum_{i=1}^n g^2_{\eta_n}(Z_i) +
		\E[g^2_{\eta_n}(Z)|A,Z_1^n] \Big). \]
		Otherwise we pick an arbitrary function in $\F_\T$. 
		Let $Z_1^{\prime, n}$ be an i.i.d. copy of $Z_1^n$.  In this
		step, we aim to show that the target probability is upper
		bounded by the following probability up to a constant,
		{\small
			\begin{equation}\label{eq:thm11.6step1}
				\P \Big\{ \exists \eta \in \F_\T:
				\frac{1}{n}\sum_{i=1}^n
				g^2_\eta(Z_i)-\frac{1}{n}\sum_{i=1}^n
				g^2_\eta(Z_i^\prime) >\frac{3\delta}{8}
				\Big(2\alpha+2\beta+\frac{1}{n}\sum_{i=1}^n
				g^2_\eta(Z_i)+\frac{1}{n}\sum_{i=1}^n
				g^2_\eta(Z_i^\prime) \Big) \Big| A_n, A_n^\prime \Big\}.
			\end{equation}
		}
		
		To do so, we start from the probability
		in~\eqref{eq:thm11.6step1} to find a lower bound.
		{\small
			\begin{align*}
				\eqref{eq:thm11.6step1} &\geq \P \Big\{
				\frac{1}{n}\sum_{i=1}^n
				g^2_{\eta_n}(Z_i)-\frac{1}{n}\sum_{i=1}^n
				g^2_{\eta_n}(Z_i^\prime)
				>\frac{3\delta}{8}\Big(2\alpha+2\beta+\frac{1}{n}\sum_{i=1}^n
				g^2_{\eta_n}(Z_i)+\frac{1}{n}\sum_{i=1}^n
				g^2_{\eta_n}(Z_i^\prime) \Big)
				\Big| A_n, A_n^\prime
				\Big\}\\
				&\geq \P \Big\{  \frac{1}{n}\sum_{i=1}^n
				g^2_{\eta_n}(Z_i)- \E[g^2_{\eta_n}(Z)|A,Z_1^n] >\delta
				\Big(\alpha+\beta+\frac{1}{n}\sum_{i=1}^n g^2_{\eta_n}(Z_i)
				+ \E[g^2_{\eta_n}(Z)|A,Z_1^n] \Big),\\
				&\hspace{0.5in} \frac{1}{n}\sum_{i=1}^n
				g^2_{\eta_n}(Z_i^\prime) - \E[g^2_{\eta_n}(Z)|A,Z_1^n] \leq
				\frac{\delta}{4} \Big(\alpha+\beta+\frac{1}{n}\sum_{i=1}^n
				g^2_{\eta_n}(Z_i^\prime) + \E[g^2_{\eta_n}(Z)|A,Z_1^n] \Big)
				\Big| A_n, A_n^\prime \Big\}.
			\end{align*}
		}
		The last inequality above holds because if the event in last
		probability is true, then the two conditions imply that 
		\begin{align*}
			\frac{1}{n}\sum_{i=1}^n g^2_{\eta_n}(Z_i)-\frac{1}{n}\sum_{i=1}^n g^2_{\eta_n}(Z_i^\prime)&>\frac{3}{4}\delta(\alpha+\beta)+\frac{\delta}{n}\sum_{i=1}^n g^2_{\eta_n}(Z_i)-\frac{\delta}{4n}\sum_{i=1}^n g^2_{\eta_n}(Z_i^\prime) +\frac{3\delta}{4} \E[g^2_{\eta_n}(Z)|A,Z_1^n],
		\end{align*}
		which is equivalent to
		\begin{align*}
			(1-\frac{5 \delta}{8})\Big(\frac{1}{n}\sum_{i=1}^n g^2_{\eta_n}(Z_i)-\frac{1}{n}\sum_{i=1}^n g^2_{\eta_n}(Z_i^\prime)\Big) &>\frac{3 \delta}{8}\Big(2\alpha+2\beta+\frac{1}{n}\sum_{i=1}^n g^2_{\eta_n}(Z_i)+\frac{1}{n}\sum_{i=1}^n g^2_{\eta_n}(Z_i^\prime)\Big)\\
			&\hspace{0.2in}+\frac{3\delta}{4} \E[g^2_{\eta_n}(Z)|A,Z_1^n].
		\end{align*}
		The last inequality follows from the facts that
		$0<1-\frac{5}{8}\delta<1$, 
		$\E[g^2_{\eta_n}(Z)|A,Z_1^n]\geq 0$, and $\alpha, \beta >0$. 
		
		Next, note that both $\mathbbm{1}(A_n)$ and 
		\[ \mathbbm{1} \Big(\frac{1}{n}\sum_{i=1}^n g^2_{\eta_n}(Z_i)- \E[g^2_{\eta_n}(Z)|A,Z_1^n] >\delta (\alpha+\beta+\frac{1}{n}\sum_{i=1}^n g^2_{\eta_n}(Z_i) + \E[g^2_{\eta_n}(Z)|A,Z_1^n])\Big) \]
		are $\sigma(Z_1^n)$-measurable. Applying the properties
		of conditional expectation, we have
		{\small 
			\begin{align*}
				&\eqref{eq:thm11.6step1}\geq \E \Bigg\{
				\mathbbm{1}(A_n) \cdot \mathbbm{1} \Big(\frac{1}{n}\sum_{i=1}^n g^2_{\eta_n}(Z_i)- \E[g^2_{\eta_n}(Z)|A,Z_1^n] >\delta (\alpha+\beta+\frac{1}{n}\sum_{i=1}^n g^2_{\eta_n}(Z_i) + \E[g^2_{\eta_n}(Z)|A,Z_1^n])\Big)\\
				&\hspace{0.5in} \cdot \P\Big( \frac{1}{n}\sum_{i=1}^n
				g^2_{\eta_n}(Z_i^\prime) - \E[g^2_{\eta_n}(Z)|A,Z_1^n] \leq
				\frac{\delta}{4} (\alpha+\beta+\frac{1}{n}\sum_{i=1}^n
				g^2_{\eta_n}(Z_i^\prime) + \E[g^2_{\eta_n}(Z)|A,Z_1^n]),
				A_n^\prime \Big| Z_1^n  \Big)  \Bigg\} \\
				& \hspace{0.5in} \cdot \frac{1}{\P(A_n \cap A_n^\prime)}.
			\end{align*}
		}
		In the above display, if we could bound the conditional probability in
		the second row, then a desired bound for the target probability in the
		form~\eqref{eq:thm11.6step1} would follow. In the following, we choose to
		bound the probability of the complement event based on the fact that
		{\small
			\begin{align*}
				&1 - \P\Big( \frac{1}{n}\sum_{i=1}^n g^2_{\eta_n}(Z_i^\prime)- \E[g^2_{\eta_n}(Z)|A,Z_1^n] \leq \frac{\delta}{4} (\alpha+\beta+\frac{1}{n}\sum_{i=1}^n g^2_{\eta_n}(Z_i^\prime) + \E[g^2_{\eta_n}(Z)|A,Z_1^n]), A_n^\prime \Big| Z_1^n  \Big)/\P(A_n^\prime)\\
				& = \P\Big( \frac{1}{n}\sum_{i=1}^n
				g^2_{\eta_n}(Z_i^\prime)- \E[g^2_{\eta_n}(Z)|A,Z_1^n] >
				\frac{\delta}{4} (\alpha+\beta+\frac{1}{n}\sum_{i=1}^n
				g^2_{\eta_n}(Z_i^\prime) + \E[g^2_{\eta_n}(Z)|A,Z_1^n]),
				A_n^\prime \Big| Z_1^n  \Big)/\P(A_n^\prime), 
			\end{align*}
		}
		almost surely.
		
		Now we fix $Z_1^n=z_1^n$, making $\eta_n$ non-random. Note that from the freezing lemma \ref{lem:freezing}, we have
		\[\E[g^2_{\eta_n}(Z)|A,Z_1^n] = \E_Z[g^2_{\eta_n(Z_1^n)}(Z)|A] \ \text{a.s.}\] 
		This implies that we can obtain the desired bound by
		establishing 
		a bound for every fixed $z_1^n$. The way to derive such a
		bound is to apply the Chebyshev inequality. 
		\begin{align*}
			&\P\Big( \frac{1}{n}\sum_{i=1}^n g^2_{\eta_n}(Z_i^\prime)- \E[g^2_{\eta_n}(Z)|A] > \frac{\delta}{4} (\alpha+\beta+\frac{1}{n}\sum_{i=1}^n g^2_{\eta_n}(Z_i^\prime) + \E[g^2_{\eta_n}(Z)|A])  \Big| A_n^\prime  \Big)\\
			&\leq \P\Big( \frac{1}{n}\sum_{i=1}^n g^2_{\eta_n}(Z_i^\prime)- \E[g^2_{\eta_n}(Z)|A] > \frac{\delta}{4} (\alpha+\beta + \E[g^2_{\eta_n}(Z)|A])  \Big| A_n^\prime  \Big)\\
			&\leq \E \Bigg\{  \mathbbm{1}(A_n^\prime)\cdot \frac{\Big| \frac{1}{n}\sum_{i=1}^n g^2_{\eta_n}(Z_i^\prime)- \E[g^2_{\eta_n}(Z)|A] \Big|^2}{\Big|  \frac{\delta}{4} (\alpha+\beta + \E[g^2_{\eta_n}(Z)|A])  \Big|^2}  \Bigg\}/\P(A_n^\prime) = \frac{ \Var \big(  g^2_{\eta_n}(Z)  \big| A \big)}{n\delta^2(\alpha+\beta + \E[g^2_{\eta_n}(Z)|A] )^2/16}.
		\end{align*}	
		To derive a more explicit bound, we further upper bound $\Var \Big(
		g^2_{\eta_n}(Z)  \Big| A \Big)$ as
		\begin{align*}
			\Var \Big(  g^2_{\eta_n}(Z)  \Big| A \Big) &= \E \Big[ g^2_{\eta_n}(Z) \cdot \big(  g^2_{\eta_n}(Z) - \E[g^2_{\eta_n}(Z)|A]  \big) \Big| A \Big]\\
			&\leq \E\Big[ g^2_{\eta_n}(Z) \cdot \big(  B^\prime -\E[g^2_{\eta_n}(Z)|A]  \big) \Big| A \Big] = \big(  B^\prime -\E[g^2_{\eta_n}(Z)|A]  \big) \cdot  \E[g^2_{\eta_n}(Z)|A].
		\end{align*}
		Based on the fact that $f(x) \coloneqq
		\frac{x(B-x)}{n\delta^2(\alpha+\beta+x)^2}\leq
		\frac{B^2}{4n\delta^2(\alpha+\beta)(B+\alpha+\beta)}$, we have
		\begin{align*}
			&\P\Big( \frac{1}{n}\sum_{i=1}^n g^2_{\eta_n}(Z_i^\prime)- \E[g^2_{\eta_n}(Z)|A] > \frac{\delta}{4} (\alpha+\beta+\frac{1}{n}\sum_{i=1}^n g^2_{\eta_n}(Z_i^\prime) + \E[g^2_{\eta_n}(Z)|A])  \Big| A_n^\prime  \Big)\\
			&\leq \frac{16 B^{\prime 2}}{4n\delta^2(\alpha+\beta)(B^\prime+\alpha+\beta)} < \frac{4 B^\prime}{n\delta^2(\alpha+\beta)}.
		\end{align*}
		Then, for $n>\frac{8B^\prime}{\delta^2(\alpha+\beta)}$, 
		\[ \P\Big( \frac{1}{n}\sum_{i=1}^n g^2_{\eta_n}(Z_i^\prime)- \E[g^2_{\eta_n}(Z)|A] > \frac{\delta}{4} (\alpha+\beta+\frac{1}{n}\sum_{i=1}^n g^2_{\eta_n}(Z_i^\prime) + \E[g^2_{\eta_n}(Z)|A])  \Big| A_n^\prime  \Big)\leq \frac{1}{2}. \]
		Note that $ B' = O \left( (\log n)^2 \right)= o(n)$. Thus,
		this bound holds when $n$ is large enough.
		
		Using this result and the freezing lemma~\ref{lem:freezing}, we have
		{\small
			\begin{align*}
				\eqref{eq:thm11.6step1} &\geq \frac{1}{2} \P\Big\{  \frac{1}{n}\sum_{i=1}^n g^2_{\eta_n}(Z_i)- \E[g^2_{\eta_n}(Z)|A,Z_1^n] >\delta (\alpha+\beta+\frac{1}{n}\sum_{i=1}^n g^2_{\eta_n}(Z_i) + \E[g^2_{\eta_n}(Z)|A,Z_1^n]) \Big| A_n \Big\}\\
				&=\frac{1}{2} \P\Big\{ \exists \eta \in \F_\T: \frac{1}{n} \sum_{i=1}^n g^2_\eta(Z_i)- \E[g^2_\eta(Z)|A] > \delta (\alpha+\beta+\frac{1}{n}\sum_{i=1}^n g^2_\eta(Z_i) + \E[g^2_\eta(Z)|A]) \Big| A_n \Big\}.
			\end{align*}
		}
		This is equivalent to the following bound for the target
		probability when $n>\frac{8 B^\prime}{\delta^2(\alpha+\beta)}$:
		{\small
			\begin{align*}
				&\P \Bigg\{  \exists \eta \in \F_\T: \frac{\sum_{i=1}^n g^2_\eta(Z_i)/n - \E[g^2_\eta(Z)|A]}{\alpha+\beta+\sum_{i=1}^n g^2_\eta(Z_i)/n + \E[g^2_\eta(Z)|A]} >\delta \Bigg| A_n \Bigg\}\\
				&\leq 2 \P \Big\{ \exists \eta \in \F_\T: \frac{1}{n}\sum_{i=1}^n g^2_\eta(Z_i)-\frac{1}{n}\sum_{i=1}^n g^2_\eta(Z_i^\prime) >\frac{3\delta}{8}(2\alpha+2\beta+\frac{1}{n}\sum_{i=1}^n g^2_\eta(Z_i)+\frac{1}{n}\sum_{i=1}^n g^2_\eta(Z_i^\prime)) \Big| A_n, A_n^\prime \Big\}\\
				&=2\cdot \eqref{eq:thm11.6step1},
			\end{align*}
		}
		When $n\leq \frac{8 B^\prime}{\delta^2(\alpha+\beta)}$,  the
		right hand side of the target inequality, namely $4\exp\big\{-\frac{3(\alpha+\beta)\delta^2 n}{40 B^\prime} \big\}$, is
		larger than 1. Therefore, it suffices to
		bound~\eqref{eq:thm11.6step1} for a large $n$. Step 1 is finished.  
		
		\textbf{Step 2.} 
		In this step, we introduce the Rademacher sequence and bound 
		the probability in \eqref{eq:thm11.6step1} by one that can be
		directly handled using the empirical process tools. 
		Let $U_1,\ldots, U_n$ be i.i.d. random variables uniformly distributed on
		$\{-1,1\}$, independent of $Z_1^n$ and $Z_1^{\prime
			n}$. Then, from the facts that the joint distribution of
		$Z_1^n$, $Z_1^{\prime n}$ remains the same if we randomly swap
		any $Z_i$ with $Z_i^\prime$ and that the value of
		$\frac{1}{n}\sum_{i=1}^n [g^2_\eta(Z_i)+g^2_\eta(Z_i^\prime)]$
		remains the same after such swaps, we have:
		\begin{align}
			\label{eq:thm11.6step2}
			\nonumber
			\eqref{eq:thm11.6step1} &= \P \Big\{ \exists \eta \in
			\F_\T:
			\frac{1}{n}\sum_{i=1}^n U_i(
			g^2_\eta(Z_i)-g^2_\eta(Z_i^\prime))
			>\frac{3\delta}{8}(2\alpha+2\beta+\frac{1}{n}\sum_{i=1}^n
			g^2_\eta(Z_i)+\frac{1}{n}\sum_{i=1}^n
			g^2_\eta(Z_i^\prime)) \Big|
			A_n, A_n^\prime \Big\}\\
			\nonumber
			&\leq \P \Big\{ \exists \eta \in \F_\T:
			\frac{1}{n}\sum_{i=1}^n U_i g^2_\eta(Z_i)
			>\frac{3\delta}{8}(\alpha+\beta+\frac{1}{n}\sum_{i=1}^n
			g^2_\eta(Z_i)) \Big| A_n \Big\}\\
			\nonumber
			&\hspace{0.2in} + \P \Big\{ \exists \eta \in \F_\T: \frac{1}{n}\sum_{i=1}^n U_i g^2_\eta(Z_i^\prime) <-\frac{3\delta}{8}(\alpha+\beta+\frac{1}{n}\sum_{i=1}^n g^2_\eta(Z_i^\prime)) \Big| A_n^\prime \Big\}\\
			&=2\P \Big\{ \exists \eta \in \F_\T: \frac{1}{n}\sum_{i=1}^n U_i g^2_\eta(Z_i) >\frac{3\delta}{8}(\alpha+\beta+\frac{1}{n}\sum_{i=1}^n g^2_\eta(Z_i)) \Big| A_n \Big\},
		\end{align}
		where the last equality follows from the fact that $Z_1^n$ and $Z_1^{\prime,
			n}$ follow the same distribution, $U_i$ and
		$-U_i$ follow the same distribution, and $U_i$'s are independent of $Z_1^n$ and $Z_1^{\prime n}$.
		
		\textbf{Step 3.}
		In this step, we further bound the probability~\eqref{eq:thm11.6step2} from step 2
		using the metric entropy and the Hoeffding's inequality.
		
		For fixed $Z_1^n=z_1^n$, let $\mathcal{G}_r$ be an r-cover of
		$\{ g^2_\eta: \eta \in \F_\T \}$ on $z_1^n$ with respect to
		the empirical $L_1$-norm $\| u \|_{z_1^n, L_1} = \frac{1}{n} \sum_{i=1}^n |u(z_i)
		|$. Then $\forall\eta \in \F_\T$, $\exists h \in
		\mathcal{G}_r$, s.t. $0\leq h(Z_i)\mathbbm{1}(A_n)\leq
		B^\prime$, as $g^2_\eta \leq B^\prime$, and $\frac{1}{n}
		\sum_{i=1}^n |h(z_i)-g^2_\eta(z_i)|<r$. We can replace
		$g^2_\eta$ in~\eqref{eq:thm11.6step2} by $h$ using the following observations:
		\begin{align*}
			&\frac{1}{n} \sum_{i=1}^n U_i g^2_\eta(z_i) = \frac{1}{n} \sum_{i=1}^n U_i h(z_i)+\frac{1}{n} \sum_{i=1}^n U_i (g^2_\eta(z_i)-h(z_i)) \leq \frac{1}{n} \sum_{i=1}^n U_i h(z_i)+r,
		\end{align*}
		and 
		\begin{align*}
			&\frac{1}{n} \sum_{i=1}^n g^2_\eta(z_i) \geq \frac{1}{n} \sum_{i=1}^n h(z_i) - \frac{1}{n} \sum_{i=1}^n |g^2_\eta(z_i)-h(z_i)| \geq \frac{1}{n} \sum_{i=1}^n h(z_i) - r.
		\end{align*}	
		Setting $r=\frac{\delta(\alpha+\beta)}{5}$, as $0 < \delta
		\leq \frac{1}{2}$, 
		\[ \frac{3\delta(\alpha+\beta)}{8}-\frac{3\delta r}{8}-r \geq \frac{3\delta(\alpha+\beta)}{8} - \frac{3\delta(\alpha+\beta)}{40} - \frac{\delta(\alpha+\beta)}{5} \geq \frac{\delta(\alpha+\beta)}{10}. \]
		Therefore, 
		{\small
			\begin{align*}
				&\mathbbm{1}(A_n) \P \Big\{ \exists \eta \in \F_\T: \frac{1}{n}\sum_{i=1}^n U_i g^2_\eta(Z_i) >\frac{3\delta}{8}(\alpha+\beta+\frac{1}{n}\sum_{i=1}^n g^2_\eta(Z_i)) \Big| Z_1^n \Big\}\\
				&\leq \mathbbm{1}(A_n) \P \Big\{ \exists h \in
				\mathcal{G}_r(Z_1^n): \frac{1}{n}\sum_{i=1}^n U_i
				h(Z_i)
				>\frac{\delta(\alpha+\beta)}{10}+\frac{3\delta}{8}
				\cdot \frac{1}{n} \sum_{i=1}^n h(Z_i) \Big| Z_1^n \Big\}\ \text{a.s.}\\
				&\leq \mathbbm{1}(A_n) N \Big(
				\frac{\delta(\alpha+\beta)}{5},\  \big\{
				g_\eta:\eta \in \F_\T \big\},\  \| \cdot \|_{z_1^n,L_1} \Big)\\
				& \hspace{0.5in} \cdot \max_{h \in \mathcal{G}_r(Z_1^n) } \P \Big\{ \frac{1}{n}\sum_{i=1}^n U_i h(Z_i) >\frac{\delta(\alpha+\beta)}{10}+\frac{3\delta}{8n} \sum_{i=1}^n h(Z_i) \Big| Z_1^n \Big\} \ \text{a.s.},
			\end{align*}
		}
		where the last inequality follows from the union bound of conditional probability.
		
		For every fixed $Z_1^n=z_1^n$, $U_ih(z_i)$ are independent
		mean-zero random variables satisfying $-h(z_i)\leq U_i h(z_i)\leq
		h(z_i)$. Applying the Hoeffding's inequality, we obtain 
		\begin{align*}
			&\P \Big\{ \frac{1}{n}\sum_{i=1}^n U_i h(z_i) >\frac{\delta(\alpha+\beta)}{10}+\frac{3\delta}{8n} \sum_{i=1}^n h(z_i)  \Big\} \leq \exp \Big\{ - \frac{2n^2(\delta(\alpha+\beta)/10+3\delta \sum_{i=1}^n h(z_i)/(8n))^2}{4\sum_{i=1}^n h^2(z_i)}  \Big\} .
		\end{align*}
		Based on the tower property, 
		{\small
			\begin{align*}
				\eqref{eq:thm11.6step2}	&= 2 \P \Big\{ \exists \eta \in \F_\T: \frac{1}{n}\sum_{i=1}^n U_i g^2_\eta(Z_i) >\frac{3\delta}{8}(\alpha+\beta+\frac{1}{n}\sum_{i=1}^n g^2_\eta(Z_i)) \Big| A_n \Big\}\\
				&= 2\E \Big[ \mathbbm{1}(A_n) \cdot \P\Big\{
				\exists \eta \in \F_\T: \frac{1}{n}\sum_{i=1}^n U_i
				g^2_\eta(Z_i)
				>\frac{3\delta}{8}(\alpha+\beta+\frac{1}{n}\sum_{i=1}^n
				g^2_\eta(Z_i)) \Big| Z_1^n \Big\} \Big] /\P(A_n).
			\end{align*}
		}
		Plugging in the result obtained from applying the Hoeffding's
		inequality, together with the ``freezing lemma''~\ref{lem:freezing}, 
		{\small 
			\begin{align*}
				\eqref{eq:thm11.6step2} &\leq 2\E \Bigg\{  N \Big(
				\frac{\delta(\alpha+\beta)}{5},\
				\big\{ g_\eta:\eta \in \F_\T
				\big\},\  \| \cdot
				\|_{z_1^n,L_1} \Big) \cdot
				\mathbbm{1}(A_n) \\
				& \hspace{0.5in} \cdot \exp \Big\{ -
				\frac{2n^2(\delta(\alpha+\beta)/10+3\delta
					\sum_{i=1}^n h(Z_i)/(8n))^2}{4\sum_{i=1}^n
					h^2(Z_i)}  \Big\}   \Bigg\}/\P(A_n).
			\end{align*}
		}
		The exponential term in the above display can be further
		bounded as 
		{\small
			\begin{align*}
				\exp \Big\{ -
				\frac{2n^2(\delta(\alpha+\beta)/10+3\delta
					\sum_{i=1}^n h(Z_i)/(8n))^2}{4\sum_{i=1}^n
					h^2(Z_i)}  \Big\}
				& \leq
				\exp \Big\{ - \frac{2n^2(\delta(\alpha+\beta)/10+3\delta \sum_{i=1}^n
					h(Z_i)/(8n))^2}{4B^\prime \sum_{i=1}^n h(Z_i)}
				\Big\}\\
				&\leq   \exp \Big\{ - \frac{9\delta^2}{128}\cdot \frac{(4n(\alpha+\beta)/15+\sum h(Z_i))^2}{B^\prime \sum h(Z_i)}  \Big\}.   
			\end{align*}
		}
		Note that $\frac{(a+y)^2}{y}\geq \frac{(a+a)^2}{a}=4a$ for
		$a>0$, $y>0$. Applying this to bound the exponential term,
		together with the previous results, we have 
		\begin{align*}
			\eqref{eq:thm11.6step2}  \leq 2 \E \Bigg\{  N \Big(
			\frac{\delta(\alpha+\beta)}{5},\  \big\{ g_\eta:\eta \in
			\F_\T \big\},\  \| \cdot \|_{z_1^n,L_1} \Big) \cdot \mathbbm{1}(A_n) \cdot \exp \Big\{ - \frac{3(\alpha+\beta)\delta^2 n}{40B^\prime}  \Big\}   \Bigg\}/\P(A_n).
		\end{align*}
		
		Therefore, combining the results of step 1, step 2, and the
		above bound, our final bound for the target probability is
		{\small
			\begin{align*}
				&\P \Bigg\{  \exists \eta \in \F_\T: \frac{\sum_{i=1}^n g^2_\eta(Z_i)/n - \E[g^2_\eta(Z)|A]}{\alpha+\beta+\sum_{i=1}^n g^2_\eta(Z_i)/n + \E[g^2_\eta(Z)|A]} >\delta \Bigg| A_n \Bigg\}\\
				&\leq 2 \P \Big\{ \exists \eta \in \F_\T: \frac{1}{n}\sum_{i=1}^n g^2_\eta(Z_i)-\frac{1}{n}\sum_{i=1}^n g^2_\eta(Z_i^\prime) >\frac{3\delta}{8}(2\alpha+2\beta+\frac{1}{n}\sum_{i=1}^n g^2_\eta(Z_i)+\frac{1}{n}\sum_{i=1}^n g^2_\eta(Z_i^\prime)) \Big| A_n, A_n^\prime \Big\}\\
				&\leq 4\P \Big\{ \exists \eta \in \F_\T: \frac{1}{n}\sum_{i=1}^n U_i g^2_\eta(Z_i) >\frac{3\delta}{8}(\alpha+\beta+\frac{1}{n}\sum_{i=1}^n g^2_\eta(Z_i)) \Big| A_n \Big\}\\
				&\leq 4 \E \Bigg\{  N \Big(
				\frac{\delta(\alpha+\beta)}{5},\  \big\{ g_\eta:\eta \in
				\F_\T \big\},\  \| \cdot \|_{Z_1^n, L_1} \Big) \cdot \mathbbm{1}(A_n) \cdot \exp \Big\{ - \frac{3(\alpha+\beta)\delta^2 n}{40B^\prime}  \Big\}   \Bigg\}/\P(A_n)\\
				&= 4 \E \Bigg\{  N \Big( \frac{\delta(\alpha+\beta)}{5},\  \big\{ g_\eta:\eta \in \F_\T \big\},\  \| \cdot \|_{Z_1^n, L_1} \Big) \Bigg| A_n \Bigg\} \cdot  \exp \Big\{ - \frac{3(\alpha+\beta)\delta^2 n}{40B^\prime}  \Big\}.
			\end{align*}
		}
		Note that the above argument also holds if we replace
		$B^\prime$ by $B$.
	\end{proof}

	\begin{lemma}\label{lem:sum-depth}
		For any $\gamma>0$, and integers $1\leq \D_1< \D_2$, we have 
		\[\sum_{\D=\D_1}^{\D_2} \exp\{ -\gamma \D \cdot 2^\D \} \leq (1+\frac{1}{\gamma})\exp\{ -\gamma \D_1 \cdot 2^{\D_1} \}. \]
	\end{lemma}
	
	\begin{proof}
		See the proof of Lemma G.7 in \cite{liu2026}.
	\end{proof}

	The following lemma is cited from the book by \cite{GyorfiKohlerKrzyzakWalk2002}.
	\begin{lemma}[Theorem 11.4 in \cite{GyorfiKohlerKrzyzakWalk2002}]\label{lem:bound_metric}
		Assume $|Y| \leq B$ {a.s.} and $B \geq 1$. Let $\F$ be a set of
		functions $f: \R^d \rightarrow \R$ and let $|f(x)| \leq B$, $B \geq
		1$. Then, for each $n \geq 1$,
		\begin{eqnarray*}
			&\P^n_{X, Y} \bigg(
			\exists f \in \F:\E(\eta (X) - Y)^2 - \E( \eta_0(X) - Y)^2 - \frac{1}{n} \sum_{i=1}^n
			\left( (\eta(X_i) - Y_i)^2 - (\eta_0(X_i) -
			Y_i)^2 \right)\\
			& \leq \epsilon \left( \alpha + \beta +\E(\eta (X) - Y)^2 - \E(
			\eta_0(X) - Y)^2 \right)
			\bigg)\\
			& \leq 14 \sup_{x_1^n}\mathcal{N}_1
			\left(\frac{\beta \epsilon}{20B}, \F, x_1^n \right)
			\exp \left( -\frac{\epsilon^2 (1- \epsilon) \alpha n }{ 214 (1+\epsilon)B^4} \right),
		\end{eqnarray*}
		where $\alpha, \beta >0$ and $ 0 < \epsilon \leq 1/2$. 
	\end{lemma}
	
	\bibliographystyle{plainnat} 
	\bibliography{./ref_tree}
	
\end{document}